\documentclass[12pt]{amsart}
\usepackage{amsmath,amssymb,mathtools}
\usepackage{microtype}
\usepackage{xcolor,enumitem,booktabs,array}
\usepackage[a4paper,total={160mm,240mm},left=20mm,top=20mm]{geometry}
\usepackage[unicode,hidelinks]{hyperref}
\hypersetup{pdftitle={A proof of Krattenthaler's Gog--Magog conjecture},pdfauthor={Tri Lai}}
\numberwithin{equation}{section}

\theoremstyle{plain}
\newtheorem{thm}{Theorem}[section]
\newtheorem{lem}[thm]{Lemma}
\newtheorem{cor}[thm]{Corollary}
\newtheorem{prop}[thm]{Proposition}

\newtheorem{clm}[thm]{Claim}

\theoremstyle{remark}
\newtheorem{rmk}[thm]{Remark}
\newtheorem{ex}[thm]{Example}

\newcommand{\Alt}{\operatorname{Alt}}
\newcommand{\Pf}{\operatorname{Pf}}
\newcommand{\Res}{\operatorname{Res}}

\begin{document}

\title[Krattenthaler's Gog--Magog conjecture]{A proof of Krattenthaler's Gog--Magog conjecture}

\author{Tri Lai}
\address{Department of Mathematics, University of Nebraska--Lincoln, Lincoln, NE 68505}
\email{tlai3@unl.edu}

\subjclass[2010]{05A15, 05-08}

\keywords{Alternating sign matrices, totally symmetric self-complementary plane partitions, Gog and Magog trapezoids, transfer matrices}

\date{\today}

\begin{abstract}
We prove Krattenthaler's refinement of the Gog--Magog conjecture. For every $m\geq0$ and $1\leq k\leq n$, the number of $[m,n,k]$-Gog trapezoids with $p$ minima and $q$ maxima equals the number of $[m,n,k]$-Magog trapezoids with $p$ maxima and $q$ minima. This extends Zeilberger's unrefined enumeration at $m=0$. We express the two generating polynomials in terms of transfer matrices on strict partitions and construct a matrix that intertwines the transfers and matches their boundary vectors.
\end{abstract}

\maketitle

\tableofcontents

%% ------------------------------------------------------------------
\section{Introduction}
Alternating sign matrices (ASMs) arise in Robbins and Rumsey's expansion of the $\lambda$-determinant, a generalization of Dodgson's condensation formula \cite{RR86}. An ASM is a square matrix with entries in $\{0,\pm1\}$ whose nonzero entries alternate in sign in each row and column, beginning and ending with $1$. Mills, Robbins, and Rumsey \cite{MRR2} conjectured that the number of ASMs of order $n$ is
\[
A_n=\prod_{j=0}^{n-1}\frac{(3j+1)!}{(n+j)!}.
\]
Zeilberger \cite{Zie1} proved this conjecture, and Kuperberg \cite{Kup} subsequently gave a shorter proof. The same product counts totally symmetric self-complementary plane partitions (TSSCPPs) in a $2n\times2n\times2n$ box and descending plane partitions (DPPs) with largest part at most $n$. For the history of these enumerations, see \cite{Bressoud,ProppASM}.

Gog and Magog trapezoids are arrays of positive integers satisfying interlacing conditions. At $m=0$ and $k=n$, the full triangles encode ASMs and TSSCPPs, respectively. Mills, Robbins, and Rumsey \cite[Conjecture~$7'$]{MRR3} introduced a pair of boundary statistics on each family at $m=0$ and conjectured that the corresponding pairs have the same joint distribution.

Zeilberger introduced the names Gog and Magog trapezoids and proved that the two families are equinumerous for each $(n,k)$ \cite[Lemma~1]{Zie1}. Krattenthaler \cite{Krat3} introduced a parameter $m$ controlling the upper bounds on the entries and extended the joint-distribution conjecture to these larger families \cite[Conjecture~5]{Krat2}. Zeilberger's result gives the unrefined specialization at $m=0$. Biane and Cheballah \cite{BC} introduced Gog and GOGAm pentagons and gave bijections in the cases of one or two diagonals. For two-diagonal Gog and Magog trapezoids, see \cite{BC2,Bet}. For left Gog and GOGAm trapezoids, see \cite{BC3}. Fischer \cite{Fischer} derived constant-term formulas for refined enumerations of Gog and Magog trapezoids. We prove Krattenthaler's conjecture.

Fix integers $m\geq 0$ and $1\leq k\leq n$. An \emph{$[m,n,k]$-Gog trapezoid} is an array of positive integers $G(i,j)$, indexed by $1\leq i\leq n$ and $1\leq j\leq\min(i,k)$, satisfying
\begin{align*}
G(i,j)&<G(i,j+1),\\
G(i+1,j)&\leq G(i,j)\leq G(i+1,j+1),\\
G(i,j)&\leq m+n-i+j,
\end{align*}
where each comparison between entries is imposed whenever both entries exist. The upper bound applies to every entry. We denote the number of such trapezoids by $G_{n,k}(m)$.

An \emph{$[m,n,k]$-Magog trapezoid} is an array of positive integers $M(i,j)$, for $1\le i\le n$ and $\max(1,i-k+1)\le j\le i$, such that
\begin{align*}
M(i+1,j)&\le M(i,j)\le M(i+1,j+1),\\
M(i,j)&\le m+j.
\end{align*}
Again, each comparison between entries is imposed whenever both entries exist, and the upper bound applies to every entry. We denote the number of these trapezoids by $M_{n,k}(m)$.

In the notation of \cite[Definitions~3 and~4]{Krat2}, we have
\[
 G(i,j)=a_{n+1-i,j},\qquad M(i,j)=b_{i-j+1,j}.
\]
For Gog trapezoids the bounds in column $k$ imply all the other bounds. In a row $i\ge k$, this follows from strict row increase. For $i<k$, we have $G(i,i)\le G(k,k)\le m+n$, and strict row increase gives $G(i,j)\le m+n-i+j$. For Magog trapezoids the bound $M(j,j)\le m+j$ implies the one for $M(i,j)$ by the first interlacing inequality.
\begin{ex}\label{example1}
We represent Gog and Magog trapezoids as triangular arrays. More precisely, the entry indexed by $(i,j)$ is placed in row $i$, with $(i+1,j)$ immediately below it to the left and $(i+1,j+1)$ immediately below it to the right, whenever these positions exist. Thus, the diagonal inequalities require that each entry be at least as large as its lower-left neighbor and at most as large as its lower-right neighbor, whenever these neighbors exist. In a Gog trapezoid, the entries in each row are also strictly increasing from left to right.

The following array is a $[3,8,5]$-Gog trapezoid. Row $i$ contains $\min(i,5)$ entries, so the trapezoid consists of $30$ entries in total. The upper bound for the entry indexed by $(i,j)$ is $m+n-i+j=11-i+j$.

\[
\begin{array}{r@{\qquad}*{12}{c}}
\scriptstyle i=1&&&&&&&&5&&&&\\
\scriptstyle i=2&&&&&&&5&&9&&&\\
\scriptstyle i=3&&&&&&3&&7&&10&&\\
\scriptstyle i=4&&&&&3&&6&&8&&10&\\
\scriptstyle i=5&&&&3&&4&&6&&9&&\underline{11}\\
\scriptstyle i=6&&&\mathbf{1}&&4&&6&&8&&\underline{10}&\\
\scriptstyle i=7&&\mathbf{1}&&2&&5&&7&&8&&\\
\scriptstyle i=8&\mathbf{1}&&2&&3&&5&&7&&&
\end{array}
\]

Similarly, the following array is a $[3,8,5]$-Magog trapezoid. Row $i$ consists of the entries $M(i,j)$ with $\max(1,i-4)\leq j\leq i$, so the trapezoid again contains $30$ entries. The upper bound for the entry indexed by $(i,j)$ is $m+j=3+j$.

\[
\begin{array}{r@{\qquad}*{12}{c}}
\scriptstyle i=1&&&&&2&&&&&&&\\
\scriptstyle i=2&&&&2&&4&&&&&&\\
\scriptstyle i=3&&&2&&3&&5&&&&&\\
\scriptstyle i=4&&1&&2&&5&&6&&&&\\
\scriptstyle i=5&\mathbf{1}&&2&&4&&5&&\underline{8}&&&\\
\scriptstyle i=6&&\mathbf{1}&&4&&4&&7&&\underline{9}&&\\
\scriptstyle i=7&&&2&&4&&5&&7&&9&\\
\scriptstyle i=8&&&&2&&4&&5&&8&&\underline{11}
\end{array}
\]
\end{ex}

We next introduce two statistics on Gog trapezoids and two corresponding statistics on Magog trapezoids.

A \emph{maximum} of an $[m,n,k]$-Gog trapezoid $G$ is an entry $G(i,k)$, with $k\leq i\leq n$, that attains its upper bound, so that
\[
G(i,k)=m+n-i+k.
\]
A \emph{minimum} of $G$ is an entry equal to $1$. We denote by $\min(G)$ and $\max(G)$ the numbers of minima and maxima of $G$, respectively.

Similarly, a \emph{maximum} of an $[m,n,k]$-Magog trapezoid $M$ is an entry $M(i,i)$, with $1\leq i\leq n$, that attains its upper bound, so that
\[
M(i,i)=m+i.
\]
A \emph{minimum} of $M$ is an entry $M(i,i-k+1)$, with $k\leq i\leq n$, that is equal to $1$. We denote by $\min(M)$ and $\max(M)$ the numbers of minima and maxima of $M$, respectively.

The two generating polynomials are
\[
\mathcal G_{m,n,k}(P,Q)
=\sum_{G}P^{\min(G)}Q^{\max(G)},\qquad
\mathcal M_{m,n,k}(P,Q)
=\sum_{M}P^{\max(M)}Q^{\min(M)},
\]
where the sums range over all $[m,n,k]$-Gog trapezoids $G$ and all $[m,n,k]$-Magog trapezoids $M$, respectively.

\begin{ex}\label{example2}
Consider the $[3,8,5]$-Gog trapezoid $G$ in Example~\ref{example1}. Its minima are indicated in boldface, while its maxima are underlined.

\begin{itemize}
\item The minima of $G$ are the entries $G(6,1)$, $G(7,1)$, and $G(8,1)$. Thus, $\min(G)=3$.

\item The statistic $\max(G)$ counts the entries $G(i,5)$, for $5\leq i\leq 8$, that attain their respective upper bounds. These are the rightmost entries in rows $5$ through $8$, whose upper bounds are $11,10,9,8$, respectively. Among these entries, $G(5,5)=11$ and $G(6,5)=10$ attain their upper bounds, whereas $G(7,5)=8<9$ and $G(8,5)=7<8$ do not. Hence, $\max(G)=2$.

\item The weight of $G$ is
\[
P^{\min(G)}Q^{\max(G)}=P^3Q^2.
\]
\end{itemize}

The minima and maxima of the $[3,8,5]$-Magog trapezoid $M$ in Example~\ref{example1} are indicated in the same manner.

\begin{itemize}
\item The statistic $\max(M)$ counts the entries $M(i,i)$, for $1\leq i\leq 8$, that attain their upper bounds $3+i$. These are the rightmost entries of the eight rows, whose upper bounds are $4,5,\dots,11$, respectively. Precisely three of these entries, namely, $M(5,5)=8$, $M(6,6)=9$, and $M(8,8)=11$, attain their upper bounds. Hence, $\max(M)=3$.

\item The statistic $\min(M)$ counts the entries $M(j+4,j)$, for $1\leq j\leq 4$, that are equal to $1$. These are the leftmost entries in rows $5$ through $8$. We have $M(5,1)=M(6,2)=1$ and $M(7,3)=M(8,4)=2$. Consequently, $\min(M)=2$. Note that the entry $M(4,1)=1$ is not counted, since it does not lie on the designated boundary.

\item The weight of $M$ is
\[
P^{\max(M)}Q^{\min(M)}=P^3Q^2.
\]
\end{itemize}
\end{ex}

Our main result is the following identity.

\begin{thm}[Gog--Magog Conjecture]\label{mainthm}
For all integers $m\geq 0$ and $1\leq k\leq n$,
\[
\mathcal G_{m,n,k}(P,Q)
=\mathcal M_{m,n,k}(P,Q).
\]
\end{thm}

Equivalently, for every pair of nonnegative integers $(p,q)$, the number of $[m,n,k]$-Gog trapezoids with exactly $p$ minima and $q$ maxima equals the number of $[m,n,k]$-Magog trapezoids with exactly $p$ maxima and $q$ minima.

For instance, when $m=3$, $k=5$, and $n=8$, there are $246\,556\,667\,205$ trapezoids in each family. Precisely $15\,512\,656\,875$ trapezoids in each family have weight $P^3Q^2$. The two trapezoids displayed in Example~\ref{example1} and analyzed in Example~\ref{example2} are representatives of the respective weight classes.

\begin{ex}\label{example3}
By specializing $P=Q=1$ in Theorem~\ref{mainthm}, we obtain the equinumeracy of $[m,n,k]$-Gog and $[m,n,k]$-Magog trapezoids. Table~\ref{tab:gog-magog-totals} lists the common count of $[3,n,5]$-Gog and $[3,n,5]$-Magog trapezoids for several small values of $n$.

\begin{table}[ht]
\centering
\begin{tabular}{rr}
\toprule
$n$ & Number of $[3,n,5]$-Gog trapezoids\\
\midrule
$5$ & $403\,572$\\
$6$ & $25\,924\,408$\\
$7$ & $2\,259\,653\,736$\\
$8$ & $246\,556\,667\,205$\\
$9$ & $32\,142\,219\,623\,160$\\
$10$ & $4\,858\,873\,341\,384\,194$\\
$11$ & $833\,704\,358\,724\,735\,030$\\
$12$ & $159\,726\,225\,881\,206\,391\,160$\\
\bottomrule
\end{tabular}
\caption{The common enumeration of $[3,n,5]$-Gog and $[3,n,5]$-Magog trapezoids for $n=5,6,\dots,12$.}\label{tab:gog-magog-totals}
\end{table}
\end{ex}

\begin{ex}\label{example4}
To illustrate the refined enumeration in Theorem~\ref{mainthm}, we consider the families of $[1,3,2]$-Gog and $[1,3,2]$-Magog trapezoids.

A $[1,3,2]$-Gog trapezoid $G$ consists of the five entries
\[
G(1,1);\qquad G(2,1),G(2,2);\qquad G(3,1),G(3,2).
\]
The upper bound for the entry $G(i,j)$ is $m+n-i+j=4-i+j$. In particular,
\[
\begin{aligned}
G(1,1)&\leq 4,\\
G(2,1)&\leq 3,\qquad G(2,2)\leq 4,\\
G(3,1)&\leq 2,\qquad G(3,2)\leq 3.
\end{aligned}
\]

A $[1,3,2]$-Magog trapezoid $M$ also consists of the five entries
\[
M(1,1);\qquad M(2,1),M(2,2);\qquad M(3,2),M(3,3).
\]
The upper bound for the entry $M(i,j)$ is $m+j=1+j$. Hence,
\[
\begin{aligned}
M(1,1)&\leq 2,\\
M(2,1)&\leq 2,\qquad M(2,2)\leq 3,\\
M(3,2)&\leq 3,\qquad M(3,3)\leq 4.
\end{aligned}
\]

The statistic $\min(G)$ counts all entries of $G$ that are equal to $1$, whereas $\max(G)$ counts the occurrences of the equalities $G(2,2)=4$ and $G(3,2)=3$.

On the Magog side, the statistic $\max(M)$ counts the occurrences of the equalities $M(1,1)=2$, $M(2,2)=3$, and $M(3,3)=4$, whereas $\min(M)$ counts the occurrences of the equalities $M(2,1)=1$ and $M(3,2)=1$.

Two examples of such trapezoids are displayed below, with a Gog trapezoid on the left and a Magog trapezoid on the right.

{\setlength{\arraycolsep}{4pt}
\[
\begin{array}{r@{\qquad}*{4}{c}}
\scriptstyle i=1&&&3&\\
\scriptstyle i=2&&2&&\underline{4}\\
\scriptstyle i=3&\mathbf{1}&&\underline{3}&
\end{array}
\qquad\qquad\qquad
\begin{array}{r@{\qquad}*{4}{c}}
\scriptstyle i=1&&1&&\\
\scriptstyle i=2&\mathbf{1}&&\underline{3}&\\
\scriptstyle i=3&&2&&\underline{4}
\end{array}
\]}

The Gog trapezoid on the left has one minimum and two maxima, and hence has weight $PQ^2$. The Magog trapezoid on the right has two maxima and one minimum, and hence has weight $P^2Q$. Note that its entry $M(1,1)=1$ is not counted as a minimum.

\medskip

\noindent\emph{The complete enumeration.}
There are $35$ trapezoids in each family. Table~\ref{tab:refined-small} lists them by weight. For convenience, each array is represented by listing its entries row by row, with consecutive rows separated by vertical bars. Thus, $3\,|\,24\,|\,13$ represents the Gog trapezoid displayed above, while $1\,|\,13\,|\,24$ represents the Magog trapezoid displayed above. Recall that the weight of a Gog trapezoid $G$ is $P^{\min(G)}Q^{\max(G)}$, whereas the weight of a Magog trapezoid $M$ is $P^{\max(M)}Q^{\min(M)}$.

\begin{table}[htbp]
\centering
\small
\begin{tabular}{@{}lc>{\raggedright\arraybackslash}p{5.6cm}>{\raggedright\arraybackslash}p{5.6cm}@{}}
\toprule
Weight & Number & Gog trapezoids with this weight & Magog trapezoids with this weight\\
\midrule
$Q$ & $2$ & $2\,|\,23\,|\,23$,\ $3\,|\,23\,|\,23$ & $1\,|\,12\,|\,22$,\ $1\,|\,12\,|\,23$\\
$Q^{2}$ & $5$ & $2\,|\,24\,|\,23$,\ $3\,|\,24\,|\,23$,\ $3\,|\,34\,|\,23$,\ $4\,|\,24\,|\,23$,\ $4\,|\,34\,|\,23$ & $1\,|\,11\,|\,11$,\ $1\,|\,11\,|\,12$,\ $1\,|\,11\,|\,13$,\ $1\,|\,12\,|\,12$,\ $1\,|\,12\,|\,13$\\
$P$ & $2$ & $2\,|\,23\,|\,12$,\ $3\,|\,23\,|\,12$ & $2\,|\,22\,|\,22$,\ $2\,|\,22\,|\,23$\\
$PQ$ & $5$ & $2\,|\,23\,|\,13$,\ $2\,|\,24\,|\,12$,\ $3\,|\,23\,|\,13$,\ $3\,|\,24\,|\,12$,\ $4\,|\,24\,|\,12$ & $1\,|\,12\,|\,24$,\ $1\,|\,13\,|\,23$,\ $1\,|\,13\,|\,33$,\ $2\,|\,12\,|\,22$,\ $2\,|\,12\,|\,23$\\
$PQ^{2}$ & $5$ & $2\,|\,24\,|\,13$,\ $3\,|\,24\,|\,13$,\ $3\,|\,34\,|\,13$,\ $4\,|\,24\,|\,13$,\ $4\,|\,34\,|\,13$ & $1\,|\,11\,|\,14$,\ $1\,|\,12\,|\,14$,\ $1\,|\,13\,|\,13$,\ $2\,|\,12\,|\,12$,\ $2\,|\,12\,|\,13$\\
$P^{2}$ & $3$ & $2\,|\,12\,|\,12$,\ $2\,|\,13\,|\,12$,\ $3\,|\,13\,|\,12$ & $2\,|\,22\,|\,24$,\ $2\,|\,23\,|\,23$,\ $2\,|\,23\,|\,33$\\
$P^{2}Q$ & $5$ & $2\,|\,13\,|\,13$,\ $2\,|\,14\,|\,12$,\ $3\,|\,13\,|\,13$,\ $3\,|\,14\,|\,12$,\ $4\,|\,14\,|\,12$ & $1\,|\,13\,|\,24$,\ $1\,|\,13\,|\,34$,\ $2\,|\,12\,|\,24$,\ $2\,|\,13\,|\,23$,\ $2\,|\,13\,|\,33$\\
$P^{2}Q^{2}$ & $3$ & $2\,|\,14\,|\,13$,\ $3\,|\,14\,|\,13$,\ $4\,|\,14\,|\,13$ & $1\,|\,13\,|\,14$,\ $2\,|\,12\,|\,14$,\ $2\,|\,13\,|\,13$\\
$P^{3}$ & $2$ & $1\,|\,12\,|\,12$,\ $1\,|\,13\,|\,12$ & $2\,|\,23\,|\,24$,\ $2\,|\,23\,|\,34$\\
$P^{3}Q$ & $2$ & $1\,|\,13\,|\,13$,\ $1\,|\,14\,|\,12$ & $2\,|\,13\,|\,24$,\ $2\,|\,13\,|\,34$\\
$P^{3}Q^{2}$ & $1$ & $1\,|\,14\,|\,13$ & $2\,|\,13\,|\,14$\\
\bottomrule
\end{tabular}
\caption{All $[1,3,2]$-Gog and $[1,3,2]$-Magog trapezoids by weight. The second column gives the multiplicity in each family.}\label{tab:refined-small}
\end{table}

Within each weight class, the two lists have the same size, as asserted by Theorem~\ref{mainthm}. Each list is in lexicographic order. The order carries no claim of a particular bijection.

Summing the weights over each family yields the same generating polynomial
\begin{align*}
\mathcal G_{1,3,2}(P,Q)
=\mathcal M_{1,3,2}(P,Q)
={}&\,\bigl(2Q+5Q^{2}\bigr)
+P\,\bigl(2+5Q+5Q^{2}\bigr)\\
&+P^{2}\,\bigl(3+5Q+3Q^{2}\bigr)
+P^{3}\,\bigl(2+2Q+Q^{2}\bigr).
\end{align*}
Specializing $P=Q=1$ recovers the common enumeration
\[
\mathcal G_{1,3,2}(1,1)
=\mathcal M_{1,3,2}(1,1)
=7+12+11+5=35.
\]
\end{ex}

Section~\ref{sec:comb} gives transfer-matrix formulas for the unweighted counts (Theorem~\ref{Prop1.1}) and the generating polynomials (Theorems~\ref{Prop3.1} and~\ref{Prop6.1}). Theorem~\ref{Dyckthm} treats the exceptional case $m=0$, $k=1$. Section~\ref{sec:red} reduces the remaining cases to three identities involving a single matrix $K_n$ (Theorem~\ref{Theorem4.1}).

Section~\ref{sec:tool} develops the algebraic machinery needed for the subsequent proofs. In particular, we introduce formal series, the basis $\mathrm{GP}_\lambda$, two eigen-equations, the determinant $D_r$, the series $R_k$, and a rational kernel together with its residues.

In Section~\ref{sec:K}, we construct the matrix $K=K_n$ and establish the first of the three matrix identities,
\[
TK_n=K_nZ.
\]
Section~\ref{sec:upper} is devoted to the proof of the upper boundary identity
\[
\mathbf{b}(Q)=K_n\mathbf{c}(Q),
\]
while Section~\ref{sec:lower} establishes the lower boundary identity
\[
\boldsymbol{\alpha}(P)=\boldsymbol{\rho}(P)K_n.
\]
Finally, in Section~\ref{sec:refmain}, we combine these three identities to complete the proof of the main theorem.

\medskip

\noindent\textbf{Future plan.}  This is the first paper in a series of papers about the Gog--Magog conjecture. In this paper, most arguments require only fundamental knowledge of posets and complex analysis. In the next part, we will provide shorter proofs, including the one using signed bijections.

\noindent\textbf{AI statement.} The author received help from AI (ChatGPT and Claude) at certain stages of the project, including with computation and data collection.  The author takes full responsibility for the content.

%% ------------------------------------------------------------------
\section{Combinatorics: arrays, transfer matrices and boundary vectors}\label{sec:comb}

%% ------------------------------------------------------------------
Let $\mathcal{ST}_k$ be the set of strict partitions with at most $k$ positive parts. We represent each partition of length $\ell$ by a $k$-tuple, padding with zeros as needed, so that
\[
 \lambda_i>\lambda_{i+1}\quad(1\leq i<\ell),\qquad \lambda_i>0\quad(1\leq i\leq\ell),\qquad \lambda_i=0\quad(\ell<i\leq k).
\]
The number $\ell=\operatorname{len}(\lambda)$ is the length and $|\lambda|=\sum_i \lambda_i$ is the size. We write $\lambda\le \mu$ when $\lambda_i\le \mu_i$ for every $i$. We call an element of $\mathcal{ST}_k$ a \textit{state}.

For $1\leq k\leq n$, let $\mathcal{I}_{n,k}=\{\lambda\in\mathcal{ST}_k:\lambda_1\leq n\}$. Its greatest element is the \textit{staircase} $\tau=\tau^{(n,k)}=(n,n-1,\dots,n-k+1)$.
The state with all entries $0$ is called the \emph{empty state} and is written $0$.
Write $s=n-k+1=\tau_k$. For $0\le j\le s$, the \textit{near-staircase} state $\tau^{[j]}$ is obtained from $\tau$ by replacing its last coordinate by $j$. In particular, $\tau^{[s]}=\tau$.

For a condition $C$, the indicator $\mathbf 1_C$ is equal to $1$ if $C$ holds and $0$ otherwise.

The rows and columns of our transfer matrices and the entries of their boundary vectors are indexed by states. We write $A(\lambda,\mu)$ for the entry of a matrix $A$ in row $\lambda$ and column $\mu$, and $\mathbf{v}(\lambda)$ for the entry of a vector $\mathbf{v}$ at the state $\lambda$.

For a state $\lambda$, the \emph{unit row vector} $\mathbf{e}_\lambda$ is defined by
\[
 \mathbf{e}_\lambda(\mu)=\begin{cases}1,& \mu=\lambda,\\ 0,& \mu\ne \lambda.\end{cases}
\]
Thus \[\mathbf{e}_\lambda\,A\,\mathbf{e}^{\top}_\mu=A(\lambda,\mu)\] for every matrix $A$, where $\mathbf{v}^{\top}$ denotes the transpose of the vector $\mathbf{v}$.

\subsection{Matrix formulas for the numbers of Gog and Magog trapezoids}\label{sec:states}
In function arguments, a bold letter can denote an ordered list of variables, such as $\mathbf U=(u_1,\dots,u_r)$ or $\mathbf W=(w_1,\dots,w_a)$. We abbreviate $D(w,u_1,\dots,u_r)$ to $D(w,\mathbf U)$. For a list $\mathbf z=(z_1,\ldots,z_k)$, write $\mathbf z^\lambda=\prod_{i=1}^k z_i^{\lambda_i}$. We apply a one-variable map to a list entrywise, so that $u(\mathbf z)=(u(z_1),\ldots,u(z_k))$.

%% ------------------------------------------------------------------

For $\lambda,\mu\in\mathcal{ST}_k$ and $j\ge 1$, define the binary matrices
\begin{gather*}
Z(\lambda,\mu)=\mathbf 1_{\lambda\le \mu}, \qquad T(\lambda,\mu)=\mathbf 1_{\lambda\le \mu}\prod_{i=1}^{k-1}\mathbf 1_{\mu_{i+1}\le \lambda_i},\\
 T_j(\lambda,\mu)=T(\lambda,\mu)\,\mathbf 1_{\mu_k=\lambda_k\ \text{or}\ \lambda_k+k\ge j}, \quad
 \mathsf{C}_j(\lambda,\mu)=Z(\lambda,\mu)\prod_{i=1}^{k}\mathbf 1_{\mu_i=\lambda_i\ \text{or}\ \mu_i+i-1\le j}.
\end{gather*}

\begin{thm}\label{Prop1.1} Let $m\geq0$ and $1\leq k\leq n$ be integers. Empty matrix products are understood to be the identity. With $\tau=\tau^{(n,k)}$, the numbers of Gog and Magog trapezoids satisfy
\begin{align}\label{eq1.1.a}
 G_{n,k}(m)=\mathbf{e}_0\,T^{m+k}\,T_{k+1}\cdots T_n\,\mathbf{e}^{\top}_{\tau},
 \end{align}
 \begin{align}\label{eq1.1.b}
 M_{n,k}(m)=\mathbf{e}_0\,\mathsf{C}_1\cdots \mathsf{C}_{n-1}\,Z^{m+1}\,\mathbf{e}^{\top}_{\tau}.
 \end{align}
\end{thm}

\begin{proof}
 Let $\mathcal{B}=\mathcal{B}_{n,k}=\{(r,c): 1\le r\le k,\ r\le c\le n\}$. View $\mathcal{B}$ as a shifted Ferrers diagram and call it a \textit{board}. Row $r$ of $\mathcal{B}$ consists of the cells in columns $r,\dots,n$.
Order $\mathcal B$ coordinatewise. Thus $(r',c')\leq(r,c)$ if $r'\leq r$ and $c'\leq c$. An \emph{ideal} is a subset $I$ containing every $(r^\prime,c^\prime)\leq(r,c)$ whenever it contains $(r,c)$. Equivalently, $I$ contains the upper and left neighbors of each of its cells whenever those neighbors exist.

An ideal is determined by the lengths of its rows. For $1\leq r\leq k$, let $\lambda_r$ be the number of cells of $I$ in row $r$, taking $\lambda_r=0$ if the row is empty. Since $I$ is closed to the left, its cells in row $r$ are the first $\lambda_r$ cells of that row. If $\lambda_{r+1}>0$, the last cell of row $r+1$ is in column $r+\lambda_{r+1}$. Its upper neighbor belongs to $I$, so $r+\lambda_{r+1}\leq r+\lambda_r-1$ and $\lambda_{r+1}<\lambda_r$.
Since the first row has $n$ cells, $\lambda_1\leq n$. Thus $\lambda=(\lambda_1,\dots,\lambda_k)\in\mathcal{I}_{n,k}$.

Conversely, let $\lambda\in\mathcal{I}_{n,k}$. Every positive part satisfies $\lambda_r\leq\lambda_1-(r-1)\leq n-r+1$, so it fits in row $r$. Let $I_\lambda$ consist of the first $\lambda_r$ cells of each row $r$. It is closed to the left by construction and upward because $\lambda_{r+1}<\lambda_r$ whenever $\lambda_{r+1}>0$. Thus, $I_\lambda$ is an ideal of the board. This gives a bijection between the states in $\mathcal{I}_{n,k}$ and the ideals of the board $\mathcal{B}$. Inclusion of ideals corresponds to coordinatewise comparison of the states, and the empty and full ideals have states $0$ and $\tau$, respectively.

Put $N=m+n$. A \emph{compatible labeling} of $\mathcal B$ is an assignment $\mathcal L$ of an integer in $\{1,\dots,N\}$ to each cell, weakly increasing to the right and downward. Equivalently, $\mathcal L$ is a shifted reverse plane partition of this shape with entries at most $N$. For $0\le t\le N$, put
\[
 I_t=\{(r,c)\in\mathcal B:\mathcal L(r,c)\le t\}.
\]
Each $I_t$ is an ideal, since the label of an existing upper or left neighbor of $(r,c)$ is at most $\mathcal L(r,c)$.
We also have \[\emptyset=I_0\subseteq I_1\subseteq\dots\subseteq I_N=\mathcal{B}.\]
Conversely, from any such chain we recover $\mathcal L$ by assigning to each cell the least index $t$ for which it belongs to $I_t$.

Given a Gog trapezoid $G$, set $X(r,c)=G(n+r-c,r)$. The coordinates are related by $(i,j)=(n+r-c,r)$ and $(r,c)=(j,n+j-i)$. The following table translates the conditions on $G$ into conditions on $X$.

\begin{center}
\begin{tabular}{ll}
\toprule
Condition on $G$ & The same condition on $X$ \\
\midrule
$G(i+1,j)\le G(i,j)$ & $X(r,c-1)\le X(r,c)$ \\
$G(i,j)\le G(i+1,j+1)$ & $X(r,c)\le X(r+1,c)$ \\
$G(i,j)<G(i,j+1)$ & $X(r,c)<X(r+1,c+1)$ \\
$G(i,j)\le m+n-i+j$ & $X(r,c)\le m+c$ \\
\bottomrule
\end{tabular}
\end{center}

Therefore, a Gog trapezoid with parameters $[m,n,k]$ corresponds to a compatible labeling $X$ of $\mathcal{B}$ with labels in $\{1,2,\dots,m+n\}$ satisfying the following conditions.
\begin{itemize}
\item[(i)] $X(r,c)<X(r+1,c+1)$ whenever both cells exist.
\item[(ii)] $X(r,c)\le m+c$. We call $m+c$ the \emph{cap} of the cell $(r,c)$.
\end{itemize}
We show that if the caps hold in row $k$, then the caps hold everywhere.
Fix a cell $(r,c)$ and put $x=\min(k-r,n-c)$. Along the diagonal from $(r,c)$ to $(r+x,c+x)$, the integer label increases by at least one at each of its $x$ steps. Hence
\[
 X(r,c)+x\leq X(r+x,c+x).
\]
If $r+x=k$, the bottom-row cap bounds the right-hand side by $m+c+x$. If $c+x=n$, the global label bound gives the same estimate, since $m+n=m+c+x$. At least one of these cases occurs, including when $x=0$. Thus $X(r,c)\leq m+c$ throughout the board. The two conditions on a compatible labeling can thus be written as follows.
\begin{itemize}
\item[(i)] $X(r,c)<X(r+1,c+1)$ whenever both cells exist.
\item[(ii')] $X(k,c)\le m+c$.
\end{itemize}

Consequently, Gog trapezoids correspond to chains of ideals of the form \[\emptyset=I_0\subseteq I_1\subseteq\dots\subseteq I_N=\mathcal{B},\]
subject to diagonal strictness and the bottom-row caps.

Fix such a chain.
Let $\lambda^t$ be the state of $I_t$. We call the transition from $I_{t-1}$ to $I_t$ \emph{layer $t$}. It adds precisely the cells labeled $t$, which in row $i$ occupy columns $i+\lambda_i^{t-1},\dots,i+\lambda_i^t-1$. The inclusions of ideals give the chain of states $0=\lambda^0\leq\lambda^1\leq\cdots\leq\lambda^N=\tau$,
where $\tau=(n,n-1,\dots,n-k+1)$ is the staircase state.

Choose each $A_t$ from the matrices $Z,T,T_j,\mathsf C_j$ defined above. The scalar $\mathbf e_0 A_1\cdots A_N\mathbf e_\tau^\top$ is the $(0,\tau)$ entry of their product. By matrix multiplication,
\[
 \mathbf{e}_0A_1\cdots A_N\mathbf{e}^{\top}_\tau=\sum A_1(\lambda^0,\lambda^1)\,A_2(\lambda^1,\lambda^2)\cdots A_N(\lambda^{N-1},\lambda^N),
\]
where the sum runs over sequences of states with $\lambda^0=0$ and $\lambda^N=\tau$. Each term equals $1$ if all its transitions are allowed and $0$ otherwise. Since each matrix vanishes unless $\lambda\leq\mu$, every contributing sequence is a chain from $0$ to $\tau$. In particular, all its states belong to $\mathcal{I}_{n,k}$, so we may restrict the matrices to this finite set. We now show that the product
\[
\mathbf{e}_0\,T^{m+k}\,T_{k+1}\cdots T_n\,\mathbf{e}^{\top}_{\tau}
 \]
counts the chains corresponding to Gog trapezoids.

Fix a compatible labeling $X$ on the board $\mathcal{B}$ and its corresponding chain of ideals $(I_i)_{i=0}^{m+n}$. The condition $X(r,c)<X(r+1,c+1)$ for every pair of cells $(r,c),(r+1,c+1)$ in the board is equivalent to
\[(r+1,c+1)\in I_t\quad\Longrightarrow\quad (r,c)\in I_{t-1}\qquad(1\leq t\leq m+n).\]
Indeed, strictness and $X(r+1,c+1)\le t$ imply $X(r,c)\le t-1$. Conversely, set $t=X(r+1,c+1)$ in the implication.

Let $\lambda$ and $\mu$ be the states corresponding to $I_{t-1}$ and $I_t$, respectively.
Then the cells of $I_t$ in row $i+1$ are in columns $i+1,\dots,i+\mu_{i+1}$ of the board $\mathcal{B}$. Their upper-left neighbors are the cells of row $i$ in columns $i,\dots,i+\mu_{i+1}-1$, that is, the first $\mu_{i+1}$ cells of row $i$. These all lie in $I_{t-1}$ exactly when $\mu_{i+1}\le \lambda_i$. For $t\leq m$ the caps are automatic, so a transition at layer $t$ is allowed exactly when $T(\lambda,\mu)=1$.

Now take $t=m+j$ with $1\leq j\leq n$.
 If $\mu_k=\lambda_k$, no cell of row $k$ gets the label $m+j$, and there is no additional cap restriction.
 If $\mu_k>\lambda_k$, the new cells of row $k$ are in columns $k+\lambda_k,\dots,k+\mu_k-1$, and they get the label $m+j$. A cell in column $c$ obeys its cap $m+c$ exactly when $m+j\le m+c$, that is, $c\ge j$. Thus all the new cells in this row obey their caps exactly when $k+\lambda_k\ge j$.
This is the additional indicator in the matrix $T_j$. Hence, layer $m+j$ is allowed exactly when $T_j(\lambda,\mu)=1$.

For $j\le k$ the condition $\lambda_k+k\ge j$ always holds, so $T_j=T$. Hence, in the chain of ideals $(I_i)_{i=0}^{m+n}$, the layers $1,\dots,m+k$ use $T$, and the layers $m+k+1,\dots,m+n$ use $T_{k+1},\dots,T_n$.
Thus $\mathbf e_0T^{m+k}T_{k+1}\cdots T_n\mathbf e_\tau^\top$ counts the chains associated with Gog trapezoids.

For a Magog trapezoid $M$, put \[Y(r,c)=m+n+1-M(n+r-c,n+1-c)\] for each $(r,c)\in\mathcal B$. The coordinates are related by $(i,j)=(n+r-c,n+1-c)$ and $(r,c)=(i-j+1,n+1-j)$. The subtraction reverses inequalities between entries. Thus the defining conditions on $M$ translate as follows.
\begin{center}
\begin{tabular}{ll}
\toprule
Condition on $M$ & The same condition on $Y$ \\
\midrule
$M(i+1,j)\le M(i,j)$ & $Y(r,c)\le Y(r+1,c)$ \\
$M(i,j)\le M(i+1,j+1)$ & $Y(r,c-1)\le Y(r,c)$ \\
$M(i,j)\le m+j$ & $Y(r,c)\ge c$ \\
$M(i,j)\ge1$ & $Y(r,c)\le m+n$ \\
\bottomrule
\end{tabular}
\end{center}
Thus a Magog trapezoid corresponds to a compatible labeling $Y$ of $\mathcal B$ with entries in $\{1,\dots,m+n\}$ satisfying the column bound
\[Y(r,c)\geq c.\]
 Each such labeling determines a chain of ideals
\[\emptyset=I'_0\subseteq I'_1\subseteq\dots\subseteq I'_{m+n}=\mathcal{B},\]
that in turn yields a chain of states
\[0=\mu^{0}\leq \mu^{1}\le \cdots \le \mu^{m+n}=\tau.\] We will show that the chains of states are counted by the product
\[\mathbf{e}_0\,\mathsf{C}_1\cdots \mathsf{C}_{n-1}\,Z^{m+1}\,\mathbf{e}^{\top}_{\tau}.\]

At layer $j$, let $\lambda$ and $\mu$ be the states of $I^\prime_{j-1}$ and $I^\prime_j$, respectively. If $\mu_i=\lambda_i$, row $i$ imposes no additional condition.
If $\mu_i>\lambda_i$, the new cells of row $i$ (whose label is $j$) are in columns $i+\lambda_i,\dots,i+\mu_i-1$ of the board. They all lie in columns at most $j$ exactly when the last one does, i.e., $\mu_i+i-1\le j$. This holds for every row exactly when $\mathsf{C}_j(\lambda,\mu)=1$.

Work on $\mathcal{I}_{n,k}$. If $\mu_i>\lambda_i$, then row $i$ of $\mu$ is nonempty, and its last cell lies in column $i+\mu_i-1\leq n$. If $\mu_i=\lambda_i$, the row imposes no constraint at this layer. Consequently, $\mathsf C_j=Z$ on $\mathcal{I}_{n,k}$ for $j\geq n$.
The first $n-1$ layers contribute $\mathsf C_1,\dots,\mathsf C_{n-1}$, and the remaining $m+1$ layers contribute $Z^{m+1}$. Hence the number of Magog trapezoids is $\mathbf e_0\mathsf C_1\cdots\mathsf C_{n-1}Z^{m+1}\mathbf e_\tau^\top$.
\end{proof}

%% ------------------------------------------------------------------

\begin{ex}\label{example5} The board for $k=5$, $n=8$ has the cells $(r,c)$ with $1\le r\le5$ and $r\le c\le8$. Row $r$ starts in column $r$.

The Gog trapezoid in Example~\ref{example1} gives the following labeling $X$.
{\setlength{\arraycolsep}{5pt}
\[
\begin{array}{r@{\qquad}*{8}{c}}
\scriptstyle c\,=&\scriptstyle 1&\scriptstyle 2&\scriptstyle 3&\scriptstyle 4&\scriptstyle 5&\scriptstyle 6&\scriptstyle 7&\scriptstyle 8\\[1pt]
\scriptstyle r=1&\mathbf{1}&\mathbf{1}&\mathbf{1}&3&3&3&5&5\\[1pt]
\scriptstyle r=2&&2&2&4&4&6&7&9\\[1pt]
\scriptstyle r=3&&&3&5&6&6&8&10\\[1pt]
\scriptstyle r=4&&&&5&7&8&9&10\\[1pt]
\scriptstyle r=5&&&&&7&8&\underline{10}&\underline{11}
\end{array}
\]}
\begin{itemize}
\item $X$ increases weakly to the right and downward, and strictly along the diagonals from $(r,c)$ to $(r+1,c+1)$. The cap of the cell $(r,c)$ is $m+c=3+c$.
\item The three minima of $G$ correspond to the three cells in row $1$ labeled $1$. The cells corresponding to the maxima of $G$ are indicated by the boldfaced numbers.
\item The maxima of $G$ correspond to cells $(5,c)$ with $X(5,c)=3+c$. The caps are $8,9,10,11$, and the labels are $7,8,10,11$, so there are two maxima. The cells corresponding to the minima of $G$ are indicated by the underlined numbers.
\item The cells with a label at most $4$ are the first $6$ cells of row $1$, the first $4$ cells of row $2$ and the first cell of row $3$. They form an ideal, and its state is $(6,4,1,0,0)$.
\end{itemize}

The Magog trapezoid in Example~\ref{example1} gives the following labeling $Y$.
{\setlength{\arraycolsep}{5pt}
\[
\begin{array}{r@{\qquad}*{8}{c}}
\scriptstyle c\,=&\scriptstyle 1&\scriptstyle 2&\scriptstyle 3&\scriptstyle 4&\scriptstyle 5&\scriptstyle 6&\scriptstyle 7&\scriptstyle 8\\[1pt]
\scriptstyle r=1&\underline{1}&3&\underline{3}&\underline{4}&6&7&8&10\\[1pt]
\scriptstyle r=2&&4&5&5&7&7&9&10\\[1pt]
\scriptstyle r=3&&&7&7&8&8&10&10\\[1pt]
\scriptstyle r=4&&&&8&8&8&10&11\\[1pt]
\scriptstyle r=5&&&&&10&10&\mathbf{11}&\mathbf{11}
\end{array}
\]}
\begin{itemize}
\item $Y$ increases weakly to the right and downward. Its values lie between $c$ and $m+n=11$.
\item The maxima of $M$ correspond to the top-row cells with $Y(1,c)=c$. There are three such cells, in columns $1,3,4$ (indicated by the underlined numbers).
\item The minima of $M$ correspond to the bottom-row cells with label $m+n=11$. There are two such cells, in columns $7,8$ (indicated by the boldfaced numbers).
\item The cells with a label at most $7$ form the ideal with the state $(6,5,2,0,0)$.
\end{itemize}
\end{ex}

\begin{rmk}\label{rmk:polynomiality} For fixed $n$ and $k$, each of $G_{n,k}(m)$ and $M_{n,k}(m)$ agrees for $m\ge0$ with a polynomial in $m$ of degree at most $b=kn-\binom k2$, the size of the staircase.

On $\mathcal{I}_{n,k}$ put $N_T=T-\mathbf I$ and $N_Z=Z-\mathbf I$, where $\mathbf I$ denotes the identity matrix.
A nonzero entry of either matrix requires $\lambda\leq\mu$ and $\lambda\ne\mu$, hence $|\lambda|<|\mu|$.
A nonzero summand in an entry of the $j$th power therefore requires $j$ strict increases in size.
Sizes range from $0$ to $|\tau|=b$, so $N_T^{b+1}=N_Z^{b+1}=0$.

For every integer $h\ge0$, the binomial theorem gives
\[
 T^h=\sum_{j=0}^b\binom hj N_T^j,\qquad Z^h=\sum_{j=0}^b\binom hj N_Z^j.
\]
Here $\binom hj=0$ for $j>h$. Theorem~\ref{Prop1.1} now gives
\begin{align*}
 G_{n,k}(m)&=\sum_{j=0}^{b}\binom{m+k}{j}\,\mathbf e_0\,N_T^j\,T_{k+1}\cdots T_n\,\mathbf e_\tau^\top,\\
 M_{n,k}(m)&=\sum_{j=0}^{b}\binom{m+1}{j}\,\mathbf e_0\,\mathsf C_1\cdots\mathsf C_{n-1}\,N_Z^j\,\mathbf e_\tau^\top.
\end{align*}

The scalar multiplying each binomial coefficient is independent of $m$, and the binomial coefficient is a polynomial in $m$ of degree $j$. This gives the claimed bound.
\end{rmk}

%% ------------------------------------------------------------------
\subsection{Matrix formulas for the generating functions of Gog and Magog trapezoids}\label{sec:p31}
Recall the four statistics on a Gog trapezoid $G$ and a Magog trapezoid $M$ with parameters $[m,n,k]$.
\begin{align*}
 \min(G)&=\#\{(i,j):\ G(i,j)=1\}, \\
 \max(G)&=\#\{i:\ k\le i\le n,\ G(i,k)=m+n-i+k\},\\
 \max(M)&=\#\{i:\ 1\le i\le n,\ M(i,i)=m+i\}, \\
 \min(M)&=\#\{j:\ 1\le j\le n-k+1,\ M(j+k-1,j)=1\}.
\end{align*}
The corresponding generating polynomials are
\[
 \mathcal G_{m,n,k}(P,Q)=\sum_{G}P^{\min(G)}Q^{\max(G)},\qquad \mathcal M_{m,n,k}(P,Q)=\sum_{M}P^{\max(M)}Q^{\min(M)} .
\]
For $k=0$, each family consists by convention of one empty array of weight $1$, so both generating polynomials equal $1$.

For $1\leq k\leq n$, write $\tau=\tau^{(n,k)}$, and $s=n-k+1$. Define the row vector $\boldsymbol\rho(P)$ and the column vector $\mathbf c(Q)$ on $\mathcal{I}_{n,k}$ by
 \[
 \boldsymbol{\rho}(P)(\lambda)=\begin{cases}P^{\lambda_1},&\operatorname{len}(\lambda)\le1,\\ 0,&\operatorname{len}(\lambda)>1,\end{cases}\qquad \mathbf{c}(Q)(\lambda)=Q^{\,s-\lambda_k}.
\]
Next we define the row vectors by $\boldsymbol{\alpha}_0(P)=\mathbf{e}_0$ and, for $1\le j\le n$,
\begin{equation}\label{eq:9}
 \boldsymbol{\alpha}_j(P)(\mu)=\mathbf 1_{\mu_1\le j}\;P^{\mathbf 1_{\mu_1=j}}\sum_{\lambda\in \mathcal{I}_{n,k},\, \lambda\le \mu}\boldsymbol{\alpha}_{j-1}(P)(\lambda),\qquad \boldsymbol{\alpha}(P)=\boldsymbol{\alpha}_n(P).
\end{equation}
The column vectors are defined by $\boldsymbol{\beta}_{n+1}(Q)=\mathbf{e}_\tau^\top$ and, for $j=n,n-1,\dots,k$,
\begin{equation}\label{eq:10}
 \boldsymbol{\beta}_j(Q)(\lambda)=\mathbf 1_{\lambda_k\ge j-k}\;Q^{\mathbf 1_{\lambda_k=j-k}}\sum_{\mu\in \mathcal{I}_{n,k}}T(\lambda,\mu)\,\boldsymbol{\beta}_{j+1}(Q)(\mu),\qquad \mathbf{b}(Q)=T^{k-1}\boldsymbol{\beta}_k(Q).
\end{equation}

\begin{thm}\label{Prop3.1} Let $m\ge1$ and $1\leq k\leq n$ be integers. Then
\begin{align}\label{eq3.1.a}
\mathcal G_{m,n,k}(P,Q)=\boldsymbol{\rho}(P)\,T^{m-1}\,\mathbf{b}(Q),
\end{align}
\begin{align}\label{eq3.1.b}
\mathcal M_{m,n,k}(P,Q)=\boldsymbol{\alpha}(P)\,Z^{m-1}\,\mathbf{c}(Q).
\end{align}
\end{thm}

\begin{proof}
Use the board labelings from the proof of Theorem~\ref{Prop1.1}, with entries in $\{1,\dots,m+n\}$. The Gog labeling $X(r,c)=G(n+r-c,r)$ is weakly increasing along rows and columns and satisfies
\begin{itemize}
\item (Diagonal strictness) $X(r,c)<X(r+1,c+1)$ whenever both cells exist.
\item (Cap condition) $X(k,c)\le m+c$.
\end{itemize}
The Magog labeling $Y(r,c)=m+n+1-M(n+r-c,n+1-c)$ is weakly increasing along rows and columns and satisfies $Y(r,c)\ge c$.

The minima of $G$ correspond to the cells with $X(r,c)=1$ and its maxima to the bottom-row cells with $X(k,c)=m+c$. The maxima of $M$ correspond to the top-row cells with $Y(1,c)=c$, the smallest label allowed in column $c$. We call such a cell a \emph{contact}. The minima of $M$ correspond to the bottom-row cells with the largest label $m+n$.

The labeling $X$ corresponds to a chain of ideals
 \[\emptyset=I_0\subseteq I_1\subseteq\dots\subseteq I_{m+n}=\mathcal{B}.\]

Suppose $X(r,c)=1$ with $r\ge2$ (so $c\geq r\geq 2$). Then $(r-1,c-1)$ is a cell of $\mathcal{B}$, and strictness gives $X(r-1,c-1)<1$, which is impossible. Thus, the cells with label $1$ lie in row $1$ of the board.
This implies that the state corresponding to $I_1$ is $(\lambda_1,0,\dots,0)$, where $\lambda_1$ is the number of cells with label $1$, that is, $\lambda_1=\min(G)$. Its weight is $P^{\lambda_1}$. Conversely, the first step from the empty ideal to any initial segment of row $1$ is allowed by $T$, and label $1$ satisfies every cap. This gives the initial row $\boldsymbol{\rho}(P)$.

Now consider layers $2,\dots,m+k-1$.
By the proof of Theorem~\ref{Prop1.1}, each of these $m+k-2$ layers is described by the matrix $T$. No cell with one of these labels is a maximum, because a maximum is a bottom-row cell $(k,c)$ with $X$-label $m+c$, and $c\ge k$ gives $m+c\ge m+k$.
Together these layers contribute the unweighted factor $T^{m+k-2}$.

Fix $k\leq j\leq n$ and put $t=m+j$. Write $\lambda$ and $\mu$ for the states of $I_{t-1}$ and $I_t$. The cell $(k,j)$ occupies position $j-k+1$ in row $k$.

The cap $X(k,j)\leq m+j$ says precisely that $(k,j)\in I_t$, or $\mu_k\geq j-k+1$. For $j>k$, the cap at $(k,j-1)$ likewise gives $\lambda_k\geq j-k$. For $j=k$ this latter bound is automatic.

Conversely, suppose that, at every layer $m+j$ with $k\leq j\leq n$, we require $T(\lambda,\mu)=1$ and impose the bound $\lambda_k\geq j-k$ on the state \emph{before} that layer. For $j<n$, the state $\mu$ is the state before the next layer, so the next bound gives $\mu_k\geq j+1-k$. For $j=n$, the terminal condition gives $\mu_k=\tau_k=n-k+1$. Thus all bottom-row caps hold. This equivalence concerns complete chains. The bound on $\lambda_k$ by itself need not force $(k,j)$ to enter by the end of the current layer.

In such a chain, $(k,j)$ attains its cap exactly when it is absent from $I_{t-1}$, since it is already guaranteed to be in $I_t$. Absence means $\lambda_k<j-k+1$, which together with $\lambda_k\geq j-k$ gives $\lambda_k=j-k$. We may therefore assign to this layer the factor
\[
 \mathbf 1_{\lambda_k\geq j-k}\,Q^{\mathbf 1_{\lambda_k=j-k}}\,T(\lambda,\mu).
\]

The sum of the products of these factors over all continuations from $\lambda$ just before layer $m+j$ to $\tau$ is $\boldsymbol{\beta}_j(Q)(\lambda)$.
Indeed, the terminal column is $\boldsymbol{\beta}_{n+1}(Q)=\mathbf{e}_\tau^\top$. Summing over the first step gives
\[
 \boldsymbol{\beta}_j(Q)(\lambda)=\mathbf 1_{\lambda_k\ge j-k}\,Q^{\mathbf 1_{\lambda_k=j-k}}\sum_{\mu}T(\lambda,\mu)\,\boldsymbol{\beta}_{j+1}(Q)(\mu),
\]
which is precisely the recursion \eqref{eq:10}.
Hence,
\[
 \mathcal G_{m,n,k}(P,Q)=\boldsymbol{\rho}(P)\,T^{m+k-2}\,\boldsymbol{\beta}_k(Q)=\boldsymbol{\rho}(P)\,T^{m-1}\,\mathbf{b}(Q).
\]
Here $m\geq1$ ensures that $m-1\geq0$. Moreover, a maximum has label at least $m+k\geq2$, so the initial layer and the layers carrying the weight $Q$ are distinct.

Now consider the Magog trapezoid $M$. The corresponding compatible labeling $Y$ generates a chain of ideals
 \[\emptyset=I'_0\subseteq I'_1\subseteq\dots\subseteq I'_{m+n}=\mathcal{B}.\]

Let $\lambda$ and $\mu$ be the states of $I'_{j-1}$ and $I'_j$, respectively.

Recall that in the labeling $Y$, a cell with label $j$ lies in a column $c\le j$ (as $Y(r,c)\geq c$). The same holds for the smaller labels. Thus, after layer $j$ every cell present lies in a column $\le j$.
The last cell of any nonempty row $i$ lies in column $\mu_i+i-1$, so we require $\mu_i+i-1\le j$ in each such row.
Strict decrease of the positive parts gives $\mu_i+i-1\leq\mu_1$ in every nonempty row. Hence all column constraints at this layer are equivalent to $\mu_1\leq j$, including when $\mu$ is empty.

For $1\leq j\leq n$, the column bound gives $Y(1,j)\geq j$. Hence $(1,j)$ is a contact precisely when $Y(1,j)\leq j$, or equivalently when $(1,j)\in I'_j$. Since $\mu_1\leq j$, this is equivalent to $\mu_1=j$.
Thus, layer $j$ contributes the factor $P$ exactly when $\mu_1=j$.

Let $\boldsymbol{\alpha}_j(P)(\mu)$ be the sum of the weights of all ways to reach the state $\mu$ after the layers $1,\dots,j$. Then $\boldsymbol{\alpha}_0(P)=\mathbf{e}_0$, and by the preceding argument,
\[\boldsymbol{\alpha}_j(P)(\mu)=\mathbf 1_{\mu_1\le j}\,P^{\mathbf 1_{\mu_1=j}}\sum_{\lambda\le \mu}\boldsymbol{\alpha}_{j-1}(P)(\lambda),\] which is \eqref{eq:9}. After $n$ layers the weighted row is $\boldsymbol{\alpha}(P)=\boldsymbol{\alpha}_n(P)$.

It remains to count the layers after layer $n$.
In layers $n+1,\dots,m+n-1$, the column bound is automatic and no contact can occur. Together these layers contribute $Z^{m-1}$, including the empty product for $m=1$.
The last layer, $m+n$, leads from a state $\lambda$ to $\tau$, and it gives the label $m+n$ to all cells that are still missing. As row $k$ has $s=n-k+1$ cells, of which $\lambda_k$ are present, $s-\lambda_k$ bottom-row cells receive the label $m+n$. Each of them corresponds to a minimum of the Magog trapezoid $M$. Therefore, the last layer from $\lambda$ has the weight $Q^{\,s-\lambda_k}=\mathbf{c}(Q)(\lambda)$.

Since $m\ge1$, the last label $m+n$ is larger than $n$. Thus, the contacts, which occur in the layers $1,\dots,n$, and the minima, which occur in the layer $m+n$, are counted in different layers. Hence
\[
 \mathcal M_{m,n,k}(P,Q)=\boldsymbol{\alpha}(P)\,Z^{m-1}\,\mathbf{c}(Q).
\]
\end{proof}

%% ------------------------------------------------------------------
\subsection{The M\"obius formula for the lattice of ideals}\label{sec:mobius}

For $\lambda\in\mathcal{ST}_k$, call row $i$ \emph{addable} if increasing $\lambda_i$ by one gives another state in $\mathcal{ST}_k$. Row $1$ is always addable in this ambient set. For $2\leq i\leq k$, row $i$ is addable exactly when $\lambda_{i-1}\geq\lambda_i+2$. Write $\operatorname{Add}(\lambda)$ for the set of addable rows and $\lambda+1_A$ for the result of increasing each row in $A\subseteq\operatorname{Add}(\lambda)$ by one. On the finite board retain only additions for which $\lambda+1_A\in\mathcal{I}_{n,k}$. In particular, row $1$ can be enlarged on the board exactly when $\lambda_1<n$.

\begin{lem}[The inverse of $Z$]\label{Mobiuslem} Define $\mathsf M(\lambda,\mu)=(-1)^{|A|}$ if $\mu=\lambda+1_A$ for some $A\subseteq\operatorname{Add}(\lambda)$, and $\mathsf M(\lambda,\mu)=0$ otherwise. Then $\mathsf M Z=\mathbf{I}$ and $Z\mathsf M=\mathbf{I}$ on every finite interval of states, where $\mathbf{I}$ denotes the identity matrix.
In particular, $Z^{-1}$ is the restriction of $\mathsf M$. For a column vector $\mathbf v$ on $\mathcal{I}_{n,k}$,
\[
 (Z^{-1}\mathbf v)(\lambda)=\sum_{A}(-1)^{|A|}\,\mathbf v(\lambda+1_A),
\]
where $A$ ranges over the subsets of $\operatorname{Add}(\lambda)$ with $\lambda+1_A\in \mathcal{I}_{n,k}$.
\end{lem}

\begin{proof}
The $(\lambda,\nu)$ entry of $\mathsf M Z$ is the sum of $(-1)^{|A|}$ over the subsets $A\subseteq\operatorname{Add}(\lambda)$ with $\lambda+1_A\le \nu$.
If $\nu\not\ge \lambda$ there is no such $A$. If $\nu=\lambda$ only the empty set qualifies and the sum is $1$.

Suppose $\lambda\leq\nu$ and $\lambda\ne\nu$. Put $R=\{i\in\operatorname{Add}(\lambda):\nu_i>\lambda_i\}$. The admissible sets $A$ are precisely the subsets of $R$.
To see that $R$ is nonempty, take the smallest $i$ with $\nu_i>\lambda_i$. If $i=1$, row $1$ is addable. If $i\geq2$, then $\lambda_{i-1}=\nu_{i-1}>\nu_i\geq\lambda_i+1$, so row $i$ is addable. Thus $i\in R$, and the signed sum is
\[
 \sum_{a=0}^{|R|}(-1)^a\binom{|R|}{a}=(1-1)^{|R|}=0.
\]

We have proved $\mathsf M Z=\mathbf I$. On each finite interval these are square matrices, so $Z\mathsf M=\mathbf I$ as well.
\end{proof}

\begin{rmk} The matrix $\mathsf M$ is the M\"obius function of the lattice of ideals of the board. For the lattice $J(\mathcal P)$ of order ideals of a finite poset $\mathcal P$, the M\"obius function on comparable ideals $I\subseteq I^{\prime}$ satisfies
$\mu_J(I,I')=(-1)^{\#(I'-I)}$ if $I'-I$ is an antichain of $\mathcal P$, and $\mu_J(I,I')=0$ otherwise \cite[Example~3.9.6]{StanleyI}.
Here $\mathcal P$ is the board $\mathcal{B}$, and $I'-I$ is an antichain exactly when $I'$ is obtained from $I$ by adding one cell in each row of a set $A$ of addable rows, that is, when their states satisfy $\mu=\lambda+1_A$.
\end{rmk}

%% ------------------------------------------------------------------
\subsection{\texorpdfstring{Matrix formulas for the case $m=0$}{Matrix formula for the case m = 0}}\label{sec:p61}

Theorem~\ref{Prop3.1} gives matrix formulas for the generating polynomials when $m\geq1$. At $m=0$, the same formulas extend to $2\leq k\leq n$.

\begin{thm}\label{Prop6.1}
Let $2\leq k\leq n$ be integers. The matrices $T$ and $Z$ on $\mathcal{I}_{n,k}$ are unitriangular in any linear extension of the state order and hence invertible. We have
\[
 \mathcal G_{0,n,k}(P,Q)=\boldsymbol{\rho}(P)\,T^{-1}\,\mathbf{b}(Q),\qquad
 \mathcal M_{0,n,k}(P,Q)=\boldsymbol{\alpha}(P)\,Z^{-1}\,\mathbf{c}(Q).
\]
\end{thm}

\begin{proof} We use the chain encodings from Theorems~\ref{Prop1.1} and~\ref{Prop3.1}.

At $m=0$, each Gog trapezoid $G$ corresponds to a compatible labeling $X(r,c)=G(n+r-c,r)$ of $\mathcal B$ with entries in $\{1,\dots,n\}$. In addition to being weakly increasing along rows and columns, $X$ satisfies
\begin{itemize}
\item (Diagonal strictness) $X(r,c)<X(r+1,c+1)$ whenever both cells exist.
\item (Cap condition) $X(k,c)\le c$.
\end{itemize}
The labeling $X$ determines a chain of ideals $\varnothing=I_0\subseteq I_1\subseteq\cdots\subseteq I_n=\mathcal B$.

 Since $\mathbf{b}(Q)=T^{k-1}\boldsymbol{\beta}_k(Q)$ and $k\ge2$,\[
 \boldsymbol{\rho}(P)\,T^{-1}\,\mathbf{b}(Q)=\boldsymbol{\rho}(P)\,T^{-1}\,T^{k-1}\,\boldsymbol{\beta}_k(Q)=\boldsymbol{\rho}(P)\,T^{k-2}\,\boldsymbol{\beta}_k (Q),
\]
with the nonnegative power $k-2$ of $T$.

We now read the Gog weight along this chain.
Layer $1$ gives the row $\boldsymbol\rho(P)$, since exactly the cells labeled $1$ contribute to the number of minima.
The next $k-2$ layers, numbered $2,\dots,k-1$, contribute copies of $T$ and carry no marks.
The bottom-row cap tests at layers $j=k,\dots,n$ give the column $\boldsymbol{\beta}_k(Q)$ as in Theorem~\ref{Prop3.1}.
Since $k\geq2$, the layers carrying the weight $Q$ are distinct from layer $1$, which carries the weight $P$.
Thus \[\mathcal G_{0,n,k}(P,Q)=\boldsymbol{\rho}(P)\,T^{k-2}\,\boldsymbol{\beta}_k(Q)=\boldsymbol{\rho}(P)\,T^{-1}\,\mathbf{b}(Q).\]

Similarly, each Magog trapezoid $M$ gives the compatible labeling $Y(r,c)=n+1-M(n+r-c,n+1-c)$ with entries in $\{1,\dots,n\}$ and $Y(r,c)\geq c$.
The resulting chain of ideals is $\varnothing=I'_0\subseteq I'_1\subseteq\cdots\subseteq I'_n=\mathcal B$.

As in the proof of Theorem~\ref{Prop3.1}, the layers $1,\dots,n-1$ give the row vector $\boldsymbol{\alpha}_{n-1}(P)$.

Layer $n$ assigns label $n$ to all remaining cells. In particular, $n\leq Y(r,n)\leq n$, so every cell in the last column enters at this layer. If $\lambda$ is the state of $I'_{n-1}$, then $\lambda_1\leq n-1$.

The cell $(1,n)$ has the label $n$. It is always a contact and contributes one factor $P$. The bottom-row cells with the largest label $n$ are those inserted in layer $n$. There are $s-\lambda_k$ of them. They contribute $Q^{\,s-\lambda_k}=\mathbf{c}(Q)(\lambda)$. Hence, \[\mathcal M_{0,n,k}(P,Q)=\sum_{\lambda\in \mathcal{I}_{n,k}}\boldsymbol{\alpha}_{n-1}(P)(\lambda)\cdot P\cdot \mathbf{c}(Q)(\lambda)=P\,\boldsymbol{\alpha}_{n-1}(P)\,\mathbf{c}(Q).\]
To finish the proof, we show that \[\boldsymbol{\alpha}_n(P)\,Z^{-1}\mathbf{c}(Q)=P\,\boldsymbol{\alpha}_{n-1}(P)\,\mathbf{c}(Q).\]

By Lemma~\ref{Mobiuslem},
\[
 (Z^{-1}\mathbf{c}(Q))(\lambda)=\sum_{A}(-1)^{|A|}\,\mathbf{c}(Q)(\lambda+1_A),
\]
where $A$ ranges over the subsets of $\operatorname{Add}(\lambda)$ with $\lambda+1_A\in \mathcal{I}_{n,k}$.
Suppose $\lambda_1<n$. Pair each admissible set of row indices $A$ with $A\mathbin{\triangle}\{1\}$ by toggling row $1$. Both choices stay within $\mathcal{I}_{n,k}$.
The signs of the paired terms are opposite. Their values of $\mathbf c(Q)$ agree because $\mathbf c(Q)(\mu)=Q^{s-\mu_k}$ depends only on the last coordinate, and $k\geq2$.
Thus $(Z^{-1}\mathbf c(Q))(\lambda)=0$ whenever $\lambda_1<n$.

On $\mathcal{I}_{n,k}$ every state $\mu$ has $\mu_1\le n$, so in \eqref{eq:9} for $j=n$ the indicator is $1$ and \[\boldsymbol{\alpha}_n(P)(\mu)=P^{\mathbf 1_{\mu_1=n}}\sum_{\lambda\le \mu}\boldsymbol{\alpha}_{n-1}(P)(\lambda).\]
In matrix form, $\boldsymbol{\alpha}_n(P)=\boldsymbol{\alpha}_{n-1}(P)\,Z\,\mathsf W_n$, where $\mathsf W_n$ is the diagonal matrix with $\mathsf W_n(\mu,\mu)=P^{\mathbf 1_{\mu_1=n}}$.

On the support of $Z^{-1}\mathbf c(Q)$ the first part equals $n$, so $\mathsf W_n Z^{-1}\mathbf c(Q)=P Z^{-1}\mathbf c(Q)$. Consequently
\[
 \boldsymbol{\alpha}_n(P)\,Z^{-1}\mathbf{c}(Q)=(\boldsymbol{\alpha}_{n-1}(P)\,Z\,\mathsf W_n)\,Z^{-1}\mathbf{c}(Q)=P\,\boldsymbol{\alpha}_{n-1}(P)\,Z\,Z^{-1}\mathbf{c}(Q)=P\,\boldsymbol{\alpha}_{n-1}(P)\,\mathbf{c}(Q).
\]
\end{proof}

The restriction $k\geq2$ in Theorem~\ref{Prop6.1} is necessary. When $m=0$ and $n=k=1$, the unique entry of either trapezoid is both a minimum and a maximum. Its weight is $PQ$, whereas $\boldsymbol{\rho}(P)\,T^{-1}\mathbf b(Q)=P+Q-1$.

\begin{thm}\label{Dyckthm}
 For every integer $n\geq1$, we have $\mathcal G_{0,n,1}(P,Q)=\mathcal M_{0,n,1}(P,Q)$.
 \end{thm}

\begin{proof}
At $k=1$ and $m=0$, a Gog trapezoid has one entry $G(i,1)$ in row $i$, with $G(i+1,1)\leq G(i,1)$ and $1\leq G(i,1)\leq n-i+1$. Thus $x_i=G(n+1-i,1)$ gives a nondecreasing sequence $1\leq x_1\leq\cdots\leq x_n$ with $x_i\leq i$ for every $i$.
A $[0,n,1]$-Magog trapezoid consists of the entries $M(i,i)$, with $M(i,i)\leq M(i+1,i+1)$ and $1\leq M(i,i)\leq i$. Setting $x_i=M(i,i)$ gives a sequence with the same constraints.

Both families are therefore encoded by the same set $\mathcal A_n$ of sequences. For $x\in\mathcal A_n$, define $p=\#\{i:x_i=1\}$ and $q=\#\{i:x_i=i\}$.

For the Gog trapezoid $G$, a minimum is an entry $1$, and $G(i,1)$ is a maximum when it equals its bound $n-i+1$, that is, $x_{n+1-i}=n+1-i$. Thus, the Gog weight is $P^{\,p}Q^{\,q}$.
For the Magog trapezoid $M$, $M(i,i)$ is a maximum when it equals $i$, and a minimum when it equals $1$. Hence, the Magog weight is $P^{\,q}Q^{\,p}$.

Therefore, we must show that the number of sequences in $\mathcal{A}_n$ with $(p,q)=(a,b)$ equals the number with $(p,q)=(b,a)$, for all nonnegative integers $a,b$.

Encode $x\in\mathcal A_n$ by a word with $n$ up-steps $U$. Place exactly $x_i-1$ down-steps $D$ before the $i$th up-step in total, then append down-steps until there are $n$ down-steps altogether. The \emph{height} of a prefix is the number of its up-steps minus the number of its down-steps. The initial height is zero.
\begin{itemize}
\item Before the $i$th up-step there are $i-1$ up-steps and $x_i-1$ down-steps, so that up-step starts at the height $i-x_i\ge0$. The final descent stops at zero, so this is a Dyck word of semilength $n$. Conversely, its $i$th up-step determines $x_i$ as one plus the number of preceding down-steps.
\item $q$ is the number of up-steps that start at height $0$. This is the number of \emph{primitive components} of the word, namely the pieces between successive visits to height $0$, including the initial visit.
\item $p$ is the number of up-steps with no down-step before them, that is, the length of the initial run of up-steps.
\end{itemize}

We construct an involution on these Dyck words that exchanges $p$ and $q$.

The first primitive component begins with $U^pD$ and reaches height $p-1$ on that down-step.
After the initial ascent $U^p$, mark the first down-step to each of the levels $p-1,p-2,\dots,0$. The first component has the unique factorization
\[
 U^{\,p}D\ A_1D\ A_2D\ \cdots\ A_{p-1}D ,
\]
where $A_i$ is the subword strictly between the marked down-steps to $p-i$ and $p-i-1$. It starts and ends at height $p-i$ and never goes below that height, so $A_i$ is a possibly empty Dyck word.

Write the remaining $q-1$ primitive components in order as $UB_jD$, where each $B_j$ is a possibly empty Dyck word.

The full word is therefore
\[
 \underbrace{U^{\,p}D\ A_1D\ \cdots\ A_{p-1}D}_{\text{first component}}\ \ \underbrace{U\,B_1\,D}_{\text{second}}\ \ \underbrace{U\,B_2\,D}_{\text{third}}\ \ \cdots\ \ \underbrace{U\,B_{q-1}\,D}_{q\text{-th}} .
\]
The word determines the two ordered lists $(A_1,\dots,A_{p-1})$ and $(B_1,\dots,B_{q-1})$.
Conversely, the displayed concatenation recovers the word from the two lists, including when one or both are empty.

Exchanging the two lists produces a Dyck word with initial ascent $q$ and $p$ primitive components, namely
\[
 \underbrace{U^{\,q}D\ B_1D\ \cdots\ B_{q-1}D}_{\text{first component}}\ \ U\,A_1\,D\ \ U\,A_2\,D\ \ \cdots\ \ U\,A_{p-1}\,D .
\]
Both words contain $p+q-1$ up-steps outside the listed subwords and use every subword once, so their semilengths agree. Exchanging the lists twice recovers the original word. This proves the required symmetry.
\end{proof}

\begin{rmk} In the language of Dyck paths, $p$ is the height of the first peak and $q$ is the number of returns to the horizontal axis. The pair of statistics $(p,q)$ has a symmetric joint distribution (see also \cite{Deu}).

For $p,q\geq1$, the decomposition also gives a coefficient formula. A Dyck word with statistics $(p,q)$ and $n$ up-steps corresponds to $p+q-2$ Dyck words $A_1,\dots,A_{p-1},B_1,\dots,B_{q-1}$ with $n-p-q+1$ up-steps in total. Thus, the number of such words is
\[
 [z^{\,n-p-q+1}]\ \mathcal C(z)^{\,p+q-2},\qquad \mathcal C(z)=\frac{1-\sqrt{1-4z}}{2z},
\]
where $\mathcal C(z)$ is the generating function of the Catalan numbers. For fixed $n$, the count depends only on $p+q$ and is therefore symmetric in $p$ and $q$. A coefficient with negative exponent is understood to be zero.
\end{rmk}

%% ------------------------------------------------------------------
\section{The reduction to three matrix identities and the plan of the proof}\label{sec:red}

\begin{thm}\label{Theorem4.1} Fix integers $1\le k\le n$. Let $K$ be a matrix over $\mathbb Q$ with rows and columns indexed by $\mathcal{I}_{n,k}$. Suppose that, for indeterminates $P$ and $Q$,
\begin{equation}\label{eq:12}
 T\,K=K\,Z,\qquad \mathbf{b}(Q)=K\,\mathbf{c}(Q), \qquad \boldsymbol{\alpha}(P)=\boldsymbol{\rho}(P)\,K.
\end{equation}
Then \[\mathcal{G}_{m,n,k}(P,Q)=\mathcal{M}_{m,n,k}(P,Q),\]
for every integer $m\ge1$, and also for $m=0$ if $k\ge2$.
 \end{thm}

\begin{proof}
For $m\ge1$, induction on $h$ gives $T^hK=KZ^h$ for every $h\ge0$. The case $h=0$ is immediate, and $T^{h+1}K=T(KZ^h)=(TK)Z^h=KZ^{h+1}$.
Applying Theorem~\ref{Prop3.1} gives
\begin{align*}
 \mathcal G_{m,n,k}(P,Q)
 &=\boldsymbol{\rho}(P)\,T^{m-1}\,\mathbf{b}(Q)
 =\boldsymbol{\rho}(P)\,T^{m-1}K\,\mathbf{c}(Q)\\
 &=\boldsymbol{\rho}(P)\,K\,Z^{m-1}\,\mathbf{c}(Q)
 =\boldsymbol{\alpha}(P)\,Z^{m-1}\,\mathbf{c}(Q)
 =\mathcal M_{m,n,k}(P,Q).
\end{align*}

For $m=0$ and $k\ge2$, unitriangularity gives the inverses of $T$ and $Z$, and $TK=KZ$ implies $T^{-1}K=KZ^{-1}$. By Theorem~\ref{Prop6.1} and the two boundary identities in \eqref{eq:12},
\begin{align*}
 \mathcal G_{0,n,k}(P,Q)
 &=\boldsymbol{\rho}(P)T^{-1}\mathbf b(Q)
 =\boldsymbol{\rho}(P)T^{-1}K\mathbf c(Q)\\
 &=\boldsymbol{\rho}(P)KZ^{-1}\mathbf c(Q)
 =\boldsymbol{\alpha}(P)Z^{-1}\mathbf c(Q)
 =\mathcal M_{0,n,k}(P,Q).
\end{align*}
\end{proof}

Theorem~\ref{Dyckthm} treats the case $m=0$, $k=1$. For the remaining cases it suffices, by Theorem~\ref{Theorem4.1}, to construct a matrix satisfying \eqref{eq:12}. Section~\ref{sec:tool} develops the algebraic ingredients. Section~\ref{sec:kdef} defines $K_n$, and Section~\ref{sec:t41} proves $TK_n=K_nZ$. Sections~\ref{sec:upper} and~\ref{sec:lower} establish the upper and lower boundary identities, respectively.

%% ------------------------------------------------------------------
\section{The algebraic toolbox}\label{sec:tool}
This section develops the two families used to construct $K_n$. The basis elements $\mathrm{GP}_\lambda$ satisfy $\sum_\mu Z(\lambda,\mu)\mathrm{GP}_\mu=d_k^{-1}\mathrm{GP}_\lambda$. The polynomials $\Psi_\lambda$ satisfy the corresponding identity for $T$. The factor $R_k$ allows us to compare these families. Sections~\ref{sec:kernel}--\ref{sec:l133} derive the residue formulas used at the upper boundary.

%% ------------------------------------------------------------------
\subsection{Formal series and ordered expansions}

%% ------------------------------------------------------------------
\subsubsection{Notation}\label{sec:conv}

We use the functions
\begin{gather*}
 u(z)=z(1-z),\qquad \bar z=-\frac{z}{1-z},\qquad s(p,q)=p+q-pq,\\
 h(p,q)=1-p+pq, \qquad e(p,q)=\frac{p-q}{s(p,q)}.
\end{gather*}
For variables $z_1,\dots,z_k$, put
\begin{gather*}
 d_k=\prod_{1\le i\le k}(1-z_i),\qquad \Delta_k=\prod_{1\le i<j\le k}(z_i-z_j),\\
 S_k=\prod_{1\le i<j\le k}s(z_i,z_j),\qquad E_k=\frac{\Delta_k}{S_k}=\prod_{1\le i<j\le k}e(z_i,z_j).
\end{gather*}
For an index set $H\subseteq\{1,\ldots,k\}$, the symbols $d_H$, $\Delta_H$, $S_H$, and $E_H$ denote the corresponding products restricted to $H$, in the inherited order. For an ordered list $\mathbf V=(v_1,\ldots,v_a)$ we similarly write $E_{\mathbf V}=E(v_1,\ldots,v_a)=\prod_{i<j}e(v_i,v_j)$ and $d_{\mathbf V}=\prod_i(1-v_i)$. All empty products equal $1$.

Direct substitution gives
\begin{equation}\label{eq:bar}
 (1-p)(1-\bar p)=1,\qquad s(a,p)=(1-p)\,(a-\bar p),\qquad s(a,\bar p)=\frac{a-p}{1-p}.
\end{equation}
Setting $a=p$ in the last identity, multiplying the two formulas for $s$, and applying the definition of $e$, respectively, give
\begin{equation}\label{eq:barcor}
 s(p,\bar p)=0,\qquad s(a,p)\,s(a,\bar p)=(a-p)(a-\bar p),\qquad e(a,p)\,e(a,\bar p)=1.
\end{equation}

For a function $F(z_1,\dots,z_k)$ and $\sigma\in\mathfrak{S}_k$, set
$\sigma(F)=F(z_{\sigma(1)},\dots,z_{\sigma(k)})$. Define the \emph{alternant} of $F$ by
\[
 \Alt_k F=\sum_{\sigma\in\mathfrak{S}_k}\operatorname{sgn}(\sigma)\,\sigma(F).
\]
$F$ is \emph{alternating} if $\sigma(F)=\operatorname{sgn}(\sigma)F$ for every $\sigma$.
An alternating polynomial vanishes when $z_i=z_j$, so it is divisible by each $z_i-z_j$. These factors for $i<j$ are pairwise nonassociate primes, so their product $\Delta_k$ divides the polynomial. The quotient is symmetric.
We also use the following two facts.
\begin{itemize}
\item The alternant of $f_1(z_1)\cdots f_k(z_k)$ equals $\det[f_i(z_j)]_{i,j=1}^k$.
\item $\Alt_k F=0$ whenever $F$ is symmetric in two of the variables.
\end{itemize}

For an ordinary power series $A(z)=\sum_{r\ge0}a_rz^r$, set $[z^r]A=a_r$ for $r\ge0$ and $[z^r]A=0$ for $r<0$. Brackets in several variables specify the exponent of each indicated variable. Unless another coefficient ring is specified, we work over $\mathbb Q$. A series over a commutative ring is a unit precisely when its constant term is a unit in that ring. Its inverse is found recursively by comparing coefficients. In particular,
\[
 (1-z)^{-N}=\sum_{j\ge0}\binom{N+j-1}{j}z^j\qquad(N\ge1).
\]
All these identities hold formally.

The denominator $v+z-vz$ has zero constant term. To expand its reciprocal we choose an order for the variables. When $z$ is \emph{formally smaller} than $v$, we factor out $v$ and expand in nonnegative powers of $z/v$. Similarly, if $z$ is smaller than $a$, then
\[
 \frac1{z-a}=-\sum_{j\ge0}\frac{z^j}{a^{j+1}}.
\]
If $a$ is smaller than $z$, then
\[
 \frac1{z-a}=\sum_{j\ge0}\frac{a^j}{z^{j+1}}.
\]
In the second expansion there is no nonnegative power of $z$.

If a rational function $F(z)$ has a simple pole at $a$, its residue is
\[
 \Res_{z=a}F(z)=\left.(z-a)F(z)\right|_{z=a}.
\]
For $F(z)=N(z)/D(z)$ with $D(a)=0$ and $D'(a)\ne0$, the residue is $N(a)/D'(a)$. If $a\ne0$ and $n\ge0$, the contribution of the simple-pole term to $[z^n]F$ in the expansion with $z$ smaller than $a$ is
\[
 -a^{-n-1}\Res_{z=a}F(z).
\]
There can also be a polynomial part, which contributes nothing if its degree is less than $n$. The sum of the finite residues is the coefficient of $z^{-1}$ in the expansion of the rational function at infinity. Indeed, expanding a partial fraction $A/(z-a)^j$ there contributes to that coefficient only when $j=1$, and then contributes $A$. A polynomial contributes no $z^{-1}$ term. Hence a rational function that is $O(z^{-2})$ at infinity has finite residues whose sum is zero. This partial-fraction identity supplies the one-variable residue sums below. Section~\ref{sec:exchange} also gives a contour interpretation of changes of chamber.

For an ordinary series $F$, the coefficient $[z^n]F$ is the residue of $F(z)\,\mathrm dz/z^{n+1}$ at zero. Ordered expansions can instead enclose a cluster of small poles. We also use the formal change of variable
\[
 \Res_{z=0} H(w(z))w'(z)=\Res_{w=0} H(w)
\]
for a Laurent series $H$ with only finitely many negative powers, where $w(0)=0$ and $w'(0)$ is a unit. Indeed, for $H(w)=w^b$ with $b\ne-1$ the left integrand is the derivative of $w(z)^{b+1}/(b+1)$, whose residue is zero. For $b=-1$, write $w(z)=z\varepsilon(z)$ with $\varepsilon$ a unit. Then $w'(z)/w(z)=1/z+\varepsilon'(z)/\varepsilon(z)$ has residue one. In particular, $w=z(1-z)$ has an inverse series with constant term zero, and the change of variable requires no analytic convergence assumption.

The \emph{valuation} of a nonzero power series is its lowest total degree, and we assign valuation $+\infty$ to the zero series. Over an integral domain valuations add under multiplication. A sum $\sum_\lambda F_\lambda$ is \emph{coefficientwise finite} if each monomial has a nonzero coefficient in only finitely many summands. In particular, if the valuation of $F_\lambda$ is at least $|\lambda|$, then only the finitely many states with $|\lambda|\le D$ can contribute through degree $D$. We may therefore group the sum by size, obtaining
\[
 \sum_\lambda F_\lambda=\sum_{d\ge0}\ \sum_{|\lambda|=d}F_\lambda .
\]

%% ------------------------------------------------------------------
\subsubsection{The Laurent convention}\label{sec:laurent}

The factor $e(p,q)=(p-q)/(p+q-pq)$ cannot be an ordinary power series in $p,q$. Indeed, if $p-q=(p+q-pq)A(p,q)$, comparing the degree-one coefficients would give both $A(0,0)=1$ and $A(0,0)=-1$. We expand in powers of the ratio of the later variable to the earlier one. The following lemma shows that such expansions can be multiplied.

\begin{lem}\label{Lemma8.1} Order the variables $z_1,z_2,\dots,z_k$, each formally smaller than the one before.

(a) Every factor $e(z_i,z_b)$ with $i<b$ has the expansion
\begin{equation}\label{eq:eexp}
 e(z_i,z_b)=\Bigl(1-\frac{z_b}{z_i}\Bigr)\sum_{r\ge0}(-1)^r(1-z_i)^r\Bigl(\frac{z_b}{z_i}\Bigr)^{r}.
\end{equation}

(b) A product of finitely many such series and ordinary power series has well-defined coefficients.

(c) Multiplying by such series never lowers total degree.

(d) The coefficient of $z_1^n\cdots z_k^n$ in $\dfrac{\Delta_kE_kA}{d_k^{\,k-1}}$ depends only on the parts of the ordinary series $A$ of degree at most $kn-\binom k2$.
\end{lem}

\begin{proof}
(a) Let $i<b$. The denominator of the factor $e(z_i,z_b)$ is \[s(z_i,z_b)=z_i+z_b-z_iz_b=z_i\,(1+w)\] with $w=\frac{(1-z_i)\,z_b}{z_i}$.
 Expand \[\frac{1}{1+w}=\sum_{r\ge0}(-1)^rw^r=\sum_{r\ge0}(-1)^r(1-z_i)^r\left(\frac{z_b}{z_i}\right)^r.\]
 The numerator is $z_i-z_b=z_i\,(1-z_b/z_i)$, and the factor $z_i$ cancels against the one in the denominator. This gives \eqref{eq:eexp}.

\medskip
(b) Expand \[(1-z_i)^r=\sum_{a=0}^{r}\binom ra(-1)^az_i^{\,a}\] in \eqref{eq:eexp}.
A term in the sum is a multiple of $(z_b/z_i)^r z_i^a$ with $0\le a\le r$. Multiplying by $1-z_b/z_i$ leaves the exponent of the ratio unchanged or raises it by one.
Thus, every monomial of the series \eqref{eq:eexp} has the form
\[
 \Bigl(\frac{z_b}{z_i}\Bigr)^{\rho}\,z_i^{\,a}\qquad\text{with }0\le a\le\rho.
\]
The ratio $z_b/z_i$ has total degree zero, and the remaining factor $z_i^a$ has degree $a$.

 Take a product of finitely many series \eqref{eq:eexp}, for various pairs $i<b$, and of ordinary power series. Pick one monomial from each factor. For each pair $i<b$ let $r_{ib}$ be the total power of the ratio $z_b/z_i$, and $a_{ib}$ the total ordinary power of $z_i$, coming from the factors for that pair. Then by the argument above, $0\le a_{ib}\le r_{ib}$. Let $\mathbf{z}^\gamma=z_1^{\gamma_1}\cdots z_k^{\gamma_k}$ be the product of the monomials picked from the ordinary series. Let $\mathbf{z}^\alpha=z_1^{\alpha_1}\cdots z_k^{\alpha_k}$ be the product of all picked monomials. Then for every $j$ with $1\le j\le k$,
\begin{equation}\label{eq:book}
 \alpha_j+\alpha_{j+1}+\dots+\alpha_k=\sum_{i<j\le b}r_{ib}+\sum_{j\le i<b}a_{ib}+(\gamma_j+\dots+\gamma_k).
\end{equation}
Indeed, the left side is the sum of the exponents of $z_j,\dots,z_k$ in $\mathbf z^\alpha$. The ratio $(z_b/z_i)^r$ contributes $r$ if $i<j\le b$. Otherwise both variables are counted or neither is counted, so the contribution is zero. The power $z_i^a$ contributes $a$ if $i\ge j$ and zero otherwise. Finally, $\mathbf z^\gamma$ contributes $\gamma_j+\dots+\gamma_k$.
Adding these gives \eqref{eq:book}. Every term on its right side is nonnegative.

 Fix a monomial $\mathbf{z}^\alpha$. We show that only finitely many choices of monomials multiply to $\mathbf{z}^\alpha$. Indeed, take $j=b$ in \eqref{eq:book}. The term $r_{ib}$ occurs on the right, and all terms are nonnegative. Thus, $r_{ib}\le\alpha_b+\dots+\alpha_k$. Then $a_{ib}\le r_{ib}$ is bounded too. Taking $j=1$ in \eqref{eq:book} gives $|\gamma|\le|\alpha|$, so only finitely many $\gamma$ are possible. Each bounded total $r_{ib}$, $a_{ib}$, or $\gamma_j$ has finitely many decompositions among the factors involved.
Therefore, only finitely many choices produce $\mathbf{z}^\alpha$, and each coefficient of the product is a finite sum. This proves (b). Finite sums can be regrouped in any way, so the product is associative and commutative.

\medskip

(c) Taking $j=1$ in \eqref{eq:book} gives $|\alpha|=\sum_{i<b}a_{ib}+|\gamma|\ge|\gamma|$.
Every monomial of the product has total degree at least the degree of the ordinary monomial that was used.
In particular, if the ordinary factors have only terms of degree at least $d$, then so does the product. This is (c).

\medskip

(d) Write $A=\sum_{D\ge0}A_D$, where $A_D$ is homogeneous of degree $D$.

The product $\Delta_k$ is a homogeneous polynomial of degree $\binom k2$, and $d_k^{-(k-1)}$ is an ordinary series with constant term $1$. Thus, the ordinary series $\Delta_k\,A_D\,d_k^{-(k-1)}$ has only terms of degree at least $D+\binom k2$.
Since $E_k$ is a product of factors \eqref{eq:eexp}, by (c), every monomial of $\Delta_kE_kA_D/d_k^{\,k-1}$ has total degree at least $D+\binom k2$.

Since the monomial $z_1^n\cdots z_k^n$ has total degree $kn$, $A_D$ contributes to the coefficient of $z_1^n\cdots z_k^n$ only if $D+\binom k2\le kn$. This is (d).
\end{proof}

\begin{rmk} Even the symmetric rational function $\Delta_k E_k/d_k^{k-1}$ can have different Laurent expansions in different orders.
When $k=2$, the part of total degree one in the order $z_1>z_2$ is the expansion of $(z_1-z_2)^2/(z_1+z_2)$, beginning with $z_1-3z_2+4z_2^2/z_1$. Thus for $n=2$ the coefficient in Lemma~\ref{Lemma8.1}(d) is $1$ for $A=z_1z_2^2$ and $-3$ for $A=z_1^2z_2$. Reversing the order interchanges these values.
We specify the chamber when extracting coefficients and justify adjacent exchanges in Section~\ref{sec:exchange}.
\end{rmk}

%% ------------------------------------------------------------------
\subsubsection{Small and large quantities}\label{sec:cluster}

We use the following conventions for formal variables.
A quantity is \emph{small} if it is a power series with zero constant term. For example, $z$, $\bar z=-z/(1-z)$, $u(z)=z(1-z)$, and $x^-_y=-y/(1-y)^2$ are small. A quantity $g$ is \emph{large} if its reciprocal is small. Examples include $1/z$ and $x^+_y=-(1-y)/y^2$, since $1/x^+_y=-y^2/(1-y)$.

Let $g$ be independent of $w$. If $g$ is large, then
\[
 \frac{1}{w-g}=-\sum_{h\ge0}w^h\,g^{-h-1}
\]
is an ordinary power series in $w$ whose coefficients are power series in the remaining variables. A small quantity $g$ \emph{has the size of} $y$ if $g=y\varepsilon$ for a power series unit $\varepsilon$. For example, $u(y)=y(1-y)$ and $x^-_y=-y/(1-y)^2$ both have the size of $y$. For such a $g$, if $y$ is smaller than $w$, expand $(w-g)^{-1}=\sum_{h\ge0}g^h w^{-h-1}$. If $w$ is smaller than $y$, expand $(w-g)^{-1}=-\sum_{h\ge0}w^h g^{-h-1}$ (see Section~\ref{sec:l1510}).

Let $W$ be a rational function whose denominator factors involving $p$ are units at the origin or factors $s(p,z_j)$ for $j$ in a finite set $H$. By \eqref{eq:bar}, $s(p,z_j)=(1-z_j)(p-\bar z_j)$. Thus the only possible poles of $W$ near $p=0$ are the small points $p=\bar z_j$. The function $W/p^{M+1}$ may also have a pole at $p=0$.

Fix the other variables at generic sufficiently small complex values. Take a positively oriented circle $C$ centered at zero, enclosing all the $\bar z_j$ for $j\in H$ and lying inside a disc where the unit factors do not vanish. On $C$, we can expand $1/(p-\bar z_j)$ in powers of $\bar z_j/p$, as prescribed when $p$ is larger than each $z_j$. For $M\in\mathbb Z$ the resulting coefficient of $p^M$ is $(2\pi i)^{-1}\oint_C W(p)\,dp/p^{M+1}$. The residue theorem therefore gives

\begin{equation}\label{eq:CN}
 [p^M]_{p\ \mathrm{larger}}\,W=\sum_{\pi\in\{0\}\,\cup\,\{\bar z_j:j\in H\}}\Res_{p=\pi}\frac{W}{p^{M+1}}.
\end{equation}
The sum is over distinct points, with residue zero at any removable singularity. It is rational in the remaining variables. Expanding in their prescribed order gives the formal identity.

%% ------------------------------------------------------------------
\subsubsection{Exchanging two neighboring variables}\label{sec:exchange}

Let $F$ be a rational function of $z_1,\dots,z_k$ whose denominator is a product of factors $s(z_i,z_j)$ with $i\ne j$ and factors with nonzero constant term.
A \emph{chamber} is an ordering of the variables from largest to smallest. The \emph{chamber coefficient} of $\mathbf{z}^\alpha$ in $F$ is the coefficient obtained when every
$1/s(z_i,z_j)$ is expanded with the later variable treated as smaller, as in Lemma~\ref{Lemma8.1}. After factoring out the reciprocal of the earlier variable, the same bounds as in \eqref{eq:book} apply, so each coefficient is a finite sum. Lemma~\ref{Lemma8.1} fixes one chamber. Here the chamber varies.

Choose $0<\delta<1/3$ so that every denominator factor with nonzero constant term is nonvanishing on the closed polydisc $|z_i|\leq\delta$. Choose all radii below $\delta$, with each radius at most one quarter of the preceding one in the chamber order. If $x$ precedes $y$, then $s(x,y)=x(1+(1-x)y/x)$ and $|(1-x)y/x|\leq(1+\delta)/4<1$. Thus the geometric expansion prescribed by the chamber converges absolutely and uniformly on the product of these circles. The unit factors also have convergent Taylor expansions there. Integrating term by term on the counterclockwise circles selects precisely the formal coefficient
\begin{equation}\label{eq:contour}
 [\mathbf{z}^\alpha]_{\text{chamber}}\,F=\frac{1}{(2\pi i)^k}\oint\!\cdots\!\oint F(\mathbf{z})\prod_{i=1}^{k}\frac{dz_i}{z_i^{\alpha_i+1}}.
\end{equation}
This argument concerns one rational function at a time and requires no convergence of an infinite sum of such functions. If the coefficients involve auxiliary indeterminates, we may specialize them to generic complex values and recover the identity of rational functions in these parameters.

Let $v$ and $z=z_j$ be adjacent, with $v$ larger. Use two radii $r_z$ and $r'_z$ for $z$, leaving the other circles fixed. In the list of radii insert $r'_z,r_v,r_z$ consecutively in that order, keeping the same factor-of-four separation. The inner $z$-circle represents the chamber $v>z$, and the outer one represents $z>v$. For any other variable $w$, on $|w|=r_w$, we have
\[
 \frac{r_w}{1+r_w}\leq |\bar w|=\left|\frac{w}{1-w}\right|
 \leq\frac{r_w}{1-r_w}.
\]
In particular $3r_w/4<|\bar w|<3r_w/2$. Hence $r_z<|\bar v|<r'_z$ for every point of the $v$-circle. If $w$ precedes both $v,z$, then $r_w\geq4r'_z$ and $|\bar w|>r'_z$. If $w$ follows both, then $r_w\leq r_z/4$ and $|\bar w|<r_z$. Adjacency exhausts the possibilities.

Fix the other variables at arbitrary points on their circles and set $G(z)=F(\mathbf z)\prod_i z_i^{-\alpha_i-1}$. Write $C_r$ for the counterclockwise circle $|z|=r$. The positively oriented boundary of the annulus is $C_{r'_z}-C_{r_z}$. Its winding number is $1$ at points in the annulus and $0$ both inside the smaller circle and outside the larger one. The one-variable residue theorem for this cycle \cite[Ch.~4, \S5.1, Theorem~17, p.~150]{Ahl} therefore gives
\begin{align}\label{variableeq1}
 \frac{1}{2\pi i}\oint_{|z|=r'_z}G(z)\,dz\ -\ \frac{1}{2\pi i}\oint_{|z|=r_z}G(z)\,dz\ =\ \sum_{z_0}\Res_{z=z_0}G(z) ,
\end{align}
where the sum ranges over the poles in $r_z<|z_0|<r'_z$. The possible pole at $0$ has winding number zero. Every nonunit denominator involving $z$ has the form $s(z,w)=(1-w)(z-\bar w)$, so the bounds above leave only $z=\bar v$ in the annulus. Its residue is zero if the singularity is removable.

This identity holds at every point of the fixed product of circles. Integrating it over those $k-1$ circles, including the $v$-circle, and using \eqref{eq:contour} on both boundary tori gives
\begin{equation}\label{eq:exchange}
 [\mathbf{z}^\alpha]_{z\text{ larger than }v}\,F\ -\ [\mathbf{z}^\alpha]_{v\text{ larger than }z}\,F
 =\frac{1}{(2\pi i)^{k-1}}\oint\!\cdots\!\oint\ \Res_{z=\bar v}\Bigl[F(\mathbf z)\prod_{i}z_i^{-\alpha_i-1}\Bigr]\ \prod_{i\ne j}dz_i ,
\end{equation}
where the remaining circles keep their original radii. For a simple pole, the sign can also be read directly from the formal expansions. Put $a=\bar v$ and let $m\in\mathbb Z$. The expansions of $(z-a)^{-1}$ in the two chambers are
\[
 \sum_{h\geq0}a^hz^{-h-1}\quad(z>v),
 \qquad
 -\sum_{h\geq0}z^h a^{-h-1}\quad(v>z).
\]
For $m<0$ only the first series contains $z^m$, and for $m\geq0$ only the second does. In either case the first coefficient minus the second is $a^{-m-1}=\Res_{z=a}\bigl(z^{-m-1}/(z-a)\bigr)$. Multiplication by the residue of $F$ at $a$, which is independent of $z$, gives the contribution of its simple-pole term.
In particular, the two coefficients agree if $s(v,z)$ is not in the denominator, or if the integral in $v$ of the residue in \eqref{eq:exchange} vanishes for every fixed choice of the remaining variables on their circles.

\begin{ex} Let $F=\frac{1}{s(v,z)}$ and take the coefficient of $z^0v^{-1}$. If $v$ is larger, then \[\frac{1}{s(v,z)}=\sum_{r\ge0}(-1)^r(1-v)^rz^rv^{-r-1}\] and the coefficient is $1$. If $z$ is larger, then \[\frac{1}{s(v,z)}=\sum_{r\ge0}(-1)^r(1-z)^rv^rz^{-r-1}\] has no negative power of $v$, and the coefficient is $0$. The difference is $-1$.
Since $s(v,z)=(1-v)(z-\bar v)$, the residue of $Fz^{-1}$ at $z=\bar v$ is $1/((1-v)\bar v)=-1/v$. Its normalized contour integral in $v$ equals $-1$, in agreement with \eqref{eq:exchange}.
\end{ex}

%% ------------------------------------------------------------------
\subsection{\texorpdfstring{The basis $\mathrm{GP}_\lambda$}{The GP basis indexed by strict partitions}}

%% ------------------------------------------------------------------
\subsubsection{\texorpdfstring{The polynomials $\mathrm{GP}$}{The GP polynomials}}\label{sec:l31}

For a state $\lambda$ of length $\ell=\operatorname{len}(\lambda)$, define
\begin{align}\label{eq:def11}
 A_\ell(\mathbf z)&=\prod_{1\le i\le \ell}\prod_{ i<j\le k}(1-z_j)=\prod_{j=1}^{k}(1-z_j)^{\min(j-1,\ell)},\notag\\
 \Phi^{k}_\lambda&=\frac{1}{(k-\ell)!}\,\Alt_k\Bigl[z_1^{\lambda_1}\cdots z_\ell^{\lambda_\ell}\,A_\ell(\mathbf z)\,E_{\{\ell+1,\dots,k\}}\Bigr],\\
 \mathrm{GP}^{k}_\lambda&=\frac{\Phi^k_\lambda}{E_k}.\notag
\end{align}
We suppress the superscript $k$ in $\Phi^k_\lambda$ and $\mathrm{GP}^k_\lambda$ when the number of variables is clear.

\begin{lem}\label{Lemma9.1} The polynomial $\mathrm{GP}^k_\lambda$ is symmetric and has valuation at least $|\lambda|$. For $k\ge1$, specialization at a zero variable gives
\begin{equation}\label{GPeq2}
\mathrm{GP}^k_\lambda(z_1,\dots,z_{k-1},0)=\mathrm{GP}^{k-1}_\lambda(z_1,\dots,z_{k-1}).
\end{equation} For $k\ge2$, the paired specialization is
\begin{equation}\label{GPeq3}
 \mathrm{GP}^k_\lambda(p,\bar p,z_3,\dots,z_k)=\mathrm{GP}^{k-2}_\lambda(z_3,\dots,z_k).
\end{equation}
Each right-hand side is zero if $\lambda$ has too many positive parts for the remaining rank.\footnote{\label{footnote1}Otherwise retain the positive parts of $\lambda$ and pad them with zeros to the required rank. In rank zero, $\mathrm{GP}^{0}_{\varnothing}=1$.}
\end{lem}

\begin{proof}
Since $S_k$ is symmetric, $S_k\Alt_k[B]=\Alt_k[S_kB]$. In the product $S_kE_{\{\ell+1,\ldots,k\}}$, the factors $s(z_i,z_j)$ with $\ell<i<j$ cancel. Thus
\begin{equation}\label{GPeq1}
 S_k\Phi_\lambda=\frac{1}{(k-\ell)!}\,
 \Alt_k\Biggl[z_1^{\lambda_1}\cdots z_\ell^{\lambda_\ell} A_\ell(\mathbf z)\,
 \Delta_{\{\ell+1,\dots,k\}}\prod_{\substack{i\le \ell\\ i<j\le k}}s(z_i,z_j)\Biggr].
\end{equation}
Thus $S_k\Phi_\lambda$ is alternating and divisible by $\Delta_k$. Its quotient $\mathrm{GP}_\lambda=S_k\Phi_\lambda/\Delta_k$ is a polynomial. The numerator and denominator are both alternating, so their quotient is symmetric.

Consider the lowest possible degree in each term of $S_k\Phi_\lambda$.
The monomial $z^\lambda$ has degree $|\lambda|$, and the Vandermonde product $\Delta_{\{\ell+1,\dots,k\}}$ has degree $\binom{k-\ell}{2}$.
There are $\binom k2-\binom{k-\ell}{2}$ factors $s$, each with lowest term of degree $1$, and the factor $A_\ell$ has constant term $1$.
Therefore, $S_k\Phi_\lambda$ has only terms of degree at least $|\lambda|+\binom k2$. Dividing by $\Delta_k$, which is homogeneous of degree $\binom k2$, gives a polynomial with only terms of degree at least $|\lambda|$.

Since $\operatorname{sgn}(\sigma)/\Delta_k=1/\sigma(\Delta_k)$, we can bring the denominator $\Delta_k$ inside each permuted summand of \eqref{GPeq1}. Canceling the Vandermonde factors for $\ell<i<j$ gives
\begin{equation}\label{eq:star}
 \mathrm{GP}_\lambda=\frac{1}{(k-\ell)!}\sum_{\sigma\in\mathfrak{S}_k}\sigma\Biggl[z_1^{\lambda_1}\cdots z_\ell^{\lambda_\ell}\prod_{\substack{i\le \ell\\ i<j\le k}}\frac{s(z_i,z_j)\,(1-z_j)}{z_i-z_j}\Biggr].
\end{equation}
This is the $K$-theoretic Schur $P$-polynomial of Ikeda and Naruse \cite[Eq.~(2.1)]{IN} at $\beta=-1$ with all factorial parameters zero. In their notation, $z_i\oplus z_j=s(z_i,z_j)$ and $z_i\ominus z_j=(z_i-z_j)/(1-z_j)$ at this specialization.

In each summand $z_{\sigma(j)}$ occupies position $j$. The variables in positions $1,\dots,\ell$ are called the \emph{heads}, or \emph{active variables}. The remaining variables are \emph{inactive} and form the \emph{tail}. The bracket is symmetric in the inactive variables.
Thus, the $(k-\ell)!$ permutations that place the same heads in the same order give the same term, and this cancels the factor $1/(k-\ell)!$.
Therefore $\mathrm{GP}_\lambda$ is the sum of the bracket over all ordered choices of $\ell$ distinct heads, each choice counted once.

Put $z_k=0$ in the ordered-heads form of \eqref{eq:star}, taking the remaining variables to be algebraically independent.
If $z_k$ is the head in position $i$, then the term has the factor $z_k^{\lambda_i}=0$, and no denominator vanishes. The term is $0$.
If $z_k$ is inactive, then for each head $w$ it occurs in the factor $\dfrac{s(w,z_k)(1-z_k)}{w-z_k}$, which at $z_k=0$ is $w\cdot1/w=1$. Thus, the term equals the term with the same heads in the $k-1$ variables $z_1,\dots,z_{k-1}$.
Summing over the ordered heads chosen from $z_1,\dots,z_{k-1}$ gives $\mathrm{GP}^{k-1}_\lambda$. If $\ell=k$, the variable $z_k$ is always a head and the result is $0$.

Next, put $z_1=p$ and $z_2=\bar p$ in \eqref{eq:star}.
If at least one of $z_1$ and $z_2$ is a head, then the product in \eqref{eq:star} runs over all pairs of positions whose earlier position is active, so it contains the factor for the pair $\{p,\bar p\}$. Its numerator contains $s(p,\bar p)=0$. As its denominator is $\pm(p-\bar p)=\pm p(2-p)/(1-p)\ne 0$, the term is $0$. If both $z_1$ and $z_2$ are inactive, then, for each head $w$, the two factors that contain $p$ or $\bar p$ multiply to
\[
 \frac{s(w,p)\,(1-p)}{w-p}\cdot\frac{s(w,\bar p)\,(1-\bar p)}{w-\bar p}=1 ,
\]
because $s(w,p)\,s(w,\bar p)=(w-p)(w-\bar p)$ by \eqref{eq:barcor} and $(1-p)(1-\bar p)=1$ by \eqref{eq:bar}. So the term equals the term with the same heads in the variables $z_3,\dots,z_k$. Summing over the ordered heads chosen from $z_3,\dots,z_k$ gives $\mathrm{GP}^{k-2}_\lambda(z_3,\dots,z_k)$. If $\ell>k-2$, at least one of the two variables is always a head and the result is $0$.

These calculations prove \eqref{GPeq2} and \eqref{GPeq3} as identities of rational functions, and hence wherever both sides are defined.
\end{proof}

%% ------------------------------------------------------------------
\subsubsection{\texorpdfstring{The $\mathrm{GP}$ basis}{The GP basis}}\label{sec:p32}

Let $\Gamma_k$ be the ring of symmetric power series $F$ in $z_1,\dots,z_k$ satisfying $F(p,\bar p,\mathbf Z)=F(0,0,\mathbf Z)$ for $k\ge2$,
where $\mathbf Z$ denotes $(z_3,\dots,z_k)$. For $k\le1$ the cancellation condition is vacuous.

We have the following simple properties of $\Gamma_k$.
\begin{itemize}
\item[(1)]\emph{$\mathrm{GP}_\lambda\in\Gamma_k$.} Indeed, $\mathrm{GP}_\lambda$ is symmetric, and for $k\ge2$, by Lemma~\ref{Lemma9.1}, both $\mathrm{GP}^k_\lambda(p,\bar p,\mathbf Z)$ and $\mathrm{GP}^k_\lambda(0,0,\mathbf Z)$ equal $\mathrm{GP}^{k-2}_\lambda(\mathbf Z)$.
\item[(2)] \emph{$\Gamma_k$ is closed under coefficientwise finite sums.} The substitutions $(z_1,z_2)\mapsto(0,0)$ and $(z_1,z_2)\mapsto(p,\bar p)$ do not lower total degree, so each output coefficient depends on only finitely many input coefficients. Each of these receives contributions from only finitely many summands.
\item[(3)] For $k\ge2$ and $F\in\Gamma_k$, the series $F'(\mathbf Z)=F(0,0,\mathbf Z)$ lies in $\Gamma_{k-2}$. It is symmetric. For $k=2,3$ the cancellation condition is vacuous. For $k\ge4$, write $\mathbf Z=(z_3,z_4,\mathbf Z')$. By symmetry and the cancellation condition for $F$,
$F'(p,\bar p,\mathbf Z')=F(p,\bar p,0,0,\mathbf Z')=F(0,0,0,0,\mathbf Z')=F'(0,0,\mathbf Z')$.
\end{itemize}
Ikeda and Naruse \cite[Theorem~3.1]{IN} prove a basis theorem for polynomials with the $K$-theoretic cancellation property. We give a proof for the power series ring $\Gamma_k$ with its total-degree filtration and record the valuation and determinant properties needed for coefficient extraction.

\begin{thm}\label{Prop9.2} (a) Every $F\in\Gamma_k$ has a unique coefficientwise finite expansion \[F=\sum_\lambda c_\lambda\,\mathrm{GP}^{k}_\lambda\] over states $\lambda$.

(b) $c_\lambda=0$ whenever $|\lambda|$ is less than the valuation of $F$.

(c) For parts (c) and (d) assume $k\ge1$. For states of length $k-1$ or $k$, written as $\alpha_1>\dots>\alpha_k\ge0$,
\begin{equation}\label{eq:det19}
 \Phi^{k}_\alpha=\det\bigl[z_j^{\alpha_i}(1-z_j)^{i-1}\bigr]_{i,j=1}^{k},
\end{equation}
and $E_k$ times the sum of the terms $c_\alpha\mathrm{GP}^{k}_\alpha$ over these states is the ordinary alternating series $\sum_\alpha c_\alpha\Phi^{k}_\alpha$.

(d) For the states $\alpha$ in (c), every monomial of $\Phi^{k}_\alpha$ has largest exponent exactly $\alpha_1$. The $\Phi^{k}_\alpha$ with $\alpha_1=M$ form a basis of the \emph{shell of $M$}, the space of
the alternating polynomials all of whose monomials have largest exponent $M$.
\end{thm}
\begin{proof}
Assume first that $k\ge1$ and let $\alpha$ have length $\ell=k-1$ or $\ell=k$, with $\alpha_k=0$ in the first case. We begin by simplifying \eqref{eq:def11}.
\begin{itemize}
\item Since $\ell=k-1$ or $k$, we have $E_{\{\ell+1,\dots,k\}}=1$ and $(k-\ell)!=1$.
\item In both cases $A_\ell=\prod_{1\le j\le k}(1-z_j)^{j-1}$, since $\min(j-1,\ell)=j-1$ for $j\le k$.
\item So the bracket is a product of one-variable functions, $\prod_jz_j^{\,\alpha_j}(1-z_j)^{j-1}$.
\end{itemize}
The alternation of a product of one-variable functions is a determinant. This gives \eqref{eq:det19}. Its rows are indexed by $i$ (the exponent $\alpha_i$ and the power $i-1$) and its columns by the variables $z_j$.

The alternant $\Phi_\alpha$ is divisible by $\Delta_k$. Its quotient $\Phi_\alpha/\Delta_k$ is a symmetric polynomial.

 Write $\alpha=\mu+(k-1,k-2,\dots,0)$ for a partition $\mu$ with at most $k$ parts.
The alternant $\det[z_j^{\alpha_i}]$ divided by $\Delta_k$ is the Schur polynomial $s_\mu$, by its definition as a ratio of alternants \cite[Chapter I, Section 3]{Macdonald}. Thus,
\begin{equation}\label{schureq}
 \frac{\Phi^{k}_\alpha}{\Delta_k}=s_\mu+(\text{terms of degree}>|\mu|).
\end{equation}

Every symmetric power series $C$ has a unique coefficientwise finite expansion
\begin{equation}\label{GPexpaneq1}
C=\sum_\mu b_\mu\,\Phi^{k}_\alpha/\Delta_k,
\end{equation}
 where $\alpha=\mu+(k-1,\dots,0)$.
For $C\ne0$, let $v$ be its valuation. The homogeneous part of degree $v$ can be written uniquely as $\sum_{|\mu|=v}b_\mu s_\mu$, since the Schur polynomials indexed by partitions of $v$ with at most $k$ parts form a basis in degree $v$ \cite[Chapter I, Section 3]{Macdonald}.
 By \eqref{schureq}, $C-\sum_{|\mu|=v}b_\mu\Phi^{k}_\alpha/\Delta_k$ has valuation larger than $v$. Repeat the argument with this series. The degrees used increase, so the resulting sum is coefficientwise finite.
For uniqueness, suppose $\sum_\mu b_\mu\Phi^{k}_\alpha/\Delta_k=0$ with some $b_\mu\ne0$, and let $v$ be the smallest $|\mu|$ with $b_\mu\ne0$. By \eqref{schureq} the part of degree $v$ of the sum is $\sum_{|\mu|=v}b_\mu s_\mu$, and it must be $0$. By the uniqueness of the Schur function expansion, these $b_\mu$ vanish, a contradiction. The construction shows $b_\mu=0$ when $|\mu|$ is less than the valuation of $C$.

(a) We prove the existence of an expansion for any $F\in \Gamma_k$,
\[F=\sum_\lambda c_\lambda\,\mathrm{GP}^{k}_\lambda\]
by induction on $k$.

 \emph{The base cases $k=0$ and $k=1$.} For $k=0$ there are no variables, $\Gamma_0$ consists of the constants, the only state is the empty one, and $\mathrm{GP}^{0}_{\varnothing}=1$. For $k=1$ the expansion is the Taylor expansion, since $\mathrm{GP}^1_{(a)}=z_1^a$ for $a\ge0$.

\emph{The induction step.} Let $k\ge2$ and $F\in\Gamma_k$.
Since $F(0,0,\mathbf Z)\in\Gamma_{k-2}$, by induction, $F(0,0,\mathbf Z)=\sum c_\lambda\,\mathrm{GP}^{k-2}_\lambda(\mathbf Z)$, a sum over the states of length at most $k-2$.

Let $\tilde F=\sum c_\lambda\,\mathrm{GP}^k_{\tilde\lambda}$, where $\tilde\lambda$ is the state obtained by appending two $0$'s to the end of $\lambda$. The sum is coefficientwise finite, because $\mathrm{GP}^k_{\tilde\lambda}$ has valuation at least $|\lambda|$ (Lemma~\ref{Lemma9.1}), and it lies in $\Gamma_k$. For example, for $k=4$ and $\lambda=(2,1)$, the polynomial $\mathrm{GP}^{2}_{(2,1)}(z_3,z_4)$ is replaced by $\mathrm{GP}^{4}_{(2,1,0,0)}(z_1,z_2,z_3,z_4)$.

 Put $B=F-\tilde F$. Then $B\in\Gamma_k$.
 By stability (Lemma~\ref{Lemma9.1} and Footnote~\ref{footnote1}),
 \[\tilde F(0,0,\mathbf Z)=\sum c_\lambda\mathrm{GP}^{k-2}_\lambda(\mathbf Z)=F(0,0,\mathbf Z).\] Thus, $B(0,0,\mathbf Z)=0$. Since $B\in\Gamma_k$, also $B(p,\bar p,\mathbf Z)=B(0,0,\mathbf Z)=0$.

We now show that $S_k$ divides $B$.

By \eqref{eq:bar}, $s(z_1,z_2)=(1-z_1)(z_2-\bar z_1)$, where $\bar z_1$ is a power series in $z_1$ with zero constant term.
Write $B=\sum_{n\ge0}b_n\,z_2^{\,n}$, where the $b_n$ are power series in the other variables. Substituting $p=z_1$ into the identity $B(p,\bar p,\mathbf Z)=0$, we have
$\sum_{n\ge0}b_n\,\bar z_1^{\,n}=0$. (Substituting $\bar z_1$ for $z_2$ is allowed because $\bar z_1$ has no constant term, so $\bar z_1^{\,n}$ has valuation at least $n$.) Subtracting this from $B$,
\[
 B=\sum_{n\ge1}b_n\,\bigl(z_2^{\,n}-\bar z_1^{\,n}\bigr)=(z_2-\bar z_1)\,\left(\sum_{n\ge1}b_n\sum_{i+j=n-1}z_2^{\,i}\,\bar z_1^{\,j}\right).
\]
The series in parentheses is coefficientwise finite, since its $n$th summand has valuation at least $n-1$. Denote it by $B_2$.
Then $B=(z_2-\bar z_1)B_2=s(z_1,z_2)(1-z_1)^{-1}B_2$. Since $1-z_1$ is a unit, $s(z_1,z_2)$ divides $B$.
By symmetry, $s(z_i,z_j)$ divides $B$ for every $1\le i<j\le k$.

The factor $s(z_i,z_j)$ divides a series $F$ exactly when $F$ becomes $0$ after substituting $\bar z_i$ for $z_j$.
Suppose $s(z_i,z_j)$ divides $HG$. After substitution, the images of $H$ and $G$ have product zero in the power series ring in the other $k-1$ variables. This ring is an integral domain, so one image vanishes. Thus $s(z_i,z_j)$ divides $H$ or $G$ and is prime.

Moreover, two of these primes for different pairs do not differ by a unit factor, because their lowest parts $z_i+z_j$ are not proportional.
Divide by these primes successively. If $B=s B_1$ and another such prime $s^\prime$ divides $B$, then $s^\prime$ divides $B_1$, because it is prime and does not divide $s$.
Thus $S_k$ divides $B$, and the quotient $C=B/S_k$ is a symmetric power series.

Let $\delta=(k-1,k-2,\dots,0)$ and put $\alpha=\mu+\delta$. By \eqref{GPexpaneq1}, $C=\sum_\mu b_\mu\Phi_\alpha/\Delta_k$. Multiplying by $S_k$ and using $\mathrm{GP}^k_\alpha=\Phi_\alpha/E_k=S_k\Phi_\alpha/\Delta_k$ gives
\[
 B=\sum_{\alpha}b_{\alpha-\delta}\,\mathrm{GP}^k_\alpha .
\]
Here $\alpha$ ranges over all states of length $k-1$ or $k$. Set $c_\alpha=b_{\alpha-\delta}$ for these states. Adding $\tilde F$ supplies the remaining states and gives the required expansion of $F$.

We prove uniqueness by induction on $k$. For $k=0$ and $k=1$ it is clear. Let $k\ge2$ and suppose $\sum_\lambda c_\lambda\,\mathrm{GP}_\lambda=0$.
Put $z_1=z_2=0$. By stability, $\mathrm{GP}_\lambda(0,0,\mathbf Z)=0$ for the states of length $k-1$ and $k$, and $\mathrm{GP}_\lambda(0,0,\mathbf Z)=\mathrm{GP}^{k-2}_\lambda(\mathbf Z)$ for the others. Thus, \[\sum_{\operatorname{len}(\lambda)\le k-2}c_\lambda\mathrm{GP}^{k-2}_\lambda(\mathbf Z)=0.\]
By induction (uniqueness in $k-2$ variables), $c_\lambda=0$ for every $\lambda$ of length at most $k-2$.
What remains is $\sum_\alpha c_\alpha\,\mathrm{GP}_\alpha=0$ over the states of length $k-1$ and $k$. Since $\mathrm{GP}_\alpha=S_k\Phi_\alpha/\Delta_k$ and $S_k\ne0$, dividing by $S_k$ gives $\sum_\alpha c_\alpha\Phi_\alpha/\Delta_k=0$.
By uniqueness of the expansion in \eqref{GPexpaneq1}, all $c_\alpha$ vanish. This proves (a).

\medskip

(b) Let $v$ be the valuation of $F\in\Gamma_k$. We prove by induction on $k$ that $c_\lambda=0$ whenever $|\lambda|<v$. The assertion is immediate for $k=0,1$. Assume $k\ge2$. The series $F(0,0,\mathbf Z)$ has valuation at least $v$. By induction, $c_\lambda=0$ for the states $\lambda$ of length at most $k-2$ with $|\lambda|<v$.
Define $\tilde F$ as in part (a) above. It has valuation at least $v$, as does $B=F-\tilde F$.
The lowest part of $S_k$ is $\prod_{i<j}(z_i+z_j)$, of degree $\binom k2$. Thus, $C=B/S_k$ has valuation at least $v-\binom k2$. By \eqref{GPexpaneq1}, $b_\mu=0$ when $|\mu|<v-\binom k2$. Since $|\alpha|=|\mu|+\binom k2$, this says $c_\alpha=b_\mu=0$ when $|\alpha|<v$.

\medskip

(c) For $k=1$, we have $E_1=1$ and $\Phi^1_{(a)}=z_1^a$, so the assertion is immediate. For $k\ge2$, part (a) gives $F=\tilde F+B$, where $\tilde F$ is the sum over states of length at most $k-2$ and $B$ is the sum over states of length $k-1$ or $k$.
Multiplying $B$ by $E_k=\Delta_k/S_k$ gives \[E_kB=\Delta_kC=\sum_\alpha c_\alpha\Phi_\alpha,\] an ordinary alternating series. This is the second half of (c). The determinant identity \eqref{eq:det19} was proved at the beginning of the proof.

\medskip

(d) Row $1$ of the determinant \eqref{eq:det19} is the pure power $z^{\alpha_1}$. Row $i\ge2$ contains the powers $\alpha_i,\dots,\alpha_i+i-1$,
all at most $\alpha_1$ because $\alpha_i\le \alpha_1-(i-1)$. Every term of the determinant takes one entry from row $1$, so every monomial of $\Phi^{k}_\alpha$ has largest exponent exactly $\alpha_1$.

Set $t_1=0$ and expand rows $2,\dots,k$ of the matrix in \eqref{eq:det19} by the binomial theorem:
\[
 \Phi^{k}_\alpha=\sum_{t_2,\dots,t_k}\ \prod_{i\ge2}(-1)^{t_i}\binom{i-1}{t_i}\ \det\bigl[z_j^{\,\alpha_i+t_i}\bigr],
\]
where the sum is taken over all $t_2,t_3,\ldots,t_k$ with $0\le t_i\le i-1$.
The term with all $t_i=0$ is the alternant $\det[z_j^{\alpha_i}]$. In any other term, either two exponents coincide and the determinant is $0$,
or after sorting the rows it is $\pm$ an alternant $\det[z_j^{b_i}]$ with $b_1=\alpha_1$ and larger total degree.

Let $f$ be any alternating polynomial.
Let $c_\beta$ be the coefficient of $z^\beta$ in $f$. Exchanging two variables changes $f$ by a sign, so $c_{\sigma(\beta)}=\operatorname{sgn}(\sigma)\,c_\beta$ for every permutation $\sigma$ of the exponents.
If two entries of $\beta$ are equal, exchanging them gives $c_\beta=-c_\beta$, so $c_\beta=0$.
Every other exponent vector is a rearrangement of exactly one strictly decreasing vector $b$, and the monomials of one such family add up to
$c_b\sum_\sigma\operatorname{sgn}(\sigma)\,\mathbf{z}^{\sigma (b)}=c_b\,\det[z_j^{b_i}]$. Hence $f=\sum_bc_b\,\det[z_j^{b_i}]$.
The combination is unique as different alternants have no monomial in common, and $c_b$ is the coefficient of $z_1^{b_1}\cdots z_k^{b_k}$ in $f$.
The monomials of $\det[z_j^{b_i}]$ are the rearrangements of $z^b$, so their largest exponent is $b_1$.
Thus the alternants with $b_1=M$ form a basis of the shell of $M$. Order the finitely many indices in this shell by increasing total degree, breaking ties arbitrarily. The change-of-basis matrix for the $\Phi^k_\alpha$ with $\alpha_1=M$ is triangular with diagonal entries $1$, so these polynomials form a basis as well.
\end{proof}

%% ------------------------------------------------------------------
\subsubsection{Coefficients as Laurent coefficients}\label{sec:p141}

Unless another chamber is specified, we take Laurent coefficients in the fixed chamber $z_1>z_2>\dots>z_k$ of Lemma~\ref{Lemma8.1}. Put
\[
 J_k(\mathbf{z})=\prod_{i=1}^{k}(1-z_i)^{\,i-1}.
\]
A \emph{full-sector} vector is an integer vector $\beta_1>\beta_2>\dots>\beta_k\ge0$. It is a state of length $k$ or $k-1$ and satisfies $\beta_i\ge k-i$.

\begin{lem}\label{Prop14.1} For every positive integer $k$, every $A\in\Gamma_k$ and every full-sector vector $\beta$, the coefficient of $\mathrm{GP}^{k}_\beta$ in the $\mathrm{GP}$-expansion of $A$ is given by
\begin{equation}\label{eq:134}
 \bigl[\mathrm{GP}^{k}_\beta\bigr]A=[\mathbf{z}^{\beta}]\ \frac{E_k\,A}{J_k}.
\end{equation}
Moreover, if $\mu$ has at most $k-2$ positive parts, then $[\mathbf z^\gamma](\Phi_\mu^k/J_k)=0$ for every integer vector $\gamma$ satisfying $\gamma_i\ge k-i$ for $1\le i\le k$.
\end{lem}

\begin{proof}
Multiplication by $E_k$ does not lower total degree by Lemma~\ref{Lemma8.1}(c), and $1/J_k=\prod_{j=1}^k(1-z_j)^{-(j-1)}$ is an ordinary power series. Write $A=\sum_\mu c_\mu\mathrm{GP}^k_\mu$ as in Theorem~\ref{Prop9.2}. Since $\mathrm{GP}^k_\mu$ has valuation at least $|\mu|$, only the finitely many states with $|\mu|\le|\beta|$ can contribute to $[\mathbf z^\beta](E_kA/J_k)$. By linearity and $E_k\mathrm{GP}^k_\mu=\Phi^k_\mu$, it therefore suffices to prove
\begin{equation}\label{Krokeckereq}
[\mathbf{z}^{\beta}]\  \frac{\Phi^{k}_\mu}{J_k}=\delta_{\mu\beta},
\end{equation}
where $\delta_{\mu\beta}$ is the Kronecker delta.

First suppose $\mu=\alpha$ with $\alpha_1>\dots>\alpha_k\ge0$. In \eqref{eq:det19}, dividing column $j$ by $(1-z_j)^{j-1}$ for every $j$ divides the determinant by $J_k$ and changes the $(i,j)$ entry to $z_j^{\alpha_i}(1-z_j)^{i-j}$. Since each column depends only on its own variable, multilinearity gives
\begin{equation}\label{eq:52}
 [\mathbf z^\beta]\frac{\Phi_\alpha}{J_k}=\det[c_{ij}]_{i,j=1}^k,\qquad c_{ij}=[z^{\beta_j-\alpha_i}](1-z)^{i-j}.
\end{equation}
Expanding the determinant gives
\[
 \det[c_{ij}]=\sum_{\sigma\in\mathfrak{S}_k}\operatorname{sgn}(\sigma)
 \prod_{j=1}^k [z^{\beta_j-\alpha_{\sigma(j)}}](1-z)^{\sigma(j)-j}.
\]

The identity permutation contributes $\delta_{\alpha\beta}$.
For a nonidentity permutation $\sigma$, let $h$ be the first nonfixed index. Then $\sigma(h)>h$, and the column $b$ with $\sigma(b)=h$ satisfies $b>h$. In column $h$, the factor $[z^{\beta_h-\alpha_{\sigma(h)}}](1-z)^{\sigma(h)-h}$ is a coefficient of a polynomial of degree $\sigma(h)-h$ \; it is nonzero only if $\beta_h\le\alpha_{\sigma(h)}+\sigma(h)-h\le\alpha_h$, where the last inequality uses the strict decrease of $\alpha$.
In column $b$ the factor $[z^{\beta_b-\alpha_h}](1-z)^{-(b-h)}$ is nonzero only if $\beta_b\ge\alpha_h$. Since $\beta_h>\beta_b$, the two factors cannot both be nonzero. Thus every nonidentity permutation contributes zero, proving \eqref{Krokeckereq} in this case.

Now suppose $\ell=\operatorname{len}(\mu)\le k-2$. Put
\[
 B=z_1^{\mu_1}\cdots z_\ell^{\mu_\ell}\,A_\ell(\mathbf z)\,E_{\{\ell+1,\dots,k\}} .
\]
By \eqref{eq:def11}, $\Phi^k_\mu/J_k$ is the sum of the terms $\sigma[B]/J_k$ weighted by $\operatorname{sgn}(\sigma)/(k-\ell)!$. Fix $\sigma$ and write
\[
 \frac{\sigma[B]}{J_k}
 =\frac{z_{\sigma(1)}^{\mu_1}\cdots z_{\sigma(\ell)}^{\mu_\ell}}{J_k}
 \prod_{j=1}^{k}(1-z_{\sigma(j)})^{\min(j-1,\ell)}
 \prod_{\ell<a<b\le k} e(z_{\sigma(a)},z_{\sigma(b)}).
\]
The variable $z_{\sigma(j)}$ occupies position $j$, which is active for $j\le \ell$ and inactive for $j>\ell$. Let
\[
 i=\min\{\sigma(\ell+1),\ldots,\sigma(k)\},\qquad t=\sigma^{-1}(i).
\]
All $i-1$ smaller indices occupy active positions, so $i-1\le \ell$. The position $t$ of $z_i$ is inactive, so $t>\ell$ and $\min(t-1,\ell)=\ell$. Thus, the factor $A_\ell$, after permuted by $\sigma$, supplies $(1-z_{\sigma(t)})^{\min(t-1,\ell)}=(1-z_i)^{\ell}$, and $1/J_k$ supplies $(1-z_i)^{-(i-1)}$. Consequently, $\sigma(A_\ell)/J_k$ supplies the polynomial factor $(1-z_i)^{\ell-i+1}$.

Every other factor involving $z_i$ is of the form $\pm e(z_i,z_c)$ with $c>i$. Here we use $e(z_c,z_i)=-e(z_i,z_c)$ before expanding in the fixed chamber. By \eqref{eq:eexp} each monomial is a multiple of $(z_c/z_i)^\rho z_i^a$ with $a\le\rho$, so its $z_i$-exponent is nonpositive. Every monomial in this summand therefore has $z_i$-exponent at most
\[
 \ell-i+1\le k-i-1<k-i.
\]
Fix any integer vector $\gamma$ with $\gamma_j\ge k-j$ for every $j$. The coefficient of $\mathbf z^\gamma$ in the chosen summand is zero. Although the deficient index $i$ can depend on $\sigma$, this vanishing holds for every summand. Summing proves the additional assertion. Taking $\gamma=\beta$ proves \eqref{Krokeckereq} for short states, since $\mu\ne\beta$. This completes the proof of \eqref{eq:134}.

 \end{proof}

\begin{ex} Let $k=4$ and $\mu=(5,2)$, so $\ell=2$ and $B=z_1^5z_2^2\,A_2(z)\,e(z_3,z_4)$ with $A_2(z)=(1-z_2)(1-z_3)^2(1-z_4)^2$.
For the permutation with $\sigma(1)=3$, $\sigma(2)=1$, $\sigma(3)=2$, $\sigma(4)=4$, we have
\[
 \sigma[B]=z_3^5\,z_1^2\cdot(1-z_1)(1-z_2)^2(1-z_4)^2\cdot e(z_2,z_4).
\]
The active variables are $z_3,z_1$ and the inactive variables are $z_2,z_4$. The least inactive index is $i=2$, and $z_2$ occupies position $3$. Hence $\sigma(A_2)$ contributes $(1-z_2)^2$, and division by $J_4$ leaves the factor $1-z_2$. The $z_2$-exponent in $\sigma[B]/J_4$ is at most $1$, whereas a full-sector vector has $\beta_2\ge2$.
\end{ex}

\begin{cor}\label{Corollary14.2} Let $n\ge k\ge2$, $s=n-k+1$ and $\tau^{[j]}=(n,n-1,\dots,n-k+2,\,j)$ for $0\le j\le s$. For every $A\in\Gamma_k$,
\begin{equation}\label{eq:78}
 \bigl[\mathrm{GP}_{\tau^{[j]}}\bigr]A=[z_1^{\,n}z_2^{\,n-1}\cdots z_{k-1}^{\,n-k+2}\,z_k^{\,j}]\ \frac{E_k\,A}{J_k},
\end{equation}
and the series $E_kA/J_k$ contains no negative power of $z_k$.
\end{cor}

\begin{proof} Since $0\le j\le n-k+1$, the penultimate entry $n-k+2$ is strictly larger than $j$. Thus $\tau^{[j]}$ is a full-sector vector, and \eqref{eq:78} follows from Lemma~\ref{Prop14.1} with $\beta=\tau^{[j]}$.

$E_k$ is the product of the factors $e(z_i,z_b)$ with $i<b$. By \eqref{eq:eexp}, such a factor is a series in the ratio $z_b/z_i$ and in $z_i$. The variable $z_k$ can only be the later variable $z_b$, so it occurs with nonnegative powers only. This implies that $E_k$ contains only nonnegative powers of $z_k$. Since $A/J_k$ is an ordinary series, the same holds for $E_kA/J_k$.
 \end{proof}

%% ------------------------------------------------------------------
\subsection{The first eigen-equation}

%% ------------------------------------------------------------------
\subsubsection{The one-row identity}\label{sec:l33}

\begin{lem}\label{Lemma9.3} For $r\ge1$,
\begin{equation}\label{lem9.3.eq1}
 \sum_{i=1}^{r}(-1)^{i-1}\,z_i\prod_{j\ne i}(1-z_j)\;E_{[r]\setminus\{i\}}=(1-d_r)\,E_r .
\end{equation}
\end{lem}

\begin{proof}
Make the invertible substitution $z_i=2x_i/(1+x_i)$, whose inverse is $x_i=z_i/(2-z_i)$. Direct computation gives
\begin{gather*}
 z_i-z_j=\frac{2(x_i-x_j)}{(1+x_i)(1+x_j)},\qquad s(z_i,z_j)=\frac{2(x_i+x_j)}{(1+x_i)(1+x_j)},\\
 e(z_i,z_j)=\frac{x_i-x_j}{x_i+x_j},\qquad \frac{z_i}{1-z_i}=\frac{2x_i}{1-x_i}.
\end{gather*}

 Removing the index $i$ from the product $E_r$ removes the factors $e(z_j,z_i)$ for $j<i$ and $e(z_i,z_j)$ for $j>i$.
Since $e(z_j,z_i)=-e(z_i,z_j)$, the removed product is $(-1)^{i-1}\prod_{j\ne i}e(z_i,z_j)$. Thus, we have $E_r=(-1)^{i-1}\prod_{j\ne i}e(z_i,z_j) E_{[r]\setminus\{i\}}$.
Dividing the left side of \eqref{lem9.3.eq1} by $d_rE_r$ and canceling common factors gives
\[
 \sum_{i=1}^{r}\frac{z_i}{1-z_i}\prod_{j\ne i}\frac{1}{e(z_i,z_j)}=\sum_{i=1}^{r}\frac{2x_i}{1-x_i}\prod_{j\ne i}\frac{x_i+x_j}{x_i-x_j}.
\]
Dividing the right-hand side by $d_rE_r$ gives $1/d_r-1=\prod_i\frac{1+x_i}{1-x_i}-1$. Thus, \eqref{lem9.3.eq1} is equivalent to
\begin{equation}\label{lem9.3.eq2}
\prod_i\frac{1+x_i}{1-x_i}=1+\sum_{i=1}^{r}\frac{2x_i}{1-x_i}\prod_{j\ne i}\frac{x_i+x_j}{x_i-x_j}.
\end{equation}

Work over $\mathbb Q(x_1,\dots,x_r)$ and put
\[
 N_+(t)=\prod_{i=1}^r(t+x_i),\qquad N_-(t)=\prod_{i=1}^r(t-x_i).
\]
Since $N_+$ and $N_-$ are monic of degree $r$, the polynomial $N_+-N_-$ has degree less than $r$ and takes the value $N_+(x_i)$ at each $x_i$. Lagrange interpolation at the distinct nodes $x_1,\ldots,x_r$ \cite[\S7.7, Theorem~7.41 and Eq.~(7.24), p.~178]{Smith} gives
\[
 N_+(t)-N_-(t)=\sum_{i=1}^{r}N_+(x_i)\frac{N_-(t)}{N_-'(x_i)(t-x_i)}.
\]
Dividing by $N_-(t)$ and adding $1$ yields
\begin{equation}\label{eq:l33pf}
 \frac{N_+(t)}{N_-(t)}=1+\sum_{i=1}^r\frac{N_+(x_i)}{N_-'(x_i)(t-x_i)}=1+\sum_{i=1}^r\frac{2x_i}{t-x_i}\prod_{j\ne i}\frac{x_i+x_j}{x_i-x_j}.
\end{equation}
Setting $t=1$ gives \eqref{lem9.3.eq2}, and hence \eqref{lem9.3.eq1}.
\end{proof}

\begin{rmk}
The coefficient $N_+(x_i)/N_-'(x_i)$ in \eqref{eq:l33pf} is also the residue of $N_+(t)/N_-(t)$ at the simple pole $t=x_i$.
\end{rmk}

%% ------------------------------------------------------------------
\subsubsection{\texorpdfstring{The $Z$ eigen-equation}{The Z eigen-equation}}\label{sec:t34}

\begin{thm}\label{Theorem9.4} For every state $\lambda\in\mathcal{ST}_k$ we have the formal power series identity
\[
 \sum_{\mu\ge \lambda}\mathrm{GP}_\mu=\frac{\mathrm{GP}_\lambda}{d_k}.
\]
Here the sum is over all $\mu\ge\lambda$ in $\mathcal{ST}_k$, with no bound on the first part, and is coefficientwise finite.
\end{thm}

Here $Z(\lambda,\mu)=\mathbf 1_{\lambda\le\mu}$ is the zeta function of the full state poset $\mathcal{ST}_k$. Each interval $[\lambda,\mu]$ lies in $\mathcal{I}_{n,k}$ for $n\ge\max(k,\mu_1)$, so Lemma~\ref{Mobiuslem} gives its M\"obius function $\mathsf M$ on every interval. We use the addable rows $\operatorname{Add}(\lambda)$ of Section~\ref{sec:mobius} in the unrestricted poset. In particular, row $1$ is always addable for $k\ge1$.

\begin{lem}\label{LemmaPhi} For every state $\lambda$ of length at most $k$, we have
\begin{equation}\label{eq:ast}
 \sum_{A\subseteq\operatorname{Add}(\lambda)}(-1)^{|A|}\,\Phi^{k}_{\lambda+1_A}=d_k\,\Phi^{k}_\lambda .
\end{equation}
Here all $\Phi$-functions are in the $k$ variables $z_1,\dots,z_k$.
\end{lem}
\begin{proof}
We extend \eqref{eq:def11} to arbitrary tuples of nonnegative exponents. For $0\le \ell\le k$ and $c_1,\dots,c_\ell\ge0$, put
\[
 \Phi^{k}_\ell(\mathbf{c})=\frac{1}{(k-\ell)!}\,\Alt_k\Bigl[z_1^{c_1}\cdots z_\ell^{c_\ell}\ A_\ell(\mathbf z)\ E_{\{\ell+1,\dots,k\}}\Bigr],
 \]
where $A_\ell(\mathbf z)$ and $E_{\{\ell+1,\dots,k\}}$ are the same as in \eqref{eq:def11}.

The subscript $\ell$ records the number of active positions. For a state $\lambda$ of length $\ell$, we have $\Phi^k_\ell(\lambda_1,\dots,\lambda_\ell)=\Phi^k_\lambda$.

These functions are needed in the next part of the proof, where entries of $\lambda$ are raised whether or not the result is a state.

\begin{clm}[Wall identity] If $c_i=c_{i+1}=t$ for two adjacent active positions, then
\[
 \Phi^{k}_\ell(\dots,t,t,\dots)=\Phi^{k}_\ell(\dots,t+1,t,\dots).
\]
\end{clm}
\begin{proof}[Proof of claim] Since $z_i^{\,t}-z_i^{\,t+1}=z_i^{\,t}(1-z_i)$, the difference of the two sides is $\frac1{(k-\ell)!}\Alt_k$ of the bracket for $(\dots,t,t,\dots)$ with the extra factor $(1-z_i)$. As $z_i$ and $z_{i+1}$ are both active, in the product $A_\ell$, the powers of $(1-z_i)$ and $(1-z_{i+1})$ are $i-1$ and $i$.
The extra factor makes both powers equal to $i$. Since $z_i$ and $z_{i+1}$ also have the same exponent $t$, the bracket is symmetric in these variables and its alternant vanishes.
\end{proof}

Let $\ell=\operatorname{len}(\lambda)$. In the next display, $\lambda+1_S$ denotes the list $(\lambda_i+\mathbf1_{\{i\in S\}})_{i=1}^\ell$ of active exponents, without trailing zeros. Consider
\[
L(\lambda):=\sum_{S\subseteq\{1,\dots,\ell\}}(-1)^{|S|}\Bigl[\Phi_\ell(\lambda+1_S)-\Phi_{\ell+1}(\lambda+1_S,\,1)\Bigr].
\]
The second term has $\ell+1$ active positions with last exponent $1$. We omit that term when $\ell=k$.

\begin{clm}
$L(\lambda)$ is the left side of \eqref{eq:ast}.
 \end{clm}

\begin{proof}[Proof of Claim]
Each summand of $L(\lambda)$ is indexed by a set $T$ of selected rows among the active rows and, if $\ell<k$, the first empty row $\ell+1$. Its sign is $(-1)^{|T|}$. Each $T\subseteq\operatorname{Add}(\lambda)$ contributes the corresponding summand on the left-hand side of \eqref{eq:ast} exactly once.
For any remaining $T$, let $j$ be the largest selected row that is not addable. Then $j\ge2$ and $\lambda_{j-1}=\lambda_j+1$. Pair $T$ with $T'=T\triangle\{j-1\}$. Addability depends only on $\lambda$, so toggling $j-1$ preserves $j$ and the number of active positions. It reverses the sign and is an involution. Writing $t=\lambda_{j-1}$, the two exponent lists agree except for the adjacent pair $(t,t)$ or $(t+1,t)$ at positions $j-1,j$. The wall identity equates the two $\Phi$-functions. Thus these summands cancel, leaving the subset sum in \eqref{eq:ast}.
\end{proof}

\begin{ex}
Let $\lambda=(3,2)$ and $k\ge3$. Row $2$ is not addable, whereas rows $1$ and $3$ are. The four selections without row $2$ give the four terms on the left-hand side of \eqref{eq:ast}.
The four selections containing row $2$ have $j=2$. Toggling row $1$ pairs $\{2\}$ with $\{1,2\}$ and $\{2,3\}$ with $\{1,2,3\}$.
The first pair consists of $-\Phi_2(3,3)$ and $+\Phi_2(4,3)$, and the second consists of $+\Phi_3(3,3,1)$ and $-\Phi_3(4,3,1)$. Each pair cancels.
\end{ex}

We now evaluate $L(\lambda)$. Write $\mathbf z^\lambda=z_1^{\lambda_1}\cdots z_\ell^{\lambda_\ell}$, so that $\mathbf z^{\lambda+1_S}=\mathbf z^\lambda\prod_{i\in S}z_i$. Then
\[
 \sum_{S\subseteq\{1,\dots,\ell\}}(-1)^{|S|}\,\mathbf{z}^{\lambda+1_S}=\mathbf{z}^\lambda\sum_{S}\ \prod_{i\in S}(-z_i)=\mathbf{z}^\lambda\prod_{i=1}^{\ell}(1-z_i)=\mathbf{z}^\lambda\,d_{\mathbf H} ,
\]
because each $S$ specifies the factors from which we choose $-z_i$ when expanding $\prod_{i\le \ell}(1-z_i)$. Inside the bracket let $\mathbf H=(z_1,\ldots,z_\ell)$ and $\mathbf V=(z_{\ell+1},\ldots,z_k)$ denote the active and tail lists, respectively. Thus, $d_{\mathbf H}d_{\mathbf V}=d_k$.

Set $a=k-\ell$. Summing over $S$ inserts the factor $d_{\mathbf H}$ into the first bracket. If $a=0$, set $L^{\prime\prime}=0$. If $a\ge1$, summing over $S$ in the second bracket produces $\mathbf z^\lambda d_{\mathbf H}z_{\ell+1}A_{\ell+1}E_{\{\ell+2,\dots,k\}}$, where $A_{\ell+1}=A_\ell\prod_{j>\ell+1}(1-z_j)$. Thus
\begin{align*}
L(\lambda)&=L'-L'',
\end{align*}
where
\begin{align*}
 L'&=\frac{1}{a!}\,\Alt_k\Bigl[z^\lambda\,d_{\mathbf H}\ A_\ell\ E_{\{\ell+1,\dots,k\}}\Bigr],\\
 L''&=\frac{1}{(a-1)!}\,\Alt_k\Bigl[z^\lambda\,d_{\mathbf H}\ \cdot\ z_{\ell+1}\ A_{\ell+1}\ E_{\{\ell+2,\dots,k\}}\Bigr],\qquad(a\ge1).
\end{align*}
To compare $L''$ with $L'$ when $a\ge1$, first group the permutations by their ordered heads.

Let $B=B(z_1,\dots,z_k)$ denote a bracket in $\Alt_k$. A permutation $\sigma\in\mathfrak{S}_k$ is determined by two choices.
\begin{itemize}
\item The \emph{ordered heads} specify the variables in positions $1,\dots,\ell$, in this order.
\item The \emph{arrangement of the tail} specifies the order in which the remaining $a=k-\ell$ variables occupy positions $\ell+1,\dots,k$.
\end{itemize}
For each choice of heads, let $\mathbf V=(v_1,\dots,v_a)$ be the remaining variables in increasing order of their indices. Write $\mathbf V\setminus\{v_i\}$ for the list obtained by deleting $v_i$. An arrangement of the tail has the form $(v_{\pi(1)},\dots,v_{\pi(a)})$ for $\pi\in\mathfrak{S}_a$.
Let $\sigma_0$ be the permutation with the same heads and with the tail in its natural order $(v_1,\dots,v_a)$. Then $\operatorname{sgn}(\sigma)=\operatorname{sgn}(\sigma_0)\,\operatorname{sgn}(\pi)$. Hence
\begin{equation*}\tag{$\star$}\label{eq:b3a}
 \Alt_k[B]=\sum_{\text{ordered heads}}\operatorname{sgn}(\sigma_0)\ \sum_{\pi}\operatorname{sgn}(\pi)\ B\bigl(\text{heads};\,v_{\pi(1)},\dots,v_{\pi(a)}\bigr).
\end{equation*}
The inner sum runs over the $a!$ arrangements of the tail. In sums over ordered heads below, factors outside the inner sum are evaluated at the chosen heads followed by $\mathbf V$.

Suppose $B=g\cdot E_{\{\ell+1,\dots,k\}}$, where $g$ is symmetric in the tail positions. In the arrangement $\pi$, the factor $g$ is the same for all $\pi$, and
\[
 E\bigl(v_{\pi(1)},\dots,v_{\pi(a)}\bigr)=\operatorname{sgn}(\pi)\,E_{\mathbf V},
\]
because $e(p,q)=-e(q,p)$ makes $E$ alternating. Thus, each of the $a!$ terms of the inner sum equals $\operatorname{sgn}(\pi)^2\,g\,E_{\mathbf V}=g\,E_{\mathbf V}$, and \eqref{eq:b3a} gives
\begin{equation*}\tag{$\star\star$}\label{eq:b3b}
 \frac{1}{a!}\,\Alt_k\bigl[g\,E_{\{\ell+1,\dots,k\}}\bigr]=\sum_{\text{ordered heads}}\operatorname{sgn}(\sigma_0)\ g\ E_{\mathbf V}.
\end{equation*}
This applies to $L'$ directly.

The bracket of $L''$ is the product of
\[
 g_0=\mathbf{z}^\lambda\,d_{\mathbf H}\,A_\ell\qquad\text{and}\qquad z_{\ell+1}\prod_{j>\ell+1}(1-z_j)\ E_{\{\ell+2,\dots,k\}} .
\]
The factor $g_0$ is symmetric in the tail positions, because each tail variable $z_i$ contributes a factor $(1-z_i)^\ell$ to $A_\ell$. The second factor contains tail variables only, and the variable in position $\ell+1$ plays a special role.
In the arrangement $\pi$, the second factor is
\[
 v_{\pi(1)}\ \prod_{m\ge2}\bigl(1-v_{\pi(m)}\bigr)\ E\bigl(v_{\pi(2)},\dots,v_{\pi(a)}\bigr).
\]
Group the arrangements by the variable $v_i=v_{\pi(1)}$ that is placed first. For a fixed $i$, there are $(a-1)!$ arrangements, one for each order $\pi'$ of the other $a-1$ variables. The following identities hold for such an arrangement.
\begin{itemize}
\item $\operatorname{sgn}(\pi)=(-1)^{i-1}\operatorname{sgn}(\pi^\prime)$, since moving $v_i$ to the front requires $i-1$ adjacent exchanges.
\item $\prod_{m\ge2}(1-v_{\pi(m)})=\prod_{j\ne i}(1-v_j)$ does not depend on $\pi'$.
\item $E(v_{\pi(2)},\dots,v_{\pi(a)})=\operatorname{sgn}(\pi')\,E_{\mathbf V\setminus\{v_i\}}$.
\end{itemize}
Thus, each of these $(a-1)!$ arrangements contributes $(-1)^{i-1}\,g_0\,v_i\prod_{j\ne i}(1-v_j)\,E_{\mathbf V\setminus\{v_i\}}$ to the inner sum.
Summing over $i$ and applying Lemma~\ref{Lemma9.3} to $v_1,\dots,v_a$ gives the inner sum for $L^{\prime\prime}$, namely
\[
 (a-1)!\ g_0\sum_{i=1}^{a}(-1)^{i-1}v_i\prod_{j\ne i}(1-v_j)\,E_{\mathbf V\setminus\{v_i\}}=(a-1)!\ g_0\ (1-d_{\mathbf V})\,E_{\mathbf V} .
\]

Inserting the inner sum into \eqref{eq:b3a}, we have
\[
 L''=\sum_{\text{ordered heads}}\operatorname{sgn}(\sigma_0)\ g_0\,(1-d_{\mathbf V})\ E_{\mathbf V}
 =\frac{1}{a!}\,\Alt_k\Bigl[z^\lambda\,d_{\mathbf H}\,A_\ell\,(1-d_{\mathbf V})\,E_{\{\ell+1,\dots,k\}}\Bigr].
\]
The second equality is \eqref{eq:b3b}, read from right to left, with $g=g_0\,(1-d_{\mathbf V})$, which is symmetric in the tail positions.
Hence,
\begin{align*}
 L(\lambda)=L'-L''&=\frac{1}{a!}\,\Alt_k\Bigl[z^\lambda\,A_\ell\,d_{\mathbf H}\,\bigl(1-(1-d_{\mathbf V})\bigr)\,E_{\{\ell+1,\dots,k\}}\Bigr]\\
 &=\frac{1}{a!}\,\Alt_k\Bigl[z^\lambda\,A_\ell\,d_{\mathbf H}\,d_{\mathbf V}\,E_{\{\ell+1,\dots,k\}}\Bigr]=d_k\,\Phi_\lambda .
\end{align*}
Since $d_{\mathbf H}d_{\mathbf V}=d_k$ is symmetric, it factors out of the alternant. The remaining expression is $\Phi_\lambda$ by \eqref{eq:def11}.

For $\ell=k$ the tail is empty, so $L(\lambda)=L^\prime$ and $d_{\mathbf H}=d_k$. For $\ell=0$ there are no heads, $L^\prime=E_k$ and $L^{\prime\prime}=(1-d_k)E_k$ by Lemma~\ref{Lemma9.3}, so $L(\lambda)=d_kE_k$.

By the preceding claim, the identity $L(\lambda)=d_k\Phi_\lambda^k$ is precisely \eqref{eq:ast}.
\end{proof}

Dividing \eqref{eq:ast} by $E_k$ and using Lemma~\ref{Mobiuslem} gives
\[\sum_{\mu}\mathsf M(\lambda,\mu)\,\mathrm{GP}^{k}_\mu=d_k\,\mathrm{GP}^{k}_\lambda.\]

\begin{proof}[Proof of Theorem~\ref{Theorem9.4}] Let $F_\lambda=\sum_{\nu\ge \lambda}\mathrm{GP}^{k}_\nu$. The sum is coefficientwise finite because $\mathrm{GP}_\nu$ has valuation at least $|\nu|$ and there are finitely many states of each size.
We apply the preceding identity with $\lambda$ replaced by $\nu$ and sum over $\nu\ge\lambda$.
For fixed $\mu$, only the finite interval $\lambda\le\nu\le\mu$ contributes, and in degree $d$ only states with $|\mu|\le d$ can contribute. Thus we may rearrange the sum coefficientwise to obtain \[d_k F_\lambda=\sum_{\nu\ge\lambda}\sum_\mu\mathsf M(\nu,\mu)\mathrm{GP}^k_\mu=\sum_\mu\left(\sum_{\nu\ge\lambda}\mathsf M(\nu,\mu)\right)\mathrm{GP}^k_\mu.\]
The coefficient multiplying $\mathrm{GP}^k_\mu$ is the corresponding entry of $Z\mathsf M=\mathbf I$ by Lemma~\ref{Mobiuslem}, so
 \[\sum_{\nu\ge\lambda}\mathsf M(\nu,\mu)=\sum_{\nu}Z(\lambda,\nu)\mathsf M(\nu,\mu)=(Z\mathsf M)(\lambda,\mu)=\delta_{\lambda\mu}.\]
Thus
\[
 d_k\,F_\lambda=\sum_{\mu}\delta_{\lambda\mu}\mathrm{GP}^{k}_\mu=\mathrm{GP}^{k}_\lambda .
\]
Since $d_k$ is a unit, division by $d_k$ proves the theorem.
\end{proof}

%% ------------------------------------------------------------------

\begin{cor}\label{cordivd} Let $A=\sum_{\lambda}a_\lambda\,\mathrm{GP}^{k}_\lambda$ be in $\Gamma_k$. Then, for every state $\mu$,
\begin{equation}\label{eq:divd}
 \bigl[\mathrm{GP}^{k}_\mu\bigr]\frac{A}{d_k}=\sum_{\lambda\le\mu}\bigl[\mathrm{GP}^{k}_\lambda\bigr]A .
\end{equation}
Thus division by $d_k$ acts on the row of $\mathrm{GP}$ coefficients by right multiplication by $Z$.
\end{cor}

\begin{proof} The series $1/d_k$ lies in $\Gamma_k$, because $(1-p)(1-\bar p)=1$. Thus, $A/d_k\in\Gamma_k$. By Theorem~\ref{Theorem9.4}, \[A/d_k=\sum_{\lambda}a_\lambda\sum_{\mu\ge\lambda}\mathrm{GP}_\mu,\] and both sums are coefficientwise finite.
Collecting the coefficient of $\mathrm{GP}_\mu$ and using the uniqueness in Theorem~\ref{Prop9.2} gives \eqref{eq:divd}.
\end{proof}

%% ------------------------------------------------------------------
\subsection{\texorpdfstring{The determinant $D_r$ and the wheel}{The determinant D(r) and the wheel}}

%% ------------------------------------------------------------------
\subsubsection{\texorpdfstring{The determinant $D_r$}{The determinant D(r)}}\label{sec:p41}

For $\mathbf U=(u_1,\dots,u_r)$, set $D_0=1$ and, for $r\ge1$,
\begin{align*}
 D_r(u_1,\dots,u_r)=\frac{\det\bigl[\pi_{r,j}(u_i)\bigr]_{1\le i\le r,\ 0\le j<r}}{\Delta_{+}(\mathbf U)},
 \end{align*}
where
\[ \pi_{r,j}(t)=t^{\,j}(1-t)^{\lfloor 3(r-1-j)/2\rfloor},\qquad \Delta_{+}(\mathbf U)=\prod_{i<j}(u_j-u_i).\]
\noindent The order of the subtraction in $\Delta_+$ is the reverse of that in $\Delta_r$. In particular, $\Delta_+(\mathbf U)=(-1)^{\binom r2}\Delta_r(\mathbf U)$.

For example, when $r=3$ the functions $\pi_{3,0},\pi_{3,1},\pi_{3,2}$ are $(1-t)^3,\ t(1-t),\ t^2$, respectively. For $r=4$, the functions $\pi_{4,0},\pi_{4,1},\pi_{4,2}, \pi_{4,3}$ are $(1-t)^4,\ t(1-t)^3,\ t^2(1-t),\ t^3$, respectively.
Write $\theta_r=\lfloor (r-1)/2\rfloor$.

\begin{prop}\label{Prop10.1} For $r\ge1$, $D_r$ is a symmetric polynomial with integer coefficients and constant term $1$. Its degree in each variable is at most $\theta_r$. Moreover, we have
\[
 D_r(u_1,\dots,u_{r-1},0)=D_{r-1}(u_1,\dots,u_{r-1}).
\]
\end{prop}

\begin{proof}
Let $N_r=\det[\pi_{r,j}(u_i)]$ be the numerator of $D_r(u_1,\dots,u_r)$, with $N_0=1$ by the empty determinant convention. It is a polynomial with integer coefficients.
Exchanging two variables exchanges the corresponding rows of the matrix. Thus $N_r$ is alternating and vanishes whenever $u_i=u_j$.

The pairwise nonassociate prime factors $u_j-u_i$ for $i<j$ therefore all divide $N_r$ in $\mathbb Z[u_1,\dots,u_r]$. Their product $\Delta_+(\mathbf U)$ divides $N_r$ as well. Since $N_r$ and $\Delta_+$ are alternating, the quotient $D_r$ is symmetric.

For a fixed integer $r$, the polynomial $\pi_{r,j}$ has degree $j+\lfloor 3(r-1-j)/2\rfloor\leq \lfloor 3(r-1)/2\rfloor$, with equality for $j=0$.
Thus, $N_r$ has degree at most $\lfloor 3(r-1)/2\rfloor$ in each $u_i$, because $u_i$ occurs in one row only.
Since $\Delta_{+}$ has degree exactly $r-1$ in $u_i$, $D_r$ has degree at most $\lfloor 3(r-1)/2\rfloor-(r-1)=\lfloor (r-1)/2\rfloor=\theta_r$ in each $u_i$.

Put $u_r=0$. Since $\pi_{r,0}(0)=1$ and $\pi_{r,j}(0)=0$ for $j\ge1$, the last row of $\bigl[\pi_{r,j}(u_i)\bigr]$ becomes $(1,0,\dots,0)$. Expanding along this row gives $N_r(u_1,\dots,u_{r-1},0)=(-1)^{r+1}N'$, where $N'$ is the minor obtained by deleting the last row and the first column.

The entries of the minor $N'$ are $\pi_{r,j}(u_i)$ with $j\ge1$ and $i<r$. For $j\ge1$,
\[
 \pi_{r,j}(t)=t\cdot \pi_{r-1,\,j-1}(t)\qquad\text{because}\qquad \Bigl\lfloor\tfrac{3(r-1-j)}{2}\Bigr\rfloor=\Bigl\lfloor\tfrac{3((r-1)-1-(j-1))}{2}\Bigr\rfloor .
\]
Factoring $u_i$ from row $i$ of the complementary minor gives $N'=u_1\cdots u_{r-1}N_{r-1}$, where $N_{r-1}$ is the numerator of $D_{r-1}$.

For the denominator, we have
\[
 \Delta_{+}(u_1,\dots,u_{r-1},0)=(-1)^{r-1}u_1\cdots u_{r-1}\Delta_{+}(u_1,\dots,u_{r-1}).
\]

The signs $(-1)^{r+1}$ and $(-1)^{r-1}$ are equal, and the products $u_1\cdots u_{r-1}$ cancel. Thus,
\[
 D_r(u_1,\dots,u_{r-1},0)=D_{r-1}(u_1,\dots,u_{r-1}).
\]

Successive applications of stability give $D_r(0,\dots,0)=D_0=1$, which is the asserted constant term.
\end{proof}

%% ------------------------------------------------------------------
\subsubsection{The wheel factorization}\label{sec:p42}

\begin{lem}\label{Prop10.2} Let $J(u_1,u_2)=u_1+u_2-3u_1u_2+u_1^2u_2^2$. For $r\ge2$ and a list $\mathbf W$ of $r-2$ further variables,
\[
 D_r(u_1,u_2,\mathbf W)\;\equiv\;D_{r-2}(\mathbf W)\prod_{w\in \mathbf W}(1-u_1u_2w)\pmod{J(u_1,u_2)},
\]
that is, the difference of the two sides is a polynomial multiple of $J$.
\end{lem}

\begin{proof}
Choose distinct nonzero numbers $u_1,u_2$ satisfying $J(u_1,u_2)=0$. Choose the entries of $\mathbf W$ pairwise distinct and different from $u_1,u_2$. Direct expansion gives
\[
 (1-u_1)^3u_2^2-(1-u_2)^3u_1^2=-(u_1-u_2)\,J(u_1,u_2).
\]
As $J(u_1,u_2)=0$ and $u_1,u_2\ne0$, the number $c=(1-u_1)^3/u_1^2$ equals $(1-u_2)^3/u_2^2$.

Consider the cubic polynomial $\omega_c(t)=(1-t)^3-c\,t^2$. Then $\omega_c(u_1)=\omega_c(u_2)=0$. The cubic $\omega_c$ has leading coefficient $-1$ and constant term $1$, so the product of its three roots is $1$.
With $a=u_1u_2$, the third root is $1/a$, so
\[
\omega_c(t)=-(t-u_1)(t-u_2)\Bigl(t-\frac1a\Bigr).
\]

For $0\le j\le r-3$, the polynomials satisfy
\[
 \pi_{r,j}(t)-c\,\pi_{r,j+2}(t)=\omega_c(t)\,\pi_{r-2,j}(t).
\]
Indeed, with $\varepsilon=\lfloor 3(r-3-j)/2\rfloor$ the three $\pi$-functions are $t^j(1-t)^{\varepsilon+3}$, $t^{j+2}(1-t)^{\varepsilon}$ and $t^j(1-t)^{\varepsilon}$.

Consider the matrix with entries $\pi_{r,j}(t)$, with rows indexed by $t=u_1,u_2,w_1,\dots,w_{r-2}$ in this order.
For $j=0,\dots,r-3$, in increasing order, subtract $c$ times column $j+2$ from column $j$.

The first $r-2$ entries of the first two rows vanish because $\omega_c(u_1)=\omega_c(u_2)=0$. For $w\in\mathbf W$, the corresponding entries are $\omega_c(w)\pi_{r-2,j}(w)$, in order of increasing $j$. The last two entries of each row indexed by $t$ are $t^{r-2}(1-t)$ and $t^{r-1}$.

Expand along the first two rows. Only their minor in the last two columns contributes. Its complementary minor uses the remaining rows and the first $r-2$ columns. The sign is $(-1)^{1+2+(r-1)+r}=1$. The first minor is
\[
 u_1^{r-2}(1-u_1)\,u_2^{r-1}-u_1^{r-1}\,u_2^{r-2}(1-u_2)=a^{\,r-2}(u_2-u_1).
\]
The second minor is $\prod_{w\in \mathbf{W}}\omega_c(w)$ times the numerator of $D_{r-2}(\mathbf W)$, that is, times $D_{r-2}(\mathbf W)\,\Delta_{+}(\mathbf W)$. For $r=2$ the complementary minor has value one. Thus
\[D_{r}(u_1,u_2,\mathbf{W})\Delta_{+}(u_1,u_2,\mathbf W)=a^{\,r-2}(u_2-u_1)\prod_{w\in \mathbf{W}}\omega_c(w)D_{r-2}(\mathbf W)\,\Delta_{+}(\mathbf W).\]
We note that $\Delta_{+}(u_1,u_2,\mathbf W)=(u_2-u_1)\prod_{w\in \mathbf{W}}(w-u_1)(w-u_2)\cdot\Delta_{+}(\mathbf W)$. Dividing both sides by $\Delta_{+}(u_1,u_2,\mathbf W)$ gives
\begin{align*}
 D_r(u_1,u_2,\mathbf W)&=a^{\,r-2}\,D_{r-2}(\mathbf W)\prod_{w\in \mathbf{W}}\frac{\omega_c(w)}{(w-u_1)(w-u_2)}\\
 &=a^{\,r-2}\,D_{r-2}(\mathbf W)\prod_{w\in \mathbf{W}}\frac{1-aw}{a}=D_{r-2}(\mathbf W)\prod_{w\in \mathbf{W}}(1-aw).
\end{align*}
Here $\omega_c(w)/((w-u_1)(w-u_2))=-(w-1/a)=(1-aw)/a$.
This equality holds for the specializations chosen above.

Now regard $u_1,u_2,\mathbf W$ as indeterminates and let $G\in\mathbb Z[u_1,u_2,\mathbf W]$ be the difference of the two sides of the proposed congruence.
We first prove that $J$ divides $G$ over $\mathbb Q$.

As a polynomial in $u_2$, $J=u_1^2u_2^2+(1-3u_1)u_2+u_1$ has leading coefficient $u_1^2$, a unit in $\mathbb Z[\mathbf W,u_1,u_1^{-1}]$. Thus we can divide $G$ by $J$ in $\mathbb Z[\mathbf W,u_1,u_1^{-1}][u_2]$, obtaining
\[G=qJ+\rho,\] where $\rho=0$ or $\deg_{u_2}\rho\le1$.

Choose any real $u_1^*$ with $0<u_1^*<1/4$. At $u_1=u_1^*$ the discriminant $(1-3u_1)^2-4u_1^3=(1-u_1)^2(1-4u_1)$ is positive.
Then $J(u_1^*,u_2)$ has two distinct roots $u_2',u_2''$. Both are nonzero since their product is $1/u_1^*$, and neither equals $u_1^*$ since $J(u_1,u_1)=u_1(u_1-1)^2(u_1+2)$.
For generic $\mathbf W$ the preceding calculation shows that $G$ vanishes at both roots, so $\rho$ does too. A polynomial of degree at most one with two distinct roots is identically zero.
The coefficients of this specialized remainder vanish as polynomials in $\mathbf W$. Clearing powers of $u_1$ now gives polynomials in $u_1$ vanishing at every $u_1^*\in(0,1/4)$, so $\rho=0$ and $G=qJ$.

Note that the coefficients of $q$ are polynomials in $\mathbf W$, $u_1$ and $1/u_1$. We write $q=q'/u_1^N$ with a polynomial $q'$ in $\mathbb{Q}[u_1,u_2,\mathbf W]$ and $N\ge0$ as small as possible. Suppose $N>0$. Then $u_1$ divides $u_1^NG=q'J$.
But $u_1$ is a prime element of $\mathbb{Q}[u_1,u_2,\mathbf W]$ (modulo $u_1$ one gets the polynomial ring $\mathbb{Q}[u_2,\mathbf W]$), and $J\equiv u_2$ modulo $u_1$, so $u_1$ does not divide $J$. Hence $u_1$ divides $q'$, contradicting the minimality of $N$.
Thus $N=0$ and $J\mid G$ in $\mathbb Q[u_1,u_2,\mathbf W]$. Since $J$ is primitive, Gauss's lemma gives the divisibility in $\mathbb Z[u_1,u_2,\mathbf W]$ as well.
\end{proof}

\begin{rmk}
We use the divisibility form of Gauss's lemma. If a primitive polynomial in $\mathbb Z[\mathbf X]$ divides another polynomial in $\mathbb Z[\mathbf X]$ over $\mathbb Q[\mathbf X]$, the quotient belongs to $\mathbb Z[\mathbf X]$. See \cite[Ch.~IV, \S~2, Corollary~2.2, p.~182]{Lang} and, for the underlying content argument, \cite[\S~9.3, Proposition~5]{DF}. The coefficients $1,1,-3,1$ of $J$ have greatest common divisor one.

\end{rmk}

%% ------------------------------------------------------------------
\subsubsection{The normalization identities}\label{sec:t43}
Recall that
\begin{gather*}
 u(z)=z(1-z),\qquad \bar z=-\frac{z}{1-z},\qquad s(p,q)=p+q-pq,\\
 h(p,q)=1-p+pq, \qquad e(p,q)=\frac{p-q}{s(p,q)}.
\end{gather*}
We write $\widehat D_r(\mathbf{z})=D_r(u(z_1),\dots,u(z_r))$ and $u_j=u(z_j)$. In a subscript a hat denotes omission, so $\mathbf{z}_{\hat\imath}$ is the list $\mathbf{z}$ with $z_i$ deleted.

\begin{thm}\label{Theorem10.3} For every $r\ge1$,
\begin{multline}\label{eq:21}
 (1-d_r)\,\widehat D_r(\mathbf{z})\,\Delta_r(\mathbf{z})\\
 =\sum_{i=1}^{r}(-1)^{i-1}z_i\prod_{j\ne i}(1-z_j)\;\widehat D_{r-1}(\mathbf{z}_{\hat\imath})\,\Delta(\mathbf{z}_{\hat\imath})\prod_{j\ne i}h(z_j,z_i)\,s(z_i,z_j).
\end{multline}
\end{thm}

\begin{proof}
 Put $L(t,w)=t+(1-t)^2w$, a polynomial in two variables.
Direct expansion gives \[h(y,t)\,s(t,y)=L(t,u(y)),\] since both sides equal $t+y-y^2-2ty+2ty^2+t^2y-t^2y^2$.

Fix a variable $z_i$. The factors of $\Delta_r$ that contain $z_i$ are $\prod_{j<i}(z_j-z_i)\prod_{j>i}(z_i-z_j)=(-1)^{i-1}\prod_{j\ne i}(z_i-z_j)$. Thus \[\Delta_r(\mathbf{z})=(-1)^{i-1}\Delta(\mathbf{z}_{\hat\imath})\prod_{j\ne i}(z_i-z_j).\]

Divide \eqref{eq:21} by $\Delta_r(\mathbf{z})$. In the $i$th term the sign and $\Delta(\mathbf{z}_{\hat\imath})$ cancel, and $h(z_j,z_i)\,s(z_i,z_j)=L(z_i,u_j)$. Thus, \eqref{eq:21} is equivalent to $\Theta_r=0$, where
\[
\Theta_r=(1-d_r)\,\widehat D_r(\mathbf{z})-\sum_{i=1}^{r}z_i\prod_{j\ne i}(1-z_j)\;\widehat D_{r-1}(\mathbf{z}_{\hat\imath})\prod_{j\ne i}\frac{L(z_i,u_j)}{z_i-z_j}.
\]
 We show that the rational expression defining $\Theta_r$ is a polynomial.

Set
\[
 B(z_1,\dots,z_r)=z_1\prod_{j\ge2}(1-z_j)\ \widehat D_{r-1}(z_2,\dots,z_r)\ \Delta(z_2,\dots,z_r)\prod_{j\ge2}h(z_j,z_1)\,s(z_1,z_j).
\]
Then the right side of \eqref{eq:21} equals $\frac1{(r-1)!}\,\Alt_r[B]$.

Thus the right side of \eqref{eq:21} is alternating and divisible by $\Delta_r(\mathbf z)$. Its quotient is symmetric, and consequently $\Theta_r$ is a symmetric polynomial.

We bound the degree of $\Theta_r$ in $z_r$.
\begin{itemize}
\item By Proposition~\ref{Prop10.1}, $D_r$ has degree at most $\theta_r=\lfloor (r-1)/2\rfloor$ in $u_r=z_r(1-z_r)$, hence at most $2\theta_r$ in $z_r$. Multiplying by $1-d_r$ increases the degree by at most one, so the first term in $\Theta_r$ has degree at most $1+2\theta_r\le r$.
 \item Consider the degree of the sum in $\Theta_r$. We count the degrees in $z_r$ of the terms on the right of \eqref{eq:21}, before the division by $\Delta_r$.
In the term $i=r$, the factor $z_r$ has degree $1$, and each of the $r-1$ factors $L(z_r,u_j)$ is quadratic in $z_r$. Thus, the degree of this term is $1+2(r-1)=2r-1$.
For $i\ne r$, the contributions to the degree from $1-z_r$, $\widehat D_{r-1}$, $\Delta(\mathbf{z}_{\hat\imath})$ and $L(z_i,u_r)$ are bounded by $1$, $2\theta_{r-1}\le r-2$, $r-2$ and $2$, respectively. Thus the whole sum has degree at most $2r-1$ before division by $\Delta_r$. Since $\Delta_r$ has degree $r-1$ in $z_r$, the quotient has degree at most $r$.
\end{itemize}
Therefore, $\Theta_r$ has degree at most $r$ in $z_r$.

For $r\ge2$, we first evaluate $\Theta_r$ at $z_r=0$.
In the first term, $d_r$ becomes $d_{r-1}$, and $\widehat D_r$ becomes $\widehat D_{r-1}(z_1,\dots,z_{r-1})$ by stability, since $u(0)=0$.
The term $i=r$ in the sum of $\Theta_r$ has the factor $z_r=0$, so is $0$.
In each term $i<r$, the factor $1-z_r$ is $1$. One of the arguments of $\widehat D_{r-1}(\mathbf z_{\hat\imath})$ is $z_r=0$, so by stability it equals $\widehat D_{r-2}$ of the other arguments. The factor $j=r$ of the last product is $L(z_i,0)/(z_i-0)=1$.
Thus, $\Theta_r$ becomes $\Theta_{r-1}$ in the variables $z_1,\dots,z_{r-1}$.

 Put $z_r=1$ in $\Theta_r$.
In the first term, $d_r=0$, and $u(1)=0$, so by stability the first term is $\widehat D_{r-1}(z_1,\dots,z_{r-1})$.
In the sum, each term $i<r$ contains the factor $1-z_r=0$, so is $0$.
For the term $i=r$, since $L(1,w)=1$ for every $w$, each factor of the last product is $1/(1-z_j)$, and these cancel $\prod_{j<r}(1-z_j)$. What is left is $z_r\,\widehat D_{r-1}(z_1,\dots,z_{r-1})=\widehat D_{r-1}$.
Hence $\Theta_r|_{z_r=1}=0$.

Next set $z_r=\bar z_j$ for some $j<r$. Write $p=z_j$, $q=\bar z_j$, $a=u(p)u(q)$ and $\mathbf Z=(z_m)_{m\notin\{j,r\}}$ in the original order.
We use the following identities.
\begin{itemize}[leftmargin=2em,itemsep=1pt]
\item By \eqref{eq:bar} and \eqref{eq:barcor}, $(1-p)(1-q)=1$ and $s(p,q)=0$.
\item $J(u(p),u(q))=0$, because
\begin{equation}\label{eq:Jfact}
 J(u(p),u(q))=s(p,q)\,(1-pq)\,h(p,q)\,h(q,p).
\end{equation}
\item For every $t$,
\begin{equation}\label{eq:23}
 L(t,u(p))\,L(t,u(q))=(t-p)(t-q)\,(1-a\,u(t)).
\end{equation}
Indeed, the left side is $h(p,t)\,s(t,p)\cdot h(q,t)\,s(t,q)$. By \eqref{eq:barcor}, $s(t,p)\,s(t,q)=(t-p)(t-q)$.
Moreover, $h(p,t)\,h(q,t)=(1-p+pt)(1-pt)/(1-p)$, which equals $1-a\,u(t)$ because $a=p\,q=-p^2/(1-p)$.
\end{itemize}
Let us evaluate $\Theta_r$ by considering its components.
\begin{itemize}[leftmargin=2em,itemsep=1pt]
\item The factors $1-p$ and $1-q$ in $d_r$ have product $1$, so $d_r$ specializes to $d_{r-2}(\mathbf Z)$. By Lemma~\ref{Prop10.2}, $\widehat D_r$ becomes $\widehat D_{r-2}(\mathbf Z)\prod_{w\in\mathbf Z}(1-a\,u(w))$.
\item The summands $i=j$ and $i=r$ vanish because $L(p,u(q))=h(q,p)s(p,q)=0$ and $L(q,u(p))=h(p,q)s(q,p)=0$.
\item In every remaining summand, $(1-p)(1-q)=1$. By Lemma~\ref{Prop10.2}, $\widehat D_{r-1}(\mathbf z_{\hat\imath})$ becomes
\[
 \widehat D_{r-3}(\mathbf Z\setminus\{z_i\})\prod_{w\in\mathbf Z\setminus\{z_i\}}(1-a\,u(w)).
\]
The two factors indexed by $j$ and $r$ in the last product of the summand supply the missing factor, since \eqref{eq:23} gives
\[
 \frac{L(z_i,u(p))L(z_i,u(q))}{(z_i-p)(z_i-q)}=1-a\,u(z_i).
\]
\end{itemize}
For $r\ge3$, we therefore obtain
\[
 \Theta_r\Big|_{z_r=\bar z_j}=\left(\prod_{w\in\mathbf Z}(1-a\,u(w))\right)\Theta_{r-2}(\mathbf Z).
\]

We now prove that $\Theta_r=0$ by induction.
For $r=1$, $\Theta_1=(1-(1-z_1))-z_1=0$. For $r=2$, $\Theta_2$ vanishes at $z_2=0,1$ by the preceding evaluations. At $z_2=\bar z_1$ both summands vanish, and $1-d_2=1-(1-z_1)(1-\bar z_1)=0$. These three roots are distinct over $\mathbb Q(z_1)$, so $\deg_{z_2}\Theta_2\le2$ implies $\Theta_2=0$.
For $r\ge3$, assume $\Theta_{r-1}=\Theta_{r-2}=0$. The evaluations above give $r+1$ distinct roots $0,1,\bar z_1,\dots,\bar z_{r-1}$ over $\mathbb Q(z_1,\dots,z_{r-1})$.
Since $\Theta_r$ has degree at most $r$ in $z_r$, it vanishes identically.
\end{proof}

%% ------------------------------------------------------------------
\subsection{The second eigen-equation}

%% ------------------------------------------------------------------
\subsubsection{The scalar interlacing sum}\label{sec:l51}

Fix $r\ge1$ and integers $b_1,\dots,b_r$ with $b_r\ge0$. Require $b_i>b_{i+1}$ for $1\le i\le r-2$, and $b_{r-1}\ge b_r$ when $r\ge2$.
Let $Y(\mathbf{b})$ be the set of integer vectors $\mu$ with
\[
 \mu_1\ge b_1,\qquad b_i\le \mu_i\le b_{i-1}\ (2\le i\le r),\qquad \mu_1>\mu_2>\dots>\mu_r ,
\]
and let $G_\mathbf{b}(\mathbf{v})=\sum_{\mu\in Y(\mathbf{b})}v_1^{\mu_1}\cdots v_r^{\mu_r}$.
The indices $i=1,\dots,r$ are called \emph{positions} (or places). The entry $\mu_i$, which is the exponent of $v_i$, is the $i$th \emph{coordinate} of the point $\mu$.

\begin{lem}\label{Lemma11.1} Put $M_1=v_1^{b_1}$, $M_i=v_i^{b_i}-v_i^{b_{i-1}+1}$ for $2\le i\le r$, and $W_i=-(1-v_i)(1-v_{i+1})(v_iv_{i+1})^{b_i}$ for $1\le i<r$.
Tile the positions $j,\dots,r$ by monomers and dimers. Give a monomer at $i$ weight $M_i$ and a dimer on $\{i,i+1\}$ weight $W_i$. The weight of a tiling is the product of its tile weights. Let $\Theta^{\mathrm{tile}}_j$ be the sum of these weights, with $\Theta^{\mathrm{tile}}_{r+1}=1$ for the empty suffix. Then
\begin{equation}\label{eq:25}
 \prod_{i=1}^{r}(1-v_i)\;G_\mathbf{b}(\mathbf{v})=\prod_{i=1}^{r}v_i^{b_i}-\sum_{j=1}^{r-1}\Bigl(\prod_{i<j}v_i^{b_i}\Bigr)(v_jv_{j+1})^{b_j}\,h(v_j,v_{j+1})\,\Theta^{\mathrm{tile}}_{j+2}.
\end{equation}
Moreover, if $A$ is a function such that $A\,h(v_j,v_{j+1})$ is symmetric in $v_j$ and $v_{j+1}$ for every $j<r$, then
\begin{equation}\label{eq:26}
 \Alt_r\bigl[A\,G_\mathbf{b}(\mathbf{v})\bigr]=\Alt_r\Bigl[A\,\prod_{i=1}^{r}\frac{v_i^{b_i}}{1-v_i}\Bigr].
\end{equation}
\end{lem}

\begin{proof}
Drop the strictness condition on $\mu$ temporarily. The remaining conditions describe a Cartesian product of intervals, which we call the box. The first coordinate ranges over $b_1,b_1+1,\dots$, and for $i\ge2$ the $i$th coordinate ranges from $b_i$ to $b_{i-1}$.
The conditions on different coordinates are now independent, so the sum of the monomials $v_1^{\mu_1}\cdots v_r^{\mu_r}$ over the box is a product of one-variable sums:
\[
 \sum_{\mu\ge b_1}v_1^{\,\mu}=\frac{v_1^{b_1}}{1-v_1},\qquad \sum_{\mu=b_i}^{b_{i-1}}v_i^{\,\mu}=\frac{v_i^{b_i}-v_i^{\,b_{i-1}+1}}{1-v_i}\quad(i\ge2).
\]
Hence the box has the generating function
\[
 \frac{v_1^{b_1}}{1-v_1}\prod_{i=2}^{r}\frac{v_i^{b_i}-v_i^{\,b_{i-1}+1}}{1-v_i}=\frac{M_1M_2\cdots M_r}{\prod_i(1-v_i)}.
\]

In the box we have $\mu_i\ge b_i\ge\mu_{i+1}$. Thus strictness fails at $i$ exactly when $\mu_i=\mu_{i+1}=b_i$. We call this event a \emph{collision at $i$}.
Collisions at $i$ and $i+1$ would imply $b_i=\mu_{i+1}=b_{i+1}$, contradicting $b_i>b_{i+1}$ for $i\le r-2$.
Hence the collisions of a box point form a set of disjoint dimers $\{i,i+1\}$.

 $G_{\mathbf b}$ is the sum of the monomials $v^\mu=v_1^{\mu_1}\cdots v_r^{\mu_r}$ over the box points without any collision. By inclusion--exclusion,
\[
 G_{\mathbf b}=\sum_{C}(-1)^{|C|}\ \Bigl(\text{sum of }\mathbf{v}^\mu\text{ over the box points having a collision at every place of }C\Bigr),
\]
where $C$ ranges over subsets of $\{1,\dots,r-1\}$. The inner sum vanishes unless the elements of $C$ are pairwise nonconsecutive, in which case $C$ indexes disjoint dimers.

Fix such a set $C$. A collision at the dimer $\{i,i+1\}$ of a point $\mu$ in the box means $\mu_i=\mu_{i+1}=b_i$. Thus, these two coordinates of $\mu$ are fixed, and they contribute the single monomial $v_i^{b_i}v_{i+1}^{b_i}=(v_iv_{i+1})^{b_i}$.
Every coordinate outside the dimers of $C$ still runs over its whole interval, and contributes its geometric sum $M_i/(1-v_i)$ as mentioned above. Thus, the inner sum is
\[
 \prod_{i\in C}(v_iv_{i+1})^{b_i}\ \cdot\prod_{i\text{ outside the dimers}}\frac{M_i}{1-v_i}.
\]
Multiply by $\prod_i(1-v_i)$, and assign one minus sign to each dimer. Each free coordinate then contributes $M_i$, and a dimer contributes $-(1-v_i)(1-v_{i+1})(v_iv_{i+1})^{b_i}=W_i$.
Each admissible $C$ determines a tiling by placing a monomer at every uncovered position. Hence
\[
 \prod_{i=1}^{r}(1-v_i)\;G_\mathbf{b}(\mathbf{v})=\Theta^{\mathrm{tile}}_1 .
\]
For example, take $r=2$ and $\mathbf b=(3,1)$. The box is given by $\mu_1\ge3$ and $1\le\mu_2\le3$, and its only point with a collision is $\mu=(3,3)$.
Thus \[G_{\mathbf{b}}=\frac{v_1^3}{1-v_1}\cdot\frac{v_2-v_2^4}{1-v_2}-(v_1v_2)^3.\] The two terms in $(1-v_1)(1-v_2)G_{\mathbf{b}}=M_1M_2+W_1$ correspond to two monomers and one dimer, respectively.

Split each $M_i$ with $i\ge2$ into its \emph{lower} monomial $v_i^{b_i}$ and its \emph{upper} monomial $-v_i^{b_{i-1}+1}$. $M_1$ only contains the lower monomial.
Each term of the expanded sum $\Theta^{\mathrm{tile}}_1$ corresponds to a tiling and a choice of monomial for each monomer.
The configuration with only lower monomers gives $\prod_iv_i^{b_i}$.

In any other configuration, read from the left and stop at the first $j$ where either a dimer covers $\{j,j+1\}$, or position $j+1$ is an upper monomer.
Positions $1,\dots,j-1$ are then lower monomers, and in the second case so is position $j$. Positions from $j+2$ on are arbitrary and contribute $\Theta^{\mathrm{tile}}_{j+2}$.
The two possible events at $\{j,j+1\}$ have total weight
\[
 W_j+v_j^{b_j}\cdot\bigl(-v_{j+1}^{\,b_j+1}\bigr)=-(v_jv_{j+1})^{b_j}\bigl[(1-v_j)(1-v_{j+1})+v_{j+1}\bigr]=-(v_jv_{j+1})^{b_j}\,h(v_j,v_{j+1}),
\]
since $(1-v_j)(1-v_{j+1})+v_{j+1}=1-v_j+v_jv_{j+1}$. Every configuration is counted exactly once, and \eqref{eq:25} follows.

Multiply \eqref{eq:25} by $A/\prod_i(1-v_i)$. For each $j$, the correction term is $A\,h(v_j,v_{j+1})$ times $(v_jv_{j+1})^{b_j}$
and factors independent of $v_j,v_{j+1}$ or symmetric in them. The entire term is therefore symmetric in this pair.
After alternation the correction terms vanish, leaving the product in \eqref{eq:26}.
\end{proof}

\begin{rmk}\label{rmklem11.1} The last step uses only the fact that the alternant of a function symmetric in two of the variables vanishes.
Consequently, \eqref{eq:26} holds for the alternation over any set of variables that contains $v_1,\dots,v_r$, and $A$ may involve the other variables of that set.
This is how it is used in Theorem~\ref{Theorem11.2}, with $\Alt_k$ and an expression that contains the tail variables.
\end{rmk}

%% ------------------------------------------------------------------
\subsubsection{\texorpdfstring{The family $\Psi_\lambda$ and the $T$ eigen-equation}{The Psi family and the T eigen-equation}}\label{sec:t52}

Let $\lambda$ be a state with $\ell$ positive parts and put $a=k-\ell$. In parallel with $\Phi_\lambda^k$ and $\mathrm{GP}_\lambda^k$ in \eqref{eq:def11}, define
\begin{gather*}
 \mathcal{H}_\ell(\mathbf{z})=\prod_{\substack{1\le i\le \ell\\ i<j\le k}}h(z_j,z_i)=\prod_{\substack{1\le i\le \ell\\ i<j\le k}}(1-z_j+z_iz_j),\\
 \Omega^{k}_\lambda(\mathbf{z})=\frac{1}{a!}\,\Alt_k\Bigl[z_1^{\lambda_1}\cdots z_\ell^{\lambda_\ell}\,\mathcal{H}_\ell(\mathbf z)\,\widehat D_a(z_{\ell+1},\dots,z_k)\,E_{\{\ell+1,\dots,k\}}\Bigr],\\
 \Psi_\lambda^k(\mathbf{z})=\frac{\Omega_\lambda^k(\mathbf{z})}{E_k}.
\end{gather*}
For an ordered list $\mathbf v=(v_1,\dots,v_a)$, write
\[
 F_a(\mathbf v)=\widehat D_a(\mathbf v)E_a(\mathbf v)
 =D_a(u(v_1),\dots,u(v_a))\prod_{1\le i<j\le a}e(v_i,v_j).
\]
Thus $F_0=1$. We abbreviate the alternating tail factor $F_a(z_{\ell+1},\dots,z_k)$ to $F_a$ when the variables are clear.
For the empty state, $\Psi_0^k=\widehat D_k$, including $\Psi^0_{\varnothing}=1$ in rank zero. As for $\mathrm{GP}^k_\lambda$, set $\Psi^k_\lambda=0$ if $\operatorname{len}(\lambda)>k$. We suppress the rank superscript when the variables determine the rank.

\begin{thm}\label{Theorem11.2} $\Psi_\lambda$ is a symmetric polynomial of valuation at least $|\lambda|$. It is stable under a zero variable. Moreover, for every state $\lambda$,
\begin{equation}\label{eq:Psi}
 \sum_{\mu}T(\lambda,\mu)\,\Psi_\mu=\frac{\Psi_\lambda}{d_k},
\end{equation}
with a coefficientwise finite sum over all states $\mu$.
\end{thm}

\begin{proof}
We follow the proof of Lemma~\ref{Lemma9.1}, replacing $A_\ell$ by $\mathcal{H}_\ell\widehat D_a$.

 Multiply $\Omega_\lambda$ by $S_k$. Inside the alternation, \[S_k\,E_{\{\ell+1,\dots,k\}}=\Delta_{\{\ell+1,\dots,k\}}\prod_{i\le \ell,\ i<j}s(z_i,z_j)\] is a polynomial.
It follows that $S_k\Omega_\lambda$ is an alternating polynomial, hence divisible by $\Delta_k$. The quotient $\Psi_\lambda=S_k\Omega_\lambda/\Delta_k$ is a symmetric polynomial.

Let us consider the degree of the terms in $S_k\Omega_\lambda$. The monomial $z^\lambda$ has degree $|\lambda|$, and the Vandermonde product $\Delta_{\{\ell+1,\dots,k\}}$ has degree $\binom{k-\ell}{2}$. There are $\binom k2-\binom{k-\ell}{2}$ factors $s$, each with degree-one component $z_i+z_j$ and zero constant term,
and $\mathcal H_\ell$ and $\widehat D_a$ have constant term one. Thus $S_k\Omega_\lambda$ has valuation at least $|\lambda|+\binom{k}{2}$. Division by the homogeneous polynomial $\Delta_k$ gives $\Psi_\lambda$ valuation at least $|\lambda|$.

Since $S_k$ is symmetric and $\Delta_k$ is alternating, we have $\frac{S_k}{\Delta_k}=\operatorname{sgn}(\sigma)\frac{\sigma(S_k)}{\sigma(\Delta_k)}$ for each permutation $\sigma\in\mathfrak{S}_k$. Thus
\begin{align}\label{eq:Qheads}
 \Psi_\lambda&=\frac{S_k\Omega_\lambda}{\Delta_k}=\frac{1}{a!}\, \frac{S_k}{\Delta_k}\Alt_k\Bigl[z_1^{\lambda_1}\cdots z_\ell^{\lambda_\ell}\,\mathcal{H}_\ell(\mathbf z)\,\widehat D_a(z_{\ell+1},\dots,z_k)\,E_{\{\ell+1,\dots,k\}}\Bigr]\notag\\
 &=\frac{1}{a!}\sum_{\sigma\in \mathfrak{S}_k}\frac{\sigma(S_k)}{\sigma(\Delta_k)}\sigma\Biggl[\mathbf{z}^{\lambda}\,\mathcal{H}_\ell\,\widehat D_aE_{\{\ell+1,\dots,k\}}\Biggr],\notag\\
 &=\frac{1}{a!}\sum_{\sigma\in \mathfrak{S}_k}\sigma\Biggl[\frac{\mathbf{z}^{\lambda}\,\mathcal{H}_\ell\,\widehat D_aS_kE_{\{\ell+1,\dots,k\}}}{\Delta_k}\Biggr],\notag\\
 &=\frac{1}{a!}\sum_{\sigma\in \mathfrak{S}_k}\sigma\Biggl[\frac{\mathbf{z}^{\lambda}\,\mathcal{H}_\ell\,\widehat D_a\Delta_{\{\ell+1,\dots,k\}}\prod_{i\le \ell,\ i<j}s(z_i,z_j)}{\Delta_k}\Biggr],\notag\\
 &=\frac{1}{a!}\sum_{\sigma\in \mathfrak{S}_k}\sigma\Biggl[\mathbf{z}^{\lambda}\,\mathcal{H}_\ell\,\widehat D_a\prod_{\substack{i\le \ell\\ i<j\le k}}\frac{s(z_i,z_j)}{z_i-z_j}\Biggr].
\end{align}
We note that the bracket is symmetric in the tail variables. Thus, the $a!$ permutations with the same ordered heads give the same term, and $\Psi_\lambda$ is the sum of the bracket over all ordered choices of $\ell$ distinct heads.

Put $z_k=0$ in this sum. If $z_k$ is a head in a term of $\Psi_\lambda$ in \eqref{eq:Qheads}, the term has a factor $z_k^{\,\lambda_i}=0$, so vanishes.
 If $z_k$ is in the tail in a term, for each head $w$, its factors are $h(0,w)=1$ and $s(w,0)/(w-0)=1$; and $\widehat D_a$, with one argument equal to $0$, is $\widehat D_{a-1}$ of the other arguments, by Proposition~\ref{Prop10.1}. Thus, the term equals the term with the same heads in $k-1$ variables. Hence \[\Psi^k_\lambda(z_1,\dots,z_{k-1},0)=\Psi^{k-1}_\lambda(z_1,\dots,z_{k-1}),\] which means $0$ if $\ell=k$.

\medskip
In the calculations below, multiply the sums of alternants by the common symmetric factor $S_k$ before expanding in total degree. By the preceding valuation argument, every summand of $S_k\Omega_\mu$ has degree at least $|\mu|+\binom{k}{2}$. Only finitely many states have bounded size, so we may sum and alternate in either order. After clearing the denominators in this way we can cancel $S_k$ in the fraction field of the power series ring.
We first prove \eqref{eq:Psi} for $1\le \ell<k$. Here $T(\lambda,\mu)=1$ exactly when $\lambda\le\mu$ and $\mu_{i+1}\le\lambda_i$ for every adjacent pair. With zeros appended after the last positive part, these conditions give
\begin{itemize}
\item $\mu_1\ge \lambda_1$;
\item $\lambda_i\le \mu_i\le \lambda_{i-1}$ for $2\le i\le \ell$;
\item $0\le \mu_{\ell+1}\le \lambda_\ell$;
\item If $\ell+2\le k$, then $\mu_{\ell+2}\le\lambda_{\ell+1}=0$, so $\mu_i=0$ for $\ell+2\le i\le k$.
\end{itemize}
Thus there are two possibilities:\begin{itemize}
\item \textit{Class 1:} $\mu$ has length $\ell$ (so $\mu_{\ell+1}=0$), or
\item \textit{Class 2:} $\mu$ has length $\ell+1$ (so $1\le \mu_{\ell+1}\le \lambda_\ell$, and $\ell<k$).
\end{itemize}
In the notation of Lemma~\ref{Lemma11.1}, the positive parts of $\mu$ form an element of $Y(\lambda_1,\dots,\lambda_\ell)$ in class~1 and of $Y(\lambda_1,\dots,\lambda_\ell,1)$ in class~2.
In class 2, the last two bounds are equal exactly when $\lambda_\ell=1$.

For the next calculation only, write $\mathbf z=(z_1,\dots,z_a)$ for a list of $a$ variables. By \eqref{eq:21} with $r=a$,
\begin{equation}
\sum_{i=1}^{a}(-1)^{i-1}z_i\prod_{j\ne i}(1-z_j)\;\widehat D_{a-1}(\mathbf{z}_{\hat\imath})\,\Delta(\mathbf{z}_{\hat\imath})\prod_{j\ne i}h(z_j,z_i)\,s(z_i,z_j)= (1-d_a)\,\widehat D_a(\mathbf{z})\,\Delta_a(\mathbf{z}).
\end{equation}
Division by $S_ad_a$ changes the right side to $(1-d_a)F_a/d_a$, since $\Delta_a/S_a=E_a$.
For the $i$th term on the left, since $S_a=S(\mathbf{z}_{\hat\imath})\prod_{j\ne i}s(z_i,z_j)$, we get \[\Delta(\mathbf{z}_{\hat\imath})\prod_{j\ne i}s(z_i,z_j)/S_a=E(\mathbf{z}_{\hat\imath}).\] Moreover, $\prod_{j\ne i}(1-z_j)/d_a=1/(1-z_i)$ and $\widehat D_{a-1}(\mathbf{z}_{\hat\imath})\,E(\mathbf{z}_{\hat\imath})=F_{a-1}(\mathbf{z}_{\hat\imath})$. Thus, we obtain
\begin{equation}\label{eq:28}
 \sum_{i=1}^{a}(-1)^{i-1}\frac{z_i}{1-z_i}\prod_{j\ne i}h(z_j,z_i)\;F_{a-1}(\mathbf{z}_{\hat\imath})=\frac{(1-d_a)\,F_a(\mathbf{z})}{d_a}.
\end{equation}

Return to the full list of $k$ variables and let $j,j+1$ be adjacent active positions. The factors of $\mathcal{H}_\ell$ involving $z_j$ or $z_{j+1}$ are
\[
 h(z_{j+1},z_j),\qquad h(z_j,z_m)\,h(z_{j+1},z_m)\ \ (m<j),\qquad h(z_m,z_j)\,h(z_m,z_{j+1})\ \ (m>j+1).
\]
All displayed factors except the first are symmetric in the pair. Multiplying the first by $h(z_j,z_{j+1})$ makes it symmetric as well. The tail factor is independent of the pair.
Hence $A=\mathcal{H}_lF_a$ satisfies the symmetry hypothesis of \eqref{eq:26} in the setting of Remark~\ref{rmklem11.1}.

Each $\mu$ in class~1 has $\ell$ active positions. Thus \[\Omega_\mu=\frac1{a!}\Alt_k\bigl[z_1^{\mu_1}\cdots z_\ell^{\mu_\ell}\,\mathcal{H}_\ell\,F_a\bigr],\] and the factors $\mathcal{H}_\ell$, $F_a$ do not depend on $\mu$.
After deleting the trailing zeros, class~1 is the set $Y(\lambda_1,\dots,\lambda_\ell)$ of Lemma~\ref{Lemma11.1}. Summing over it, and using that $\Alt_k$ is linear,
\[
 \sum_{\mu\in\text{class 1}}\Omega_\mu=\frac{1}{a!}\,\Alt_k\Bigl[G_\lambda(z_1,\dots,z_\ell)\;\mathcal{H}_\ell\,F_a\Bigr],
\]
where $G_\lambda=\sum_{\mu}z_1^{\mu_1}\cdots z_\ell^{\mu_\ell}$ is the monomial sum of that lemma, for $r=\ell$, $b=\lambda$ and the variables $v_i=z_i$.

By Remark~\ref{rmklem11.1}, \eqref{eq:26} applies to alternation over all $k$ variables, including the tail. Taking $A=\mathcal H_\ell F_a$ replaces $G_\lambda$ inside the alternation by $\prod_{i\le \ell}\bigl(z_i^{\lambda_i}/(1-z_i)\bigr)$.
 Hence
\begin{equation}\label{eq:class1}
 \sum_{\mu\in\text{class 1}}\Omega_\mu=\frac{1}{a!}\,\Alt_k\Bigl[\frac{z^{\lambda}}{\prod_{i\le \ell}(1-z_i)}\,\mathcal{H}_\ell\,F_a\Bigr]=\frac{1}{a!}\,\Alt_k\Bigl[z^{\lambda}\,\mathcal{H}_\ell\,F_a\,\frac{d_{\mathrm{tail}}}{d_k}\Bigr].
\end{equation}
Here the second equality only rewrites $1/\prod_{i\le \ell}(1-z_i)$ as $d_{\mathrm{tail}}/d_k$, where $d_{\mathrm{tail}}=\prod_{j>\ell}(1-z_j)$, so that the result has the denominator $d_k$.

We now express $\sum_{\mu\in\text{class 2}}\Omega_\mu$ in the same form.

A state $\mu$ of class~2 has $\ell+1$ positive parts ($\ell<k$). Thus, $\Omega_\mu$ has $\ell+1$ active positions and $a-1$ tail positions:
\[
 \Omega_\mu=\frac1{(a-1)!}\,\Alt_k\Bigl[z_1^{\mu_1}\cdots z_{\ell+1}^{\mu_{\ell+1}}\ \mathcal{H}_{\ell+1}\ F_{a-1}(z_{\ell+2},\dots,z_k)\Bigr].
\]
Only the monomial depends on $\mu$.

After deleting the trailing zeros, class~2 is the set $Y(\mathbf b)$ of Lemma~\ref{Lemma11.1} for $\mathbf{b}=(\lambda_1,\dots,\lambda_\ell,1)$ and $r=\ell+1$. Since $\Alt_k$ is linear,
\[
 \sum_{\mu\in\text{class 2}}\Omega_\mu=\frac1{(a-1)!}\,\Alt_k\Bigl[G_{\mathbf b}(z_1,\dots,z_{\ell+1})\ \mathcal{H}_{\ell+1}\ F_{a-1}\Bigr],\qquad G_{\mathbf b}=\sum_{\mu\in Y(\mathbf b)}z_1^{\mu_1}\cdots z_{\ell+1}^{\mu_{\ell+1}} .
\]

The factor $A=\mathcal{H}_{\ell+1}F_{a-1}$ satisfies the same symmetry hypothesis by the preceding argument with $\ell+1$ active positions (see Remark~\ref{rmklem11.1}). By \eqref{eq:26}, inside the alternation $G_\mathbf{b}$ may be replaced by $\prod_{i=1}^{\ell+1}\frac{z_i^{b_i}}{1-z_i}$. The last entry of $\mathbf{b}$ is $1$, so the factor for $i=\ell+1$ is $z_{\ell+1}/(1-z_{\ell+1})$:
\[
 \sum_{\mu\in\text{class 2}}\Omega_\mu=\frac1{(a-1)!}\,\Alt_k\Bigl[\frac{z^{\lambda}}{\prod_{i\le \ell}(1-z_i)}\cdot\frac{z_{\ell+1}}{1-z_{\ell+1}}\ \mathcal{H}_{\ell+1}\ F_{a-1}(z_{\ell+2},\dots,z_k)\Bigr].
\]

 By its definition, $\mathcal{H}_{\ell+1}=\mathcal{H}_\ell\cdot\prod_{j>\ell+1}h(z_j,z_{\ell+1})$: the first factor collects the pairs with $i\le \ell$, the second those with $i=\ell+1$. Thus, the bracket is $g\cdot t$ with
\[
 g=\frac{z^{\lambda}}{\prod_{i\le \ell}(1-z_i)}\ \mathcal{H}_\ell,\qquad
 t=\frac{z_{\ell+1}}{1-z_{\ell+1}}\prod_{j>\ell+1}h(z_j,z_{\ell+1})\ F_{a-1}(z_{\ell+2},\dots,z_k).
\]
Here the product $g$ is symmetric in the $a$ variables in the positions $\ell+1,\dots,k$: these variables occur in $g$ only through $\mathcal{H}_\ell$, which contains $\prod_{i\le \ell}h(z_j,z_i)$ for each of them.
The product $t$ contains only the variables in the positions $\ell+1,\dots,k$, and the variable in position $\ell+1$ plays a special role.

Apply \eqref{eq:b3a} from the proof of Lemma~\ref{LemmaPhi}. For each ordered choice of heads, list the remaining variables as $\mathbf v=(v_1,\dots,v_a)$ in their inherited order. Let $\sigma_0$ put the heads first and leave the tail in this order. Any permutation with these ordered heads arranges the tail as $(v_{\pi(1)},\dots,v_{\pi(a)})$ for some $\pi\in\mathfrak{S}_a$. In the sum over heads below, $g$ is evaluated on the corresponding reordered list.
Since $g$ is symmetric in these variables, it is the same for every arrangement. So
\[
 \Alt_k[g\,t]=\sum_{\text{ordered heads}}\operatorname{sgn}(\sigma_0)\ g\ \sum_{\pi}\operatorname{sgn}(\pi)\ t\bigl(v_{\pi(1)};\,v_{\pi(2)},\dots,v_{\pi(a)}\bigr).
\]

Group the arrangements by the variable $v_i=v_{\pi(1)}$ that is put into position $\ell+1$. For a fixed $i$ there are $(a-1)!$ arrangements, one for each order $\pi'$ of the other $a-1$ variables. For each such order,
\begin{itemize}
\item $\operatorname{sgn}(\pi)=(-1)^{i-1}\,\operatorname{sgn}(\pi')$, because bringing $v_i$ to the front passes $v_1,\dots,v_{i-1}$;
\item the factor $\frac{v_i}{1-v_i}\prod_{j\ne i}h(v_j,v_i)$ does not depend on $\pi'$;
\item $F_{a-1}$ of the other variables in the order $\pi'$ equals $\operatorname{sgn}(\pi')\,F_{a-1}(\mathbf v_{\hat\imath})$, because $F_{a-1}=\widehat D_{a-1}E_{a-1}$ is alternating.
\end{itemize}
Thus each of these $(a-1)!$ arrangements contributes
\[
 (-1)^{i-1}\,\frac{v_i}{1-v_i}\prod_{j\ne i}h(v_j,v_i)\ F_{a-1}(\mathbf v_{\hat\imath}).
\]
Summing over $i$ and using the tail identity \eqref{eq:28} for the $a$ variables $v_1,\dots,v_a$, the inner sum is
\[
 (a-1)!\sum_{i=1}^{a}(-1)^{i-1}\frac{v_i}{1-v_i}\prod_{j\ne i}h(v_j,v_i)\ F_{a-1}(\mathbf v_{\hat\imath})=(a-1)!\ \frac{1-d_{\mathrm{tail}}}{d_{\mathrm{tail}}}\ F_a(v_1,\dots,v_a),
\]
where $d_{\mathrm{tail}}=\prod_{j=1}^{a}(1-v_j)$ is the product over the tail variables.
Thus, we have
\[
 \sum_{\mu\in\text{class 2}}\Omega_\mu=\sum_{\text{ordered heads}}\operatorname{sgn}(\sigma_0)\ g\ \frac{1-d_{\mathrm{tail}}}{d_{\mathrm{tail}}}\ F_a(v_1,\dots,v_a).
\]

Let $g'$ be any function that is symmetric in the tail. Apply \eqref{eq:b3a} again to the bracket $g'F_a$: since $F_a$ is alternating, each of the $a!$ arrangements gives $\operatorname{sgn}(\pi)^2g'F_a=g'F_a$. So
\[
 \frac1{a!}\,\Alt_k[g'\,F_a]=\sum_{\text{ordered heads}}\operatorname{sgn}(\sigma_0)\ g'\ F_a(v_1,\dots,v_a).
\]
Read this from right to left with $g'=g\,(1-d_{\mathrm{tail}})/d_{\mathrm{tail}}$, which is symmetric in the tail. With $\prod_{i\le \ell}(1-z_i)\cdot d_{\mathrm{tail}}=d_k$, we get
\begin{equation}\label{eq:class2}
 \sum_{\mu\in\text{class 2}}\Omega_\mu=\frac{1}{a!}\,\Alt_k\Bigl[z^{\lambda}\,\mathcal{H}_\ell\,F_a\,\frac{1-d_{\mathrm{tail}}}{d_k}\Bigr].
\end{equation}
This has the same bracket as \eqref{eq:class1}, with $1-d_{\mathrm{tail}}$ in place of $d_{\mathrm{tail}}$.

As mentioned above, $\sum_{\mu}T(\lambda,\mu)\,\Omega_\mu$ is the sum of $\Omega_\mu$ over the two classes of $\mu$. By \eqref{eq:class1} and \eqref{eq:class2}, we have
\begin{align*}
 \sum_{\mu}T(\lambda,\mu)\,\Omega_\mu&=\frac{1}{a!}\,\Alt_k\Bigl[z^{\lambda}\,\mathcal{H}_\ell\,F_a\,\frac{d_{\mathrm{tail}}}{d_k}\Bigr]+\frac{1}{a!}\,\Alt_k\Bigl[z^{\lambda}\,\mathcal{H}_\ell\,F_a\,\frac{1-d_{\mathrm{tail}}}{d_k}\Bigr]\\
&= \frac{1}{a!}\,\Alt_k\Bigl[z^{\lambda}\,\mathcal{H}_\ell\,F_a\,\frac{d_{\mathrm{tail}}+1-d_{\mathrm{tail}}}{d_k}\Bigr]=\frac{1}{d_k}\cdot\frac1{a!}\Alt_k\bigl[z^\lambda\mathcal{H}_lF_a\bigr]=\frac{\Omega_\lambda}{d_k},
\end{align*}
because $d_k$ is symmetric and can be taken out of the alternation. Dividing by $E_k$ gives \eqref{eq:Psi} for $1\le \ell<k$.

It remains to treat the two endpoints.
\begin{itemize}
\item Case $\ell=k$. There is no tail and only class~1. The argument for \eqref{eq:class1} applies with $a=0$, $F_0=d_{\mathrm{tail}}=1$, and gives $\Omega_\lambda/d_k$.
\item Case $\ell=0$. Class~1 is the single state $0$, with $\Omega_0=F_k$. Class~2 consists of the states $(j)$ with $j\ge1$. Summing their first factors gives $\sum_{j\ge1}z_1^j=z_1/(1-z_1)$. Grouping the permutations by their first variable as above and applying \eqref{eq:28} with $a=k$ gives $(1-d_k)F_k/d_k$ for class~2, so the total is $F_k/d_k$.
\end{itemize}

Dividing by $E_k$ in each case gives \eqref{eq:Psi}. The sum is coefficientwise finite since $\Psi_\mu$ has valuation at least $|\mu|$.
\end{proof}

%% ------------------------------------------------------------------
\subsection{\texorpdfstring{The series $R_k$}{The series R(k)}}

%% ------------------------------------------------------------------
\subsubsection{\texorpdfstring{Definition and properties of $R_k$}{Definition and properties of R(k)}}\label{sec:p63}

We define
\begin{equation}\label{eq:37}
 \chi(z)=\frac{1-2z}{(1-z)^2},\qquad \kappa(p,q)=\frac{1-p-q}{(1-pq)\,h(p,q)\,h(q,p)},
\end{equation}
\begin{equation}\label{eq:38}
 R_k(\mathbf z)=\widehat D_k(\mathbf z)^2\prod_i\chi(z_i)\prod_{i<j}\kappa(z_i,z_j),
\end{equation}
where $R_0=1$ by convention. The denominators of $\chi$ and $\kappa$ have constant term one, and $\kappa(p,q)=\kappa(q,p)$. Thus $R_k$ is an ordinary symmetric power series.

\begin{lem}\label{lem:R} (a) For any positive integer $k$, we have \[R_k(z_1,\dots,z_{k-1},0)=R_{k-1}(z_1,\dots,z_{k-1}).\]

(b) If $k\ge2$, then $R_k(p,\bar p,\mathbf Z)=R_{k-2}(\mathbf Z)$.

(c) The constant term of $R_k$ is $1$. Moreover, $R_k\in\Gamma_k$ and $R_k\,d_k^{-N}\in\Gamma_k$ for every integer $N$.
\end{lem}

\begin{proof}
 Direct multiplication gives
\begin{equation}\label{eq:twofact}
 u(p)-u(q)=(p-q)(1-p-q),\qquad J(u(p),u(q))=s(p,q)\,(1-pq)\,h(p,q)\,h(q,p),
\end{equation}
where $J(x,y)=x+y-3xy+x^2y^2$, $u(x)=x(1-x)$, $s(p,q)=p+q-pq$, and $h(p,q)=1-p+pq$.
Let $F(u_1,u_2)=(u_1-u_2)/J(u_1,u_2)$. Dividing the first identity by the second gives
\[
 F(u(p),u(q))=e(p,q)\,\kappa(p,q),
\]
where $e(p,q)=\frac{p-q}{s(p,q)}=\frac{p-q}{p+q-pq}$.

(a) We note that $\chi(0)=1$ and $\kappa(p,0)=(1-p)/h(p,0)=1$.
By Proposition~\ref{Prop10.1}, $\widehat D_k(z_1,\dots,z_{k-1},0)=\widehat D_{k-1}(z_1,\dots,z_{k-1})$. Substitution in \eqref{eq:38} gives the asserted stability of $R_k$.
Setting all variables to zero gives the constant term $R_0=1$. Likewise $d_k$ with $z_k=0$ is $d_{k-1}$.

(b) and (c). For $k\ge2$, put $z_1=p$ and $z_2=\bar p$, and set $a=u(p)u(\bar p)=p\bar p$. Then $J(u(p),u(\bar p))=0$ by \eqref{eq:twofact}, because $s(p,\bar p)=0$.
By Lemma~\ref{Prop10.2}, we have
\begin{gather*}
 \widehat D_k(p,\bar p,\mathbf Z)=\widehat D_{k-2}(\mathbf Z)\prod_{w\in\mathbf Z}(1-a\,u(w)).
\end{gather*}
The definitions give
\begin{gather*}
 \kappa(p,w)\,\kappa(\bar p,w)=\frac{1}{(1-a\,u(w))^{2}},\\
 \chi(p)\,\chi(\bar p)\,\kappa(p,\bar p)=1,\qquad (1-p)(1-\bar p)=1.
\end{gather*}

Substitute $z_1=p$, $z_2=\bar p$ in the formula for $R_k=\widehat D_k^2\prod_i\chi(z_i)\prod_{i<j}\kappa(z_i,z_j)$.
Under this substitution the factors in \eqref{eq:38} transform as follows.
\begin{itemize}
\item $\widehat D_k^2$ gives $\widehat D_{k-2}(\mathbf Z)^2\prod_{w\in\mathbf Z}(1-a\,u(w))^2$;
\item for each $w\in\mathbf Z$, the two factors $\kappa(p,w)\,\kappa(\bar p,w)$ give $(1-a\,u(w))^{-2}$, which cancels the square from $\widehat D_k^2$;
\item the factors that contain only $p$ and $\bar p$ are $\chi(p)\,\chi(\bar p)\,\kappa(p,\bar p)=1$;
\item the remaining factors contain only variables of $\mathbf Z$, and with $\widehat D_{k-2}(\mathbf Z)^2$ they form $R_{k-2}(\mathbf Z)$.
\end{itemize}
Thus, we have $R_k(p,\bar p,\mathbf Z)=R_{k-2}(\mathbf Z)$, which equals $R_k(0,0,\mathbf Z)$ by (a), and $d_k$ becomes $d_{k-2}$ in both substitutions.
For $k=1$ the cancellation condition is vacuous. The series $d_k$ is a unit of constant term $1$. Consequently $R_k\in\Gamma_k$ and $R_k\,d_k^{-N}\in\Gamma_k$ for every integer $N$.
\end{proof}

%% ------------------------------------------------------------------
\subsubsection{Cancellation and pair reduction}\label{sec:l131}

 For $\lambda\in\mathcal{ST}_k$, write $\psi_\lambda^k=\Psi_\lambda^k/\widehat D_k$, omitting the superscript when the rank is understood. For $t\in\mathbb Z$ define
\[
 \varphi_{k,t}=\frac{R_k}{\widehat D_k}\,d_k^{-t}=\widehat D_k(\mathbf z)\prod_i\chi(z_i)\prod_{i<j}\kappa(z_i,z_j)\;d_k^{-t},\qquad A^{k,t}_\lambda=\varphi_{k,t}\,\Psi^k_\lambda=R_k\,d_k^{-t}\,\psi_\lambda .
\]
$\varphi_{k,t}$ is an ordinary power series because $\widehat D_k$ has constant term $1$.

Fix an assignment of the variables to active and inactive positions. We call a rational function $W$ \emph{pair-reducing} if it satisfies both of the following conditions.

(i) In lowest terms, each nonunit irreducible factor of the denominator is, up to a unit, a factor $s(v,z)$ for a pair of inactive variables, and its multiplicity is one.

(ii) For each such pair, $W=e(v,z)\,\widetilde W$, where $\widetilde W$ has no pole along $z=\bar v$ and its restriction to $z=\bar v$ does not depend on $v$.

We call the restriction $\widetilde W|_{z=\bar v}$ the \emph{reduced wave} for the ordered pair $(v,z)$.

We have $s(v,z)=(1-v)(z-\bar v)$, so $s(v,z)$ vanishes exactly at $z=\bar v$, and ``a pole along $z=\bar v$'' means a factor $s(v,z)$ in the reduced denominator.
Here a denominator factor is a \emph{unit} if it has nonzero constant term, as do $1-v$ and $h(v,z)$. Its inverse is then an ordinary power series. The factor $s(v,z)$ has zero constant term. Condition~(i) requires that any pole along $z=\bar v$ be simple.

\begin{ex} Assume that $v$ and $z$ are inactive variables.
The function $W=e(v,z)\,(1-v)(1-z)$ is pair-reducing. Its only non-unit denominator is the factor $s(v,z)$ of $e(v,z)$, and $\widetilde W=(1-v)(1-z)$ becomes $(1-v)(1-\bar v)=1$ at $z=\bar v$. The reduced wave is $1$.
The function $W'=e(v,z)\,(1-v)$ satisfies (i) but not (ii): here $\widetilde W'=1-v$, which depends on $v$.
Thus condition~(ii) requires that any dependence on $v$ disappear from $\widetilde W$ upon setting $z=\bar v$. \end{ex}

Fix a pair of inactive variables $v,z$. If $s(v,z)$ is absent from the reduced denominator, the residue at $z=\bar v$ is zero. Otherwise, conditions (i) and (ii) give
\[
 \Res_{z=\bar v}W=\frac{v-\bar v}{1-v}\,\widetilde W\Big|_{z=\bar v}=\frac{v(2-v)}{(1-v)^2}\,\widetilde W\Big|_{z=\bar v}.
\]
The restriction $\widetilde W|_{z=\bar v}$ is independent of $v$ by (ii).

\begin{lem}\label{Lemma13.1} Let $k\ge1$, $\lambda\in\mathcal{ST}_k$ and $t\in\mathbb Z$. Write $\ell=\operatorname{len}(\lambda)$ and $a=k-\ell$.

\textup{(a)} The ordinary symmetric series $A^{k,t}_\lambda$ is stable under a zero variable and satisfies the cancellation condition. In particular, $A^{k,t}_\lambda\in\Gamma_k$.

\textup{(b)} For every $\sigma\in\mathfrak{S}_k$, the rational function
\[
 W_\sigma=\varphi_{k,t}\,\sigma\bigl[\mathbf z^\lambda\mathcal{H}_\ell\widehat D_aE_{\{\ell+1,\dots,k\}}\bigr]
\]
is pair-reducing, with the variables in the last $a$ positions of this permuted term regarded as inactive. Thus the same holds for each summand $\operatorname{sgn}(\sigma)W_\sigma/a!$ of $\varphi_{k,t}\Omega_\lambda$.
\end{lem}

\begin{proof}

We first establish the pair specialization of $\Psi_\lambda^k$.
\begin{clm}
\begin{equation}\label{eq:46}
 \Psi^k_\lambda(v,\bar v,\mathbf Z)=\prod_{w\in\mathbf Z}(1-c\,u(w))\cdot \Psi^{k-2}_\lambda(\mathbf Z),
\end{equation}
where $k\ge2$, $\mathbf Z$ is the list of the remaining $k-2$ variables, and $c=u(v)u(\bar v)=v\bar v=-v^2/(1-v)$. The right side is interpreted as zero if $\lambda$ has more than $k-2$ parts.
\end{clm}

\begin{proof}[Proof of claim]
Use the ordered-head expansion \eqref{eq:Qheads} of the symmetric polynomial $\Psi_\lambda$. For each ordered choice of $\ell$ distinct heads $p_1,\dots,p_\ell$, the corresponding summand is
\begin{equation}\label{eq:Psi2}
 p_1^{\lambda_1}\cdots p_\ell^{\lambda_\ell}\ \prod_{i<j\le \ell}\frac{h(p_j,p_i)\,s(p_i,p_j)}{p_i-p_j}\ \ \prod_{i\le \ell}\ \prod_{w\in\mathrm{tail}}\frac{h(w,p_i)\,s(p_i,w)}{p_i-w}\ \cdot\ \widehat D_a(\mathrm{tail}).
\end{equation}
The first product has one factor for each pair of heads. The second has one factor for each pair of a head and a tail variable. The last factor is $\widehat D_a$ of the tail variables.
(In \eqref{eq:Qheads} the pairs of positions $i<j$ with $i\le \ell$ are of these two kinds; $\mathcal{H}_\ell$ gives the factors $h$, and the other product gives the quotients.)

Specialize the ordered-head sum at $z_1=v$ and $z_2=\bar v$.

\emph{Case 1: at least one of $z_1$, $z_2$ is a head.} Then the term \eqref{eq:Psi2} contains the factor for the pair $\{z_1,z_2\}$: in the first product if both are heads, and in the second if one is a head and the other a tail variable. Its numerator contains $s(v,\bar v)=0$, and its denominator is $\pm(v-\bar v)\ne0$. Thus, the term vanishes.

\emph{Case 2: both are tail variables.} Then all heads lie in $\mathbf Z$. The values $v$ and $\bar v$ enter the term in two places.
\begin{itemize}
\item \emph{In the second product.} For each head $p_i$ there are two factors, one for the pair of $p_i$ and $z_1$ and one for the pair of $p_i$ and $z_2$. Their product is
\[
 \frac{h(v,p_i)\,s(p_i,v)}{p_i-v}\cdot\frac{h(\bar v,p_i)\,s(p_i,\bar v)}{p_i-\bar v}=1-c\,u(p_i).
\]
(Indeed $s(p_i,v)\,s(p_i,\bar v)=(p_i-v)(p_i-\bar v)$ by \eqref{eq:barcor}, and $h(v,p_i)\,h(\bar v,p_i)=1-c\,u(p_i)$.)
\item \emph{In the tail determinant.} It is $\widehat D_a$ of $v$, $\bar v$ and the other tail variables. Since $J(u(v),u(\bar v))=0$ by \eqref{eq:twofact}, Lemma~\ref{Prop10.2} gives that $\widehat D_a$ is equal to $\widehat D_{a-2}$ of the other tail variables, times $1-c\,u(w)$ for each other tail variable $w$.
\end{itemize}
The monomial, the first product, and the factors of the second product that belong to the other tail variables do not contain $z_1$ or $z_2$.
Thus, the term \eqref{eq:Psi2} equals the term of $\Psi^{k-2}_\lambda(\mathbf Z)$ with the same heads, times $1-c\,u(p)$ for every head $p$ and $1-c\,u(w)$ for every other tail variable $w$.
These factors give $\prod_{w\in\mathbf Z}(1-c\,u(w))$, independently of the choice of heads. Summing proves \eqref{eq:46}.
\end{proof}

We return to the proof of the lemma.

(a) Recall that $A^{k,t}_\lambda=R_k\cdot d_k^{-t}\cdot\psi_\lambda$ with $\psi_\lambda=\Psi_\lambda/\widehat D_k$. We show that each of the three factors is an ordinary symmetric series, is stable under a zero variable, and satisfies the cancellation condition.

$\Psi_\lambda$ is a symmetric polynomial (Theorem~\ref{Theorem11.2}). $\widehat D_k$ is a symmetric polynomial with constant term $1$ (Proposition~\ref{Prop10.1}), so $1/\widehat D_k$ is a symmetric power series. Thus $\psi_\lambda$ is an ordinary symmetric series.
For $k\ge2$ evaluate $\psi_\lambda$ at $(v,\bar v,\mathbf Z)$. By \eqref{eq:46} and Lemma~\ref{Prop10.2}, the numerator and denominator acquire the same factor $\prod_{w\in\mathbf Z}(1-c\,u(w))$. This factor has constant term one, so we can cancel it and obtain
\[
 \psi^k_\lambda(v,\bar v,\mathbf Z)=\frac{\Psi^{k-2}_\lambda(\mathbf Z)}{\widehat D_{k-2}(\mathbf Z)}=\psi^{k-2}_\lambda(\mathbf Z).
\]
 Let us evaluate $\psi_\lambda$ at $(0,0,\mathbf Z)$. $\Psi_\lambda$ is stable under a zero variable (Theorem~\ref{Theorem11.2}), and so is $\widehat D_k$ (Proposition~\ref{Prop10.1}). Applying this twice gives $\psi^k_\lambda(0,0,\mathbf Z)=\psi^{k-2}_\lambda(\mathbf Z)$ as well.

By Lemma~\ref{lem:R}, the ordinary symmetric series $R_k$ is stable and satisfies the cancellation condition.

Since $(1-v)(1-\bar v)=1$ by \eqref{eq:bar}, we have $d_k(v,\bar v,\mathbf Z)=d_{k-2}(\mathbf Z)=d_k(0,0,\mathbf Z)$. Thus, $d_k^{-t}$ satisfies the cancellation condition for every $t\in\mathbb Z$. It is symmetric and stable.

If $F$ and $G$ are symmetric series that satisfy the cancellation condition, then
\[
 (FG)(v,\bar v,\mathbf Z)=F(v,\bar v,\mathbf Z)\,G(v,\bar v,\mathbf Z)=F(0,0,\mathbf Z)\,G(0,0,\mathbf Z)=(FG)(0,0,\mathbf Z),
\]
so $FG$ satisfies the same conditions as $F$ and $G$. The same argument applies to stability.
Hence $A^{k,t}_\lambda$ is an ordinary symmetric series, is stable, and satisfies the cancellation condition. For $k=1$ the pair condition is vacuous. Thus $A^{k,t}_\lambda\in\Gamma_k$ for every $k\ge1$.

\medskip

(b) Fix $\sigma\in\mathfrak{S}_k$. Let $p_1,\dots,p_\ell$ be the variables in the active positions of its term and retain the inherited order of the tail positions. In these variables $W=W_\sigma$ becomes
\[
 W=\varphi_{k,t}\ \cdot\ p_1^{\lambda_1}\cdots p_\ell^{\lambda_\ell}\ \cdot\prod_{i<j\le \ell}h(p_j,p_i)\ \prod_{i\le \ell}\ \prod_{w\in\mathrm{tail}}h(w,p_i)\ \cdot\ \widehat D_a(\mathrm{tail})\ \cdot\ E_{\mathrm{tail}}.
\]
The two products of factors $h$ are from $\mathcal{H}_\ell$, and $E_{\mathrm{tail}}$ is a product of one factor $e$ for each pair of tail variables. We will verify conditions (i) and (ii) of pair reduction.

\emph{Condition (i).} The denominators of $\varphi_{k,t}=\widehat D_k\prod_i\chi(z_i)\prod_{i<j}\kappa(z_i,z_j)\,d_k^{-t}$ are powers of $1-z_i$ and products of $1-z_iz_j$, $h(z_i,z_j)$ and $h(z_j,z_i)$ from $\kappa(z_i,z_j)$. All of these have constant term $1$, so they are units. The monomial, $\mathcal{H}_\ell$ and $\widehat D_a$ are polynomials.
Thus the only possible nonunit denominator factors of $W$ come from $E_{\mathrm{tail}}$, one factor $s$ for each pair of inactive variables, to the first power. This proves (i).

\emph{Condition (ii).} Take two tail variables and call them $v$ and $z$. Put $\widetilde W=W/e(v,z)$ and give $z$ the value $\bar v$. As before, write $c=u(v)u(\bar v)$. The table lists the factors of $\widetilde W$ that contain $v$ or $z$, with their values at $z=\bar v$. In the table, $p$ is any head and $w$ is any tail variable other than $v$ and $z$.
\begin{center}
\small
\renewcommand{\arraystretch}{1.18}
\begin{tabular}{@{}>{\raggedright\arraybackslash}p{.24\linewidth}>{\raggedright\arraybackslash}p{.29\linewidth}>{\raggedright\arraybackslash}p{\dimexpr.47\linewidth-4\tabcolsep\relax}@{}}
\toprule
Source & Factors with $v$ or $z$ & Value at $z=\bar v$\\
\midrule
$\widehat D_k$ in $\varphi_{k,t}$ & $\widehat D_k$ of all variables & $\widehat D_{k-2}$ of the other variables, times $1-c\,u(p)$ for each $p$ and $1-c\,u(w)$ for each $w$\\
$\chi$, $\kappa$ of the pair & $\chi(v)\,\chi(z)\,\kappa(v,z)$ & $1$\\
$\kappa$ with a head & $\kappa(v,p)\,\kappa(z,p)$ & $(1-c\,u(p))^{-2}$\\
$\kappa$ with a tail variable & $\kappa(v,w)\,\kappa(z,w)$ & $(1-c\,u(w))^{-2}$\\
$d_k^{-t}$ & $\bigl((1-v)(1-z)\bigr)^{-t}$ & $1$\\
$\mathcal{H}_\ell$ & $h(v,p)\,h(z,p)$ & $1-c\,u(p)$\\
$\widehat D_a$ of the tail & $\widehat D_a$ of all tail variables & $\widehat D_{a-2}$ of the other tail variables, times $1-c\,u(w)$ for each $w$\\
$E_{\mathrm{tail}}$ & the two factors $e$ that join $w$ to $v$ and to $z$ & $\pm\,e(w,v)\,e(w,\bar v)=\pm1$\\
\bottomrule
\end{tabular}
\end{center}
Lemma~\ref{Prop10.2} gives the first and seventh rows. The identities in the proof of Lemma~\ref{lem:R} give rows two through four, \eqref{eq:bar} gives row five, the preceding claim gives row six, and \eqref{eq:barcor} gives row eight, with the sign determined by the tail order.

For each surviving variable $x$, count the exponent of $1-cu(x)$ in $\widetilde W|_{z=\bar v}$. For a surviving head $x=p$ it is $1-2+1=0$, from $\widehat D_k$, the two $\kappa$ factors, and $\mathcal H_\ell$, respectively.
For a surviving tail $x=w$ the exponent is again $1-2+1=0$, now from $\widehat D_k$, the two $\kappa$ factors, and $\widehat D_a$.

Thus the remaining product is
\[
 \widetilde W\Big|_{z=\bar v}=\pm\ \varphi_{k-2,t}\ \cdot\ p_1^{\lambda_1}\cdots p_\ell^{\lambda_\ell}\ \mathcal{H}_\ell\ \widehat D_{a-2}\ E_{\mathrm{tail}} ,
\]
where $\varphi_{k-2,t}$ and $\mathcal H_\ell$ are formed in the $k-2$ surviving variables, and $\widehat D_{a-2}$ and $E_{\mathrm{tail}}$ use only the surviving tail variables in their inherited order. This expression is independent of $v$.
After removing $e(v,z)$, the only remaining nonunit denominator factors involve pairs other than $\{v,z\}$. None vanishes identically at $z=\bar v$, so $\widetilde W$ has no pole there.
Thus, (ii) holds, and $W$ is pair-reducing. \end{proof}

%% ------------------------------------------------------------------
\subsection{The rational kernel and its residues}

%% ------------------------------------------------------------------
\subsubsection{The kernel of a summand}\label{sec:kernel}
For an ordered head list $\mathbf H=(p_1,\dots,p_\ell)$ and an ordered list of tail arguments $\mathbf W=(w_1,\dots,w_a)$, put $k=\ell+a$ and write $u(\mathbf H)=(u(p_1),\dots,u(p_\ell))$. We define
\begin{gather}
 M(p,w)=1-p+p^2w,\qquad f_p(w)=\frac{u(p)-w}{M(p,w)},\notag\\ \mathfrak{b}(p,q)=f_p(u(q)),\qquad \mathfrak{B}_{\mathbf H}=\prod_{i<j\le \ell}\mathfrak{b}(p_i,p_j),\label{eq:42}\\
 \mathcal{K}_{\ell,a}(\mathbf H;\mathbf W)=\mathfrak{B}_{\mathbf H}\,D_k\bigl(u(p_1),\dots,u(p_\ell),\mathbf W\bigr)\,D_a(\mathbf W)\prod_{i=1}^{\ell}\prod_{b=1}^{a}f_{p_i}(w_b)\prod_{b<c\le a}F(w_b,w_c).\label{eq:43}
\end{gather}
Here $F(u_1,u_2)=(u_1-u_2)/J(u_1,u_2)$ as before.

By the definition of $\kappa$ in \eqref{eq:37}, the factorization \eqref{eq:twofact}, and the identity
\[
M(p,u(q))=1-p+p^2q(1-q)=(1-pq)\,h(p,q),
\]
we obtain
\begin{equation}\label{eq:51}
 (p-q)\,\kappa(p,q)\,h(q,p)=f_p(u(q)),\qquad \frac{(p-q)\,\kappa(p,q)}{s(p,q)}=F(u(p),u(q)).
\end{equation}

\begin{prop}\label{prop:regroup}
Let $k,\ell,a$ be nonnegative integers with $k=\ell+a$. Suppose that the active positions contain $p_1,\dots,p_\ell$ and the inactive positions contain $\mathbf v=(v_1,\dots,v_a)$, in the indicated order. Let $\Delta_k$ be the Vandermonde product on the concatenated list $(p_1,\dots,p_\ell,v_1,\dots,v_a)$. Then
\begin{equation}\label{eq:regroup}
 \Delta_k\cdot\frac{R_k}{\widehat D_k}\cdot\mathcal{H}_\ell\,\widehat D_a(\mathbf v)\,E_a(\mathbf v)=\prod_{\text{all variables }z}\chi(z)\ \cdot\ \Delta_a(\mathbf v)\ \cdot\ \mathcal{K}_{\ell,a}\bigl(\mathbf H;\,u(v_1),\dots,u(v_a)\bigr).
\end{equation}
\end{prop}

\begin{proof}
List the factors on the left of \eqref{eq:regroup}:
\begin{itemize}
\item $R_k/\widehat D_k=\widehat D_k\prod_z\chi(z)\prod\kappa$, with one factor $\chi$ for each variable and one factor $\kappa$ for each pair of variables.
\item $\Delta_k$ is the product of the differences (earlier variable minus later variable) over all pairs: $p_i-p_j$ for two heads with $i<j$, $p_i-v_b$ for a head and a tail variable, $v_b-v_c$ for two tail variables with $b<c$.
\item $\mathcal{H}_\ell$ is the product of $h(p_j,p_i)$ over the pairs of heads with $i<j$, and of $h(v_b,p_i)$ over the pairs of a head and a tail variable.
\item $E_a(\mathbf v)$ is the product of $e(v_b,v_c)$ over the pairs of tail variables with $b<c$.
\end{itemize}
Grouping the factors by pairs and applying \eqref{eq:51} gives the following products.
\begin{center}
\begin{tabular}{@{}l>{\raggedright\arraybackslash}p{6.4cm}l@{}}
\toprule
Pair & Factors on the left of \eqref{eq:regroup} & Product\\
\midrule
heads $p_i,p_j$ with $i<j$ & $(p_i-p_j)$ from $\Delta_k$, $\kappa(p_i,p_j)$, $h(p_j,p_i)$ from $\mathcal{H}_\ell$ & $\mathfrak{b}(p_i,p_j)$\\
head $p_i$ and tail $v_b$ & $(p_i-v_b)$, $\kappa(p_i,v_b)$, $h(v_b,p_i)$ & $f_{p_i}(u(v_b))$\\
tail $v_b,v_c$ with $b<c$ & $(v_b-v_c)$, $\kappa(v_b,v_c)$, $e(v_b,v_c)$ & $(v_b-v_c)\,F(u(v_b),u(v_c))$\\
\bottomrule
\end{tabular}
\end{center}
Collecting the factors, we get the right side of \eqref{eq:regroup}.
\end{proof}

The following change of variables applies to the extraction of a tail coefficient. The \emph{weight} of a variable in a product means the product of the factors that contain this variable and no other.

\begin{prop}\label{prop:changevariable}
Let $G(w)=\sum_{j\ge j_0}g_jw^j$ be a formal Laurent series, where $j_0\in\mathbb Z$ and the coefficients $g_j$ are independent of $v,w$. They may depend on the remaining parameters. Let $r\ge0$ be an integer. Then
\begin{equation}\label{eq:cov}
 [v^{\,r}]\ \frac{1-2v}{(1-v)^{\,r+1}}\ G\bigl(u(v)\bigr)=[w^{\,r}]\ G(w),\qquad u(v)=v(1-v).
\end{equation}
In other words, if a variable $v$ occurs with the weight $(1-2v)/(1-v)^{r+1}$ and otherwise only through $w=u(v)$, then extracting $v^r$ is the same as extracting $w^r$ from the rest.
\end{prop}
\begin{proof} Both sides are linear in $G$, and only the terms of $G$ of degree at most $r$ matter. It therefore suffices to take $G=w^j$, where the integer $j$ may be negative.
Then $G(u(v))=v^{\,j}(1-v)^{\,j}$.
The left side is then $[v^{\,r-j}]\,(1-2v)(1-v)^{\,j-r-1}$. For $j>r$ it is $0$, and for $j=r$ it is $1$.
For $j<r$ put $m=r-j$: the coefficient of $v^m$ in $(1-2v)(1-v)^{-(m+1)}$ is $\binom{2m}{m}-2\binom{2m-1}{m-1}=0$. Thus, the left side is $1$ for $j=r$ and $0$ otherwise, as is the right side.
\end{proof}

Let $\iota(w)$ be the compositional inverse of $u$ with $\iota(0)=0$. In terms of the Catalan series of Section~\ref{sec:p61}, $\iota(w)=w\mathcal C(w)$. In Sections~\ref{sec:l1511} and~\ref{sec:l1512} we need the coefficient of $w^r$ in $G(w)=g(\iota(w))$, where $g(y)$ is a formal Laurent series with only finitely many negative powers.
Then $G(u(y))=g(y)$, because $\iota(u(y))=y$. Thus \eqref{eq:cov}, read from right to left and with $v=y$, gives
\begin{equation}\label{eq:covinv}
 [w^{\,r}]\ g\bigl(\iota(w)\bigr)=[y^{\,r}]\ \frac{1-2y}{(1-y)^{\,r+1}}\ g(y).
\end{equation}
Thus we can extract $[w^r]g(\iota(w))$ by multiplying $g(y)$ by $(1-2y)/(1-y)^{r+1}$ and extracting $[y^r]$.
Because $\iota(w)=w(1+w+2w^2+\cdots)$, composition preserves a finite lower Laurent bound. For a fixed chamber $z_1>\cdots>z_k$, use the iterated field $\mathbb Q((z_1))\cdots((z_k))$. If $w$ is an inner variable, apply \eqref{eq:cov} to each coefficient of the variables later in the order. Each such coefficient is Laurent in $w$ with a finite lower bound. The substitutions $w=u(v)$ and $v=\iota(w)$ preserve the position of that variable in the chamber.

 Formula \eqref{eq:cov} applies when, apart from its weight, the variable $v_b$ occurs only through $w_b=u(v_b)$. On the right of \eqref{eq:regroup} one factor is not of this form: the Vandermonde product $\Delta_a(\mathbf v)=\prod_{b<c}(v_b-v_c)$ contains the variables $v_b$ themselves. To write it in the new variables, one needs $v_b$ as a function of $w_b$.

 Solve $v(1-v)=w$ for $v$, taking the root with $v=0$ at $w=0$:
\[
 v=\iota(w)=\frac{1-\sqrt{1-4w}}{2}=w+w^2+2w^3+5w^4+14w^5+\cdots=\sum_{m\ge1}C_{m-1}\,w^m ,
\]
where the \textit{Catalan numbers} $C_m$ are given by $C_m=\frac{1}{m+1}\binom{2m}{m}$ for $m\ge0$ (see, e.g., \cite{Stanley}). We have $\iota(u(v))=v$. Thus, $v_b=\iota(w_b)$, an ordinary power series in $w_b$ without constant term.

As a determinant, $\Delta_a(\mathbf v)=\det\bigl[v_b^{\,a-c}\bigr]_{b,c=1}^{a}$. Thus, $\Delta_a(\mathbf v)$ is a signed sum of $a!$ monomials $\prod_bv_b^{\,j_b}$, in which the exponents $j_1,\dots,j_a$ are the numbers $0,1,\dots,a-1$ in some order. In the new variables such a monomial is
\[
 \prod_{b=1}^{a}v_b^{\,j_b}=\prod_{b=1}^{a}\iota(w_b)^{\,j_b}.
\]
A power $\iota(w_b)^{\,j}$ is called a \emph{Catalan power}, and $j$ its exponent. Thus, each term of the expansion gives every tail variable one Catalan power, and the exponents are distinct. %
For example, when $a=2$, $\Delta_2(v)=v_1-v_2=\iota(w_1)-\iota(w_2)$. In the first term the exponents of the two Catalan powers are $(1,0)$, and in the second they are $(0,1)$.

A Catalan power $\iota(w)^{\,j}$ is an ordinary power series in the one variable $w$, with lowest term $w^{\,j}$:
\[
 \iota(w)^{\,j}=w^{\,j}+j\,w^{\,j+1}+\cdots,\qquad [w^m]\ \iota(w)^{\,j}=\frac{j}{2m-j}\binom{2m-j}{m}\quad(m\ge j\ge1).
\]
Indeed, by \eqref{eq:covinv} the coefficient for $m\ge j\ge1$ is
\[
 [y^{m-j}]\frac{1-2y}{(1-y)^{m+1}}
 =\binom{2m-j}{m}-2\binom{2m-j-1}{m}
 =\frac{j}{2m-j}\binom{2m-j}{m}.
\]
For $j=0$ we have $\iota(w)^0=1$. For every $j\ge0$ the factor $\iota(w)^j$ is regular at $w=0$ and lies outside the rational kernel $\mathcal K_{\ell,a}$.

\begin{ex} Take $G(w)=\iota(w)$, so that $G(u(v))=v$. For $r\ge1$, \eqref{eq:cov} gives
\[
 [v^{\,r}]\ \frac{v\,(1-2v)}{(1-v)^{\,r+1}}=[w^{\,r}]\ \iota(w)=C_{r-1}.
\]
For $r=0$ both coefficient extractions equal zero. For $r=3$ the left side is $[v^{2}]\,(1-2v)(1-v)^{-4}=10-2\cdot4=2$, and $C_2=2$.
\end{ex}

%% ------------------------------------------------------------------
\subsubsection{The head and inactive-pair residues}\label{sec:l93}

Let $a\ge1$. In the kernel $\mathcal{K}_{\ell,a}(\mathbf H;\mathbf W)$ of \eqref{eq:43}, take $w_b=u(v_b)$ for $1\le b\le a$, single out $x=w_a$, and write $\mathbf W'=(w_1,\dots,w_{a-1})$.
Regard the other parameters as independent indeterminates. As a rational function of $x$, the kernel has two possible types of finite poles.
\begin{itemize}
\item For each head $p_i$, the denominator $M(p_i,x)=1-p_i+p_i^2x$ of $f_{p_i}(x)$ vanishes at the \emph{head pole}
\[
 x^+_i=-\frac{1-p_i}{p_i^{2}} .
\]
\item For each $b<a$, the kernel contains $F(w_b,x)=(w_b-x)/J(w_b,x)$, where $J(x,y)=x+y-3xy+x^2y^2$. Its denominator is quadratic in $x$, so it gives two poles. The quadratic splits after the substitution $w_b=u(y)=y(1-y)$. For expansion in the original chamber, choose the inverse branch $y=\iota(w_b)$. Then
\[
 J\bigl(y(1-y),\,x\bigr)=y^2(1-y)^2\,(x-x^+_y)(x-x^-_y),\qquad x^+_y=-\frac{1-y}{y^{2}},\qquad x^-_y=-\frac{y}{(1-y)^{2}} .
\]
\end{itemize}
Indeed, \eqref{eq:twofact} gives $J(u(y),u(q))=0$ at $q=1/y$ and $q=\bar y$. Hence the two roots are $u(1/y)=x_y^+$ and $u(\bar y)=x_y^-$. The leading coefficient is $u(y)^2=y^2(1-y)^2$.

Recall that a quantity is \emph{small} if it is a power series in the variables without constant term, so that it vanishes when all variables are put to $0$. A quantity $g$ is \emph{large} if $1/g$ is small. Here we write $z\approx t$ if $z$ and $t$ have the \emph{same size}, that is, $z=t\cdot \varepsilon$, where $\varepsilon$ is a power series with nonzero constant term.

For small $y$, $x^+_y\approx-1/y^2$ is large and $x^-_y\approx-y$ is small. The factor $\mathfrak{B}_{\mathbf H}$ and the two determinants have no finite poles in $x$.

At a head pole $x^+_i=u(1/p_i)$ we have $J(u(p_i),x^+_i)=0$ by \eqref{eq:twofact}. Hence Lemma~\ref{Prop10.2} applies.

\begin{lem}\label{Lemma13.2h} Let $\ell,a,i$ be positive integers with $1\le i\le \ell$. Let $\mathbf H_i$ be the ordered list obtained from $\mathbf H$ by deleting $p_i$, and let $\mathfrak{B}_{\mathbf H_i}$ denote the product in \eqref{eq:42} for this list. Set
\[
 \Lambda_i=\prod_{j\ne i}\bigl[(1-p_i-p_j)\,h\bigl(p_{\max(i,j)},p_{\min(i,j)}\bigr)\bigr].
\]
Then
\begin{multline}\label{eq:53}
 \Res_{x=x^+_i}\mathcal{K}_{\ell,a}=(-1)^{i+a-2}\,(1-p_i)(1+p_i^3)\,p_i^{\,a-\ell-4}\;\Lambda_i\;\mathfrak{B}_{\mathbf H_i}\;D_{k-2}\bigl(u(\mathbf H_i),\mathbf W'\bigr)\;D_a(\mathbf W',x^+_i)\\
 \cdot\prod_{q\in \mathbf H_i}\prod_{w\in \mathbf W'}f_q(w)\prod_{b<c<a}F(w_b,w_c).
\end{multline}
\end{lem}

\begin{proof} Write $p=p_i$ and $x^+=x^+_i=u(1/p)$. To find the residues of the kernel $\mathcal{K}_{\ell,a}$, we group the factors involving $x$ or $p$ and evaluate the regular factors at $x=x^+$.
The factors from \eqref{eq:43} fall into four groups.

\smallskip\noindent\emph{(1) The $f$-factors from the first product in \eqref{eq:43}.}\ The only $f$-factor with a pole at $x=x^+$ is $f_p(x)=(u(p)-x)/\bigl(p^2(x-x^+)\bigr)$. It has the residue $(u(p)-x^+)/p^2=(1-p)(1+p^3)/p^4$ at $x=x^+$.

\smallskip\noindent\emph{(2) Factor generated by $D_k$.}\  At $x=x^+$, $J(u(p),x^+)=0$. By Lemma~\ref{Prop10.2}, $D_k$ specializes to $D_{k-2}$ of the other arguments times the product of the factors $(1-u(p)x^+w)$ over these arguments $w$.
Here $1-u(p)x^{+}w=\bigl(p+(1-p)^2w\bigr)/p$.

\smallskip\noindent\emph{(3) Factors involving another tail variable $w$.}\  The kernel $\mathcal{K}_{\ell,a}$ contains $w$ together with $p$ or $x$ in three factors: $f_p(w)$, from the head $p$; $F(w,x)$, from the pair of tail variables, now at $x=x^+$; and the factor $1-u(p)x^+w$ just obtained above. Their product is a constant:
\begin{equation}\label{eq:55}
 f_p(w)\,\bigl(1-u(p)x^+w\bigr)\,F(w,x^+)=-p .
\end{equation}
To see this, write the three factors with $x^+=-(1-p)/p^2$:
\begin{gather*}
 f_p(w)=\frac{u(p)-w}{M(p,w)},\qquad 1-u(p)x^+w=\frac{p+(1-p)^2w}{p},\\
 F(w,x^+)=\frac{w-x^+}{J(w,x^+)}=\frac{p^2\,M(p,w)}{\bigl(w-u(p)\bigr)\bigl(p+(1-p)^2w\bigr)} .
\end{gather*}

\smallskip\noindent\emph{(4) Factors involving another head variable} $q$.\  The kernel contains $q$ together with $p$ or $x$ in three factors: $f_q(x^+)$, the wheel factor for the argument $u(q)$, and the factor of $\mathfrak{B}_{\mathbf H}$ that contains $p$ and $q$. The first identity applies when $q$ follows $p$ in the head list, and the second when $q$ precedes $p$:
\begin{align*}
 f_q(x^+)\,\bigl(1-u(p)x^+\,u(q)\bigr)\,\mathfrak{b}(p,q)&=\frac{(1-p-q)\,h(q,p)}{p},\\
 f_q(x^+)\,\bigl(1-u(p)x^+\,u(q)\bigr)\,\mathfrak{b}(q,p)&=-\frac{(1-p-q)\,h(p,q)}{p}.
\end{align*}
Both follow from $f_q(x^+)=\frac{(1-pq)\,h(p,q)}{(p-q)\,s(p,q)}$ and $1-u(p)x^+u(q)=\frac{h(q,p)s(p,q)}{p}$.

Now, let us collect all the factors in the kernel. The $a-1$ tail variables give $(-p)^{a-1}$. The $\ell-1$ other heads give $\Lambda_i/p^{\,\ell-1}$, with the sign $(-1)^{i-1}$ from the $i-1$ earlier heads.
With the residue of $f_p(x)$, the power of $p$ is $-4+(a-1)-(\ell-1)=a-\ell-4$ and the sign is $(-1)^{i+a-2}$.
The factor $D_a(\mathbf W',x^+)$ is unchanged, because Lemma~\ref{Prop10.2} was applied to $D_k$ only. The remaining factors involve neither $x$ nor $p_i$. This is \eqref{eq:53}.
\end{proof}

\begin{lem}\label{Lemma13.2t} For $1\le b<a$ write $w_b=y(1-y)$, and let $C_{\mathbf H}(y)=\prod_{i=1}^{\ell}\bigl[(1-p_i-y)\,h(y,p_i)\bigr]$. Then
\begin{equation}\label{eq:54}
 \Res_{x=x^+_y}\mathcal{K}_{\ell,a}=(-1)^{k-1-b}\;\frac{(1-y)(1+y)\,C_{\mathbf H}(y)}{y^{\,\ell+2}\,(2y-1)}\;\mathcal{K}_{\ell,a-2}\bigl(\mathbf H;\,\mathbf W'\setminus\{w_b\}\bigr).
\end{equation}
The residue at $x=x^-_y$ is obtained by replacing $y$ with $1-y$ in the rational expression on the right. The subsequent coefficient extraction still uses the branch $y=\iota(w_b)$.
\end{lem}

\begin{proof} We first prove the following identity.

\begin{clm} If $J(u_1,u_2)=0$, the following identity holds as a rational function of $w$:
\begin{equation}\label{eq:56}
 F(u_1,w)\,F(u_2,w)\,(1-u_1u_2w)^2=1.
\end{equation}
\end{clm}
\begin{proof}[Proof of claim] Since $F(u_1,w)=(u_1-w)/J(u_1,w)$, the claim is that $J(u_1,w)\,J(u_2,w)=(u_1-w)(u_2-w)(1-u_1u_2w)^2$ when $J(u_1,u_2)=0$.
First suppose $u_1u_2\ne0$. As a polynomial in $w$, $J(u_1,w)=u_1^2w^2+(1-3u_1)w+u_1$ has leading coefficient $u_1^2$, and the product of its two roots is $u_1/u_1^2=1/u_1$.
One root is $w=u_2$, because $J(u_1,u_2)=0$; so the other is $1/(u_1u_2)$. By symmetry the roots of $J(u_2,w)$ are $u_1$ and $1/(u_1u_2)$. Hence
\[
 J(u_1,w)=u_1^2\,(w-u_2)\Bigl(w-\frac1{u_1u_2}\Bigr),\qquad J(u_2,w)=u_2^2\,(w-u_1)\Bigl(w-\frac1{u_1u_2}\Bigr),
\]
and the product is $(w-u_1)(w-u_2)\,(u_1u_2w-1)^2$, as claimed.
The following polynomial identity, obtained by expansion, covers $u_1u_2=0$ as well: for all $u_1,u_2,w$, the difference $J(u_1,w)J(u_2,w)-(u_1-w)(u_2-w)(1-u_1u_2w)^2$ equals $w\,J(u_1,u_2)\,\bigl(2-3w-u_1u_2w+(u_1+u_2)w^2\bigr)$.
\end{proof}

We now compute the residue at $x=x_y^+$ as in Lemma~\ref{Lemma13.2h}. The factors involving $x$ or $w_b$ fall into three groups.

\smallskip\noindent\emph{(1) The $F$-factors from the second product in \eqref{eq:43}.} $F(w_b,x)=(w_b-x)/\bigl(w_b^2(x-x^+_y)(x-x^-_y)\bigr)$ has the residue
$(w_b-x^+_y)/\bigl(w_b^2(x^+_y-x^-_y)\bigr)=(1-y)(1+y)/\bigl(y^2(2y-1)\bigr)$ at $x=x^{+}_y$.

\smallskip\noindent\emph{(2) Factors involving another tail variable $w$.}\  The factors that contain $w$ together with $w_b$ or $x$ (evaluated at $x=x_y^+$) are: the factor $F(w_b,w)$ or $F(w,w_b)$; the factor $F(w,x^+_y)$; and one factor $(1-w_bx^{+}_yw)$ from each determinant $D_k$ and $D_a$ after applying Lemma~\ref{Prop10.2}. Both determinants contain the pair $w_b,x_y^+$, and $J(w_b,x_y^+)=J(u(y),u(1/y))=0$, so Lemma~\ref{Prop10.2} applies to both.
The claim shows that the factors joining $w$ to the removed pair contribute only an order sign. The reduced kernel can still depend on $w$.
With $u_1=w_b$, $u_2=x^+_y$ and $w=w_c$, the two $F$-factors are $F(w_b,w_c)F(w_c,x^+_y)=-F(u_1,w)F(u_2,w)$ when $b<c<a$, and $F(w_c,w_b)F(w_c,x^+_y)=F(u_1,w)F(u_2,w)$ when $c<b$.
Thus the surviving tail variables contribute the sign $(-1)^{a-1-b}$.

\smallskip\noindent\emph{(3) Factors related to each head variable $p$.}\  The factors that contain $p$ together with $w_b$ or $x$ are $f_p(w_b)$, $f_p(x)$ at $x=x^+_y$, and one wheel factor, which occurs in $D_k$ only:
\begin{equation}\label{eq:57}
 f_p(u(y))\,f_p(x^+_y)\,\bigl(1-u(y)x^+_y\,u(p)\bigr)=-\frac{(1-p-y)\,h(y,p)}{y}.
\end{equation}
To see this, compute the three factors, with $x^+_y=-(1-y)/y^2$:
\begin{gather*}
 f_p(u(y))=\mathfrak{b}(p,y)=\frac{(p-y)(1-p-y)}{(1-py)\,h(p,y)},\qquad f_p(x^+_y)=\frac{(1-py)\,h(y,p)}{(y-p)\,s(y,p)},\\
 1-u(y)x^+_y\,u(p)=\frac{y+(1-y)^2u(p)}{y}=\frac{h(p,y)\,s(y,p)}{y}.
\end{gather*}

There is only one factor for a head generated by applying Lemma~\ref{Prop10.2}, because $u(p)$ is an argument of $D_k$ but not of the tail determinant $D_a$.
The $\ell$ heads give $(-1)^\ell\,C_{\mathbf H}(y)/y^\ell$.

Combining these factors gives the sign $(-1)^{\ell+a-1-b}=(-1)^{k-1-b}$ and the power $y^{-2-\ell}$. The remaining factors form $\mathcal{K}_{\ell,a-2}$ in the surviving tail variables. This proves \eqref{eq:54}.

For the second root, note that the kernel depends on $y$ only through $u(y)=u(1-y)$, and that $x^+_{1-y}=x^-_y$.
\end{proof}

%% ------------------------------------------------------------------
\subsubsection{The head coefficient above the polynomial part}\label{sec:l133}

\begin{lem}\label{Lemma13.3} Let $k\ge2$, let $p_1,\dots,p_{k-1}$ be independent variables and let $r\ge k$ be an integer. With $\Lambda_i$, $\mathbf H_i$ and $\mathfrak{B}_{\mathbf H_i}$ as in Lemma~\ref{Lemma13.2h}, the ordinary expansion in $w$ at zero satisfies
\begin{multline}\label{eq:65}
 [w^r]\Bigl(\mathfrak{B}_{\mathbf H}\,D_k\bigl(u(p_1),\dots,u(p_{k-1}),w\bigr)\prod_{i=1}^{k-1}f_{p_i}(w)\Bigr)\\
 =(-1)^r\sum_{i=1}^{k-1}(-1)^{i-1}\,\frac{p_i^{\,2r-k}\,(1+p_i^3)}{(1-p_i)^{r}}\;\widehat D_{k-2}(p_1,\dots,\widehat{p_i},\dots,p_{k-1})\;\Lambda_i\;\mathfrak{B}_{\mathbf H_i}.
\end{multline}
Every factor after $p_i^{\,2r-k}$ is an ordinary power series in the variables $p$.
\end{lem}
\begin{proof}
 The function $G(w)$ in the bracket is the kernel $\mathcal{K}_{k-1,1}$ of \eqref{eq:43}, with $D_1=1$ and no factor $F$.
Work first in the rational function field $\mathbb Q(p_1,\dots,p_{k-1})(w)$. In the displayed product the numerator has degree at most $\theta_k+k-1$ in $w$ and the denominator has degree $k-1$. Its only possible finite poles are the distinct simple head poles $x^+_i=-(1-p_i)/p_i^2$. Thus
\[G(w)=\Pi(w)+ \sum_{i=1}^{k-1}\frac{\Res_{w=x^+_i}G(w)}{w-x^{+}_i}, \]
where $\Pi(w)$ is a polynomial of degree at most $\theta_k<k\le r$ and does not contribute to $w^r$.
Each head pole $x_i^+$ is large in the sense of Section~\ref{sec:cluster}, because $1/x^+_i=-p_i^2/(1-p_i)$ is a power series in $p_i$ without constant term.
Thus the ordinary expansion of $\rho/(w-x^+_i)$ in $w$ is $-\rho\sum_{h\ge0}w^h(x^+_i)^{-h-1}$, where each $(x^+_i)^{-h-1}$ is a power series in $p_i$. Consequently, each pole contributes $-(x^+_i)^{-r-1}$ times its residue to the coefficient of $w^r$.

Let us evaluate the residues of $G(w)$ at $w=x_i^+$. Apply \eqref{eq:53} with $\ell=k-1$, $a=1$ and empty $\mathbf W'$. Then the sign is $(-1)^{a+i-2}=(-1)^{i-1}$, the power of $p_i$ is $p_i^{\,a-\ell-4}=p_i^{\,-k-2}$, and $D_a=D_1=1$. So the residue of $G$ at $x^+_i$ is
\[
\Res_{w=x^+_i}G(w)=\rho_i=(-1)^{i-1}\,(1-p_i)(1+p_i^3)\,p_i^{\,-k-2}\ \Lambda_i\,\mathfrak{B}_{\mathbf H_i}\,D_{k-2}(u(\mathbf H_i)).
\]
Since $x^+_i=-(1-p_i)/p_i^2$, we have $-(x^+_i)^{-r-1}=(-1)^{r}\,p_i^{\,2r+2}/(1-p_i)^{r+1}$. Thus, the pole contributes $-(x^+_i)^{-r-1}\rho_i$ to the coefficient of $w^r$.
In this product the exponent of $p_i$ is $(2r+2)-(k+2)=2r-k$, and the exponent of $1-p_i$ is $1-(r+1)=-r$. This gives the $i$th term of \eqref{eq:65}.

Finally, $\Lambda_i$ is a polynomial, $\mathfrak{B}_{\mathbf H_i}$ is a product of factors $\mathfrak b$ with unit denominators, $\widehat D_{k-2}$ is a polynomial, and $(1-p_i)^{-r}$ is an ordinary series. Since $2r-k\ge0$, the coefficient identity therefore holds in the ordinary power series ring in the head variables.
\end{proof}

%% ------------------------------------------------------------------
\section{\texorpdfstring{The matrix $K_n$}{The matrix K(n)}}\label{sec:K}

%% ------------------------------------------------------------------
\subsection{Definition}\label{sec:kdef}

Fix $k\ge1$. For the construction of $K_n$ and the first matrix identity, we allow any $n\ge0$, using the same finite set $\mathcal{I}_{n,k}=\{\lambda\in\mathcal{ST}_k:\lambda_1\le n\}$ even when $n<k$. We suppress the dependence of $K_n$ on $k$. Recall that $\psi_\lambda=\Psi_\lambda/\widehat D_k$. For $\lambda,\mu\in\mathcal{I}_{n,k}$, put
\begin{equation}\label{eq:11}
 K_n(\lambda,\mu)=\bigl[\mathrm{GP}_\mu\bigr]\ R_k\,d_k^{-(n-1)}\,\psi_\lambda.
\end{equation}
Thus $K_n(\lambda,\mu)$ is the coefficient of $\mathrm{GP}_\mu$ in the $\mathrm{GP}$-expansion of $R_kd_k^{-(n-1)}\psi_\lambda$.

Recall that $\mathrm{GP}_\mu=\Phi_\mu/E_k$ by Section~\ref{sec:l31}. By Theorems~\ref{Theorem9.4} and~\ref{Theorem11.2}, respectively,
\[
 \sum_{\mu\ge\lambda}\mathrm{GP}_\mu=\mathrm{GP}_\lambda/d_k,
 \qquad \sum_{\mu\in\mathcal{ST}_k}T(\lambda,\mu)\psi_\mu=\psi_\lambda/d_k.
\]
Lemma~\ref{Lemma13.1} gives $R_kd_k^{-t}\psi_\lambda\in\Gamma_k$ for every integer $t$. The family $(\mathrm{GP}_\mu)_{\mu\in\mathcal{ST}_k}$ gives the unique coefficientwise finite expansion of Theorem~\ref{Prop9.2}, so the coefficients in \eqref{eq:11} are well defined.

\begin{ex}For $k=1$, $K_n(\lambda,\mu)=[z^{\mu-\lambda}]\,(1-2z)/(1-z)^{n+1}$ (see Section~\ref{sec:w1}).
For $k=2$ and $n=2$, with the states in the order $(0,0)$, $(1,0)$, $(2,0)$, $(2,1)$, the definition gives
\[
 K_2=\begin{pmatrix}1&1&0&0\\0&1&1&1\\0&0&1&1\\0&0&0&1\end{pmatrix}.
\]
\end{ex}

For $1\le k\le n$ ,we verify the three identities in \eqref{eq:12} for $K_n$. Section~\ref{sec:t41} proves $TK_n=K_nZ$, Section~\ref{sec:upper} proves $\mathbf b(Q)=K_n\mathbf c(Q)$, and Section~\ref{sec:lower} proves $\boldsymbol\alpha(P)=\boldsymbol\rho(P)K_n$.

%% ------------------------------------------------------------------
\subsection{First-part support}\label{sec:l143}

\begin{lem}\label{Lemma14.3} Let $k\ge1$, let $t$ be any integer, and let $\lambda,\mu\in\mathcal{ST}_k$. Then
\begin{equation}\label{eq:55s}
 \bigl[\mathrm{GP}^{k}_\mu\bigr]\,R_k\,d_k^{-t}\,\psi_\lambda=0\qquad\text{if } \mu_1<\lambda_1 .
\end{equation}
\end{lem}

\begin{proof}
Write $A=R_kd_k^{-t}\psi_\lambda$, $c_\mu=[\mathrm{GP}_\mu^k]A$, and $m=\lambda_1$. By Lemma~\ref{Lemma13.1}, $A\in\Gamma_k$. We may assume $m>0$. Fix the chamber $z_1>\cdots>z_k$ of Lemma~\ref{Lemma8.1} and let $\mathcal B_m$ consist of all exponent vectors whose coordinates are less than $m$. Since
\[E_kA=(R_k/\widehat D_k)d_k^{-t}\Omega_\lambda,\]
each summand contains a factor $z_i^m$ from its first active position. The only nonunit denominator factors arise from the $e$-factors joining inactive variables. All other factors are polynomials or ordinary power series. Hence no additional factor contributes a negative power of $z_i$, and every monomial of $E_kA$ has some exponent at least $m$.

Consider $\Phi_\nu$ with $\nu_1\ge m$. By definition, $\Phi_\nu$ is $\frac1{(k-\ell)!}$ times the signed sum, over all assignments of the variables to the positions, of
\[
 v_1^{\nu_1}\cdots v_\ell^{\nu_\ell}\ \prod_{\substack{1\le i\le \ell\\ i<j\le k}}(1-v_j)\ \prod_{\ell<i<j\le k}e(v_i,v_j),
\]
where $v_j$ denotes the variable placed in position $j$, and $\ell=\operatorname{len}(\nu)\ge1$.
The only factor involving $v_1$ is $v_1^{\nu_1}$. Every monomial in the summand therefore has $v_1$-exponent $\nu_1\ge m$. The same support conclusion holds for $\Phi_\nu$: its coefficients vanish throughout $\mathcal B_m$.

We prove \eqref{eq:55s} by induction on $k$. For $k=1$, $\mathrm{GP}_{(j)}^1=z^j$ and $A$ is $z^m$ times an ordinary power series, so $c_{(j)}=0$ for $j<m$.
Let $k\ge2$. Set two variables equal to zero in $A=\sum_\mu c_\mu\mathrm{GP}_\mu^k$. By Lemma~\ref{Lemma9.1}, this gives
\[A(0,0,\mathbf Z)=\sum_{\operatorname{len}(\mu)\le k-2}c_\mu\mathrm{GP}_\mu^{k-2}(\mathbf Z).\]
By stability in Lemma~\ref{Lemma13.1}, the left side is zero if $\operatorname{len}(\lambda)>k-2$, and otherwise equals $R_{k-2}d_{k-2}^{-t}\psi_\lambda$ in the remaining variables. In the first case all surviving coefficients vanish by uniqueness. In the second case induction gives $c_\mu=0$ when $\mu_1<m$. When $k=2$, only the first case occurs, since $m>0$.

It remains to prove \eqref{eq:55s} for states of length $k-1$ or $k$.

Put
\[
 C=E_kA-\sum_{\operatorname{len}(\mu)\le k-2}[\mathrm{GP}_\mu]A\ \cdot\Phi_\mu .
\]
By Theorem~\ref{Prop9.2}(c), $C=\sum_{\alpha_1>\cdots>\alpha_k\ge0} c_\alpha\Phi_\alpha$ is an ordinary alternating series. In the subtraction defining $C$, each nonzero term has $\mu_1\ge m$ by the preceding argument. Both $E_kA$ and every such $\Phi_\mu$ vanish coefficientwise throughout $\mathcal B_m$. The same holds for $C$, since Lemma~\ref{Lemma8.1} ensures coefficientwise finiteness after multiplication by $E_k$.

Fix an integer $0\le M<m$. By Theorem~\ref{Prop9.2}(d), the part of $C$ with largest exponent $M$ is precisely the sum of $c_\alpha\Phi_\alpha$ over states $\alpha$ of length $k-1$ or $k$ with $\alpha_1=M$. All its monomials lie in $\mathcal B_m$, so this finite sum is zero. Linear independence in the same theorem gives $c_\alpha=0$ for each such $\alpha$. This proves \eqref{eq:55s}.
\end{proof}

%% ------------------------------------------------------------------
\subsection{The intertwining identity}\label{sec:t41}

\begin{thm}\label{thm:identity1} Fix $k\ge1$ and $n\ge0$. Then
\begin{equation}\label{eq:identity1}
T\,K_n=K_n\,Z
\end{equation}
 on $\mathcal{I}_{n,k}$. More precisely, the $(\lambda,\mu)$-entries on both sides are $[\mathrm{GP}^{k}_\mu]\,R_k\,d_k^{-n}\,\psi_\lambda$.
\end{thm}

\begin{proof}

Fix $\lambda,\mu\in \mathcal{I}_{n,k}$. By Theorem~\ref{Theorem11.2}, $\sum_{\nu\in\mathcal{ST}_k}T(\lambda,\nu)\,\Psi_\nu=\Psi_\lambda/d_k$. Dividing by $\widehat D_k$ gives
\[
 \sum_{\nu\in\mathcal{ST}_k}T(\lambda,\nu)\,\psi_\nu=\frac{\psi_\lambda}{d_k}.
\]
Multiplying by $R_k\,d_k^{-(n-1)}$, we have \[\sum_{\nu\in\mathcal{ST}_k}T(\lambda,\nu)\ R_k\,d_k^{-(n-1)}\psi_\nu=R_k\,d_k^{-n}\,\psi_\lambda.\] Every term of the sum lies in $\Gamma_k$.

The $\nu$-summand has valuation at least $|\nu|$. By Theorem~\ref{Prop9.2}(b), only the finitely many states with $|\nu|\le|\mu|$ can contribute to $[\mathrm{GP}_\mu]$. We may therefore extract this coefficient term by term.

If $\nu_1>n$, then $\mu_1\le n<\nu_1$ and Lemma~\ref{Lemma14.3} gives $[\mathrm{GP}_\mu]R_kd_k^{-(n-1)}\psi_\nu=0$. For $\nu\in\mathcal{I}_{n,k}$, this coefficient equals $K_n(\nu,\mu)$ by \eqref{eq:11}. Hence
\begin{equation}\label{eq:indentity1b}
[\mathrm{GP}_\mu]\,R_k\,d_k^{-n}\,\psi_\lambda=\sum_{\nu\in \mathcal{I}_{n,k}}T(\lambda,\nu)\,K_n(\nu,\mu),
\end{equation}
 the $(\lambda,\mu)$-entry of $T\,K_n$.

Next, we apply \eqref{eq:divd} to $A=R_k\,d_k^{-(n-1)}\psi_\lambda$, whose coefficients are $[\mathrm{GP}_\nu]A=K_n(\lambda,\nu)$ for $\nu\in \mathcal{I}_{n,k}$, and obtain
\[[\mathrm{GP}_\mu]\,R_k\,d_k^{-n}\psi_\lambda=\sum_{\nu\le\mu}[\mathrm{GP}_\nu]A.\] If $\mu\in \mathcal{I}_{n,k}$, every $\nu\le\mu$ is in $\mathcal{I}_{n,k}$, so this is $\sum_{\nu\in \mathcal{I}_{n,k}}K_n(\lambda,\nu)Z(\nu,\mu)$. Thus
\begin{equation}\label{eq:indentity1c}
[\mathrm{GP}_\mu]\,R_k\,d_k^{-n}\psi_\lambda=\sum_{\nu\in \mathcal{I}_{n,k}}K_n(\lambda,\nu)Z(\nu,\mu).
\end{equation}
From \eqref{eq:indentity1b} and \eqref{eq:indentity1c}, we have \eqref{eq:identity1}.
\end{proof}

%% ------------------------------------------------------------------

\subsection{The case of width one}\label{sec:w1}

Assume $n\ge1$. We verify the three identities in \eqref{eq:12} directly when $k=1$. There is one variable $z$, and we identify the states with the integers $0,1,\ldots,n$.

Here $T(\lambda,\mu)=\mathbf 1_{\lambda\le\mu}$, so $T=Z$. Also $s=n$ and $\tau=(n)$. Since the defining alternants each contain one term and $\widehat D_1=1$, we have $\mathrm{GP}_{(j)}=\psi_{(j)}=z^j$. Substituting $R_1=\chi(z)=(1-2z)/(1-z)^2$ and $d_1=1-z$ into \eqref{eq:11} gives
\[
 K_n(\lambda,\mu)=[z^{\,\mu}]\ \chi(z)\,(1-z)^{-(n-1)}\,z^{\,\lambda}=[z^{\,\mu-\lambda}]\ \frac{1-2z}{(1-z)^{n+1}} .
\]

Both $K_n(\lambda,\mu)$ and $Z(\lambda,\mu)$ depend only on $\mu-\lambda$ and vanish for $\mu<\lambda$. Let $S(\lambda,\mu)=\mathbf1_{\mu=\lambda+1}$. Since $S^{n+1}=0$,
\[
 Z=\sum_{d=0}^n S^d,\qquad K_n=\sum_{d=0}^n\kappa_dS^d,\qquad
 \kappa_d=[z^d]\frac{1-2z}{(1-z)^{n+1}}.
\]
These polynomials in $S$ commute. Since $T=Z$, this proves $TK_n=K_nZ$.

It remains to verify the two boundary identities in \eqref{eq:12}.
\begin{prop}\label{Propex}
For $k=1$, $\boldsymbol{\alpha}(P)=\boldsymbol{\rho}(P)K_n$ and $\mathbf{b}(Q)=K_n\,\mathbf{c}(Q)$.
\end{prop}

\begin{proof}
For $N\ge0$ and $\mu\ge0$ put
\[
 \gamma_N(\mu)=[z^\mu]\ \frac{1-2z}{(1-z)^{N+1}(1-Pz)} .
\]

For every ordinary series $F$, $[z^\mu](F/(1-z))=\sum_{\lambda=0}^\mu[z^\lambda]F$. Therefore, for $N\ge1$,
\[\gamma_N(\mu)=\sum_{\lambda=0}^\mu\gamma_{N-1}(\lambda).\]

Multiplying the series defining $\gamma_N$ by $1-Pz$ and extracting $[z^N]$ gives, for $N\ge1$,
\begin{equation}\label{eq:w1contact}
 \gamma_N(N)-P\,\gamma_N(N-1)=[z^N]\ \frac{1-2z}{(1-z)^{N+1}}=\binom{2N}{N}-2\binom{2N-1}{N-1}=0 .
\end{equation}
Here $[z^m](1-z)^{-N-1}=\binom{N+m}{m}$ and $\binom{2N}{N}=2\binom{2N-1}{N-1}$.

We prove by induction on $N$ that for $0\le\mu\le N\le n$,
\begin{equation}\label{eq:Propex1}
\boldsymbol{\alpha}_N(P)(\mu)=\gamma_N(\mu).
\end{equation}

At $N=0$, $\boldsymbol\alpha_0(P)(0)=\gamma_0(0)=1$. Suppose $N\ge1$, and suppress the argument $P$ in $\boldsymbol\alpha$ temporarily. If $\mu<N$, the indicator in \eqref{eq:9} is one and the exponent of $P$ is zero. Hence
\[\boldsymbol\alpha_N(\mu)=\sum_{\lambda=0}^\mu\boldsymbol\alpha_{N-1}(\lambda)=\sum_{\lambda=0}^\mu\gamma_{N-1}(\lambda)=\gamma_N(\mu),\]
where induction applies because $\lambda\le\mu<N$.

If $\mu=N$, the exponent of $P$ in \eqref{eq:9} equals one. The term indexed by $\lambda=N$ vanishes since $\boldsymbol\alpha_{N-1}$ is supported on $0,\ldots,N-1$. Thus
\[\boldsymbol\alpha_N(N)=P\sum_{\lambda=0}^{N-1}\gamma_{N-1}(\lambda)=P \cdot \gamma_N(N-1)=\gamma_N(N),\]
where the last equality follows from \eqref{eq:w1contact}. This proves \eqref{eq:Propex1}.

We first establish the lower boundary identity
\begin{equation}\label{eq:Propex2}
\boldsymbol{\alpha}(P)=\boldsymbol{\rho}(P)\,K_n.
\end{equation}
For $k=1$ every state has length at most $1$, so $\boldsymbol{\rho}(P)(\lambda)=P^{\,\lambda}$. For $0\le \mu\le n$,
\begin{align*}
 (\boldsymbol{\rho}(P) K_n)(\mu)&=\sum_{\lambda\le \mu}P^{\,\lambda}\,[z^{\,\mu-\lambda}]\frac{1-2z}{(1-z)^{n+1}}=[z^\mu]\ \Bigl(\sum_{\lambda\ge0}P^{\,\lambda}z^{\,\lambda}\Bigr)\frac{1-2z}{(1-z)^{n+1}}\\
 &=[z^\mu]\frac{1-2z}{(1-z)^{n+1}(1-Pz)}=\gamma_n(\mu).
\end{align*}
Taking $N=n$ in \eqref{eq:Propex1} now proves \eqref{eq:Propex2}.

The column $\boldsymbol\beta_{n+1-j}(Q)$ is obtained by reversing the entries of the row $\boldsymbol\alpha_j(Q)$ and transposing. More precisely, for $0\le j,\mu\le n$,
\begin{equation}\label{eq:Propex3}
 \boldsymbol{\beta}_{n+1-j}(Q)(n-\mu)=\boldsymbol{\alpha}_j(Q)(\mu).
\end{equation}
We prove \eqref{eq:Propex3} by induction on $j$. For $j=0$, $\boldsymbol\beta_{n+1}(Q)=\mathbf e_\tau^\top$ with $\tau=(n)$ and $\boldsymbol\alpha_0(Q)=\mathbf e_0$. Both entries in \eqref{eq:Propex3} equal $\mathbf1_{\mu=0}$.

For $1\le j\le n$, assume \eqref{eq:Propex3} at $j-1$. Applying \eqref{eq:10} at index $n+1-j$ and state $n-\mu$, with $T=Z$, gives
\begin{align*}
 \boldsymbol{\beta}_{n+1-j}(Q)(n-\mu)&=\mathbf 1_{n-\mu\ge n-j}\ Q^{\mathbf 1_{n-\mu=n-j}}\sum_{\mu'\ge n-\mu}\boldsymbol{\beta}_{n+2-j}(Q)(\mu')\\
 &=\mathbf 1_{\mu\le j}\ Q^{\mathbf 1_{\mu=j}}\sum_{\lambda\le \mu}\boldsymbol{\beta}_{n+1-(j-1)}(Q)(n-\lambda)\\
 &=\mathbf 1_{\mu\le j}\ Q^{\mathbf 1_{\mu=j}}\sum_{\lambda\le \mu}\boldsymbol{\alpha}_{j-1}(Q)(\lambda)=\boldsymbol{\alpha}_j(Q)(\mu).
\end{align*}
The second equality substitutes $\mu'=n-\lambda$, and the third uses the induction hypothesis. The last equality is \eqref{eq:9} with $P=Q$.

Since $\mathbf b(Q)=T^0\boldsymbol\beta_1(Q)=\boldsymbol\beta_1(Q)$, setting $j=n$ in \eqref{eq:Propex3} gives
\begin{equation}\label{eq:Propex4}
 \mathbf b(Q)(\lambda)=\boldsymbol\beta_1(Q)(\lambda)=\boldsymbol\alpha_n(Q)(n-\lambda).
\end{equation}

For the upper boundary identity, use the two symmetries below.
\begin{itemize}
\item $\mathbf{c}(Q)(\mu)=Q^{n-\mu}=\boldsymbol{\rho}(Q)(n-\mu)$.
\item $K_n(\lambda,\mu)=K_n(n-\mu,\,n-\lambda)$, because $K_n(\lambda,\mu)$ depends only on $\mu-\lambda$.
\end{itemize}
Therefore, substituting $\lambda'=n-\mu$ in the sum,
\begin{align*}
 (K_n\mathbf{c}(Q))(\lambda)&=\sum_{\mu}K_n(\lambda,\mu)\,\mathbf{c}(Q)(\mu)=\sum_{\mu}K_n(n-\mu,\,n-\lambda)\,\boldsymbol{\rho}(Q)(n-\mu)\\
 &=\sum_{\lambda'}\boldsymbol{\rho}(Q)(\lambda')\,K_n(\lambda',\,n-\lambda)=\bigl(\boldsymbol{\rho}(Q)K_n\bigr)(n-\lambda).
\end{align*}
By \eqref{eq:Propex2} with $P=Q$, this equals $\boldsymbol\alpha_n(Q)(n-\lambda)$. By \eqref{eq:Propex4}, the latter is $\mathbf b(Q)(\lambda)$. Thus $K_n\mathbf c(Q)=\mathbf b(Q)$.
\end{proof}

%% ------------------------------------------------------------------
\section{The upper boundary identity}\label{sec:upper}

The goal of this section is to prove $\mathbf b(Q)=K_n\mathbf c(Q)$. Throughout this section assume $n\ge k\ge2$. Proposition~\ref{Propex} proves the upper boundary identity for $k=1$.

%% ------------------------------------------------------------------
\subsection{The sparse ending identity}\label{sec:id13}

Write $\tau=\tau^{(n,k)}$ and $s=n-k+1$. For $0\le j\le s$, let $\tau^{[j]}=(n,n-1,\dots,n-k+2,\,j)$. Thus $\tau^{[s]}=\tau$, and $\tau^{[0]}$ has $k-1$ positive parts.

\begin{prop}\label{Identity(13).} For every $A=\sum_{\lambda}a_\lambda\,\mathrm{GP}_\lambda$ in $\Gamma_k$,
\begin{equation}\label{eq:13}
 \sum_{\lambda\in \mathcal{I}_{n,k}}Q^{\,s-\lambda_k}a_\lambda=\bigl[\mathrm{GP}_\tau\bigr]\frac{A}{d_k}+(Q-1)\sum_{j=0}^{s-1}Q^{\,s-j-1}\bigl[\mathrm{GP}_{\tau^{[j]}}\bigr]\frac{A}{d_k}.
\end{equation}
\end{prop}

\begin{proof} By \eqref{eq:divd},
\[[\mathrm{GP}_{\tau^{[j]}}](A/d_k)=\sum_{\lambda\le\tau^{[j]}}a_\lambda.\]
The inequality $\lambda\le\tau^{[j]}$ requires $\lambda_i\le n-i+1$ for $i<k$ and $\lambda_k\le j$. The first set of bounds holds for every $\lambda\in\mathcal{I}_{n,k}$ by strictness of the positive parts and $n\ge k$. Thus $\lambda\le\tau^{[j]}$ is equivalent to $\lambda\in\mathcal{I}_{n,k}$ and $\lambda_k\le j$. In particular, $\lambda\le\tau^{[s]}=\tau$ is equivalent to $\lambda\in\mathcal{I}_{n,k}$.

For a fixed $\lambda\in\mathcal{I}_{n,k}$, the coefficient of $a_\lambda$ on the right side of \eqref{eq:13} is
\[
 1+(Q-1)\sum_{j=\lambda_k}^{s-1}Q^{s-j-1}=Q^{s-\lambda_k}.
\]
The sum telescopes after multiplication by $Q-1$. When $\lambda_k=s$ it is empty, and both sides equal one. This proves \eqref{eq:13}.
\end{proof}

Taking $A=R_k\,d_k^{-(n-1)}\psi_\lambda$ in \eqref{eq:13} expresses the $\lambda$-entry of $K_n\,\mathbf{c}(Q)$ in terms of the $s+1$ coefficients $[\mathrm{GP}_{\tau^{[j]}}]\,R_k\,d_k^{-n}\,\psi_\lambda$.
%% ------------------------------------------------------------------
\subsection{\texorpdfstring{The columns $V^Q_t$}{The columns V(t) with parameter Q}}\label{sec:V}

By \eqref{eq:10}, the marked cap columns $\boldsymbol\beta_j=\boldsymbol\beta_j(Q)$ have terminal value $\boldsymbol\beta_{n+1}=\mathbf e_\tau^\top$ and satisfy
\begin{equation}\label{eq:57c}
 \boldsymbol{\beta}_j(\lambda)=\mathbf 1_{\lambda_k\ge j-k}\;Q^{\mathbf 1_{\lambda_k=j-k}}\sum_{\mu\in \mathcal{I}_{n,k}}T(\lambda,\mu)\,\boldsymbol{\beta}_{j+1}(\mu)\qquad(n\ge j\ge k),
\end{equation}
and $\mathbf{b}(Q)=T^{k-1}\boldsymbol{\beta}_k$, $\mathbf{c}(Q)(\lambda)=Q^{\,s-\lambda_k}$.

For $\lambda\in\mathcal{ST}_k$ and $t\in\mathbb Z$, recall that $A^{k,t}_\lambda=R_k\,d_k^{-t}\,\psi_\lambda\in\Gamma_k$ by Lemma~\ref{Lemma13.1}. Define
\begin{equation}\label{eq:81}
 V^Q_t(\lambda)=[z_1^{\,n}z_2^{\,n-1}\cdots z_k^{\,s}]\ \Bigl(\frac{E_k\,A^{k,t}_\lambda}{J_k}\cdot\frac{1-z_k}{1-Qz_k}\Bigr).
\end{equation}

\begin{lem}\label{Lemma15.3} With $\tau^{[j]}=(n,n-1,\dots,n-k+2,\,j)$,
\begin{equation}\label{eq:82}
 V^Q_t(\lambda)=\bigl[\mathrm{GP}_{\tau^{[s]}}\bigr]A^{k,t}_\lambda+(Q-1)\sum_{j=0}^{s-1}Q^{\,s-j-1}\bigl[\mathrm{GP}_{\tau^{[j]}}\bigr]A^{k,t}_\lambda .
\end{equation}
\end{lem}

\begin{proof}
Write $A=A^{k,t}_\lambda$. First extract the coefficient in $z_1,\ldots,z_{k-1}$.
By Corollary~\ref{Corollary14.2}, the coefficient of $z_1^{\,n}z_2^{\,n-1}\cdots z_{k-1}^{\,n-k+2}$ in $E_kA/J_k$ is a series $\sum_{j\ge0}g_j\,z_k^{\,j}$ in $z_k$ without negative powers, and $g_j=[\mathrm{GP}_{\tau^{[j]}}]A$ for $0\le j\le s$.

We have \[\frac{1-z}{1-Qz}=(1-z)\sum_{h\ge0}Q^hz^h=1+(Q-1)\sum_{h\ge1}Q^{h-1}z^h.\]
Thus, the coefficient of $z_k^{\,s}$ in the product of the two series $\sum_{j\ge0}g_j\,z_k^{\,j}$ and $\frac{1-z_k}{1-Qz_k}$ is $g_s+(Q-1)\sum_{h=1}^{s}Q^{h-1}g_{s-h}$.
By definition, this is $V^Q_t(\lambda)$. Reindexing the sum by $j=s-h$ gives \eqref{eq:82}.
\end{proof}

\begin{lem}\label{Lemma15.4} On $\mathcal{I}_{n,k}$, for every integer $t$,
\begin{equation}\label{eq:60}
 V^Q_n=K_n\,\mathbf{c}(Q) \quad \text{and} \quad T\,V^Q_t=V^Q_{t+1}.
\end{equation}
\end{lem}
\begin{proof}
 Fix $\lambda\in \mathcal{I}_{n,k}$ and apply the identity \eqref{eq:13} to the series $A=A^{k,n-1}_\lambda=R_k\,d_k^{-(n-1)}\psi_\lambda$.
The coefficients of $A$ are now $a_\mu=K_n(\lambda,\mu)$ for $\mu\in \mathcal{I}_{n,k}$. Thus, the left side of \eqref{eq:13} is $\sum_{\mu\in \mathcal{I}_{n,k}}Q^{\,s-\mu_k}K_n(\lambda,\mu)=(K_n\mathbf{c}(Q))(\lambda)$.
We have $A/d_k=A^{k,n}_\lambda$. Thus, the right side of \eqref{eq:13} is $[\mathrm{GP}_\tau]A^{k,n}_\lambda+(Q-1)\sum_{j=0}^{s-1}Q^{\,s-j-1}[\mathrm{GP}_{\tau^{[j]}}]A^{k,n}_\lambda$. Since $\tau=\tau^{[s]}$, this is $V^Q_n(\lambda)$ by \eqref{eq:82}.

For the second identity, fix $\lambda\in\mathcal{I}_{n,k}$.
Dividing \eqref{eq:Psi} (Theorem~\ref{Theorem11.2}) by $\widehat D_k$ and multiplying by $R_k\,d_k^{-t}$, we obtain
\[
 \sum_{\mu\in\mathcal{ST}_k}T(\lambda,\mu)\,A^{k,t}_\mu=R_k\,d_k^{-t-1}\psi_\lambda=A^{k,t+1}_\lambda .
\]
For each $0\le j\le s$, extract $[\mathrm{GP}_{\tau^{[j]}}]$ term by term, as in the proof of Theorem~\ref{thm:identity1}. Indeed, $A^{k,t}_\mu$ has valuation at least $|\mu|$, so only the finitely many $\mu$ with $|\mu|\le|\tau^{[j]}|$ can contribute by Theorem~\ref{Prop9.2}(b).
If $\mu_1>n$, Lemma~\ref{Lemma14.3} gives $[\mathrm{GP}_{\tau^{[j]}}]A_\mu^{k,t}=0$, since $(\tau^{[j]})_1\le n$. The remaining $\mu$ are in $\mathcal{I}_{n,k}$. Thus \[[\mathrm{GP}_{\tau^{[j]}}]A^{k,t+1}_\lambda=\sum_{\mu\in \mathcal{I}_{n,k}}T(\lambda,\mu)\,[\mathrm{GP}_{\tau^{[j]}}]A^{k,t}_\mu.\]

Multiply the equation for $j=s$ by $1$ and the equation for $j<s$ by $(Q-1)Q^{\,s-j-1}$, and add. By \eqref{eq:82} the result is $V^Q_{t+1}(\lambda)=\sum_{\mu\in \mathcal{I}_{n,k}}T(\lambda,\mu)\,V^Q_t(\mu)$.
Hence $T\,V^Q_t=V^Q_{t+1}$.
\end{proof}

Since $n-s=k-1$, Lemma~\ref{Lemma15.4} gives $V_n^Q=T^{k-1}V_s^Q$. To obtain $K_n\mathbf c(Q)=T^{k-1}\boldsymbol\beta_k=\mathbf b(Q)$, it suffices to prove
\begin{equation}\label{eq:VsBk}
 V^Q_s(\lambda)=\boldsymbol{\beta}_k(\lambda)\qquad\text{for all }\lambda\in \mathcal{I}_{n,k}.
\end{equation}
Lemma~\ref{Prop15.13} in Section~\ref{sec:cap2} will prove \eqref{eq:VsBk}.

%% ------------------------------------------------------------------
\subsection{The full sector}\label{sec:ord}

Recall from Section~\ref{sec:p141} that a state $\lambda$ lies in the full sector if it has length $k-1$ or $k$, equivalently if $\lambda_1>\cdots>\lambda_k\ge0$. In this sector $\Omega_\lambda=\Alt_k[\mathbf z^\lambda\mathcal H_k]$ is a polynomial, with $\mathcal H_k=\prod_{i<j}h(z_j,z_i)$. When the length is $k-1$, the single tail variable contributes $\widehat D_1=E_1=1$. In the same $k$ variables we have $\mathcal H_{k-1}=\mathcal H_k$, since $i<j\le k$ implies $i\le k-1$.
For an arbitrary integer vector $\mathbf{c}=(c_1,\dots,c_k)$ define
\begin{equation}\label{eq:84}
 \widetilde V^Q_t(\mathbf c)=(-1)^{\binom k2}\,[z_1^{\,n-c_1}\cdots z_k^{\,n-c_k}]\ \widehat D_k(\mathbf{z})\prod_{i=1}^{k}\frac{1-2z_i}{(1-z_i)^{\,t+k}(1-Qz_i)}\prod_{i<j}\mathfrak{b}(z_i,z_j).
\end{equation}

\begin{lem}\label{Lemma15.5} If $\lambda$ is in the full sector, then $V^Q_t(\lambda)=\widetilde V^Q_t(\lambda)$ for every integer $t$.
More generally, if $A\in\Gamma_k$ and $E_kA=(R_k/\widehat D_k)\,d_k^{-t}\,\Alt_k[\mathbf{z}^\mathbf{c}\mathcal{H}_k]$ for an integer vector $\mathbf{c}$, then the right side of \eqref{eq:81}, with $A$ in place of $A^{k,t}_\lambda$, equals $\widetilde V^Q_t(\mathbf c)$. Equivalently,
\begin{equation}\label{eq:81b}
 \widetilde V^Q_t(\mathbf{c})=[z_1^{\,n}z_2^{\,n-1}\cdots z_k^{\,s}]\ \left(\frac{E_k\,A}{J_k}\cdot\frac{1-z_k}{1-Qz_k}\right).
\end{equation}
\end{lem}

\begin{proof}
Let $F=E_kA$. We first check that $F$ is an ordinary alternating series, even when some $c_i$ are negative. Put $M=\max(0,-c_1,\ldots,-c_k)$ and $L=(z_1\cdots z_k)^M$. Then $L\Alt_k[\mathbf z^{\mathbf c}\mathcal H_k]$ is a polynomial. The factor $(R_k/\widehat D_k)d_k^{-t}$ is ordinary, so $G=LF$ is ordinary as well.
Since $E_k=\Delta_k/S_k$, we have $S_kG=L\Delta_kA$ in the ordinary power series ring. Each $z_i$ is prime in this ring and does not divide $S_k$, whose specialization at $z_i=0$ is nonzero. It follows that $z_i^M$ divides $G$ for every $i$. These primes are pairwise nonassociate, so $L$ divides $G$. Thus $F$ is ordinary. It is alternating because $E_k$ is alternating and $A$ is symmetric.
For a full-sector state $\lambda$, the required factorization follows from $E_k\psi_\lambda=\Omega_\lambda/\widehat D_k$ and $\Omega_\lambda=\Alt_k[\mathbf z^\lambda\mathcal H_k]$.
Write $\mathfrak m=z_1^n\cdots z_k^n$. The right side $V$ of \eqref{eq:81b} equals $[\mathfrak m](F\mathcal W)$, where
\[
 \mathcal{W}=\prod_{i=1}^{k}\zeta_i^{\,i-1}\cdot\frac{1}{1+\theta\,\zeta_k},\qquad \zeta_i=\frac{z_i}{1-z_i},\quad \theta=1-Q.
\]
Indeed, the target in \eqref{eq:81b} is $\mathfrak m/\prod_i z_i^{i-1}$. Moving this monomial factor into the series, using $J_k=\prod_i(1-z_i)^{i-1}$ and $(1-z_k)/(1-Qz_k)=(1+\theta\zeta_k)^{-1}$, yields the displayed weight. The weight $\mathcal W$ is ordinary, and the target $\mathfrak m$ is symmetric.

\begin{clm}
$[\mathfrak m]\,(F\,\mathcal{W})=\frac1{k!}\,[\mathfrak m]\,\bigl(F\cdot\Alt_k\mathcal{W}\bigr)$.
\end{clm}
\begin{proof}[Proof of claim]
Since $\mathfrak m$ is symmetric, $[\mathfrak m]\sigma(G)=[\mathfrak m]G$ for every ordinary series $G$ and every permutation $\sigma$. Alternation of $F$ then gives
\[
 [\mathfrak m]\bigl(F\operatorname{sgn}(\sigma)\sigma(\mathcal W)\bigr)=[\mathfrak m]\sigma(F\mathcal W)=[\mathfrak m](F\mathcal W).
\]
Sum over all permutations and divide by $k!$.
\end{proof}

Write $\mathcal W=\prod_i g_i(\zeta_i)$, with $g_i(u)=u^{i-1}$ for $i<k$ and $g_k(u)=u^{k-1}/(1+\theta u)$. Its alternation is the determinant $\det[g_i(\zeta_j)]_{i,j=1}^k$, which we evaluate by column scaling and row operations.
\begin{itemize}
\item Multiply column $j$ by $1+\theta\zeta_j$ for every $j$. The determinant is multiplied by $\prod_j(1+\theta\zeta_j)$. Entry $(i,j)$ becomes $\zeta_j^{i-1}+\theta\zeta_j^i$ for $i<k$, and the last row has entries $\zeta_j^{k-1}$.
\item For $i=k-1,k-2,\ldots,1$, subtract $\theta$ times the current row $i+1$ from row $i$. Entry $(i,j)$ is now $\zeta_j^{i-1}$.
\item The result is the Vandermonde determinant $\det[\zeta_j^{\,i-1}]=\prod_{i<j}(\zeta_j-\zeta_i)$.
\end{itemize}
Thus, $\Alt_k\mathcal{W}=\prod_{i<j}(\zeta_j-\zeta_i)\big/\prod_i(1+\theta \zeta_i)$. To return to the variables $z_i$, use $\zeta_j-\zeta_i=(z_j-z_i)/\bigl((1-z_i)(1-z_j)\bigr)$ and $1/(1+\theta \zeta_i)=(1-z_i)/(1-Qz_i)$.
In the product over the pairs each factor $1-z_i$ occurs $k-1$ times, and $\prod_{i<j}(z_j-z_i)=(-1)^{\binom k2}\Delta_k$. Hence
\begin{equation}\label{eq:81c}
 \Alt_k\mathcal{W}=\frac{\prod_{i<j}(\zeta_j-\zeta_i)}{\prod_i(1+\theta \zeta_i)}=(-1)^{\binom k2}\,\frac{\Delta_k}{d_k^{\,k-1}}\prod_{i}\frac{1-z_i}{1-Qz_i}.
\end{equation}

 By the claim, \[ V=\frac1{k!}\,[\mathfrak m]\,(F\cdot\Alt_k\mathcal{W})\] with $\mathfrak m=z_1^n\cdots z_k^n$, and by hypothesis $F=(R_k/\widehat D_k)\,d_k^{-t}\,\Alt_k[\mathbf z^{\mathbf c}\mathcal{H}_k]$.
Put \[S=(R_k/\widehat D_k)\,d_k^{-t}\,\Alt_k\mathcal{W}.\] By \eqref{eq:81c}, $S$ is an ordinary series, and it is alternating, because $\Delta_k$ is alternating and the other factors are symmetric. Then $F\cdot\Alt_k\mathcal{W}=S\cdot\Alt_k[\mathbf z^{\mathbf c}\mathcal{H}_k]$.

The series $S$ is alternating, so $\operatorname{sgn}(\sigma)S\sigma(\mathbf z^{\mathbf c}\mathcal H_k)=\sigma(S\mathbf z^{\mathbf c}\mathcal H_k)$. The product $LS\mathbf z^{\mathbf c}\mathcal H_k$ is ordinary, and both $L$ and $L\,\mathfrak m$ are symmetric monomials. Thus
\[
 [\mathfrak m]\sigma(S\mathbf z^{\mathbf c}\mathcal H_k)=[L\,\mathfrak m]\sigma(LS\mathbf z^{\mathbf c}\mathcal H_k)=[\mathfrak m](S\mathbf z^{\mathbf c}\mathcal H_k).
\]
Summing over $\sigma$ cancels the factor $1/k!$. Hence $V=[z_1^{n-c_1}\cdots z_k^{n-c_k}]S\mathcal H_k$.
By \eqref{eq:81c} and $d_k^{-(k-1)}\prod_i(1-z_i)=d_k^{-(k-2)}$, we have
\begin{align}\label{eq:81d}
V=(-1)^{\binom k2}\,[z_1^{\,n-c_1}\cdots z_k^{\,n-c_k}]\ \frac{\Delta_k\,\mathcal{H}_k}{d_k^{\,k-2}\prod_i(1-Qz_i)}\cdot\frac{R_k}{\widehat D_k}\,d_k^{-t}.
\end{align}
It remains to see that the series in this display is the series of \eqref{eq:84}. Recall the definitions
\begin{align*}
 d_k=\prod_i(1-z_i),\qquad &\Delta_k=\prod_{i<j}(z_i-z_j),\\
 \mathcal{H}_k=\prod_{i<j}h(z_j,z_i),\qquad &R_k=\widehat D_k^{\,2}\prod_i\chi(z_i)\prod_{i<j}\kappa(z_i,z_j).
\end{align*}
In particular $R_k/\widehat D_k=\widehat D_k\prod_i\chi(z_i)\prod_{i<j}\kappa(z_i,z_j)$. Group the factors in \eqref{eq:81d} as follows.
\begin{itemize}
\item \emph{The determinant $\widehat D_k$.} $R_k/\widehat D_k$ contributes one factor $\widehat D_k$.
\item \emph{Factors in a single variable $z=z_i$.} These come from $\chi(z)$, $d_k^{-(k-2)}$, $d_k^{-t}$ and $(1-Qz)^{-1}$. Their product is
\[
 \frac{1-2z}{(1-z)^{2}}\cdot\frac{1}{(1-z)^{k-2}}\cdot\frac{1}{(1-z)^{t}}\cdot\frac{1}{1-Qz}=\frac{1-2z}{(1-z)^{\,t+k}\,(1-Qz)}.
\]
\item \emph{Factors involving two variables $z_i,z_j$ with $i<j$.} The factors from $\Delta_k$, $\mathcal H_k$ and $R_k$ multiply to
\[(z_i-z_j)\,\kappa(z_i,z_j)\,h(z_j,z_i)=\mathfrak b(z_i,z_j)\] by the first identity in \eqref{eq:51}.
\end{itemize}
Thus
\[
 \frac{\Delta_k\,\mathcal{H}_k}{d_k^{\,k-2}\prod_i(1-Qz_i)}\cdot\frac{R_k}{\widehat D_k}\,d_k^{-t}
 =\widehat D_k(\mathbf z)\prod_{i=1}^{k}\frac{1-2z_i}{(1-z_i)^{\,t+k}(1-Qz_i)}\prod_{i<j}\mathfrak{b}(z_i,z_j).
\]
Substituting this product in \eqref{eq:81d} gives \eqref{eq:84}, proving the lemma.
\end{proof}

\begin{lem}\label{Lemma15.6} Let $1\le t\le s=n-k+1$, and let $\lambda\in\mathcal{I}_{n,k}$ be in the full sector with $\lambda_k=s-t$. Put $\eta_k=(0,\dots,0,1)$. Then
\begin{equation}\label{eq:85}
 V^Q_t(\lambda)=Q\,\widetilde V^Q_t(\lambda+\eta_k).
\end{equation}
\end{lem}

\begin{proof}
 Let $\mathcal F$ denote the series whose coefficient is taken in \eqref{eq:84}:
\begin{gather*}
 \mathcal F=\widehat D_k(\mathbf z)\prod_{i=1}^{k}\frac{1-2z_i}{(1-z_i)^{\,t+k}(1-Qz_i)}\prod_{i<j}\mathfrak{b}(z_i,z_j),
\end{gather*}
so that $\widetilde V^Q_t(\mathbf c)=(-1)^{\binom k2}\,[z_1^{\,n-c_1}\cdots z_k^{\,n-c_k}]\ \mathcal F$.
Put $r_0=n-\lambda_k=t+k-1\ge k$ and $\mathfrak m'=\prod_{i<k}z_i^{n-\lambda_i}$. By Lemma~\ref{Lemma15.5}, $V_t^Q(\lambda)=\widetilde V_t^Q(\lambda)$. The targets for $\lambda$ and $\lambda+\eta_k$ are $\mathfrak m'z_k^{r_0}$ and $\mathfrak m'z_k^{r_0-1}$, respectively. Formula \eqref{eq:84} applies to the shifted vector even if its last two entries coincide. Hence
\[
 V^Q_t(\lambda)-Q\,\widetilde V^Q_t(\lambda+\eta_k)=(-1)^{\binom k2}\Bigl([\mathfrak m'z_k^{\,r_0}]\,\mathcal F-Q\,[\mathfrak m'z_k^{\,r_0-1}]\,\mathcal F\Bigr)=(-1)^{\binom k2}\,[\mathfrak m'z_k^{\,r_0}]\ (1-Qz_k)\,\mathcal F.
\]

Multiplication by $1-Qz_k$ cancels the marking factor in the denominator. The resulting one-variable weight of $z_k$ is
\[
 \frac{1-2z_k}{(1-z_k)^{\,t+k}}=\frac{1-2z_k}{(1-z_k)^{\,r_0+1}} .
\]
This is the weight in Proposition~\ref{prop:changevariable} for extracting $[z_k^{r_0}]$.
Besides this weight, the variable $z_k$ enters $(1-Qz_k)\,\mathcal F$ only through $w=u(z_k)$, namely in
\[
 \widehat D_k(\mathbf z)=D_k\bigl(u(z_1),\dots,u(z_k)\bigr)\qquad\text{and}\qquad \mathfrak{b}(z_i,z_k)=f_{z_i}\bigl(u(z_k)\bigr)\quad(i<k).
\]
Thus, as a series in $z_k$ with the other variables as parameters,
\[
 (1-Qz_k)\,\mathcal F=\frac{1-2z_k}{(1-z_k)^{\,r_0+1}}\ G\bigl(u(z_k)\bigr),\qquad G(w)=\prod_{i<k}\frac{1-2z_i}{(1-z_i)^{\,t+k}(1-Qz_i)}\ \cdot\ \mathcal R(w),
\]
where
\[
 \mathcal R(w)=\mathfrak{B}_{\mathbf H}\,D_k\bigl(u(z_1),\dots,u(z_{k-1}),w\bigr)\prod_{i<k}f_{z_i}(w),\qquad \mathfrak{B}_{\mathbf H}=\prod_{i<j<k}\mathfrak{b}(z_i,z_j).
\]
The first product in $G(w)$ is independent of $w$. The function $G$ has an ordinary expansion in $w$ because $D_k$ is a polynomial and the denominator $1-z_i+z_i^2w$ of each $f_{z_i}(w)$ has constant coefficient $1-z_i$ in $w$, a unit in the remaining variables.
By the change of variable in Proposition~\ref{prop:changevariable}, with $v=z_k$ and $r=r_0$,
\[
 [z_k^{\,r_0}]\ (1-Qz_k)\,\mathcal F=[w^{r_0}]\ G(w)=\prod_{i<k}\frac{1-2z_i}{(1-z_i)^{\,t+k}(1-Qz_i)}\ \cdot\ [w^{r_0}]\ \mathcal R(w).
\]

By Lemma~\ref{Lemma13.3} with $r=r_0\ge k$, $[w^{r_0}]\mathcal R$ is a sum over $i<k$ of terms of the form $z_i^{\,2r_0-k}$ times an ordinary series.
The remaining weights $(1-2z_i)/((1-z_i)^{t+k}(1-Qz_i))$ are ordinary series. Since $2r_0-k\ge r_0=n-\lambda_k>n-\lambda_i$ for every $i<k$, the $i$th term cannot contribute to the coefficient of $\mathfrak m'$. This proves \eqref{eq:85}.
\end{proof}

\begin{lem} \label{Lemma15.7} Under the same hypotheses as in Lemma~\ref{Lemma15.6}, we have
\begin{equation}\label{eq:86}
 \widetilde V^Q_t(\lambda+\eta_k)=\sum_{\mu\in \mathcal{I}_{n,k},\ \mu_k>\lambda_k}T(\lambda,\mu)\,V^Q_{t-1}(\mu).
\end{equation}
\end{lem}
\begin{proof}
Put $\mathbf b=\lambda+\eta_k$. Only its last two entries can be equal. For each adjacent pair, $\mathcal H_k h(z_j,z_{j+1})$ contains the symmetric factor $h(z_{j+1},z_j)h(z_j,z_{j+1})$. Each outside index contributes two factors interchanged by $z_j\leftrightarrow z_{j+1}$, and the remaining factors are fixed. Thus the hypotheses of \eqref{eq:26} in Lemma~\ref{Lemma11.1} hold with $r=k$ and $A=\mathcal H_k$.
The set $Y(\mathbf{b})$ of that lemma consists of the $\mu$ with $\mu_1\ge \lambda_1$, $\lambda_i\le \mu_i\le \lambda_{i-1}$ for $1<i<k$, $\lambda_k+1\le \mu_k\le \lambda_{k-1}$ and $\mu_1>\dots>\mu_k$:
these are exactly the states $\mu\in\mathcal{ST}_k$ with $T(\lambda,\mu)=1$ and $\mu_k>\lambda_k$. All have length $k$, so $\Omega_\mu=\Alt_k[\mathbf{z}^\mu\mathcal{H}_k]$. Since $\Alt_k$ is linear,
\[
 \sum_{\mu\in Y(\mathbf{b})}\Omega_\mu=\Alt_k\Bigl[\mathcal{H}_k\,G_\mathbf{b}(\mathbf{z})\Bigr],\qquad G_\mathbf{b}(\mathbf{z})=\sum_{\mu\in Y(\mathbf{b})}z_1^{\mu_1}\cdots z_k^{\mu_k},
\]
where $G_\mathbf{b}$ is the monomial sum of Lemma~\ref{Lemma11.1}.
Now apply \eqref{eq:26} with $r=k$, $v_i=z_i$ and the function $\mathcal{H}_k$: inside the alternation, $G_{\mathbf b}$ may be replaced by $\prod_i\bigl(z_i^{b_i}/(1-z_i)\bigr)=\mathbf{z}^{\,\mathbf{b}}/d_k$.
Finally $d_k$ is symmetric, and $\Alt_k[\,f\,G\,]=f\,\Alt_k[\,G\,]$ for every symmetric $f$:
\[
 \sum_{\mu\in Y(\mathbf b)}\Omega_\mu=\Alt_k\Bigl[\mathcal{H}_k\,\frac{\mathbf{z}^{\,\mathbf{b}}}{d_k}\Bigr]=\frac{1}{d_k}\,\Alt_k\bigl[\mathbf{z}^{\,\mathbf{b}}\mathcal{H}_k\bigr].
\]

 Let
\[
 A=R_k\,d_k^{-(t-1)}\sum_{\mu\in Y(\mathbf{b})}\psi_\mu=\sum_{\mu\in Y(\mathbf b)}A^{k,t-1}_\mu .
\]
Each summand belongs to $\Gamma_k$ by Lemma~\ref{Lemma13.1} and has valuation at least $|\mu|$. The sum is therefore coefficientwise finite, and the symmetry and cancellation conditions pass to the sum degree by degree. We evaluate
\[
 \mathcal N=[z_1^{\,n}z_2^{\,n-1}\cdots z_k^{\,s}]\ \Bigl(\frac{E_k\,A}{J_k}\cdot\frac{1-z_k}{1-Qz_k}\Bigr),
\]
in two ways.

First, since $E_k\psi_\mu=\Omega_\mu/\widehat D_k$, the preceding alternant identity gives
\[
E_kA=\frac{R_k}{\widehat D_k}\,d_k^{-(t-1)}\sum_{\mu\in Y(\mathbf{b})}\Omega_\mu=\frac{R_k}{\widehat D_k}\,d_k^{-t}\,\Alt_k[\mathbf z^{\mathbf b}\mathcal{H}_k].
\]
Lemma~\ref{Lemma15.5} with $\mathbf c=\mathbf b$ now yields $\mathcal N=\widetilde V_t^Q(\lambda+\eta_k)$.

Second, the coefficient calculation in Lemma~\ref{Lemma15.3} applies to every $A\in\Gamma_k$, giving
\[\mathcal N=[\mathrm{GP}_{\tau^{[s]}}]A+(Q-1)\sum_{j=0}^{s-1}Q^{\,s-j-1}[\mathrm{GP}_{\tau^{[j]}}]A,\]
 a finite combination of $\mathrm{GP}$ coefficients of $A$.
These coefficients may be taken term by term in the sum over $\mu$ (Theorem~\ref{Prop9.2}(b)). For each $\mu$ the same combination of the coefficients of $A^{k,t-1}_\mu$ is $V^Q_{t-1}(\mu)$, by \eqref{eq:82}. Thus, $\mathcal N=\sum_{\mu\in Y(\mathbf b)}V^Q_{t-1}(\mu)$.

For $\mu\in Y(\mathbf b)$ we have $T(\lambda,\mu)=1$ and $\mu_k>\lambda_k$. If $\mu_1>n$, Lemma~\ref{Lemma14.3} gives $[\mathrm{GP}_{\tau^{[j]}}]A^{k,t-1}_\mu=0$ for every $j$, since $(\tau^{[j]})_1\le n$. Hence \eqref{eq:82} gives $V_{t-1}^Q(\mu)=0$.
The remaining $\mu$ lie in $\mathcal{I}_{n,k}$. Hence \[\widetilde V^Q_t(\lambda+\eta_k)=\sum_{\mu\in \mathcal{I}_{n,k},\ \mu_k>\lambda_k}T(\lambda,\mu)\,V^Q_{t-1}(\mu),\] which is \eqref{eq:86}. \end{proof}

Combining Lemmas~\ref{Lemma15.6} and~\ref{Lemma15.7} gives the boundary recurrence.
\begin{cor}\label{cor:floorrule} For $1\le t\le s$ and $\lambda\in \mathcal{I}_{n,k}$ of length $k-1$ or $k$ with $\lambda_k=s-t$, we have
\begin{equation}\label{eq:floorrule}
 V^Q_t(\lambda)=Q\sum_{\mu\in \mathcal{I}_{n,k},\ \mu_k>\lambda_k}T(\lambda,\mu)\,V^Q_{t-1}(\mu).
\end{equation}
\end{cor}

%% ------------------------------------------------------------------
\subsection{Short sources and the partial antisymmetrization}\label{sec:short}

\begin{lem} \label{Lemma15.8} Let $n\ge k\ge2$ and let $\lambda\in \mathcal{I}_{n,k}$ have length $\ell=\operatorname{len}(\lambda)\le k-2$. Set $a=k-\ell$, $s=n-k+1$, and $A_\lambda=A^{k,s}_\lambda=R_k\,d_k^{-s}\,\psi_\lambda$. Then
\begin{equation}\label{eq:87}
 c_j:=\bigl[\mathrm{GP}_{\tau^{[j]}}\bigr]A_\lambda=0\qquad\text{for }0\le j\le s .
\end{equation}
Consequently, $V^Q_s(\lambda)=0$, by \eqref{eq:82}.
\end{lem}

For the remainder of the proof of Lemma~\ref{Lemma15.8}, fix $\lambda$ as above and $0\le j\le s$. Write $\xi=z_k$. In a given term of the alternant for $\Omega_\lambda$, the variables in positions $1,\ldots,\ell$ are its \emph{heads}, and those in the last $a\ge2$ positions are its \emph{tails}. These roles depend on the term.
The variable $\xi$ is the \emph{spectator}. It stays last in the chamber order, and we extract its coefficient last. We call $z_1,\ldots,z_{k-1}$ the \emph{integrated variables}.

\medskip\noindent\textbf{Proof plan for Lemma~\ref{Lemma15.8}.}
Lemma~\ref{Lemma15.9} expresses $c_j$ as one coefficient in the fixed chamber. We then expand $E_kA_\lambda$ into rational summands and rewrite each contribution in the form \eqref{eq:Phi}. Lemma~\ref{Lemma15.10} evaluates a coefficient in one tail variable by residues. If the spectator belongs to the tail, Lemma~\ref{Lemma15.11} proves that the contribution vanishes. If it is a head, Lemma~\ref{Lemma15.12} gives the same conclusion. These two cases exhaust the summands.

\begin{lem}\label{Lemma15.9} Under the hypotheses of Lemma~\ref{Lemma15.8}, let $A_\lambda=R_kd_k^{-s}\psi_\lambda$ and $\xi=z_k$. In the chamber $z_1>\cdots>z_{k-1}>\xi$, for $0\le j\le s$,
\begin{equation}\label{eq:88}
 c_j=\frac{(-1)^{\binom{k-1}{2}}}{(k-1)!}[\xi^j][z_1^n\cdots z_{k-1}^n]
 \frac{\Delta_{k-1}(z_1,\ldots,z_{k-1})E_k A_\lambda}{\prod_{i<k}(1-z_i)^{k-2}(1-\xi)^{k-1}}.
\end{equation}
\end{lem}

\begin{proof}
Since $\tau^{[j]}$ is a full-sector vector, Corollary~\ref{Corollary14.2} gives $c_j=[\mathbf z^{\tau^{[j]}}]E_kA_\lambda/J_k$. Put $\mathfrak m=\xi^j\prod_{i<k}z_i^n$ and $\zeta(z)=z/(1-z)$, with $\zeta_i=\zeta(z_i)$. Moving $\prod_{i<k}z_i^{i-1}$ into the series and using $J_k=\prod_{i\le k}(1-z_i)^{i-1}$ yields
\begin{equation}\label{eq:88b}
 c_j=[\mathfrak m]\,U E_k A_\lambda,\qquad U=(1-\xi)^{-(k-1)}\prod_{i<k}\zeta_i^{i-1}.
\end{equation}

We show that this coefficient is invariant under exchanges of adjacent integrated variables with $\xi$ fixed last. The function $A_\lambda$ is rational and regular at the origin, since $\Psi_\lambda$ is a polynomial and $R_k/\widehat D_k$ and $d_k^{-s}$ have unit denominators. Only the factors $s(z_i,z_h)$ in the denominator of $E_k$ can produce a crossed pole in \eqref{eq:exchange}.
Let $v,z$ be adjacent integrated variables, with $v$ larger in the initial chamber, and let $\mathbf Z$ be the list of the remaining variables in their original order. At the possible pole $z=\bar v$ we have
\[
 \left.\frac{E_kA_\lambda}{e(v,z)}\right|_{z=\bar v}
 =\pm E_{k-2}(\mathbf Z)A_\lambda(0,0,\mathbf Z).
\]
Indeed, after separating $e(v,z)$, every $w\in\mathbf Z$ contributes, up to sign, the product $e(w,v)e(w,\bar v)=1$ by \eqref{eq:barcor}. Lemma~\ref{Lemma13.1}(a) gives $A_\lambda(v,\bar v,\mathbf Z)=A_\lambda(0,0,\mathbf Z)$. The displayed expression is therefore independent of $v$, even when its value depends on the spectator $\xi\in\mathbf Z$.

Let $b_v,b_z\in\{0,\ldots,k-2\}$ be the exponents of $\zeta(v)$ and $\zeta(z)$ in $U$. Apply \eqref{eq:exchange} with the $z>v$ coefficient first and the $v>z$ coefficient second. Their difference is the normalized integral of the residue at $z=\bar v$ over the remaining circles, including the $v$-circle. The factors depending on $v$ after taking the $z$-residue are
\[
 \begin{aligned}
 \Res_{z=\bar v} e(v,z)&=\frac{v(2-v)}{(1-v)^2},\qquad
 \zeta(v)^{b_v}\zeta(\bar v)^{b_z}=\frac{v^{b_v}(-v)^{b_z}}{(1-v)^{b_v}},\\
 v^{-n-1}\bar v^{-n-1}&=(-1)^{n+1}v^{-2n-2}(1-v)^{n+1}.
 \end{aligned}
\]
Their product is $\pm v^{b_v+b_z-2n-1}(1-v)^{n-b_v-1}(2-v)$. All other factors are independent of $v$. The remaining $v$-residue vanishes because
\begin{equation}\label{eq:89}
 [v^{2n-b_v-b_z}](1-v)^{n-b_v-1}(2-v)=0.
\end{equation}
Indeed, $n\ge k$ implies $n-b_v-1\ge0$, and the requested exponent exceeds the polynomial degree $n-b_v$ by $n-b_z\ge2$. Thus each adjacent exchange preserves $[\mathfrak m](UE_kA_\lambda)$. Such exchanges connect all orders of the integrated variables. For $k=2$ there is just one such order.
Let $\pi$ permute the integrated variables. The monomial $\mathfrak m$ is invariant under $\pi$, and $E_kA_\lambda$ is alternating as a rational function. Permuting the arguments of $UE_kA_\lambda$ permutes its chamber. The invariance just proved therefore gives
\[
 [\mathfrak m](UE_kA_\lambda)=[\mathfrak m]\bigl(\operatorname{sgn}(\pi)(\pi U)E_kA_\lambda\bigr)
\]
in the fixed chamber. Average over all $(k-1)!$ permutations. The alternation of $\prod_{i<k}\zeta_i^{i-1}$ is
\[
 \prod_{i<h<k}(\zeta_h-\zeta_i)=(-1)^{\binom{k-1}{2}}
 \frac{\Delta_{k-1}(z_1,\ldots,z_{k-1})}{\prod_{i<k}(1-z_i)^{k-2}},
\]
which proves \eqref{eq:88}.
\end{proof}

We now express the contribution of each summand to $c_j$ in the form \eqref{eq:Phi}, used in Lemmas~\ref{Lemma15.11} and~\ref{Lemma15.12}.

By definition $A_\lambda=R_k\,d_k^{-s}\,\Psi_\lambda/\widehat D_k$, and $E_k\Psi_\lambda=\Omega_\lambda$. Thus
\[
 E_kA_\lambda=\frac{R_k}{\widehat D_k}\,d_k^{-s}\,\Omega_\lambda .
\]
Insert this expression into \eqref{eq:88} and expand $\Omega_\lambda$ by its defining alternant. By linearity in the fixed chamber, $c_j$ is the sum of the resulting coefficients, including their signs and normalization. We call each such coefficient the \emph{contribution} of its summand and prove that it vanishes.

Fix a summand. Write $\mathbf H=(p_1,\ldots,p_\ell)$ and $\mathbf v=(v_1,\ldots,v_a)$ for its ordered head and tail lists. In this summand $\mathcal H_\ell$ is evaluated on $(\mathbf H,\mathbf v)$. For a head $p=p_i$ we write $\lambda_p=\lambda_i$, using its position in the head list. Up to its normalization and sign, this summand is $p_1^{\lambda_1}\cdots p_\ell^{\lambda_\ell}\mathcal H_\ell\widehat D_a(\mathbf v)E_a(\mathbf v)$. Its contribution is a constant times the coefficient of $\xi^jz_1^n\cdots z_{k-1}^n$ in
\[
B=\frac{\Delta_{k-1}}{\prod_{i<k}(1-z_i)^{k-2}\,(1-\xi)^{k-1}}\cdot\frac{R_k}{\widehat D_k}\,d_k^{-s}\cdot p_1^{\lambda_1}\cdots p_\ell^{\lambda_\ell}\ \mathcal{H}_\ell\,\widehat D_a(\mathbf{v})\,E_a(\mathbf{v}),
\]
where $\Delta_{k-1}=\Delta_{k-1}(z_1,\ldots,z_{k-1})$. Since $\xi=z_k$, $\Delta_k=\Delta_{k-1}\prod_{i<k}(z_i-\xi)$. The list $(p_1,\ldots,p_\ell,v_1,\ldots,v_a)$ is a permutation of $(z_1,\ldots,z_k)$. Its sign enters when \eqref{eq:regroup} is written with the displayed $\Delta_k$, giving
\[
 \Delta_k(R_k/\widehat D_k)\mathcal H_\ell\widehat D_a(\mathbf v)E_a(\mathbf v)
 =\pm\Bigl(\prod_{i=1}^k\chi(z_i)\Bigr)\Delta_a(\mathbf v)\mathcal K_{\ell,a}(\mathbf H;u(\mathbf v)).
\]

Using the above two identities and also $d_k^{-s}=\prod_{z}(1-z)^{-s}$, we get
\[
B=\pm\ \prod_{i<k}\frac{\chi(z_i)}{(1-z_i)^{\,s+k-2}}\ \cdot\ \frac{\chi(\xi)}{(1-\xi)^{\,s+k-1}}\ \cdot\ p_1^{\lambda_1}\cdots p_\ell^{\lambda_\ell}\ \cdot\ \frac{\Delta_a(\mathbf{v})\ \mathcal{K}_{\ell,a}\bigl(\mathbf H;u(\mathbf{v})\bigr)}{\prod_{i<k}(z_i-\xi)} .
\]
Since $\chi(z)=(1-2z)/(1-z)^2$ and $s=n-k+1$, the one-variable factors in $B$ are
\[
 \frac{1-2z}{(1-z)^{\,n+1}}\quad\text{for each integrated variable } z,\quad \omega(\xi):=\frac{1-2\xi}{(1-\xi)^{\,n+2}}\quad\text{for the spectator},
\]
together with the monomial $p_i^{\lambda_i}$ for each head variable $p_i$. In final form,
\begin{equation}\label{eq:Phi}
B=\pm\ \prod_{i<k}\frac{1-2z_i}{(1-z_i)^{\,n+1}}\ \cdot\ \frac{1-2\xi}{(1-\xi)^{\,n+2}}\ \cdot\ p_1^{\lambda_1}\cdots p_\ell^{\lambda_\ell}\ \cdot\ \frac{\Delta_a(\mathbf{v})\ \mathcal{K}_{\ell,a}\bigl(\mathbf H;u(\mathbf{v})\bigr)}{\prod_{i<k}(z_i-\xi)},
\end{equation}
and the contribution of the summand to $c_j$ is a constant times the coefficient of $\xi^{\,j}z_1^n\cdots z_{k-1}^n$ in $B$.
The first two factors give the one-variable weights. An integrated head $p_i$ has target exponent $n$, which becomes $n-\lambda_i$ once its monomial is removed. If the spectator is the head $p_i=\xi$, its target exponent changes from $j$ to $j-\lambda_i$. A spectator in the tail retains exponent $j$. Each integrated tail variable has target exponent $n$ and one-variable weight $(1-2z)/(1-z)^{n+1}$, as required by \eqref{eq:cov}.

The remaining factor is $\Delta_a(\mathbf{v})\,\mathcal{K}_{\ell,a}(\mathbf H;u(\mathbf{v}))$ divided by $\prod_{i<k}(z_i-\xi)$.
Two cases occur, according to whether the spectator $\xi$ is one of the tail variables of the summand (Lemma~\ref{Lemma15.11}) or one of its heads (Lemma~\ref{Lemma15.12}).

%% ------------------------------------------------------------------x
\subsection{One rational extraction}\label{sec:l1510}
Let $\mathbf H=(p_1,\dots,p_\ell)$ be the ordered list of heads in the fixed summand. Put $\mathbf W=(w_1,\dots,w_a)$ with $w_b=u(v_b)$. Recall the kernel from \eqref{eq:43},
\begin{gather}\label{eq:43b}
 \mathcal{K}_{\ell,a}(\mathbf H;\mathbf W)=\mathfrak{B}_{\mathbf H}\,D_k\bigl(u(p_1),\dots,u(p_\ell),\mathbf W\bigr)\,D_a(\mathbf W)\prod_{i=1}^{\ell}\prod_{b=1}^{a}f_{p_i}(w_b)\prod_{b<c\le a}F(w_b,w_c).
\end{gather}
First take $x=w_a$ and $\mathbf W'=(w_1,\ldots,w_{a-1})$. Write $\mathbf H_i$ for the ordered list obtained by deleting $p_i$ from $\mathbf H$. At the head pole $x_i^+=x_{p_i}^+=-(1-p_i)/p_i^2$, Lemma~\ref{Lemma13.2h} gives
 \begin{multline}\label{eq:53b}
 \Res_{x=x^+_i}\mathcal{K}_{\ell,a}=(-1)^{i+a-2}\,(1-p_i)(1+p_i^3)\,p_i^{\,a-\ell-4}\;\Lambda_i\;\mathfrak{B}_{\mathbf H_i}\;D_{k-2}\bigl(u(\mathbf H_i),\mathbf W'\bigr)\;D_a(\mathbf W',x^+_i)\\
 \cdot\prod_{q\in \mathbf H_i}\prod_{w\in \mathbf W'}f_q(w)\prod_{b<c<a}F(w_b,w_c).
\end{multline}
For $1\le b<a$, write $w_b=u(y)$ with $y=\iota(w_b)$. The two roots of $J(w_b,x)$ in $x$ are $x_y^+=-(1-y)/y^2$ and $x_y^-=-y/(1-y)^2$. Lemma~\ref{Lemma13.2t} gives
\begin{equation}\label{eq:54b}
 \Res_{x=x^+_y}\mathcal{K}_{\ell,a}=(-1)^{k-1-b}\;\frac{(1-y)(1+y)\,C_{\mathbf H}(y)}{y^{\,\ell+2}\,(2y-1)}\;\mathcal{K}_{\ell,a-2}\bigl(\mathbf H;\,\mathbf W'\setminus\{w_b\}\bigr),
\end{equation}
\begin{equation}\label{eq:54c}
 \Res_{x=x^-_y}\mathcal{K}_{\ell,a}=(-1)^{k-1-b}\;\frac{y(2-y)\,C_{\mathbf H}(1-y)}{(1-y)^{\,\ell+2}\,(1-2y)}\;\mathcal{K}_{\ell,a-2}\bigl(\mathbf H;\,\mathbf W'\setminus\{w_b\}\bigr).
\end{equation}
Here $\mathbf W'\setminus\{w_b\}$ retains the order of the remaining arguments. If the selected variable is $x=w_d$ rather than $w_a$, move argument $d$ to the end of the tail list. The determinants and the product of the head factors are symmetric in the tail arguments, and the product of the $F$-factors is alternating. Thus moving $w_d$ to the end multiplies the kernel by $(-1)^{a-d}$. Equations \eqref{eq:53b}--\eqref{eq:54c} apply with this common sign and the indices of the reordered list. Only the argument list of the rational kernel is permuted. We expand in the original chamber throughout. The factors in these formulas are
\begin{gather*}
\Lambda_i=\prod_{j\ne i}\bigl[(1-p_i-p_j)\,h\bigl(p_{\max(i,j)},p_{\min(i,j)}\bigr)\bigr],\\
 M(p,w)=1-p+p^2w,\qquad f_p(w)=\frac{u(p)-w}{M(p,w)},\qquad F(x,y)=\frac{x-y}{J(x,y)},\\
 \mathfrak{b}(p,q)=f_p(u(q)),\qquad \mathfrak{B}_{\mathbf H_i}=\prod_{t<j,\,t,j\ne i}\mathfrak{b}(p_t,p_j),\\
C_{\mathbf H}(y)=\prod_{i=1}^{\ell}\bigl[(1-p_i-y)\,h(y,p_i)\bigr]=\prod_{i=1}^{\ell}\bigl[(1-p_i-y)(1-y+yp_i)\bigr].
\end{gather*}

\begin{lem}\label{Lemma15.10} Let $n,k,\ell,a$ be integers with $n\ge k=\ell+a$, $\ell\ge0$, and $a\ge2$. Choose $x=w_d=u(v_d)$ with $v_d$ an integrated tail variable. Regard the kernel $\mathcal{K}_{\ell,a}(\mathbf H;\mathbf W)$ as a rational function of $x$, and take its coefficient of $x^n$ in the fixed chamber. The following statements hold.

\textup{(a)} The polynomial part of the kernel in $x$ has degree less than $n$, so it contributes nothing to this coefficient.

\textup{(b)} A simple pole $x_0$ larger than $x$, with residue $\rho$, contributes $-\rho\,x_0^{-n-1}$ to this coefficient. This applies to all head poles, to every large root $x^+_y$, and to the small root $x^-_y$ when $u(y)$ is larger than $x$.

\textup{(c)} A pole smaller than $x$ contributes zero. This applies to $x^-_y$ when $u(y)$ is smaller than $x$, in particular to $x^-_\xi$ when the spectator is a tail.

\textup{Consequently,} $[x^n]\ \mathcal{K}_{\ell,a}=-\sum_{x_0}\rho_{x_0}\,x_0^{-n-1}$, where the sum is over the poles $x_0$ of the kernel that are larger than $x$, and $\rho_{x_0}$ is the residue at $x_0$.
\end{lem}

\begin{proof}
Treat the other variables as indeterminates. Over the coefficient field containing $y=\iota(w_b)$ for each remaining tail $w_b$, the kernel has a finite partial-fraction decomposition in $x$. The possible poles are simple, since the roots in \eqref{eq:53b}--\eqref{eq:54c} are distinct for independent head and tail variables. Each residue is independent of $x$.
Embed this identity in the iterated Laurent field $\mathbb Q((t_1))\cdots((t_k))$ for the fixed chamber $t_1>\cdots>t_k$. Here $w_b=u(v_b)$ takes the position of $v_b$. To project onto $x^n$, first fix the exponents of all variables smaller than $x$. For each such choice the series is Laurent in $x$ over the field of larger variables. The projection is linear over the iterated field of the remaining variables, since multiplication by a series independent of $x$ preserves each $x$-exponent and the coefficient sums in the smaller variables are finite. Thus each partial fraction gives
\begin{equation}\label{eq:92}
 [x^n]\frac{\rho}{x-x_0}=\begin{cases}-\rho\,x_0^{-n-1}&\text{if $x_0$ is larger than $x$ (expand in powers of $x/x_0$),}\\[2pt] 0&\text{if $x_0$ is smaller than $x$ (expand in powers of $x_0/x$).}\end{cases}
\end{equation}
For a head pole or a root $x_y^+$, the inverse pole is an ordinary series with zero constant term, so $x/x_0$ is small for every position of $x$. The root $x_y^-$ is $u(y)$ times a unit. Hence its comparison with $x$ is the comparison of $u(y)$ with $x$ in the fixed order. In particular, when $\xi$ is a tail, $x^-_\xi$ is smaller than every integrated variable.

This proves parts (b) and (c). It remains to bound the polynomial part.

For (a), count the degrees in $x$ of the factors in \eqref{eq:43b}.
\begin{itemize}
\item By Proposition~\ref{Prop10.1}, the determinants $D_k$ and $D_a$ have degree at most $\theta_k$ and $\theta_a$, respectively, in $x$.
\item Each of the $\ell$ factors $f_p(x)=(u(p)-x)/M(p,x)$ has numerator and denominator of degree $1$.
\item Each of the $a-1$ factors $F$ involving $x$ has numerator of degree $1$ and denominator $J$ of degree $2$.
\end{itemize}
The numerator therefore has degree at most $\theta_k+\theta_a+\ell+a-1$ in $x$, and the denominator has degree $\ell+2(a-1)$. By polynomial division, the degree of the polynomial part is bounded above by
\begin{equation}\label{eq:70}
\theta_k+\theta_a-a+1\le k-1<n.
 \end{equation}
Here $\theta_r=\lfloor(r-1)/2\rfloor\le r-1$ for $r=k,a$. The polynomial part contributes zero to $[x^n]$, and the stated sum over poles follows.
\end{proof}

The following consequence of Lemma~\ref{Lemma15.10}(b) and \eqref{eq:53b} will be used in the proofs of Lemmas~\ref{Lemma15.11} and~\ref{Lemma15.12}.

For a head $p$, the contribution of $x_p^+$ to $[x^n]\mathcal K_{\ell,a}$ is
\[
 -\rho\,(x^+_p)^{-n-1},\qquad\text{where }\rho=\Res_{x=x^+_p}\mathcal{K}_{\ell,a}\text{ is given by \eqref{eq:53b}.}
\]
We need a lower bound on the exponent of $p$ in the remaining chamber expansion.

\begin{cor}\label{cor:15.10} Put
\begin{equation}\label{eq:73}
N=2n+a-\ell-2-2\theta_a=\begin{cases}2n-\ell,&a\text{ even},\\ 2n-\ell-1,&a\text{ odd}.\end{cases}
\end{equation}
Every monomial in the fixed-chamber expansion of $-\rho(x_p^+)^{-n-1}$ has $p$-exponent at least $N$.
\end{cor}

\begin{proof} Set $p=p_i$ in \eqref{eq:53b} and collect all factors involving $p$.
\begin{itemize}
\item Since $x^+_p=-(1-p)/p^2$, we have $(x^+_p)^{-n-1}=(-1)^{n+1}\,p^{2n+2}/(1-p)^{n+1}$. This gives the power $p^{2n+2}$. The factor $1/(1-p)^{n+1}$ has no pole at $p=0$.
\item Formula \eqref{eq:53b} has the factor $p^{\,a-\ell-4}$.
\item By Proposition~\ref{Prop10.1}, $D_a$ has degree at most $\theta_a$ in its last variable. Writing $D_a(\mathbf W',x^+_p)=\sum_{h=0}^{\theta_a}b_h(\mathbf W')\,(x^+_p)^h$ and using $(x^+_p)^h=(-1)^h(1-p)^h p^{-2h}$ shows that $p^{2\theta_a}D_a(\mathbf W',x^+_p)$ is a polynomial in $p$.
\item The factors $(1-p)(1+p^3)$ and $\Lambda_i$ of \eqref{eq:53b} are polynomials in $p$.
\item The remaining factors of \eqref{eq:53b} do not contain $p$. They are
\[
 \mathfrak{B}_{\mathbf H_i},\qquad D_{k-2}\bigl(u(\mathbf H_i),\mathbf W'\bigr),\qquad \prod_{q\in\mathbf H_i}\prod_{w\in\mathbf W'}f_q(w),\qquad \prod_{b<c<a}F(w_b,w_c).
\]
\end{itemize}
After division by $p^N$, the factors involving $p$ form a polynomial in $p$ divided by $(1-p)^{n+1}$. All other denominators are independent of $p$. Expanding in the fixed chamber therefore introduces no negative powers of $p$ in this quotient. The resulting lower bound is $N=(2n+2)+(a-\ell-4)-2\theta_a$. Since $\theta_a=\lfloor(a-1)/2\rfloor$, its two values are those in \eqref{eq:73}.
\end{proof}

%% ------------------------------------------------------------------
\subsection{An inactive spectator}\label{sec:l1511}

\begin{lem}\label{Lemma15.11}
Under the hypotheses of Lemma~\ref{Lemma15.8}, each summand in which $\xi$ is a tail variable contributes zero to $c_j$ for every $0\le j\le s$.
\end{lem}

\begin{proof}
Fix such a summand. Its contribution to $c_j$ is a constant multiple of the coefficient of $\xi^jz_1^n\cdots z_{k-1}^n$ in $B$ from \eqref{eq:Phi}. The simultaneous permutation of the arguments of $\Delta_a$ and of the tail list of $\mathcal K_{\ell,a}$ leaves their product unchanged, since each factor is alternating in that list. We may therefore list $\xi$ last among the tails without changing the chamber. The tails consist of $a-1$ integrated variables $v_1,\dots,v_{a-1}$ and the spectator $\xi$. Every head is integrated. Thus \eqref{eq:Phi} gives
\begin{align*}
 B=\pm\ &\prod_{p\in \mathbf H}\frac{(1-2p)\,p^{\,\lambda_p}}{(1-p)^{\,n+1}}\ \cdot\ \prod_{b=1}^{a-1}\frac{1-2v_b}{(1-v_b)^{\,n+1}}\ \cdot\ \omega(\xi)\\
 &\cdot\ \frac{\Delta_a(v_1,\dots,v_{a-1},\xi)\ \mathcal{K}_{\ell,a}\bigl(\mathbf H;\,u(v_1),\dots,u(v_{a-1}),u(\xi)\bigr)}{\prod_{i<k}(z_i-\xi)} ,
\end{align*}
where $\lambda_p\ge1$ is the part of $\lambda$ that is the exponent of the head $p$, and $\omega(\xi)=(1-2\xi)/(1-\xi)^{n+2}$. We next rewrite the last fraction.

With the spectator listed last, the Vandermonde factor is $\Delta_a(v_1,\dots,v_{a-1},\xi)=\Delta_{a-1}(v_1,\ldots,v_{a-1})\prod_b(v_b-\xi)$.
The integrated variables are the heads and the tails $v_1,\ldots,v_{a-1}$. Consequently, $\prod_{i<k}(z_i-\xi)=\prod_{p\in\mathbf H}(p-\xi)\prod_b(v_b-\xi)$, and
\[
 \frac{\Delta_a(v_1,\ldots,v_{a-1},\xi)}{\prod_{i<k}(z_i-\xi)}=\frac{\Delta_{a-1}(v_1,\ldots,v_{a-1})}{\prod_{p\in \mathbf H}(p-\xi)} .
\]

Recall that $\iota(w)$ is the power series with $\iota(0)=0$ and $\iota(w)\bigl(1-\iota(w)\bigr)=w$, that is,
\[
 \iota(w)=\tfrac12\bigl(1-\sqrt{1-4w}\bigr)=w+w^2+2w^3+5w^4+\cdots .
\]
The series $\iota$ is the compositional inverse of $u$ at the origin. Set $w_b=u(v_b)$, so $v_b=\iota(w_b)$, and set $w_\xi=u(\xi)$.
Write $\mathbf W=(w_1,\ldots,w_{a-1})$ for the integrated tails and $\iota(\mathbf W)=(\iota(w_1),\dots,\iota(w_{a-1}))$. The last fraction in $B$ becomes
\begin{equation}\label{eq:94}
 \frac{\Delta_{a-1}(\iota(\mathbf W))\ \mathcal{K}_{\ell,a}\bigl(\mathbf H;\,\mathbf W,\,w_\xi\bigr)}{\prod_{p\in \mathbf H}(p-\xi)},
\end{equation}
where the overall sign belongs to the original summand. Since $\xi$ is smallest, $(p-\xi)^{-1}=\sum_{h\ge0}\xi^hp^{-h-1}$.

For each integrated tail $v_b$, equation \eqref{eq:cov} with $r=n$ converts its weighted $v_b^n$ extraction into a $w_b^n$ extraction. To apply that one-variable identity at an arbitrary position in the fixed chamber, first fix the exponents of all variables smaller than $v_b$, starting with the smallest. The resulting coefficient is a Laurent series in $v_b$ over the field of larger variables and has a finite lower bound in $v_b$. The substitutions $w_b=u(v_b)$ and $v_b=\iota(w_b)$ act coefficientwise on the smaller variables. Thus \eqref{eq:cov} applies successively to every integrated tail in the original chamber. Removing $p^{\lambda_p}$ lowers the required head exponent from $n$ to $n-\lambda_p$. The spectator keeps its weight $\omega(\xi)$ and exponent $j$. Denoting the expression in \eqref{eq:94} by $\mathcal E$, we obtain
\begin{equation}\label{eq:15.11}
 \bigl[\xi^{\,j}z_1^n\cdots z_{k-1}^n\bigr]\ B=\pm\ \Bigl[\xi^{\,j}\prod_{p\in \mathbf H}p^{\,n-\lambda_p}\prod_{b}w_b^{\,n}\Bigr]\ \ \prod_{p\in \mathbf H}\frac{1-2p}{(1-p)^{\,n+1}}\ \cdot\ \omega(\xi)\ \cdot\ \mathcal E .
\end{equation}
The lemma states that this coefficient is $0$.

Put $m=a-1$. Expanding the Vandermonde determinant gives
\[
 \Delta_m(\iota(\mathbf W))=\det[\iota(w_b)^{m-d}]_{b,d=1}^{m}=\sum_\sigma\varepsilon_\sigma\prod_{b=1}^{m}\iota(w_b)^{\sigma(b)},
\]
where $\sigma$ ranges over all bijections from $\{1,\ldots,m\}$ to $\{0,\ldots,m-1\}$ and $\varepsilon_\sigma$ is the sign of the permutation $b\mapsto m-\sigma(b)$. We call $\iota(w)^i$ a \emph{Catalan power}. Each assignment $\sigma$ uses every exponent exactly once.

Substitution into \eqref{eq:94} gives $\mathcal E=\sum_\sigma\varepsilon_\sigma\mathcal E_\sigma$, where
\begin{equation*}
 \mathcal E_\sigma=\prod_{b=1}^{a-1}\iota(w_b)^{\,\sigma(b)}\ \cdot\ \frac{\mathcal{K}_{\ell,a}\bigl(\mathbf H;\,\mathbf W,\,w_\xi\bigr)}{\prod_{p\in \mathbf H}(p-\xi)}.
\end{equation*}
The terms $\mathcal E_\sigma$ differ only in the Catalan powers. The second factor is the same in all of them.

Set $\mathrm{wt}=\omega(\xi)\prod_{p\in\mathbf H}\frac{1-2p}{(1-p)^{n+1}}$. For a fixed assignment we extract the target in \eqref{eq:15.11} from
\begin{equation}\label{eq:94b}
\mathrm{wt}\,\mathcal E_\sigma=\prod_{p\in \mathbf H}\frac{1-2p}{(1-p)^{\,n+1}}\omega(\xi)\cdot \prod_{b=1}^{a-1}\iota(w_b)^{\,\sigma(b)}\frac{\mathcal{K}_{\ell,a}\bigl(\mathbf H;\,\mathbf W,\,w_\xi\bigr)}{\prod_{p\in \mathbf H}(p-\xi)} .
\end{equation}

Fix $\sigma$ and let $x$ be the unique integrated tail assigned exponent zero. Its Catalan factor equals $1$, so its only occurrence is in the rational kernel. Lemma~\ref{Lemma15.10} applies.

Write $m_\sigma$ for the target monomial in \eqref{eq:15.11}. Projecting onto exponent $n$ in $x$ within the fixed chamber gives
\[
 [m_\sigma]\,(\mathrm{wt}\,\mathcal E_\sigma)=[m_\sigma/x^n]\,\Bigl([x^n]\,(\mathrm{wt}\,\mathcal E_\sigma)\Bigr),
\]
where the \emph{remaining target} $m_\sigma/x^n$ equals $\xi^{\,j}\prod_{p\in\mathbf H}p^{\,n-\lambda_p}\prod_{w_b\ne x}w_b^{\,n}$.

Only the kernel depends on $x$. By Lemma~\ref{Lemma15.10}, $[x^n]\mathcal K_{\ell,a}$ is the sum of $-\rho x_0^{-n-1}$ over the poles $x_0$ larger than $x$, where $\rho$ is the residue at $x_0$. The remaining variables retain their original relative order.

 Multiply each surviving residue contribution by the factors of \eqref{eq:94b} independent of $x$. We show that the coefficient of the remaining target in each resulting term is zero.

\medskip\noindent\textit{(1) Head poles.}\  Let $p$ be a head. By Lemma~\ref{Lemma15.10}\,(b) the pole $x^+_p$ contributes $-\rho\,(x^+_p)^{-n-1}$ to the coefficient of $x^n$.
By Corollary~\ref{cor:15.10}, this contribution is $p^{N}$ times a series without negative powers of $p$, where $N$ is defined in \eqref{eq:73}.

 The factor $(p-\xi)^{-1}=\sum_{h\ge0}\xi^h p^{-h-1}$ in \eqref{eq:94b} lowers the sum of the $p$- and $\xi$-exponents by one. After the explicit $p^N$ is removed from the residue, its $p$-dependent factors are polynomials divided by $(1-p)^{n+1}$, by \eqref{eq:53b}. All remaining factors have nonnegative $\xi$-exponents. In particular, each tail-pair denominator involving $u(\xi)$ specializes at $\xi=0$ to $J(w,0)=w$, which is nonzero in the coefficient field of the larger variables. Therefore every monomial in the full contribution has combined $p,\xi$ exponent at least $N-1$.

In the remaining target, the head $p$ has the exponent $n-\lambda_p$ and the spectator has the exponent $j$. These two exponents add up to at most $(n-1)+s=2n-k$, because $\lambda_p\ge1$ and $j\le s=n-k+1$.
Now $N-1-(2n-k)$ equals $k-\ell-1=a-1$ if $a$ is even, and $a-2$ if $a$ is odd. Since $a\ge2$, and $a\ge3$ when $a$ is odd, this number is at least $1$.
The target has combined exponent at most $2n-k<N-1$, so its coefficient is zero.

\medskip\noindent\textit{(2) The two poles that belong to another integrated tail variable.}\  Let $w_b=u(y)$ be an integrated tail variable other than $x$, and let $j'$ be its Catalan exponent. Since $x$ has the exponent $0$, we have $j'\in\{1,\dots,a-2\}$.
The factor $F(w_b,x)$ of the kernel has two poles in $x$: the large root $x^+_y=-(1-y)/y^2$ and the small root $x^-_y=-y/(1-y)^2$ (Section~\ref{sec:l93}).
The large root is always larger than $x$. The small root has the size of $w_b$, so its position relative to $x$ is determined by the chamber.
\begin{itemize}
\item \emph{If $w_b$ is smaller than $x$,} the small root contributes $0$ by Lemma~\ref{Lemma15.10}\,(c). Only the large root remains.
\item \emph{If $w_b$ is larger than $x$,} both roots are larger than $x$.
\end{itemize}
By Lemma~\ref{Lemma15.10}(b), a root $x_0$ that is larger than $x$ contributes $-\rho\,x_0^{-n-1}$ to the coefficient of $x^n$, where $\rho$ is the residue of the kernel at the pole $x_0$.
We show that each root retained by the chamber rule contributes zero to the full target coefficient.

By \eqref{eq:54b} and \eqref{eq:54c}, each residue is an explicit function of $y$ times the reduced kernel $\mathcal K_{\ell,a-2}$, which is independent of $y$.
Apart from $\rho\,x_0^{-n-1}$, the variable $y$ occurs only in the Catalan power $\iota(w_b)^{j'}$ and in the extraction of $w_b^{\,n}$.
Factor $-\rho\,x_0^{-n-1}$ as $r_{x_0}(y)$ times the reduced kernel, including the sign in $r_{x_0}(y)$. The function of $w_b$ whose coefficient of $w_b^{\,n}$ is needed is $g(\iota(w_b))$, where
\[
 g(y)=y^{\,j'}\,r_{x_0}(y),
\]
because $\iota(w_b)^{j'}=y^{j'}$. Each $r_{x_0}(y)$ is Laurent in $y$ with finitely many negative powers. Applying \eqref{eq:covinv} with $r=n$ gives
\begin{equation}\label{eq:covinvb}
 [w_b^{\,n}]\ g\bigl(\iota(w_b)\bigr)=[y^{\,n}]\ \frac{1-2y}{(1-y)^{\,n+1}}\ y^{\,j'}\,r_{x_0}(y).
\end{equation}
The $y$-dependent part of the remaining extraction has three factors. They are the residue factor in \eqref{eq:54b} for $x_y^+$ or in \eqref{eq:54c} for $x_y^-$, the pole weight $-x_0^{-n-1}$, and the factor $y^{j'}(1-2y)/(1-y)^{n+1}$ in \eqref{eq:covinvb}.

\emph{The large root $x_0=x^+_y$.} The three factors are
\[
 \underbrace{\pm\frac{(1-y)(1+y)\,C_{\mathbf H}(y)}{y^{\,\ell+2}(2y-1)}}_{\text{from \eqref{eq:54b}}}\ ,\qquad \underbrace{-(x^+_y)^{-n-1}=\pm\frac{y^{\,2n+2}}{(1-y)^{n+1}}}_{\text{pole weight from \eqref{eq:92}}}\ ,\qquad \underbrace{\frac{y^{\,j'}(1-2y)}{(1-y)^{n+1}}}_{\text{from \eqref{eq:covinvb}}} .
\]
Thus, the product is
\begin{equation}\label{eq:61}
 \pm\ \frac{y^{\,2n+j'-\ell}\,(1+y)\,C_{\mathbf H}(y)}{(1-y)^{2n+1}} .
\end{equation}
Here $C_{\mathbf H}(y)$ is a polynomial. Thus, \eqref{eq:61} is $y^{\,2n+j'-\ell}$ times a power series in $y$: every exponent of $y$ in it is at least $2n+j'-\ell$.
This number is larger than $n$, because $n+j'-\ell\ge a+1$ (use $n\ge k=\ell+a$ and $j'\ge1$). Thus, the coefficient of $y^{\,n}$ is $0$.

\emph{The small root $x_0=x^-_y$, when $w_b$ is larger than $x$.} By Lemma~\ref{Lemma13.2t}, the residue of the kernel at $x^-_y$ is given by \eqref{eq:54c}. The three factors are
\[
 \pm\frac{y\,(2-y)\,C_{\mathbf H}(1-y)}{(1-y)^{\,\ell+2}(1-2y)}\ ,\qquad -(x^-_y)^{-n-1}=\pm\frac{(1-y)^{2n+2}}{y^{\,n+1}}\ ,\qquad \frac{y^{\,j'}(1-2y)}{(1-y)^{n+1}} ,
\]
and $C_{\mathbf H}(1-y)=\prod_{p\in \mathbf H}\bigl[(y-p)\,s(p,y)\bigr]$, because $1-p-(1-y)=y-p$ and $h(1-y,p)=y+p-yp=s(p,y)$.

Thus, the product is
\[
 \pm\ y^{\,j'-n}\,(1-y)^{\,n-\ell-1}\,(2-y)\prod_{p\in \mathbf H}\bigl[(y-p)\,s(p,y)\bigr] .
\]
Removing the factor $y^{j'-n}$ converts the required $y^n$ coefficient into
\begin{equation}\label{eq:62}
 \pm\ [y^{\,2n-j'}]\ (1-y)^{\,n-\ell-1}\,(2-y)\prod_{p\in \mathbf H}\bigl[(y-p)\,s(p,y)\bigr] .
\end{equation}
The expression following the coefficient bracket in \eqref{eq:62} is a polynomial in $y$, since $n-\ell-1\ge a-1\ge1$. Its degree is at most $(n-\ell-1)+1+2\ell=n+\ell$. The requested exponent exceeds this bound by $n-\ell-j'\ge a-(a-2)=2$, so the coefficient vanishes.

Hence both poles belonging to $w_b$ contribute $0$.

\medskip\noindent\textit{(3) The two poles that belong to the spectator.}\  The spectator is a tail variable, so the kernel contains a factor $F$ with the arguments $w_\xi=u(\xi)$ and $x$.
It has two poles in $x$: the large root $x^+_\xi=-(1-\xi)/\xi^2$ and the small root $x^-_\xi=-\xi/(1-\xi)^2$.

\emph{The small root.} Since $x^-_\xi$ has the size of $\xi$, it is smaller than $x$. By Lemma~\ref{Lemma15.10}(c), it contributes zero to $[x^n]$.

\emph{The large root $x^+_\xi$.} By Lemma~\ref{Lemma15.10}\,(b) it contributes $-\rho\,(x^+_\xi)^{-n-1}$, where $\rho$ is the residue of the kernel at $x=x^+_\xi$.
By \eqref{eq:54b}, the residue at the large root factors as a function of $\xi$ times a reduced kernel independent of $\xi$. Unlike the integrated variable $y$ in case~(2), the spectator retains its original target $\xi^j$, with $0\le j\le s$. The factors involving $\xi$ are
\[
 \underbrace{\pm\frac{(1-\xi)(1+\xi)\,C_{\mathbf H}(\xi)}{\xi^{\,\ell+2}(2\xi-1)}}_{\text{from \eqref{eq:54b}}}\ ,\quad -(x^+_\xi)^{-n-1}=\pm\frac{\xi^{\,2n+2}}{(1-\xi)^{n+1}}\ ,\quad \underbrace{\omega(\xi)=\frac{1-2\xi}{(1-\xi)^{n+2}}}_{\text{weight of }\xi}\ ,\quad \underbrace{\prod_{p\in \mathbf H}\frac{1}{p-\xi}}_{\text{from \eqref{eq:94b}}} .
\]
Thus, the product is
\begin{equation}\label{eq:99}
 \pm\,\frac{\xi^{\,2n-\ell}\,(1+\xi)\,C_{\mathbf H}(\xi)}{(1-\xi)^{2n+2}\ \prod_{p\in \mathbf H}(p-\xi)} ,
\end{equation}
times a factor that does not contain $\xi$.
Apart from $\xi^{\,2n-\ell}$, every factor of \eqref{eq:99} has only nonnegative powers of $\xi$: $C_{\mathbf H}(\xi)$ is a polynomial, $(1-\xi)^{-2n-2}$ is a power series, and $1/(p-\xi)=\sum_{h\ge0}\xi^{h}p^{-h-1}$.
Thus, every monomial of \eqref{eq:99} has $\xi$-exponent at least $2n-\ell$.
Since $j\le s=n-k+1$ and $2n-\ell-s=n+a-1>0$, the required $\xi^j$ coefficient vanishes.

Hence both poles belonging to the spectator contribute $0$.

 The polynomial part contributes zero by Lemma~\ref{Lemma15.10}(a). Each pole contributes zero after the remaining extractions.
Thus, every assignment of the Catalan powers contributes $0$, and so does every summand in which the spectator is inactive. This includes the empty source ($\ell=0$), where there are no head poles. \end{proof}

%% ------------------------------------------------------------------
\subsection{An active spectator and the proof of Lemma~\ref{Lemma15.8}}\label{sec:l1512}

\begin{lem}\label{Lemma15.12} Under the hypotheses of Lemma~\ref{Lemma15.8}, each summand in which the spectator $\xi$ is a head with exponent $d>0$ contributes zero to $c_j$ for every $0\le j\le s$. Here $d=\lambda_i$ when $\xi=p_i$.
\end{lem}

\begin{proof}
 The spectator is now a head. All $a$ tail variables are integrated, and each contributes a factor to the denominator in \eqref{eq:Phi}.

By \eqref{eq:Phi}, the contribution of the fixed summand to $c_j$ is a constant multiple of $[\xi^j z_1^n\cdots z_{k-1}^n]B$. Delete $\xi$ from the ordered head list to obtain $\mathbf H'$. The integrated variables are the heads in $\mathbf H'$ and the tails $v_1,\ldots,v_a$, so
\[
 \prod_{i<k}(z_i-\xi)=\prod_{p\in \mathbf H'}(p-\xi)\ \prod_{b=1}^{a}(v_b-\xi),
\]
and \eqref{eq:Phi} reads
\begin{align*}
 B=\pm\ &\prod_{p\in \mathbf H'}\frac{(1-2p)\,p^{\,\lambda_p}}{(1-p)^{\,n+1}}\ \cdot\ \prod_{b=1}^{a}\frac{1-2v_b}{(1-v_b)^{\,n+1}}\ \cdot\ \omega(\xi)\,\xi^{\,d}\\
 &\qquad \qquad \cdot\ \frac{\Delta_a(v)\ \mathcal{K}_{\ell,a}\bigl(\mathbf H;\,u(v_1),\dots,u(v_a)\bigr)}{\prod_{p\in \mathbf H'}(p-\xi)\ \prod_{b=1}^{a}(v_b-\xi)}.
\end{align*}
As in the proof of Lemma~\ref{Lemma15.11}, put $w_b=u(v_b)$, so that $v_b=\iota(w_b)$. The last fraction becomes, up to sign,
\begin{equation}\label{eq:101}
 \frac{\Delta_a(\iota(\mathbf W))\ \mathcal{K}_{\ell,a}(\mathbf H;\mathbf W)}{\prod_{p\in \mathbf H'}(p-\xi)\ \prod_{b=1}^{a}\bigl(\xi-\iota(w_b)\bigr)},
\end{equation}
where $\frac{1}{\xi-v}=-\sum_{h\ge0}\xi^{h}v^{-h-1}$ and $\frac1{p-\xi}=\sum_{h\ge0}\xi^{h}p^{-h-1}$ because $\xi$ is the smallest variable.

Apply \eqref{eq:cov} with $r=n$ to each integrated tail, fixing the exponents of all smaller variables as in the proof of Lemma~\ref{Lemma15.11}. In particular, at a fixed power $\xi^h$ with $h\ge0$, the factor $(\xi-\iota(w_b))^{-1}$ contributes $-\iota(w_b)^{-h-1}$, a Laurent series of order $-h-1$ in $w_b$. A lower bound uniform in $h$ is unnecessary. Removing the head monomials $p^{\lambda_p}$ for $p\in\mathbf H'$ and $\xi^d$ gives
\begin{align}\label{eq:15.12}
 \bigl[\xi^{\,j}z_1^n\cdots z_{k-1}^n\bigr]\ B=\pm\ \left[\xi^{\,j-d}\prod_{p\in \mathbf{H}'}p^{n-\lambda_p}\prod_{b}w_b^n\right] &\prod_{p\in \mathbf H'}\frac{(1-2p)}{(1-p)^{\,n+1}}\  \cdot \omega(\xi) \notag\\
 &\qquad \cdot\  \frac{\Delta_a(\iota(\mathbf W))\ \mathcal{K}_{\ell,a}(\mathbf H;\mathbf W)}{\prod_{p\in \mathbf H'}(p-\xi)\ \prod_{b=1}^{a}\bigl(\xi-\iota(w_b)\bigr)}.
\end{align}
The lemma asserts that this coefficient is equal to $0$.

The two geometric expansions $\frac{1}{\xi-v}=-\sum_{h\ge0}\xi^{h}v^{-h-1}$ and $\frac1{p-\xi}=\sum_{h\ge0}\xi^{h}p^{-h-1}$ have only nonnegative powers of $\xi$. The same holds for $\omega(\xi)$ and for the kernel: its $\xi$-dependent denominator factors, including $M(\xi,w)$ and $M(q,u(\xi))$, are units in $\xi$ over the field of the larger variables. Thus the target coefficient vanishes when $j<d$. For $j\ge d$ we have
\[
 0\le j-d\le s-d\le s-1=n-k .
\]

\begin{clm} For distinct $v_1,\dots,v_a$,
\begin{equation}\label{eq:102}
 \frac{\Delta_a(v)}{\prod_{b=1}^{a}(\xi-v_b)}=\sum_{b=1}^{a}(-1)^{b-1}\,\frac{\Delta_{a-1}(v_1,\dots,\widehat{v_b},\dots,v_a)}{\xi-v_b},
\end{equation}
where the hat means that $v_b$ is left out.
\end{clm}
\begin{proof}[Proof of claim] Both sides are rational functions of $\xi$ that tend to $0$ as $\xi\to\infty$, with at most simple poles at the points $v_b$. Thus, it suffices to compare the residues.
On the left, the residue at $\xi=v_b$ is $\Delta_a(v)/\prod_{c\ne b}(v_b-v_c)$. In $\Delta_a(v)=\prod_{i<j}(v_i-v_j)$ the factors that contain $v_b$ are $\prod_{i<b}(v_i-v_b)\prod_{j>b}(v_b-v_j)=(-1)^{b-1}\prod_{c\ne b}(v_b-v_c)$, and the other factors form $\Delta_{a-1}$ without $v_b$.
Thus, the residue is $(-1)^{b-1}\Delta_{a-1}(v_1,\dots,\widehat{v_b},\dots,v_a)$, which is the residue on the right.
\end{proof}

Apply \eqref{eq:102} with $v_b=\iota(w_b)$ to \eqref{eq:101}. We treat the resulting $a$ summands separately. Fix $b$, put $y=\iota(w_b)$, and let $\mathbf W_{\widehat b}$ denote the ordered list obtained by deleting $w_b$ from $\mathbf W$. Up to sign, this summand is
\[
 \frac{\Delta_{a-1}\bigl(\iota(\mathbf W_{\widehat b})\bigr)\ \mathcal{K}_{\ell,a}(\mathbf H;\mathbf W)}{\prod_{p\in \mathbf H'}(p-\xi)\ \cdot\ (\xi-y)} .
\]
We call $y$ the \emph{distinguished} tail variable. It occurs in $(\xi-y)^{-1}$ and in the kernel through $w_b=u(y)$. The Vandermonde determinant omits $y$. As in the proof of Lemma~\ref{Lemma15.11}, each term of this determinant assigns the exponents $0,\ldots,a-2$ to the $a-1$ other tails, each once. Fix an assignment and denote by $x$ the integrated tail assigned exponent zero. Only the kernel depends on $x$.

By Lemma~\ref{Lemma15.10}, the polynomial part contributes zero to $[x^n]$, and a pole $x_0$ with residue $\rho$ contributes $-\rho x_0^{-n-1}$ precisely when $x_0$ is larger than $x$. The possible poles are as follows.
\begin{itemize}
\item The head poles $x^+_p$ for $p\in\mathbf H$, including $x^+_\xi=-(1-\xi)/\xi^2$. They are large, hence larger than $x$.
\item Every other tail $u(y'')$, including the distinguished tail, gives a large root $x_{y''}^+$ and a small root $x_{y''}^-$. The large root always contributes to the pole sum. The small root is retained only when $u(y'')$ is larger than $x$.
\end{itemize}
The following steps show that every pole that is larger than $x$ contributes $0$ after the remaining extractions.

After extracting $x^n$, the remaining target in \eqref{eq:15.12} is $\xi^{j-d}\prod_{p\in\mathbf H'}p^{n-\lambda_p}\prod_{w_c\ne x}w_c^n$. In the four cases below we compare each retained residue contribution with this target.

\medskip\noindent\textit{(1) The pole of an integrated head $p\in \mathbf H'$.}\  By Corollary~\ref{cor:15.10}, the contribution $-\rho\,(x^+_p)^{-n-1}$ is $p^{N}$ times a series without negative powers of $p$, with $N$ from \eqref{eq:73}.
The factor $(p-\xi)^{-1}=\sum_{h\ge0}\xi^h p^{-h-1}$ lowers the combined $p,\xi$ exponent by one. The factors $(p'-\xi)^{-1}$ for $p'\ne p$ and $(\xi-y)^{-1}=-\sum_{h\ge0}\xi^h y^{-h-1}$ are independent of $p$ and have only nonnegative $\xi$-exponents. In the reduced residue \eqref{eq:53b}, the denominators involving the remaining head $\xi$ are units in $\xi$ over the larger variables. Thus every monomial has combined exponent at least $N-1$. As in case~(1) of Lemma~\ref{Lemma15.11}, $N-1>2n-k$, while $(n-\lambda_p)+(j-d)\le(n-1)+(n-k)<2n-k$. The target coefficient is zero.

\medskip\noindent\textit{(2) The head pole of the spectator.}\  By Corollary~\ref{cor:15.10}, applied to the head $\xi$, the contribution $-\rho\,(x^+_\xi)^{-n-1}$ is $\xi^{N}$ times a series without negative powers of $\xi$.
All other factors have only nonnegative powers of $\xi$. Thus, every monomial has $\xi$-exponent at least $N$.
The target exponent is $j-d\le n-k$, and $N\ge2n-\ell-1$, so $N-(n-k)\ge n+k-\ell-1=n+a-1>0$. Thus the coefficient of $\xi^{j-d}$ vanishes.

\medskip\noindent\textit{(3) The two poles of another tail.}\  Let $u(y'')$ be a tail distinct from both $x$ and $u(y)$. Its Catalan exponent $j'$ lies in $\{1,\dots,a-2\}$. This case is empty when $a=2$.
The factor $(\xi-y)^{-1}$ is independent of $y''$. Case~(2) in the proof of Lemma~\ref{Lemma15.11} therefore applies with all $\ell$ heads. Equation \eqref{eq:61} puts the large-root contribution in degrees strictly above $n$ in $y''$. If the small root is larger than $x$, the required exponent in \eqref{eq:62} exceeds the polynomial degree $n+\ell$. If it is smaller, it contributes zero to $[x^n]$ already. Both remaining target coefficients vanish.

\medskip\noindent\textit{(4) The two poles of the distinguished variable.}\quad For $w_b=u(y)$ these are $x_y^+$ and $x_y^-$. The calculation in case~(2) of Lemma~\ref{Lemma15.11} now has $j'=0$ and the additional factor $(\xi-y)^{-1}$.

\emph{The large root $x_y^+$.} Including this additional factor in \eqref{eq:61} gives
\begin{equation}\label{eq:103}
 \pm\,y^{\,2n-\ell}\,\frac{(1+y)\,C_{\mathbf H}(y)}{(1-y)^{2n+1}}\cdot\frac{1}{\xi-y} ,
\end{equation}
up to a factor independent of $y$. Expand $(\xi-y)^{-1}=-\sum_{h\ge0}\xi^h y^{-h-1}$. For each fixed power of $\xi$, equation \eqref{eq:covinv} applies to a Laurent series in $y$ with a finite lower bound. All other factors have nonnegative $\xi$-exponents, so only $h\le j-d\le n-k$ can contribute. For each such $h$, the $y$-exponent is at least
\[
 (2n-\ell)-(h+1)\ \ge\ 2n-\ell-1-(n-k)=n+k-\ell-1=n+a-1\ >\ n .
\]
Thus, in each of these terms every exponent of $y$ is larger than $n$, and the coefficient of $y^{\,n}$ is $0$.

\emph{The small root $x_y^-$.} If $w_b$ is smaller than $x$, Lemma~\ref{Lemma15.10}(c) gives zero. Suppose that $w_b$ is larger. Setting $j'=0$ in the small-root calculation of Lemma~\ref{Lemma15.11} and multiplying by $(\xi-y)^{-1}$ gives
\[
 \pm\ y^{-n}\,(1-y)^{\,n-\ell-1}\,(2-y)\ \frac{\prod_{p\in \mathbf H}\bigl[(y-p)\,s(p,y)\bigr]}{\xi-y} .
\]
The factor $y-\xi$ from the head $p=\xi$ cancels the denominator $\xi-y$ with sign $-1$. Removing $y^{-n}$, we obtain the required coefficient in the form
\begin{equation}\label{eq:104}
 \pm[y^{\,2n}]\ (1-y)^{\,n-\ell-1}(2-y)\,s(\xi,y)\prod_{p\in \mathbf H'}\bigl[(y-p)\,s(p,y)\bigr].
\end{equation}
Since $n-\ell-1\ge a-1$, the expression following the bracket is a polynomial in $y$. Its degree is at most $(n-\ell-1)+1+1+2(\ell-1)=n+\ell-1<2n$. The coefficient in \eqref{eq:104} is therefore zero.

Thus for every summand in \eqref{eq:102} and every Catalan assignment, the polynomial part and all poles give zero after the remaining extractions. Summing proves that every original summand with a head spectator contributes zero to $c_j$.
\end{proof}

We now combine the two spectator cases.

\begin{proof}[Proof of Lemma~\ref{Lemma15.8}] In each summand of $\Omega_\lambda$, the spectator is a tail or a head. Lemmas~\ref{Lemma15.11} and~\ref{Lemma15.12} give zero in the two cases, respectively.
Section~\ref{sec:short} expresses $c_j$ as a finite sum of these contributions. Thus $c_j=0$ for $0\le j\le s$, proving \eqref{eq:87}. Formula \eqref{eq:82} at $t=s$ now gives $V_s^Q(\lambda)=0$. \end{proof}

%% ------------------------------------------------------------------
\subsection{The marked cap induction}\label{sec:cap2}

\begin{lem}\label{Prop15.13} Let $n\ge k\ge2$, set $s=n-k+1$, and let $t$ be an integer with $0\le t\le s$. Every $\lambda\in\mathcal{I}_{n,k}$ of length $k-1$ or $k$ satisfying $\lambda_k\ge s-t$ obeys
\begin{equation}\label{eq:105}
 V^Q_t(\lambda)=\boldsymbol{\beta}_{n-t+1}(\lambda).
\end{equation}
At $t=s$ the equality $V^Q_s=\boldsymbol{\beta}_k$ holds on all of $\mathcal{I}_{n,k}$.
\end{lem}

\begin{proof}
We prove \eqref{eq:105} by induction on $t$. For $1\le t\le s$, apply the recurrence \eqref{eq:57c} to $\boldsymbol{\beta}_j$ with $j=n-t+1$. Its cutoff is determined by
\[
 j-k=(n-t+1)-k=(n-k+1)-t=s-t .
\]
Thus the cutoff is $\lambda_k\ge s-t$, and the exponent of $Q$ is $1$ exactly when $\lambda_k=s-t$. For $t\ge2$ the cutoff for the next column is $s-t+1$. At $t=1$ the next column is the terminal column.

We first identify the sole state that occurs in the base case.

\medskip\noindent\textit{The base case $t=0$.}\  %
Suppose $\lambda\in\mathcal{I}_{n,k}$ and $\lambda_k\ge s$. Then $\lambda$ has $k$ positive parts and $n-i+1\ge\lambda_i\ge\lambda_k+k-i\ge n-i+1$ for every $i$. Hence $\lambda=\tau$. By \eqref{eq:10}, $\boldsymbol{\beta}_{n+1}=\mathbf e_\tau^\top$, the unit column at $\tau$. Thus it suffices to show that $V^Q_0(\tau)=1$.

Apply Lemma~\ref{Lemma15.5}, equation \eqref{eq:84}, at $t=0$ and $\lambda=\tau$:
\[
 V^Q_0(\tau)=(-1)^{\binom k2}\,\bigl[z_1^{\,0}z_2^{\,1}\cdots z_k^{\,k-1}\bigr]\ \widehat D_k(\mathbf z)\prod_{i=1}^{k}\frac{1-2z_i}{(1-z_i)^{k}(1-Qz_i)}\prod_{i<j}\mathfrak{b}(z_i,z_j),
\]
because $n-\tau_i=n-(n-i+1)=i-1$. The target monomial has total degree $0+1+\dots+(k-1)=\binom k2$.

Each factor $\mathfrak{b}(z_i,z_j)=(z_i-z_j)(1-z_i-z_j)/M(z_i,u(z_j))$ is a power series whose term of lowest degree is $z_i-z_j$, because $M$ has constant term $1$.
Thus, the product of the $\binom k2$ factors $\mathfrak{b}$ equals $\Delta_k=\prod_{i<j}(z_i-z_j)$ plus terms of degree larger than $\binom k2$.
The other factors, $\widehat D_k$ and the one-variable factors, are power series with constant term $1$.
Hence the homogeneous part of total degree $\binom{k}{2}$ of the product inside the extraction is $\Delta_k$.

In $\Delta_k=\det[z_i^{k-j}]=\sum_\sigma\operatorname{sgn}(\sigma)\prod_iz_i^{\,k-\sigma(i)}$, only the reversal $\sigma(i)=k-i+1$ produces $z_1^0z_2^1\cdots z_k^{k-1}$. Its sign is $(-1)^{\binom{k}{2}}$, so it cancels the prefactor and gives $V_0^Q(\tau)=1$ for all $Q$.

\medskip\noindent\textit{Induction step.}\quad Fix $1\le t\le s$ and assume \eqref{eq:105} at $t-1$. Let $\lambda\in\mathcal{I}_{n,k}$ have length $k-1$ or $k$ and satisfy $\lambda_k\ge s-t$. First suppose $\lambda_k>s-t$.

By Lemma~\ref{Lemma15.4}, \[V^Q_t(\lambda)=\sum_{\mu\in \mathcal{I}_{n,k}}T(\lambda,\mu)\,V^Q_{t-1}(\mu).\]
If $T(\lambda,\mu)=1$, then $\mu_k\ge\lambda_k\ge s-t+1\ge1$. Thus $\mu$ has length $k$ and satisfies the threshold for $t-1$. The induction hypothesis gives $V^Q_{t-1}(\mu)=\boldsymbol{\beta}_{n-t+2}(\mu)$, and hence
\[V^Q_t(\lambda)=\sum_{\mu\in \mathcal{I}_{n,k}}T(\lambda,\mu)\,\boldsymbol{\beta}_{n-t+2}(\mu).\]
 Because $j-k=s-t<\lambda_k$, the recurrence \eqref{eq:57c} gives the same sum for $\boldsymbol{\beta}_{n-t+1}(\lambda)$.
Hence, $V^Q_t(\lambda)=\boldsymbol{\beta}_{n-t+1}(\lambda)$ when $\lambda_k>s-t$.

We next consider the case when $\lambda_k=s-t$.
 By \eqref{eq:floorrule},
 \[V^Q_t(\lambda)=Q\sum_{\mu\in \mathcal{I}_{n,k},\ \mu_k>s-t}T(\lambda,\mu)\,V^Q_{t-1}(\mu).\]
 For these $\mu$, we have $\mu_k\ge s-t+1=s-(t-1)$, so $\mu$ has length $k$ and the induction hypothesis again gives $V^Q_{t-1}(\mu)=\boldsymbol{\beta}_{n-t+2}(\mu)$.

 The column $\boldsymbol{\beta}_{n-t+2}$ vanishes whenever $\mu_k\le s-t$. For $t\ge2$ this follows from the cutoff $\mu_k\ge s-t+1$ in \eqref{eq:57c}. At $t=1$, the column is $\mathbf e_\tau^\top$, supported only at $\tau$, and $\tau_k=s$.

Thus, the restriction $\mu_k>s-t$ may be dropped, and we have \[V^Q_t(\lambda)=Q\sum_{\mu\in \mathcal{I}_{n,k}}T(\lambda,\mu)\,\boldsymbol{\beta}_{n-t+2}(\mu).\]
 At $j=n-t+1$ we have $j-k=\lambda_k$, so \eqref{eq:57c} gives exactly this expression for $\boldsymbol{\beta}_{n-t+1}(\lambda)$.
Hence, $V^Q_t(\lambda)=\boldsymbol{\beta}_{n-t+1}(\lambda)$. This completes the induction and proves \eqref{eq:105}.

\medskip
 When $t=s$, the cutoff becomes $\lambda_k\ge0$. Thus \eqref{eq:105} holds for all states of length $k-1$ or $k$. It remains to treat $\lambda\in\mathcal{I}_{n,k}$ of length at most $k-2$.
We have $V^Q_s(\lambda)=0$ by Lemma~\ref{Lemma15.8}.
By \eqref{eq:57c} with $j=k$ and $\lambda_k=0$,
\[\boldsymbol{\beta}_k(\lambda)=Q\sum_{\mu\in \mathcal{I}_{n,k}}T(\lambda,\mu)\,\boldsymbol{\beta}_{k+1}(\mu).\]

 If $T(\lambda,\mu)=1$, interlacing gives $0\le\mu_k\le\lambda_{k-1}=0$. Therefore $\mu_k=0$. We show that $\boldsymbol{\beta}_{k+1}(\mu)=0$ in both possible cases.
 \begin{itemize}
 \item If $n>k$, then the recursion \eqref{eq:57c} with $j=k+1$ contains the indicator of $\mu_k\ge1$, which is $0$.
 \item If $n=k$, then $\boldsymbol{\beta}_{k+1}=\boldsymbol{\beta}_{n+1}=\mathbf e_\tau^\top$ and $\tau_k=1$. Since $\mu_k=0$, the entry of this terminal column $\mathbf e_\tau^\top$ at $\mu$ is zero.
 \end{itemize}
Thus, $\boldsymbol{\beta}_k(\lambda)=0=V^Q_s(\lambda)$. Hence $V^Q_s=\boldsymbol{\beta}_k$ on all of $\mathcal{I}_{n,k}$.
\end{proof}

\begin{thm}\label{Theorem15.14}
For $n\ge k\ge2$, $\mathbf{b}(Q)=K_n\,\mathbf{c}(Q)$ on $\mathcal{I}_{n,k}$.
\end{thm}

\begin{proof}
 By Lemma~\ref{Lemma15.4}, $K_n\,\mathbf{c}(Q)=V^Q_n$ and $V^Q_{t+1}=T\,V^Q_t$ for every $t$. Since $n-s=k-1$, applying the second relation $k-1$ times gives $V^Q_n=T^{k-1}V^Q_s$.
By Lemma~\ref{Prop15.13}, $V_s^Q=\boldsymbol{\beta}_k$ on all of $\mathcal{I}_{n,k}$. Therefore
\[
 K_n\,\mathbf{c}(Q)=V^Q_n=T^{k-1}V^Q_s=T^{k-1}\boldsymbol{\beta}_k=\mathbf{b}(Q).
\]
\end{proof}

%% ------------------------------------------------------------------
\section{The lower boundary identity}\label{sec:lower}
We prove $\boldsymbol{\alpha}(P)=\boldsymbol{\rho}(P)K_n$ by computing the $\mathrm{GP}$ coefficients of a single series in two ways. A Pfaffian representation yields the recurrence at the boundary $\mu_1=N$, while a generating function for the one-row states relates the same coefficients to $K_n$.

%% ------------------------------------------------------------------
\subsection{Pfaffians}\label{sec:pf}
Let $r$ be a nonnegative integer. A \emph{perfect matching} of $\{1,\dots,2r\}$ is a partition of this set into $r$ unordered pairs.
Let $A$ be a skew-symmetric matrix of even size $2r$. Its Pfaffian is
\[
 \Pf(A)=\sum_{\mu}\operatorname{sgn}(\mu)\prod_{\substack{\{i,j\}\in\mu\\ i<j}}A_{ij},
\]
where the sum runs over all perfect matchings $\mu$ of $\{1,\dots,2r\}$. Write the pairs as $\{i_s,j_s\}$ with $i_s<j_s$, and order them by increasing $i_s$. Then $\operatorname{sgn}(\mu)$ is the sign of the permutation $(i_1,j_1,\dots,i_r,j_r)$.
The empty Pfaffian is $1$. We use the following properties of the Pfaffian.
\begin{description}
\item[(P1) Row expansion] For $r\ge1$, $\Pf(A)=\sum_{j=2}^{2r}(-1)^jA_{1j}\,\Pf(A^{(1,j)})$, where $A^{(1,j)}$ is the matrix obtained from $A$ by deleting rows and columns $1$ and $j$.
\item[(P2) Scaling] If every entry $A_{ij}$ is replaced by $c_ic_jA_{ij}$, then the Pfaffian is multiplied by the product $c_1\cdots c_{2r}$. In particular, multiplying every entry by $c$ multiplies the Pfaffian by $c^r$.
\item[(P3) Relabeling] Applying the same permutation $\sigma$ to the rows and columns multiplies the Pfaffian by $\operatorname{sgn}(\sigma)$.
\item[(P4) Square] $\Pf(A)^2=\det(A)$. In particular, the Pfaffian of a singular skew-symmetric matrix is $0$.
\end{description}
For further properties of Pfaffians, see Stembridge~\cite{Stem3}.

For odd $k$, append a final index $*$ to the skew-symmetric matrix on $1,\ldots,k$. Assign the entries $A_{i,*}$, set $A_{*,i}=-A_{i,*}$ and $A_{*,*}=0$. The Pfaffian of this $(k+1)\times(k+1)$ matrix is the \emph{bordered Pfaffian}. In every perfect matching, exactly one index is paired with $*$.

%% ------------------------------------------------------------------
\subsection{A mixed determinant--Pfaffian identity}\label{sec:p221}

Let $v$ be a parameter and define
\begin{equation}\label{eq:122}
 F_v(u_1,u_2)=\frac{(u_1-u_2)(1-v\,u_1u_2)}{J(u_1,u_2)} .
\end{equation}
Recall that $J(x,y)=x+y-3xy+x^2y^2$.
For even $k$, write $\Pf_k(F_v)$ for the Pfaffian of the matrix $[F_v(u_i,u_j)]_{1\le i,j\le k}$. For odd $k$, use its bordered Pfaffian with $A_{i,*}=1$ for every $i$.

\begin{lem}\label{Prop18.1} For every $k\ge0$,
\begin{equation}\label{eq:124}
 \Pf_k(F_v)=\prod_{i<j}\frac{u_i-u_j}{J(u_i,u_j)}\cdot D_k(u_1,\dots,u_k)\,D_{k+1}(u_1,\dots,u_k,v).
\end{equation}
\end{lem}

\begin{proof}
Denote the right-hand side of \eqref{eq:124} by
\[
\mathcal{T}_k(u_1,\dots,u_k;v)=\prod_{1\le i<j\le k}\frac{u_i-u_j}{J(u_i,u_j)}\cdot D_k(u_1,\dots,u_k)\,D_{k+1}(u_1,\dots,u_k,v).
\]
When the arguments are clear, we write $\mathcal{T}_k$ alone.

We proceed by induction on $k$.

For $k=0,1$, both sides equal $1$ because $D_0=D_1=D_2=1$. Let $k\ge2$ and assume the identity \eqref{eq:124} for $k-1$ and $k-2$. Regard both sides as rational functions of $u_1$ over $\mathbb Q(v,u_2,\ldots,u_k)$.

Let $A$ be the matrix defining $\Pf_k(F_v)$, including its border when $k$ is odd. By (P1), the term pairing $1$ with $j$, for $2\le j\le k$, is $(-1)^jF_v(u_1,u_j)\Pf(A^{(1,j)})$. This minor Pfaffian is independent of $u_1$, as is the entire border term when $k$ is odd.
Since the $D_r$ are polynomials, the only possible finite poles on either side are the roots of $J(u_1,u_j)$ for $2\le j\le k$. With $v,u_2,\ldots,u_k$ algebraically independent, these roots are simple and distinct across different $j$. Indeed, the discriminant in $u_1$ is $(1-u_j)^2(1-4u_j)$, and a root for one $u_j$ cannot also satisfy $J(u_1,u_b)=0$ for an independent $u_b$.

Write $\mathbf W=(u_3,\ldots,u_k)$ and $a=u_1u_2$. On the locus $J(u_1,u_2)=0$, Lemma~\ref{Prop10.2} gives
\begin{align*}
 D_k(u_1,u_2,\mathbf W)&=D_{k-2}(\mathbf W)\prod_{w\in \mathbf W}(1-aw),\\
 D_{k+1}(u_1,u_2,\mathbf W,v)&=D_{k-1}(\mathbf W,v)\,(1-av)\prod_{w\in \mathbf W}(1-aw),
\end{align*}
and \eqref{eq:56} gives, for every $w\in\mathbf W$,
\[
 \frac{(u_1-w)(u_2-w)}{J(u_1,w)J(u_2,w)}=(1-aw)^{-2}.
\]

Sorting the factors of $\mathcal{T}_k$ according to the variables they contain, we have
\begin{align*}
 \mathcal{T}_k={}&\frac{u_1-u_2}{J(u_1,u_2)}\ \cdot\ \prod_{w\in \mathbf W}\frac{(u_1-w)(u_2-w)}{J(u_1,w)\,J(u_2,w)}\ \cdot\ \prod_{3\le i<j\le k}\frac{u_i-u_j}{J(u_i,u_j)}\\
 &\cdot\ D_k(u_1,u_2,\mathbf W)\,D_{k+1}(u_1,u_2,\mathbf W,v).
\end{align*}
Fix a root $r$ of $J(u_1,u_2)$ as a polynomial in $u_1$. Multiply by $J(u_1,u_2)$ before evaluating at $u_1=r$. The two wheel factors $(1-aw)$ for each $w$ cancel the corresponding factor $(1-aw)^{-2}$. Consequently
\begin{align*}
 \left.J(u_1,u_2)\mathcal{T}_k\right|_{u_1=r}
 &=(r-u_2)(1-vru_2)\mathcal{T}_{k-2}(\mathbf W;v).
\end{align*}
Only the term pairing indices $1$ and $2$ can be singular at $r$, and its sign is positive. Hence
\[
 \left.J(u_1,u_2)\Pf_k(F_v)\right|_{u_1=r}
 =(r-u_2)(1-vru_2)\Pf_{k-2}(F_v)(\mathbf W).
\]
By induction in rank $k-2$, these regularized values agree. Dividing by $\partial_1J(r,u_2)\ne0$ gives equality of the residues at $r$.

Both sides of \eqref{eq:124} are alternating in the $u_i$, by (P3) on the left and by the alternating Vandermonde factor and the symmetry of both $D$-polynomials on the right. Interchanging $u_2$ and $u_j$ therefore reduces the comparison at a root of $J(u_1,u_j)$ to the case $J(u_1,u_2)=0$.

Each $F_v(u_1,u_j)$ has numerator of degree at most $2$ and denominator of degree $2$ in $u_1$, so the left side is bounded as $u_1\to\infty$.
On the right the numerator has degree at most $(k-1)+\theta_k+\theta_{k+1}=2k-2$ in $u_1$ (Proposition~\ref{Prop10.1}) and the denominator has degree $2(k-1)$.
The difference has no finite poles and is bounded at infinity. It is therefore constant in $u_1$.

Set $u_1=0$. Since $J(0,u_j)=u_j$, we have $F_v(0,u_j)=-1$. By stability of $D_k$ and $D_{k+1}$ (Proposition~\ref{Prop10.1}),
\begin{equation}\label{eq:103s}
 \mathcal{T}_k(0,u_2,\dots,u_k;v)=(-1)^{k-1}\mathcal{T}_{k-1}(u_2,\dots,u_k;v).
\end{equation}
We show the same identity for the Pfaffian.

\emph{Even $k$.} Moving index $1$ to the last position multiplies the Pfaffian by $(-1)^{k-1}$, by (P3). Since $F_v(u_j,0)=1$, the resulting $k\times k$ matrix is the bordered matrix on $u_2,\ldots,u_k$. Its Pfaffian is $\Pf_{k-1}(F_v)(u_2,\ldots,u_k)$.

\emph{Odd $k$.} At $u_1=0$, let $B$ be obtained from the bordered matrix $A$ by setting $A_{1,*}$ and $A_{*,1}$ to zero. Rows $1$ and $*$ of $B$ coincide, since $F_v(0,u_j)=-1$ for $2\le j\le k$. Thus $\Pf(B)=0$ by (P4), while expansion along the first row gives
\[
 \Pf(A)-\Pf(B)
 =(-1)^{k+1}\Pf\bigl(A^{(1,*)}\bigr)
 =\Pf_{k-1}(F_v)(u_2,\ldots,u_k).
\]
Since $(-1)^{k-1}=1$, this is the required specialization.

The rank-$k-1$ induction hypothesis now gives equality at $u_1=0$. The constant difference is zero, proving \eqref{eq:124}.
\end{proof}

%% ------------------------------------------------------------------
\subsection{The marked candidate series}\label{sec:cand}

For the marking variable $P$, put $v=u(P)=P(1-P)$ and define, for $N\ge0$,
\begin{equation}\label{eq:127}
 g_{N,P}(z)=\frac{1-2z}{(1-z)^{N+1}(1-Pz)} .
\end{equation}

Put $u_i=u(z_i)$. Define $W_{k,N,P}$ as the Pfaffian of the skew-symmetric matrix whose entries above the diagonal are
\[
 g_{N,P}(z_i)\,g_{N,P}(z_j)\,F_v(u_i,u_j) \qquad (i<j).
\]
For odd $k$, append the border column with entries $g_{N,P}(z_i)$ and the corresponding negative transpose row, with a zero in the last diagonal position. Set $A_{k,N,P}=W_{k,N,P}/E_k$. For $k=0$ both $W_{0,N,P}$ and $A_{0,N,P}$ equal $1$.

\begin{lem}\label{Formula106} For all nonnegative integers $k$ and $N$,
\begin{equation}\label{eq:129}
 A_{k,N,P}(\mathbf{z})=\widehat D_k(\mathbf{z})\,\widehat D_{k+1}(z_1,\dots,z_k,P)\prod_{i=1}^{k}\frac{1-2z_i}{(1-z_i)^{N+1}(1-Pz_i)}\prod_{i<j}\kappa(z_i,z_j).
\end{equation}
Here $\widehat D_{k+1}(z_1,\dots,z_k,P)=D_{k+1}(u_1,\dots,u_k,u(P))$. The last argument of $D_{k+1}$ is $v=P(1-P)$, whereas the one-variable factors contain $P$ itself through $1-Pz_i$.
\end{lem}

\begin{proof}

Apply (P2) with $c_i=g_{N,P}(z_i)$, taking $c_*=1$ when $k$ is odd. This gives
\[
 W_{k,N,P}=\Bigl(\prod_i g_{N,P}(z_i)\Bigr)\Pf_k(F_v)(u_1,\dots,u_k).
\]
 By Lemma~\ref{Prop18.1} with the arguments $u_i=u(z_i)$,
\[
 \Pf_k(F_v)=\prod_{i<j}\frac{u_i-u_j}{J(u_i,u_j)}\cdot D_k(u_1,\dots,u_k)\,D_{k+1}(u_1,\dots,u_k,v).
\]
By \eqref{eq:twofact}, $\frac{u_i-u_j}{J(u_i,u_j)}=e(z_i,z_j)\,\kappa(z_i,z_j)$, and $\prod_{i<j}e(z_i,z_j)=E_k$.

Substituting and dividing by $E_k$ gives \eqref{eq:129}.
\end{proof}

\begin{lem}\label{Lemma19.1} For all nonnegative integers $k,N$, the series $A_{k,N,P}$ is symmetric in $z_1,\ldots,z_k$, has coefficients in $\mathbb{Q}[P]$, and has constant term $1$. In rank zero, $A_{0,N,P}=1$. With $\mathbf Z$ denoting the remaining variables in each case,
\begin{equation}\label{eq:130}
 \begin{aligned}
 A_{k,N,P}(0,\mathbf Z)&=A_{k-1,N,P}(\mathbf Z) && (k\ge1),\\
 A_{k,N,P}(p,\bar p,\mathbf Z)&=A_{k-2,N,P}(\mathbf Z) && (k\ge2).
 \end{aligned}
\end{equation}
Thus $A_{k,N,P}$ satisfies the cancellation condition defining $\Gamma_k$ and has a unique expansion of the form
\begin{equation}\label{eq:109}
 A_{k,N,P}=\sum_{\mu\in\mathcal{ST}_k}c_{k,N,P}(\mu)\,\mathrm{GP}^{k}_\mu ,\qquad c_{k,N,P}(\mu)\in\mathbb Q[P].
\end{equation}
\end{lem}
\begin{proof}
We use \eqref{eq:129}.
The denominators in \eqref{eq:129} are $(1-z_i)^{N+1}$, $1-Pz_i$, and the denominators $(1-z_iz_j)\,h(z_i,z_j)\,h(z_j,z_i)$ of the factors $\kappa$. All have constant term $1$. Since the numerators are polynomials in the $z_i$ and $P$, $A_{k,N,P}$ is an ordinary power series with coefficients in $\mathbb{Q}[P]$.
Since $\widehat D_k$ and $\widehat D_{k+1}$ are symmetric in $z_1,\dots,z_k$, and $\kappa(p,q)=\kappa(q,p)$, $A_{k,N,P}$ is symmetric.

For $k\ge1$, set $z_k=0$. Then $u_k=0$, $g_{N,P}(0)=1$, and $\kappa(z_i,0)=(1-z_i)/\bigl(1\cdot(1-z_i)\cdot1\bigr)=1$. By Proposition~\ref{Prop10.1},
\begin{align*}
 D_k(u_1,\dots,u_{k-1},0)&=D_{k-1}(u_1,\dots,u_{k-1}),\\
 D_{k+1}(u_1,\dots,u_{k-1},0,v)&=D_k(u_1,\dots,u_{k-1},v).
\end{align*}
Hence $A_{k,N,P}(z_1,\dots,z_{k-1},0)=A_{k-1,N,P}(z_1,\dots,z_{k-1})$. Symmetry gives the same identity when any variable is set to zero.
Iterating the specialization gives $A_{k,N,P}(0,\ldots,0)=A_{0,N,P}=D_0D_1(v)=1$.

For $k\ge2$, put $z_1=p$, $z_2=\bar p$ in \eqref{eq:129}, and let $a=u(p)\,u(\bar p)$. Since $J(u(p),u(\bar p))=0$, Lemma~\ref{Prop10.2} applies to both determinants. The following table records all affected factors.
\begin{center}
\begin{tabular}{ll}
\toprule
Factor & Value at $z_1=p$, $z_2=\bar p$\\
\midrule
$\widehat D_k$ & $\widehat D_{k-2}(\mathbf Z)\prod_{w\in\mathbf Z}(1-a\,u(w))$\\
$\widehat D_{k+1}(\,\cdot\,,P)$ & $\widehat D_{k-1}(\mathbf Z,P)\,(1-av)\prod_{w\in\mathbf Z}(1-a\,u(w))$\\
$\kappa(p,w)\,\kappa(\bar p,w)$, for each $w\in\mathbf Z$ & $(1-a\,u(w))^{-2}$\qquad (proof of Lemma~\ref{lem:R})\\
$g_{N,P}(p)\, g_{N,P}(\bar p)\,\kappa(p,\bar p)$ & $\chi(p)\chi(\bar p)\kappa(p,\bar p)/(1-av)=1/(1-av)$\\
\bottomrule
\end{tabular}
\end{center}
For the last row, we have $g_{N,P}(z)=\chi(z)\,(1-z)^{1-N}/(1-Pz)$, because $\chi(z)=\frac{1-2z}{(1-z)^2}$. Thus,
\[
 g_{N,P}(p)\, g_{N,P}(\bar p)=\frac{\chi(p)\chi(\bar p)\,\bigl[(1-p)(1-\bar p)\bigr]^{1-N}}{(1-Pp)(1-P\bar p)}=\frac{\chi(p)\chi(\bar p)}{1-av}.
\]
Here $(1-p)(1-\bar p)=1$ and $p+\bar p=p\bar p=a$, so $(1-Pp)(1-P\bar p)=1-aP(1-P)=1-av$. The proof of Lemma~\ref{lem:R} gives $\chi(p)\chi(\bar p)\kappa(p,\bar p)=1$.

In the product of the four rows, all factors $1-a\,u(w)$ and the factor $1-av$ cancel. The remaining determinants and the factors of \eqref{eq:129} involving only $\mathbf Z$ give $A_{k-2,N,P}(\mathbf Z)$, proving the second identity in \eqref{eq:130}.

Applying the first identity in \eqref{eq:130} twice, we have $A_{k,N,P}(0,0,\mathbf Z)=A_{k-2,N,P}(\mathbf Z)$ as well. Thus
 \[A_{k,N,P}(p,\bar p,\mathbf Z)=A_{k,N,P}(0,0,\mathbf Z).\]
The cancellation condition thus holds coefficientwise in $P$. Apply Theorem~\ref{Prop9.2} to each $[P^j]A_{k,N,P}$. For fixed $\mu$, only finitely many powers of $P$ occur in the coefficients of the $z$-monomials of total degree at most $|\mu|$. For every other $j$, the series $[P^j]A_{k,N,P}$ has valuation greater than $|\mu|$ and its $\mathrm{GP}^k_\mu$ coefficient vanishes by part~(b) of that theorem. Collecting coefficients in $P$ proves existence and uniqueness in \eqref{eq:109} over $\mathbb Q[P]$. 
\end{proof}

\begin{lem}\label{Recurrence110} For $k\ge0$, $N\ge1$, and $\mu\in\mathcal{ST}_k$,
\begin{equation}\label{eq:110}
c_{k,N,P}(\mu)=\sum_{\lambda\le \mu}c_{k,N-1,P}(\lambda),
\end{equation}
where $c_{k,N,P}$ is defined in Lemma~\ref{Lemma19.1}. For every $N\ge0$, these coefficients are stable under adjoining a trailing zero to $\mu$ and increasing $k$ by one. Moreover, $c_{k,N,P}(0)=1$ for every $k,N\ge0$.
\end{lem}

\begin{proof}
In \eqref{eq:129}, only the factors $(1-z_i)^{-(N+1)}$ depend on $N$, and $\prod_i(1-z_i)^{-(N+1)}=d_k^{-1}\prod_i(1-z_i)^{-N}$. Thus, $A_{k,N,P}=A_{k,N-1,P}/d_k$.
Applying \eqref{eq:divd} coefficientwise in $P$ gives \eqref{eq:110}. In rank zero the recurrence is immediate from $A_{0,N,P}=1$.

For $k\ge1$, put $z_k=0$ in \eqref{eq:109}. By Lemma~\ref{Lemma9.1}, $\mathrm{GP}^k_\mu$ becomes $\mathrm{GP}^{k-1}_\mu$ if $\mu$ has length at most $k-1$, and $0$ if $\mu$ has length $k$.
The left side becomes $A_{k-1,N,P}$ by \eqref{eq:130}. Hence \[A_{k-1,N,P}=\sum_{\operatorname{len}(\mu)\le k-1}c_{k,N,P}(\mu)\,\mathrm{GP}^{k-1}_\mu.\]
By the uniqueness of the expansion in $\Gamma_{k-1}$, $c_{k-1,N,P}(\mu)=c_{k,N,P}(\mu)$ for every state $\mu$ of length at most $k-1$.

By Lemma~\ref{Lemma9.1}, $\mathrm{GP}^{k}_\mu$ has valuation at least $|\mu|$, so $\mathrm{GP}^{k}_\mu$ has constant term $0$ for $\mu\ne0$, and $\mathrm{GP}^{k}_0=1$. Thus, $c_{k,N,P}(0)$ is the constant term of $A_{k,N,P}$, which is $1$.
 \end{proof}

%% ------------------------------------------------------------------
\subsection{Straightening at the wall}\label{sec:straight}

\begin{lem}\label{Lemma20.1} Let $\mathcal{W}$ be an ordinary alternating power series and put $G=\mathcal{W}/J_k$, where $J_k=\prod_{i=1}^{k}(1-z_i)^{i-1}$. For $1\le i<k$, put $x=z_i$ and $y=z_{i+1}$. For every integer $a\ge1$ and any fixed powers of the other variables,
\begin{equation}\label{eq:137}
 [x^ay^a]\,G=[x^ay^{a-1}]\,G .
\end{equation}
\end{lem}

\begin{proof}
Interchanging $x$ and $y$ changes the sign of $\mathcal W$. The factors $(1-x)^{i-1}(1-y)^i$ of $J_k$ become $(1-y)^{i-1}(1-x)^i$, so the interchange multiplies $J_k$ by $(1-x)/(1-y)$.
Writing $G(x,y)$ for $G$ and $G(y,x)$ for $G$ with the two variables exchanged, this gives $G(y,x)=-G(x,y)\,(1-y)/(1-x)$, that is,
\[
 (1-x)\,G(y,x)=-(1-y)\,G(x,y).
\]
Both sides are ordinary power series, so exchanging the variables is legitimate.

Fix the powers of the other variables and write $b_{c,d}$ for the coefficient of $x^cy^d$ in $G(x,y)$. The coefficient of $x^cy^d$ in $G(y,x)$ is $b_{d,c}$. Comparing the coefficients of $x^ay^a$ gives
\[
 b_{a,a}-b_{a,a-1}=-b_{a,a}+b_{a,a-1}.
\]
It follows that $b_{a,a}=b_{a,a-1}$, as asserted.
\end{proof}

For $N\ge1$ and a state $\mu$ with $\mu_1=N$, define
\begin{equation}\label{eq:138}
 \mu^-_i=\min\{\,\mu_i,\ \max(N-i,0)\,\}\qquad(1\le i\le k).
\end{equation}
Let $\ell=\operatorname{len}(\mu)$. Since the positive parts decrease strictly from $N$, we have
\[
 \mu_i\le N-i+1\qquad\text{for }1\le i\le\ell .
\]

Let $r$ be the largest index with $1\le r\le\ell$ and $\mu_i=N-i+1$ for all $i\le r$. Then $r\le N$, because $\mu_r=N-r+1$ is a nonzero part.

If $r<\ell$, maximality gives $\mu_{r+1}\le N-r-1$, and strict decrease then gives $\mu_i\le N-i$ for $r<i\le\ell$. Thus \eqref{eq:138} lowers just the first $r$ entries by $1$, giving
\begin{align*}
 \mu&=(N,\ldots,N-r+1,\mu_{r+1},\ldots,\mu_k),\\
 \mu^-&=(N-1,\ldots,N-r,\mu_{r+1},\ldots,\mu_k).
\end{align*}
The vector $\mu^-$ is again a state with first part $N-1$. If $r<\ell$, its $r$th part $N-r$ exceeds $\mu_{r+1}$. If $r=\ell$, this part is nonnegative and vanishes precisely when $r=N$.

\begin{rmk} The index $r$ is taken among the positive parts. For example, if $\mu=(2,1,0)$ and $N=2$, the equality $\mu_i=N-i+1$ holds also for $i=3$, with both sides zero. We have $r=2$ and $\mu^-=(1,0,0)$ by \eqref{eq:138}.
In Lemma~\ref{Lemma20.2}, $N\ge k$ ensures that $N-i+1\ge1$ for every $i\le k$.
\end{rmk}

\begin{lem} \label{Lemma20.2} Let $N\ge k\ge1$, let $\mu$ be a full-sector vector with $N=\mu_1>\mu_2>\cdots>\mu_k\ge0$, and let $A\in\Gamma_k$. Then
\begin{equation}\label{eq:139}
 [z_1^{\,N-1}z_2^{\,\mu_2}\cdots z_k^{\,\mu_k}]\ \frac{E_k\,A}{J_k}=\bigl[\mathrm{GP}_{\mu^-}\bigr]A .
\end{equation}
\end{lem}

\begin{proof}
The exponent vector $\gamma=(N-1,\mu_2,\dots,\mu_k)$ on the left may have equal neighboring entries. To straighten it, we first isolate the ordinary alternating part of $E_kA$.

Let
\[
 \mathcal{W}=E_kA-\sum_{\operatorname{len}(\lambda)\le k-2}[\mathrm{GP}^k_\lambda]A\,\Phi^k_\lambda .
\]
By Theorem~\ref{Prop9.2}(c), $\mathcal W$ is an ordinary alternating series.
The additional vanishing assertion of Lemma~\ref{Prop14.1} gives $[\mathbf z^\nu](\Phi^k_\lambda/J_k)=0$ for every state of length at most $k-2$ whenever $\nu_i\ge k-i$ for all $i$. This estimate allows repeated entries in $\nu$.
Hence $E_kA/J_k$ and $\mathcal{W}/J_k$ have the same coefficient at each such $\nu$.

Let $r$ be the length of the initial string of positive parts satisfying $\mu_i=N-i+1$. If $r<k$, maximality and $N\ge k$ give $\mu_{r+1}\le N-r-1$. If $r=k$, then $\mu^-=(N-1,\ldots,N-k)$. In either case, $\mu^-$ is a full-sector vector, so $\mu^-_i\ge k-i$ for all $i$.
Starting at $\gamma$, for $j=1,\ldots,r-1$ replace the pair of exponents in positions $j,j+1$ by
\[
 (N-j,N-j)\ \longmapsto\ (N-j,N-j-1).
\]
The first entry of the pair comes from the preceding step, or from $\gamma_1=N-1$ when $j=1$. The second entry equals $\mu_{j+1}=N-j$. Since $N-j\ge1$, each step preserves the coefficient in $\mathcal W/J_k$ by \eqref{eq:137}. The final vector is $\mu^-$. For $r=1$ we start with $\gamma=\mu^-$ and there are no steps. Every intermediate vector dominates $\mu^-$ coordinatewise, so the vanishing estimate applies throughout.
Therefore
\[
 [\mathbf z^{\gamma}]\frac{E_kA}{J_k}=[\mathbf z^{\gamma}]\frac{\mathcal{W}}{J_k}=[\mathbf z^{\,\mu^-}]\frac{\mathcal{W}}{J_k}=[\mathbf z^{\,\mu^-}]\frac{E_kA}{J_k}.
\]
The last coefficient is $[\mathrm{GP}_{\mu^-}]A$ by Lemma~\ref{Prop14.1}. The argument includes $k=1$, when the sum defining the correction to $E_k A$ is empty.
\end{proof}

%% ------------------------------------------------------------------
\subsection{The marked pair residue and the wall vanishing}\label{sec:mres}

Fix $N\ge1$ and write $p=z_1$ for the largest variable in the fixed chamber. For a series $W$ in this chamber, put
\begin{equation}\label{eq:114}
 \mathcal L_{N,P}(W)=[p^N]_{p\ \mathrm{larger}}\,(1-Pp)\,W .
\end{equation}
The coefficient $\mathcal L_{N,P}(W)$ is a Laurent series in $z_2,\ldots,z_k$. The operator is linear, and $\mathcal L_{N,P}(HW)=H\mathcal L_{N,P}(W)$ whenever $H$ is independent of $p$ and the product is defined in this chamber.

\begin{lem}\label{eq115n116} Let $q$ be smaller than $p$. With $w(p,q)=g_{N,P}(p)\,g_{N,P}(q)\,F_v(u(p),u(q))$ and $v=P(1-P)$,
\begin{equation}\label{eq:142}
 \mathcal L_{N,P}\bigl(g_{N,P}(p)\bigr)=0,\qquad \mathcal L_{N,P}\bigl(w(p,q)\bigr)=-\mathfrak{r}_{N,P}(q),
\end{equation}
where
\begin{equation}\label{eq:143}
 \mathfrak{r}_{N,P}(q)=\frac{(-1)^{N-1}q^{2N}(1+q)}{(1-q)^{2N+1}(1-Pq)}\Bigl(1+\frac{P(1-P)(1-q)^2}{q}\Bigr).
\end{equation}
The series $\mathfrak{r}_{N,P}(q)$ is ordinary, of valuation at least $2N-1$.
\end{lem}

\begin{proof}
 By definition, \[(1-Pp)\,g_{N,P}(p)=(1-2p)/(1-p)^{N+1}.\] Since $[p^m](1-p)^{-N-1}=\binom{N+m}{m}$, the coefficient of $p^N$ is
\[
 \binom{2N}{N}-2\binom{2N-1}{N-1}=0 ,
\]
because $\binom{2N}{N}=\binom{2N-1}{N}+\binom{2N-1}{N-1}=2\binom{2N-1}{N-1}$.

After canceling $1-Pp$ against the denominator of $g_{N,P}(p)$,
\[
 (1-Pp)\,w(p,q)=\frac{1-2p}{(1-p)^{N+1}}\ g_{N,P}(q)\ F_v\bigl(u(p),u(q)\bigr).
\]
By \eqref{eq:CN}, its coefficient of $p^N$, with $p$ larger than $q$, is the sum of the residues at $p=0$ and at the small pole $p=\bar q$ of the rational function
\begin{equation}\label{eq:118}
 F(p,q)=\frac{1-2p}{[p(1-p)]^{N+1}}\ g_{N,P}(q)\ \frac{(u(p)-u(q))\,(1-v\,u(p)u(q))}{J(u(p),u(q))} .
\end{equation}
Write $\Res_a$ for the residue of $F$ at $p=a$. We will obtain $\mathcal L_{N,P}(w)=\Res_0+\Res_{\bar q}$ by pairing the poles of $F$.

For generic $q$ and $P$, the only possible finite poles of $F$ as a function of $p$ are $0$ and $1$, from $[p(1-p)]^{N+1}$, and the zeros of $J(u(p),u(q))$. By \eqref{eq:twofact}, the latter come from the four factors $s(p,q)$, $1-pq$, $h(p,q)$, and $h(q,p)$, respectively. They are
\[
 p=\bar q,\qquad p=\frac1q,\qquad p=\frac1{1-q},\qquad p=1-\frac1q.
\]
There is no pole at $p=1/P$ because the factor $1-Pp$ has canceled.

Since $u(1-p)=u(p)$ and $1-2(1-p)=-(1-2p)$, we have $F(1-p,q)=-F(p,q)$.
Thus the differential $F(p,q)\,dp$ is invariant under $p\mapsto1-p$, and its residues at $p=a$ and $p=1-a$ agree. In particular,
\[
 \Res_0=\Res_1,\quad \Res_{\bar q}=\Res_{1/(1-q)}\ \ \bigl(\text{since }1-\bar q=\tfrac1{1-q}\bigr),\quad \Res_{1/q}=\Res_{1-1/q}.
\]

In $p$, the numerator of $F$ has degree at most $1+2+2=5$ and the denominator has degree $(2N+2)+4$, because $J(u_1,u_2)$ contains $u_1^2u_2^2$. Thus, $F=O(p^{-2N-1})$ as $p\to\infty$, and $2N+1\ge3$.
The residue at infinity is therefore zero. By the partial-fraction argument of Section~\ref{sec:conv}, the finite residues sum to zero. Hence
\[
 2\,(\Res_0+\Res_{\bar q}+\Res_{1/q})=0,\qquad\text{so}\qquad \mathcal L_{N,P}(w)=\Res_0+\Res_{\bar q}=-\Res_{1/q}.
\]

We now evaluate the residue at $p_0=1/q$. The only factor of the denominator of $F$ that vanishes at $p_0$ is $1-pq=-q\,(p-p_0)$. Thus $\Res_{1/q}$ is the value at $p_0$ of the remaining factors, divided by $-q$. The values needed are
\begin{center}
\begin{tabular}{@{}l@{\qquad}l@{\qquad}l@{}}
\toprule
$u(p_0)=-\dfrac{1-q}{q^2}$ & $u(p_0)\,u(q)=-\dfrac{(1-q)^2}{q}$ & $1-2p_0=-\dfrac{2-q}{q}$\\[8pt]
$u(p_0)-u(q)=-\dfrac{(1-q)(1+q^3)}{q^2}$ & $s(p_0,q)=\dfrac{1-q+q^2}{q}$ & $h(p_0,q)=\dfrac{2q-1}{q}$\\[8pt]
$h(q,p_0)=2-q$ & & \\
\bottomrule
\end{tabular}
\end{center}
Hence,
\begin{align*}
 \Res_{1/q}&=u(p_0)^{-N-1}\, g_{N,P}(q)\cdot\frac{(1-2p_0)\,(u(p_0)-u(q))}{-q\,s(p_0,q)\,h(p_0,q)\,h(q,p_0)}\cdot\bigl(1-v\,u(p_0)u(q)\bigr)\\
 &=\frac{(-1)^{N+1}q^{2N+2}}{(1-q)^{N+1}}\cdot\frac{1-2q}{(1-q)^{N+1}(1-Pq)}\cdot\frac{(1-q)(1+q)}{q^2(1-2q)}\cdot\Bigl(1+\frac{v(1-q)^2}{q}\Bigr).
\end{align*}
Thus $\Res_{1/q}=\mathfrak{r}_{N,P}(q)$ and $\mathcal L_{N,P}(w)=-\mathfrak{r}_{N,P}(q)$. The calculation gives a rational identity, which we now expand at $q=0$.

The bracket in \eqref{eq:143} is $\bigl(q+v(1-q)^2\bigr)/q$. Thus
\[\mathfrak{r}_{N,P}(q)=(-1)^{N-1}q^{\,2N-1}(1+q)\bigl(q+v(1-q)^2\bigr)/\bigl((1-q)^{2N+1}(1-Pq)\bigr),\] an ordinary series whose terms have degree at least $2N-1$.
\end{proof}

\begin{lem}\label{eq125} Let $k,N\ge1$ and let $\mu_i$ be integers with $0\le\mu_i\le N-1$ for $2\le i\le k$. Then
\begin{equation}\label{eq:151}
 [z_1^{\,N}z_2^{\,\mu_2}\cdots z_k^{\,\mu_k}]\ (1-Pz_1)\,\frac{W_{k,N,P}}{J_k}=0 .
\end{equation}
\end{lem}

\begin{proof}
For $k=1$, we have $W_{1,N,P}=g_{N,P}(z_1)$ and $J_1=1$, so the assertion follows from \eqref{eq:142}. For $k\ge2$, expansion along the first row by (P1) gives
\[
 W_{k,N,P}=\sum_{j=2}^{k}(-1)^{j}\,w(z_1,z_j)\ W_{k-2,N,P}(z_2,\dots,\widehat{z_j},\dots,z_k)\ +\ (\text{border term}),
\]
where the border term occurs only for odd $k$. Its sign is $(-1)^{k+1}=1$, so it equals $g_{N,P}(z_1)W_{k-1,N,P}(z_2,\ldots,z_k)$. Each Pfaffian on the right is independent of $z_1$.

Apply $\mathcal L_{N,P}$ to $W_{k,N,P}$. By \eqref{eq:142}, $\mathcal L_{N,P}(w(z_1,z_j))=-\mathfrak{r}_{N,P}(z_j)$ and $\mathcal L_{N,P}(g_{N,P}(z_1))=0$. Thus
\begin{equation}\label{eq:150}
 \mathcal L_{N,P}(W_{k,N,P})=\sum_{j=2}^{k}(-1)^{j+1}\,\mathfrak{r}_{N,P}(z_j)\ W_{k-2,N,P}(z_2,\dots,\widehat{z_j},\dots,z_k).
\end{equation}
The product $J_k=\prod_c(1-z_c)^{c-1}$ does not contain $z_1$. Thus, the coefficient of $z_1^{\,N}$ in $(1-Pz_1)\,W_{k,N,P}/J_k$ is $\mathcal L_{N,P}(W_{k,N,P})/J_k$.

In the $j$th summand of \eqref{eq:150}, the factor $\mathfrak{r}_{N,P}(z_j)$ has valuation at least $2N-1$ in $z_j$, and the Pfaffian is independent of $z_j$. Dividing by $J_k$ introduces only nonnegative powers of $z_j$.
Hence every monomial has $z_j$-exponent at least $2N-1>\mu_j$. The desired coefficient vanishes in each summand. It follows that
\begin{align*}
 [z_1^{\,N}z_2^{\,\mu_2}\cdots z_k^{\,\mu_k}]\ (1-Pz_1)\,\frac{W_{k,N,P}}{J_k}&=[z_2^{\,\mu_2}\cdots z_k^{\,\mu_k}][z_1^{N}](1-Pz_1)\,\frac{W_{k,N,P}}{J_k}\\
 &=[z_2^{\,\mu_2}\cdots z_k^{\,\mu_k}]\frac{\mathcal L_{N,P}(W_{k,N,P})}{J_k}=0.
 \end{align*}
\end{proof}

%% ------------------------------------------------------------------
\subsection{The candidate has the capped coefficients}\label{sec:t262}

\begin{prop}\label{Prop22.1} For all positive integers $k,N$ and every state $\mu\in\mathcal{ST}_k$ with $\mu_1=N$,
\begin{equation}\label{eq:126}
 c_{k,N,P}(\mu)=P\,c_{k,N,P}(\mu^-),
\end{equation}
with $\mu^-$ defined as in \eqref{eq:138}.
\end{prop}
\begin{proof}
First suppose that $\mu$ is a full-sector vector and $N\ge k$. Since $\mu_1=N$ and the parts decrease strictly, $0\le\mu_i\le N-1$ for $i\ge2$. Put $A=A_{k,N,P}$, so $W_{k,N,P}=E_kA$. By Lemma~\ref{eq125},
\[
 [z_1^{\,N}z_2^{\,\mu_2}\cdots z_k^{\,\mu_k}]\ (1-Pz_1)\,\frac{E_kA}{J_k}=0 .
\]
This implies that
\[
 [z_1^{\,N}z_2^{\,\mu_2}\cdots z_k^{\,\mu_k}]\frac{E_kA}{J_k}=P\,[z_1^{\,N-1}z_2^{\,\mu_2}\cdots z_k^{\,\mu_k}]\frac{E_kA}{J_k}.
\]
Apply Lemmas~\ref{Prop14.1} and~\ref{Lemma20.2} coefficientwise in $P$, as justified by Lemma~\ref{Lemma19.1}. The left-hand side is $c_{k,N,P}(\mu)$ and the right-hand side is $P\,c_{k,N,P}(\mu^-)$. This proves \eqref{eq:126} in the full sector when $N\ge k$.

Now let $\mu$ be any state with $\mu_1=N$, and put $\ell=\operatorname{len}(\mu)$. The $\ell$ positive parts are distinct and at most $N$, so $1\le\ell\le N$. Set $\nu=(\mu_1,\ldots,\mu_\ell)$. The full-sector case in rank $\ell$ gives $c_{\ell,N,P}(\nu)=P\,c_{\ell,N,P}(\nu^-)$. By \eqref{eq:138}, appending $k-\ell$ zeros to $\nu$ and $\nu^-$ yields $\mu$ and $\mu^-$, respectively. Stability in Lemma~\ref{Recurrence110} now gives \eqref{eq:126}.
\end{proof}

\begin{thm}\label{Theorem22.2} Fix $k\ge1$. For every $N\ge0$ and every $\mu\in\mathcal{ST}_k$ with $\mu_1\le N$,
\begin{equation}\label{eq:127t}
 c_{k,N,P}(\mu)=\boldsymbol{\alpha}_N(P)(\mu),
\end{equation}
where the recurrence in \eqref{eq:9} is extended to all states in $\mathcal{ST}_k$. For $0\le N\le n$, its restriction to $\mathcal{I}_{n,k}$ agrees with the boundary row defined there, since $\lambda\le\mu\in\mathcal{I}_{n,k}$ implies $\lambda\in\mathcal{I}_{n,k}$. The initial value is $\boldsymbol{\alpha}_0(P)=\mathbf{e}_0$, and for every $N\ge1$ the recurrence is
 \[\boldsymbol{\alpha}_N(P)(\mu)=\mathbf 1_{\mu_1\le N}\,P^{\mathbf 1_{\mu_1=N}}\sum_{\lambda\le \mu}\boldsymbol{\alpha}_{N-1}(P)(\lambda).\]
\end{thm}

\begin{proof}
We prove the theorem by induction on $N$.

When $N=0$, the only state with $\mu_1\le0$ is $\mu=0$, and $c_{k,0,P}(0)=1=\boldsymbol{\alpha}_0(P)(0)$ by Lemma~\ref{Recurrence110}.

For the induction step, let $N\ge1$ and assume \eqref{eq:127t} for $N-1$.

First suppose that $\mu_1<N$.
For every $\lambda\le\mu$ we have $\lambda_1\le N-1$, so Lemma~\ref{Recurrence110} and the induction hypothesis give
\[
 c_{k,N,P}(\mu)
 =\sum_{\lambda\le\mu}c_{k,N-1,P}(\lambda)
 =\sum_{\lambda\le\mu}\boldsymbol{\alpha}_{N-1}(P)(\lambda)
 =\boldsymbol{\alpha}_N(P)(\mu).
\]

Now suppose that $\mu_1=N$. By \eqref{eq:138}, $\mu^-$ is a state with first part $N-1$. We claim that
\begin{equation}\label{eq:154}
 \{\lambda:\ \lambda\le \mu,\ \lambda_1<N\}=\{\lambda:\ \lambda\le \mu^-\}.
\end{equation}
If $\lambda\le \mu^-$, then $\lambda\le \mu$ and $\lambda_1\le N-1$. Conversely, let $\lambda\le \mu$ and $\lambda_1\le N-1$. A state is strictly decreasing in its positive entries, so $\lambda_i\le\max(N-i,0)$ for every $i$.
Together with $\lambda_i\le \mu_i$, this gives $\lambda_i\le\min\{\mu_i,\max(N-i,0)\}=\mu^-_i$.

Next, we compute
\begin{align*}
c_{k,N,P}(\mu)&=P\,c_{k,N,P}(\mu^-)&&\text{(by Proposition~\ref{Prop22.1})}\\
&=P\sum_{\lambda\le \mu^-}\boldsymbol{\alpha}_{N-1}(P)(\lambda)&&\text{(by the previous case for $\mu^-$, since $\mu^-_1<N$)}\\
&=P\sum_{\lambda\le \mu,\ \lambda_1<N}\boldsymbol{\alpha}_{N-1}(P)(\lambda)&&\text{(by \eqref{eq:154})}\\
&=P\sum_{\lambda\le \mu}\boldsymbol{\alpha}_{N-1}(P)(\lambda)&&\text{(as $\boldsymbol{\alpha}_{N-1}(P)(\lambda)=0$ for $\lambda_1\ge N$)}\\
&=\boldsymbol{\alpha}_N(P)(\mu)&&\text{(by definition with $\mu_1=N$)}.
\end{align*}
This completes the induction.
\end{proof}

%% ------------------------------------------------------------------
\subsection{The marked lower identity}\label{sec:p271}

\begin{lem}\label{Prop23.1} For $k\ge1$, with $\Psi_{(0)}=\Psi_0=\widehat D_k(\mathbf{z})$,
\begin{equation}\label{eq:155}
 \sum_{j\ge0}P^{\,j}\,\Psi_{(j)}(\mathbf{z})=\frac{\widehat D_{k+1}(z_1,\dots,z_k,P)}{\prod_{i=1}^{k}(1-Pz_i)} .
\end{equation}
\end{lem}

\begin{proof}
For $j\ge1$, the state $(j)$ has one head variable. By \eqref{eq:Qheads}, written as a sum over the choice of the head $z_i$,
\begin{equation}\label{eq:130s}
 \Psi_{(j)}(\mathbf{z})=\sum_{i=1}^{k}z_i^{\,j}\,\widehat D_{k-1}(\mathbf{z}_{\hat\imath})\prod_{b\ne i}\frac{h(z_b,z_i)\,s(z_i,z_b)}{z_i-z_b},
\end{equation}
where $\mathbf{z}_{\hat\imath}$ denotes the variables other than $z_i$.
By Theorem~\ref{Theorem11.2}, $\Psi_{(j)}$ has valuation at least $j$, so the sum over $j$ is coefficientwise finite in $\mathbf z$. We may first sum \eqref{eq:130s} in $\mathbb Q(z_1,\ldots,z_k)[[P]]$, where $\sum_{j\ge1}P^jz_i^j=Pz_i/(1-Pz_i)$. Including the $j=0$ term gives
\begin{equation}\label{eq:157}
 \sum_{j\ge0}P^{\,j}\Psi_{(j)}(\mathbf{z})=\widehat D_k(\mathbf{z})+\sum_{i=1}^{k}\frac{Pz_i}{1-Pz_i}\,\widehat D_{k-1}(\mathbf{z}_{\hat\imath})\prod_{b\ne i}\frac{h(z_b,z_i)\,s(z_i,z_b)}{z_i-z_b}.
\end{equation}

Regard the right-hand sides of \eqref{eq:157} and \eqref{eq:155} as rational functions of $P$ over $\mathbb{Q}(z_1,\ldots,z_k)$. Their only possible finite poles are simple poles at $P=1/z_i$.

Fix $i$. Since $1-Pz_i=-z_i(P-1/z_i)$, the residue of $B(P)/(1-Pz_i)$ at $P=1/z_i$ is $-B(1/z_i)/z_i$ whenever $B$ is regular there.
In \eqref{eq:157}, only the $i$th summand can have this pole. Its residue is
\[
 -\frac{1}{z_i}\widehat D_{k-1}(\mathbf{z}_{\hat\imath})\prod_{b\ne i}\frac{h(z_b,z_i)\,s(z_i,z_b)}{z_i-z_b}.
\]
For the right-hand side of \eqref{eq:155}, the residue is $-\widehat D_{k+1}(\mathbf{z},1/z_i)\big/\bigl(z_i\prod_{b\ne i}(1-z_b/z_i)\bigr)$.
Now $\widehat D_{k+1}(\mathbf{z},P)=D_{k+1}(u_1,\dots,u_k,u(P))$, where $u_i=u(z_i)$, and at $P=1/z_i$, the last argument is $g=u(1/z_i)=-(1-z_i)/z_i^2$. By \eqref{eq:twofact}, $J(u_i,g)=0$. Thus Lemma~\ref{Prop10.2} gives
\[\widehat D_{k+1}(\mathbf{z},1/z_i)=D_{k+1}(u_1,\dots,u_k,g)=\widehat D_{k-1}(\mathbf{z}_{\hat\imath})\prod_{b\ne i}(1-u_i\,g\,u_b).\]

For each $b\ne i$, since $u_i\,g=-(1-z_i)^2/z_i$, we have
\begin{equation}\label{eq:158}
 \frac{1-u_i\,g\,u_b}{1-z_b/z_i}=\frac{z_i+(1-z_i)^2u_b}{z_i-z_b}=\frac{h(z_b,z_i)\,s(z_i,z_b)}{z_i-z_b},
\end{equation}
where the last step is the factorization $t+(1-t)^2u(y)=h(y,t)\,s(t,y)$ (see the proof of Theorem~\ref{Theorem10.3} in Section~\ref{sec:t43}).
The residues agree at each $P=1/z_i$. The difference of the two functions therefore has no finite poles and is a polynomial in $P$.

The right-hand side of \eqref{eq:157} is bounded at infinity because $Pz_i/(1-Pz_i)\to-1$ as $P\to\infty$.
In \eqref{eq:155}, the numerator has degree at most $\theta_{k+1}$ in $v=P(1-P)$ by Proposition~\ref{Prop10.1}, hence at most $2\theta_{k+1}\le k$ in $P$. The denominator has degree $k$, so this function is bounded at infinity as well.
Their difference is therefore constant in $P$.

At $P=0$, the right-hand side of \eqref{eq:157} is $\widehat D_k(\mathbf z)$. By Proposition~\ref{Prop10.1}, the right-hand side of \eqref{eq:155} is then $\widehat D_{k+1}(\mathbf z,0)=\widehat D_k(\mathbf z)$. This proves equality of the rational functions. Their expansions at $P=0$ consequently agree, proving \eqref{eq:155}.
\end{proof}

\begin{lem}\label{Identity134} For $k\ge1$ and $N\ge0$,
\[
 A_{k,N,P}=R_k\,d_k^{-(N-1)}\sum_{j\ge0}P^{\,j}\psi_{(j)}.
\]
\end{lem}

\begin{proof} Divide \eqref{eq:155} by $\widehat D_k(\mathbf{z})$, whose constant term is $1$. Since $\psi_\lambda=\Psi_\lambda/\widehat D_k$, this gives
\[
 \sum_{j\ge0}P^{\,j}\psi_{(j)}(\mathbf{z})=\frac{\widehat D_{k+1}(\mathbf{z},P)}{\widehat D_k(\mathbf{z})\prod_i(1-Pz_i)}.
\]
 Multiplying by $R_k\,d_k^{-(N-1)}$, where $R_k=\widehat D_k^2\prod_i\chi(z_i)\prod_{i<j}\kappa(z_i,z_j)$, we obtain
\[
 R_k\,d_k^{-(N-1)}\sum_{j\ge0}P^{\,j}\psi_{(j)}(\mathbf{z})=\widehat D_k(\mathbf{z})\,\widehat D_{k+1}(\mathbf{z},P)\prod_{i}\frac{\chi(z_i)\,(1-z_i)^{-(N-1)}}{1-Pz_i}\prod_{i<j}\kappa(z_i,z_j).
\]
Since $\chi(z)\,(1-z)^{-(N-1)}=(1-2z)/(1-z)^{N+1}$, the right side is the formula \eqref{eq:129} for $A_{k,N,P}(\mathbf{z})$.
\end{proof}

\begin{thm}[Marked lower identity]\label{thm:lower}
For $1\le k\le n$, the row vectors satisfy $\boldsymbol{\alpha}(P)=\boldsymbol{\alpha}_n(P)=\boldsymbol{\rho}(P)\,K_n$ on $\mathcal{I}_{n,k}$.
\end{thm}
\begin{proof} Let $\mu\in \mathcal{I}_{n,k}$. We compute $c_{k,n,P}(\mu)$, the coefficient of $\mathrm{GP}_\mu$ in $A_{k,n,P}$, in two ways.

First, Lemma~\ref{Identity134} with $N=n$ gives
 \[A_{k,n,P}=\sum_{j\ge0}P^{\,j}\,R_k\,d_k^{-(n-1)}\psi_{(j)}.\]
By Lemma~\ref{Lemma13.1}, each summand belongs to $\Gamma_k$ coefficientwise in $P$. The $j$th summand has valuation at least $j$ in the $z$-variables, so by Theorem~\ref{Prop9.2}(b) only $j\le|\mu|$ can contribute to the coefficient of $\mathrm{GP}_\mu$. We may therefore take this coefficient term by term, obtaining
\begin{equation}\label{eq:163}
 c_{k,n,P}(\mu)=\sum_{j\ge0}P^{\,j}\,\bigl[\mathrm{GP}_\mu\bigr]R_k\,d_k^{-(n-1)}\psi_{(j)} .
\end{equation}
Lemma~\ref{Lemma14.3} gives the stronger vanishing for $j>\mu_1$. Since $\mu_1\le n$, we can truncate the sum at $j=n$. For $0\le j\le n$, the state $(j)$ belongs to $\mathcal{I}_{n,k}$, and \eqref{eq:11} gives
 \[[\mathrm{GP}_\mu]\,R_k\,d_k^{-(n-1)}\psi_{(j)}=K_n\bigl((j),\mu\bigr).\]
The row $\boldsymbol{\rho}(P)$ has entry $P^j$ at $(j)$, with $(0)$ the empty state, and vanishes on states of length at least two.
Thus \eqref{eq:163} becomes \[c_{k,n,P}(\mu)=\sum_{j=0}^{n}P^{\,j}K_n\bigl((j),\mu\bigr)=\bigl(\boldsymbol{\rho}(P)\,K_n\bigr)(\mu).\]

Second, since $\mu_1\le n$, Theorem~\ref{Theorem22.2} with $N=n$ gives
 \[c_{k,n,P}(\mu)=\boldsymbol{\alpha}_n(P)(\mu).\]

Comparing the two expressions for $c_{k,n,P}(\mu)$ gives $\boldsymbol{\alpha}_n(P)(\mu)=(\boldsymbol{\rho}(P)K_n)(\mu)$ for every $\mu\in \mathcal{I}_{n,k}$.
\end{proof}

%% ------------------------------------------------------------------
\clearpage
\section{Proof of the main theorem}\label{sec:refmain}
We now combine the three matrix identities to prove Theorem~\ref{mainthm}, restated here for convenience.
\begin{thm}\label{Theorem25.1} For all integers $m\ge0$ and $1\le k\le n$, \[\mathcal G_{m,n,k}(P,Q)=\mathcal M_{m,n,k}(P,Q).\]
Equivalently, for all integers $p,q\ge0$, the number of $[m,n,k]$-Gog trapezoids with $p$ minima and $q$ maxima equals the number of $[m,n,k]$-Magog trapezoids with $p$ maxima and $q$ minima.
\end{thm}
\begin{proof}
Theorem~\ref{thm:identity1} gives $TK_n=K_n Z$. Theorem~\ref{Theorem15.14} gives $\mathbf b(Q)=K_n\mathbf c(Q)$ for $k\ge2$, and Proposition~\ref{Propex} gives the same identity for $k=1$. The lower boundary identity $\boldsymbol\alpha(P)=\boldsymbol\rho(P)K_n$ follows from Theorem~\ref{thm:lower}. Thus $K_n$ satisfies all three identities in \eqref{eq:12}.
Theorem~\ref{Theorem4.1} now gives the result for $m\ge1$ and for $m=0$ with $k\ge2$. The Dyck-word involution in Theorem~\ref{Dyckthm} proves the remaining case $m=0$, $k=1$.
\end{proof}

Both generating polynomials have nonnegative integer coefficients by their counting interpretations. Thus the identity holds in $\mathbb Z[P,Q]$. For $k=0$ both polynomials equal $1$ by convention.

Setting $P=Q=1$ gives the unrefined enumeration.
\begin{cor}\label{Corollary25.2} For all integers $m\ge0$ and $1\le k\le n$, we have $G_{n,k}(m)=M_{n,k}(m)$. For fixed $n,k$, the common count is a polynomial in $m$.
\end{cor}
\begin{proof}
Theorem~\ref{Theorem25.1} at $P=Q=1$ gives equality at every nonnegative integer $m$. By Remark~\ref{rmk:polynomiality}, each counting function agrees there with a polynomial in $m$. Two polynomials agreeing at all nonnegative integers coincide.
\end{proof}

\clearpage
\bibliographystyle{plain}

\bibliography{TriMaster}

\end{document}